\documentclass[11pt,reqno]{amsart}
\usepackage[T1]{fontenc}
\usepackage[utf8]{inputenc}
\usepackage{lmodern}
\usepackage{amsmath,amssymb,amsthm,mathtools}
\usepackage{mathrsfs}
\usepackage{geometry}
\usepackage{microtype,flafter}
\usepackage{xcolor,tikz}
\newif\ifKeepCuts       \KeepCutstrue       
\newcommand{\EstC}{\normalcolor C}
\long\def\TrimText#1{\ifKeepCuts{\normalcolor\ignorespaces#1}\fi}

\definecolor{linkblue}{RGB}{30,63,100}
\usepackage[colorlinks=true,linkcolor=linkblue,citecolor=linkblue,urlcolor=linkblue]{hyperref}
\hypersetup{pdftitle={Parameter selection and separatrix layers for steady Kolmogorov flows on near-square tori},pdfsubject={Steady Navier--Stokes flows, singular selection and internal layers},pdfkeywords={Kolmogorov flow, inviscid limit, separatrix, parameter selection}}
\usepackage{enumitem}
\setlist[enumerate]{leftmargin=*,itemsep=3pt}
\numberwithin{equation}{section}
\newtheorem{theorem}{Theorem}[section]
\newtheorem{proposition}[theorem]{Proposition}
\newtheorem{lemma}[theorem]{Lemma}
\newtheorem{corollary}[theorem]{Corollary}
\theoremstyle{definition}

\theoremstyle{remark}
\newtheorem{remark}[theorem]{Remark}
\newcommand{\T}{\mathbb T}
\newcommand{\R}{\mathbb R}
\newcommand{\Z}{\mathbb Z}
\newcommand{\eps}{\varepsilon}
\newcommand{\dd}{\,\mathrm d}
\newcommand{\ip}[2]{\langle #1,#2\rangle}
\newcommand{\norm}[1]{\lVert #1\rVert}
\newcommand{\F}{\mathcal F}

\newcommand{\sech}{\operatorname{sech}}

\newcommand{\diag}{\operatorname{diag}}
\newcommand{\Ran}{\operatorname{Ran}}
\newcommand{\Div}{\operatorname{div}}
\allowdisplaybreaks[2]
\title[Viscous Selection and Bifurcation of Steady Kolmogorov Flows]{Viscous Selection and Bifurcation of Steady Kolmogorov Flows on Nearly Square Tori}
\author{Zhi Chen}
\address{School of Mathematics and Statistics, Anhui Normal University, Wuhu 241002, China}
\email{zhichenmath@ahnu.edu.cn}
\author{Mingwen Fei}
\address{School of Mathematics and Statistics, Anhui Normal University, Wuhu 241002, China}
\email{mwfei@ahnu.edu.cn}
\author{Chen Gao}
\address{School of Mathematical Sciences, University of Science and Technology of China, Hefei 230026, China}
\email{gaochen@amss.ac.cn}
\author{Zhiwu Lin}
\address{School of Mathematical Sciences, Fudan University,
Shanghai 200433, China}
\email{zwlin@fudan.edu.cn}
\author{Lvqiao Liu}
\address{School of Mathematics and Statistics, Anhui Normal University, Wuhu 241002, China}
\email{lvqiaoliu@ahnu.edu.cn}
\date{}
\begin{document}
\begin{abstract}
In \cite{Okamoto1998}, Okamoto asked which steady Euler flows arise as
vanishing-viscosity limits of steady Kolmogorov flows. 
On nearly square tori, his formal expansion about the cellular state
\(H=-(\cos x+\cos y)/2\) yielded a first correction \(\phi\) for which
\((1+\Delta)\phi\) is logarithmically singular along the separatrices.

We construct a family of exact steady Navier--Stokes flows converging
to \(H\) and determine the corresponding aspect ratios. Let
\(\delta=\nu/\alpha\), where \(\nu\) is the viscosity and \(\alpha\) is
the aspect ratio, and let \(\mu\) be the coefficient of \(\cos x\) minus
that of \(\cos y\) in the stream function. For
\(\mu=\zeta\delta^{3/4}\), uniformly on each bounded interval of
\(\zeta\), we obtain
$1-\alpha^2=\kappa\delta^{3/2}+8\Gamma\mu^2+o(\delta^{3/2})$.
{A saddle-layer moment determines $\kappa$, which also admits a
representation in terms of dissipation along the separatrices.}
Here $\Gamma>0$ is a constant determined by the streamline
geometry of $H$. The quadratic dependence on $\mu$ implies that,
for a range of aspect ratios close to one, there exist at least
two distinct steady flows with the same viscosity and aspect ratio,
one with $\mu>0$ and the other with $\mu<0$.

%
%
For each fixed $M>\kappa$ and all sufficiently small $\delta>0$,
every mean-zero nonlaminar solution with
$0\le\gamma\le M\delta^{3/2}$ lies on this curve modulo horizontal
translations. Its unique nondegenerate fold at
$\gamma_*(\delta)\sim\kappa\delta^{3/2}$ determines the exact
number of nonlaminar solutions in this regime. We thus obtain a complete classification of mean-zero steady
Kolmogorov flows in this parameter regime, up to horizontal
translations.
%
%
\end{abstract}
\maketitle
\setcounter{tocdepth}{2}

\section{Introduction and main results}\label{sec:intro}

Consider the steady incompressible Navier--Stokes system
\begin{equation}\label{eq:physical}
 -\nu\Delta u+(u\cdot\nabla)u+\nabla \mathsf p
 =\nu\sin y\,e_1,\qquad \nabla\cdot u=0,
\end{equation}
on the rectangular torus
$\T_\alpha^2=(\R/(2\pi/\alpha)\Z)\times(\R/2\pi\Z)$.
{Here $e_1=(1,0)$.}
The forcing has the same viscosity factor as the diffusion. In this normalization the laminar flow $(\sin y,0)$ is a solution for every $\nu>0$ and $\alpha>0$.

On the square torus every stream function $a\cos x+b\cos y$ gives a
steady Euler flow. For $a=b=-1/2$, four separatrix edges join the two
saddles $(0,\pi)$ and $(\pi,0)$. 
This raises two natural questions. How do viscosity and the
aspect ratio constrain the first-harmonic coefficients $a$ and $b$?
How do the viscous layers along the separatrices contribute to
the asymptotic expansion of the stream function?

The classical bifurcation problem starts from the laminar flow
$(\sin y,0)$. Meshalkin and Sinai \cite{MeshalkinSinai1961} studied
its linear stability, and Iudovich \cite{Iudovich1965} established
bifurcation of steady flows for $0<\alpha<1$. Matsuda and Miyatake
\cite{MatsudaMiyatake2002} proved supercriticality for $\alpha$ close
to one. Chen and Price \cite{ChenPrice2006} constructed a circle of
steady solutions bifurcating supercritically at each critical Reynolds
number. Computer-assisted proofs have established the existence of
nontrivial steady solutions at prescribed parameter values
\cite{Watanabe2016} and of a symmetry-breaking bifurcation point
\cite{CaiWatanabe2021}.

Our starting point is the behavior of steady flows at large Reynolds
numbers. Okamoto and Sh\=oji \cite{OkamotoShoji1993} computed bifurcation
diagrams for varying Reynolds numbers and aspect ratios. Okamoto
observed internal layers numerically \cite{Okamoto1996} and derived a
formal expansion about the cellular state \cite[Section~3]{Okamoto1998}. Kim and Okamoto observed a sharp
internal layer in rhombic flows \cite{KimOkamoto2003}. Their later
computations exhibited large vortices under oscillatory forcing
\cite{KimOkamoto2010}, unimodal streamline patterns \cite{KimOkamoto2015},
and localized vorticity at small aspect ratios \cite{KimOkamoto2023}.
For nearly circular or elliptical eddies they compared the computed
vorticity with Prandtl--Batchelor theory \cite{KimOkamoto2020}.

Batchelor's closed-streamline argument \cite{Batchelor1956} gives
constant leading-order vorticity inside an unforced steady eddy.
For several interacting eddies, Childress and Kim
\cite{ChildressKim2001} derived vorticity selection conditions by
analyzing linearized boundary layers near a symmetric flow.
For a forced flow in a square with stress-free walls, Gallet and Young
\cite{GalletYoung2013} used a quasilinear model to predict the amplitude
of the large-scale vortex. Fei, Gao, Lin and Tao constructed steady
viscous flows converging to rigid rotation with the Batchelor--Wood
angular velocity in a disk \cite{FeiGaoLinTao2023} and to rotating
Euler shears in an annulus \cite{FeiGaoLinTao2024}. In smooth simply
connected domains, Drivas, Iyer and Nguyen \cite{DrivasIyerNguyen2024}
proved a sufficiency result for the Feynman--Lagerstrom condition
at the level of the periodic Prandtl equations.
For fixed $\alpha<1$ sufficiently close to one, Gao and Lin
\cite{GaoLin2026} constructed two viscous branches with distinct
nonsmooth Euler limits. 

The size of the body force matters for selection. Gui, Xie and Xu
\cite[Theorem~1.1 and Remark~1.4]{GuiXieXu2026} classified unforced
limits under their hypotheses in bounded planar domains and periodic
strips. They pointed out that forces of order $\nu$ can change the
selection. For forcing of this order in a periodic channel with slip
boundary conditions, Song and Tao \cite{SongTao2027} constructed
steady flows converging to a shear determined by the force, wall
velocity and flux. Equation~\eqref{eq:physical} has the same forcing
scale on a doubly periodic domain.

On the square torus, Coti Zelati, Elgindi and Widmayer
\cite{CotiZelatiElgindiWidmayer2023} constructed analytic steady Euler
flows near the Kolmogorov shear. By testing the viscous equation
against functions of the stream function, Okamoto \cite{Okamoto1994}
obtained a necessary condition for an Euler flow to arise as a viscous limit.
For the cellular state this condition holds by symmetry. Indeed,
for every smooth $g$, exchanging $x$ and $y$ gives
$\int_{\T^2}(\cos y-\cos x)\,g\bigl(-(\cos x+\cos y)/2\bigr)\,dx\,dy=0$.
This condition, however, gives no information on the rate
at which the aspect ratio approaches one as the viscosity vanishes.

A small imbalance between $a$ and $b$ separates the saddle values
and opens channels between neighboring cells. For prescribed cellular
flows, Childress and Soward \cite{ChildressSoward1989} studied the
effect of such channels on scalar transport. Related work on effective
diffusivity and separatrix layers includes
\cite{FannjiangPapanicolaou1994,NovikovPapanicolaouRyzhik2005}.

The same geometry arises in the eddy viscosity problem of Novikov
and Papanicolaou \cite{NovikovPapanicolaou2001}. Their cell problem,
after projection and rescaling, leads to the linear transport equation
underlying our selection law. In Theorem~\ref{jl:eddy-viscosity},
we resolve the sharp asymptotic question left open by their work
and identify the transition between closed cells and open channels.

For steady Kolmogorov flows, the interaction between viscous
smoothing along the separatrices and the splitting of the saddle
values gives rise to a nondegenerate fold. We determine its location
and obtain a complete classification of nonlaminar solutions
at the scale of the fold, without any a priori symmetry assumption
(Theorem~\ref{fold:main}). At a larger scale, a bifurcation from
the laminar flow yields a third nonlaminar solution
(Theorem~\ref{thm:laminarco}).

To our knowledge, this is the first rigorous determination
of the near-square fold and the first complete classification
of nonlaminar steady Kolmogorov flows in the critical regime
$0\le 1-\alpha^2\le M(\nu/\alpha)^{3/2}$, up to horizontal
translations. In particular, neither symmetry nor proximity to the cellular
state is assumed a priori.

Write $x=\alpha\xi,~ \xi\in(\R/(2\pi/\alpha)\Z)$, where $\xi$ is the first physical coordinate, and introduce
\begin{equation}\label{eq:parameters}
 \delta=\frac\nu\alpha,\qquad \gamma=1-\alpha^2,
 \qquad L_\gamma=(1-\gamma)\partial_x^2+\partial_y^2.
\end{equation}
{We consider divergence-free velocities of zero spatial mean and normalize their periodic stream functions to have zero mean.}
Let $\Psi$ be the physical stream function, so that $u=(\partial_y\Psi,-\partial_\xi\Psi)$, and set
$\psi(x,y)=\Psi(x/\alpha,y)$ on the fixed torus $\T^2=(\R/2\pi\Z)^2$.
The chain rule gives
\[
 u(\xi,y)=(\psi_y,-\alpha\psi_x)(\alpha\xi,y),\qquad
 \omega(\xi,y)=-\Delta_{\xi,y}\Psi(\xi,y)
               =-(L_\gamma\psi)(\alpha\xi,y).
\]
Thus, with \(J(f,g)=f_xg_y-f_yg_x\), the transport term takes the form
\[
(u\cdot\nabla_{\xi,y}\omega)(\xi,y)
=\alpha J(\psi,L_\gamma\psi)(\alpha\xi,y).
\]
 Dividing the curl equation by $\alpha$ gives
\begin{equation}\label{eq:F}
 \F_\delta(\psi,\gamma)
 :=\delta\bigl(L_\gamma^2\psi+Y\bigr)
   +J(\psi,L_\gamma\psi)=0,~~~(x,y)\in\T^2,
\end{equation}
where
\begin{equation}\label{eq:basic}
 X=\cos x,\quad Y=\cos y,\quad S=\sin x\sin y,
 \quad \psi_0=-\tfrac12(X+Y),\quad F_0=\tfrac12(Y-X).
\end{equation}
For $\alpha=1$ the velocity associated with $\psi_0$ is
$u_0=(\tfrac12\sin y,-\tfrac12\sin x)$. Since $-\Delta\psi_0=\psi_0$,
its vorticity is constant along the streamlines of $u_0$ and $u_0\cdot\nabla\omega_0=0$. Thus $u_0$ solves the steady Euler vorticity equation.

We use the normalized measure $\dd A=(4\pi^2)^{-1}\,dx\,dy$ on $\T^2$.
{We write $\langle f\rangle=\int_{\T^2} f\,\dd A$.}
Let $E^s$ consist of real, mean-zero elements of $H^s(\T^2)$ invariant under $(x,y)\mapsto(-x,-y)$, with invariance understood by duality for $s<0$ (i.e., $\langle f,\eta(x,y)\rangle
=\langle f,\eta(-x,-y)\rangle$).

For $k=(k_x,k_y)\in\Z^2$, write $e_k(x,y)=\exp\big(i(k_x x+k_y y)\big)$.  
{Let $P$ be the Fourier projection onto $|k|^2\ge2$. Thus, if} \(f\) has the Fourier expansion \(f=\sum_{k\in\mathbb Z^2}\widehat f_k e_k\), then
$Pf=\sum_{|k|^2\ge 2}\widehat f_k e_k$.
On $E^s$ the first eigenspace of $-\Delta$ is spanned by $X$ and $Y$ because the two first $\sin x,\sin y$ modes are centrally odd. The inverses of $1+\Delta$ and $1+L_\gamma$ below act on $\Ran P$.
{For $|\gamma|<1/4$ and $|k|^2\ge2$, the eigenvalue of $-L_\gamma$ satisfies $(1-\gamma)k_x^2+k_y^2-1\ge |k|^2/4$, so both inverses gain two derivatives uniformly.}
{
At $\gamma=0$, set $\psi=\psi_0+\delta\phi$ to compute the
first variation of $J(\psi,\Delta\psi)$ in the direction $\phi$.
} Since \(\Delta\) is linear and \(J\) is bilinear,
\[
\begin{aligned}
J(\psi_0+\delta\phi,\Delta\psi_0+\delta\Delta\phi)=J(\psi_0,\Delta\psi_0)+\delta\bigl[J(\phi,\Delta\psi_0)+J(\psi_0,\Delta\phi)\bigr]+\delta^2J(\phi,\Delta\phi).
\end{aligned}
\]

To combine these terms, use \(\Delta\psi_0=-\psi_0\) and the antisymmetry \(J(f,g)=-J(g,f)\). 
By linearity in the second argument,
\[
J(\phi,\Delta\psi_0)+J(\psi_0,\Delta\phi)
=J(\psi_0,\phi)+J(\psi_0,\Delta\phi)
=J\bigl(\psi_0,(1+\Delta)\phi\bigr).
\]
Also $\Delta^2\psi_0+Y=F_0$. Thus the order-$\delta$ equation for $Q_0=(1+\Delta)\phi$ is
$KQ_0=-F_0$, where $K=J(\psi_0,\cdot)$. For any smooth function \(f\), we have
$K\bigl(f(X+Y)\bigr)=0$.
It follows that \({Q_0-f(X+Y)}\) also satisfies the transport equation \(KQ=-F_0\).

Define a particular solution
\begin{align}
 Q_0(x,y)&=\log\left|\cos\frac{x+y}{2}\right|
          -\log\left|\cos\frac{x-y}{2}\right|,
          \label{eq:Q0}\\
 \phi&=(1+\Delta)^{-1}Q_0
 =\sum_{n=1}^\infty
 \frac{2(-1)^n}{n(1-2n^2)}\sin(nx)\sin(ny).
 \label{eq:phi}
\end{align}
In Okamoto's formal expansion, the first-order coefficient $\psi^{0,1}$ satisfies
$(1+\Delta)\psi^{0,1}=Q_0-f(X+Y)$, where $f(X+Y)$ is an undetermined function constant along the Euler streamlines. {For a mean-zero solution in our symmetry class, compatibility requires $\langle f(X+Y)\rangle=\langle (X+Y)f(X+Y)\rangle=0$, since the $X$ and $Y$ moments agree by exchange symmetry.} Setting $f=0$ gives $\psi^{0,1}=\phi+c_1X+c_2Y$, with the last two terms in the kernel of $1+\Delta$. Okamoto also found $\gamma(0,1)=0$, the coefficient of the pure $\delta$ term in his two-parameter expansion of $1-\alpha^2$. The theorem below identifies $\phi$ as the $H^2$ limit of $(\psi_\delta-\psi_0)/\delta$ and gives the first nonzero term in $1-\alpha_\delta^2$ (i.e., \eqref{eq:main-parameter}) along the normalized family.

{Okamoto's computations at turning points suggested that $\delta\phi$
accurately predicts the diagonal Fourier coefficients of the stream
function at intermediate wave numbers \cite[Fig.~3~(right) and (11)]{Okamoto1998}.
For the fixed-$Y$ solutions of Theorem~\ref{thm:main},
Proposition~\ref{diag:window} makes this prediction precise.
The relative error in approximating $\widehat{\psi_\delta}_k$ by
$\delta\widehat\phi_k$ tends to zero uniformly for $k=(\pm n,\pm n)$,
$1\le n\le N_\delta$, whenever $N_\delta\sqrt\delta\,(1+|\log\delta|)\to0$.}

The logarithms belong to $L^p$ for every $1\le p<\infty$. {By the product-to-sum formula, each product $\sin(nx)\sin(ny)$ has frequencies $(\pm n,\pm n)$ and Laplacian eigenvalue $-2n^2$. Thus $PQ_0=Q_0$.} The series for $Q_0$ in \eqref{eq:QFourier} gives $Q_0\notin H^1$, while elliptic regularity gives $\phi\in W^{2,p}$ for $1<p<\infty$. In particular, $\phi\in H^2$ and $\phi\notin H^3$.

\begin{theorem}\label{thm:main}
There exist $\delta_0>0$ and a family of aspect ratios and viscosities
$(\alpha_\delta,\nu_\delta)\in(0,1)\times(0,\infty)$, indexed by
$0<\delta<\delta_0$, such that
\begin{equation}\label{eq:main-parameter}
 \nu_\delta=\delta\alpha_\delta,\qquad
 1-\alpha_\delta^2=\kappa\delta^{3/2}+o(\delta^{3/2})
 \quad(\delta\downarrow0),
\end{equation}
where $\kappa=(32/\pi)\int_0^\infty\sech^2(\xi^2)\dd\xi$,
and the following holds for each pair in this family.
Set $\gamma_\delta=1-\alpha_\delta^2$.
Then \eqref{eq:F} has a smooth solution $\psi_\delta$ at
$(\delta,\gamma_\delta)$ satisfying
\begin{equation}\label{eq:gauge}
 \psi_\delta\in E^s\quad\text{for all }s,\qquad
 \ip{\psi_\delta}{Y}=-\frac14.
\end{equation}
Along this family, as $\delta\downarrow0$,
\begin{align}
 \psi_\delta&=\psi_0+\delta\phi+o_{H^2}(\delta),
 \label{eq:main-expansion}\\
 \delta^{-3/2}\norm{\nabla\Delta(\psi_\delta-\psi_0)}_2^2
 &\longrightarrow \frac\kappa8.
 \label{eq:main-H3}
\end{align}
In particular, $\norm{\psi_\delta-\psi_0}_{H^3}\approx\delta^{3/4}$.
{
Let $R_\delta=\psi_\delta-\psi_0-\delta\phi$, and let $\Pi_N$ be the
{Fourier projection onto $|k|\le N$. For $N=\lfloor\delta^{-1/4}\rfloor$,
\[
 \|R_\delta\|_{H^2}
 \approx \|(I-\Pi_N)R_\delta\|_{H^2}
 \approx \delta^{5/4}\sqrt{\log(1/\delta)}.
\]
}Moreover, $R_\delta/\|R_\delta\|_{H^2}\rightharpoonup0$ in $H^2$.
Hence no positive scalar family $t_\delta$ and fixed nonzero
$\Phi\in H^2$ satisfy $R_\delta=t_\delta\Phi+o_{H^2}(t_\delta)$.
}
Writing $\psi_\delta=-a_\delta X-\tfrac12Y+r_\delta$ with $Pr_\delta=r_\delta$, one also has
\begin{equation}\label{eq:main-first}
 a_\delta=\frac12+\frac\kappa2\delta^{3/2}+o(\delta^{3/2}).
\end{equation}
{
For each fixed $\delta>0$ the stream function is spatially real analytic.
With normalized Haar measure and
$\|f\|_{H^s}^2=\sum_{k\in\Z^2}(1+|k|^2)^s|\widehat f_k|^2$, one has
\[
 \frac{\psi_\delta-\psi_0}{\delta}\to\phi
    \quad\text{strongly in }H^s\quad(s<5/2),\qquad
 \frac{\|(\psi_\delta-\psi_0)/\delta\|_{H^{5/2}}^2}
      {\log(1/\delta)}\to\frac1{\sqrt2}.
\]
%
}
\end{theorem}

For the family in Theorem~\ref{thm:main}, the aspect ratio satisfies
$1-\alpha_\delta=\tfrac{\kappa}{2}\nu_\delta^{3/2}
+o(\nu_\delta^{3/2})$ as $\delta\downarrow0$.
Section~\ref{sec:physical} recovers a smooth periodic velocity field
$u_\delta$ solving \eqref{eq:physical} on $\T_{\alpha_\delta}^2$ with
viscosity $\nu_\delta$. On the fixed torus, the velocity
$\bar u_\delta(x,y)=u_\delta(x/\alpha_\delta,y)$ satisfies
\begin{equation}\label{eq:velocity-expansion}
 \bar u_\delta=
 \left(\tfrac12\sin y,-\tfrac12\sin x\right)
 +\nu_\delta(\phi_y,-\phi_x)+o_{H^1}(\nu_\delta).
\end{equation}

{
The logarithmic factor in the sharp $H^2$ remainder estimate
originates from an outgoing separatrix edge near a saddle.
A key observation is that the remainder retains its full
order in $H^2$ even after all Fourier modes
$|k|\leq\lfloor\delta^{-1/4}\rfloor$ are removed.
This concentration at high frequencies precludes a fixed
nonzero $H^2$ profile for the next term in the expansion.

Another consequence of \eqref{eq:main-H3} and
\eqref{eq:main-parameter} is a direct quantitative relation
between the deviation from the limiting Euler flow and
the geometry of the underlying torus.
Indeed, the common constant $\kappa$ cancels, yielding
$\lim_{\delta\downarrow0}\frac{\|\nabla\Delta(\psi_\delta-\psi_0)\|_2^2} {1-\alpha_\delta^2}=\frac18$.
}
\subsection*{Selection and the number of nonlaminar solutions}
We now allow both first harmonics to vary. Write $H=\psi_0$ and
$\mathcal C=(X-Y)/2$. For $\psi\in E^3$, set
\[
 h=(I-P)\psi=aX+bY=\sigma H+\mu\mathcal C,\qquad
 \sigma=-(a+b),\quad \mu=a-b.
\]
The detuning $\mu$ separates the saddle values of $h$,
since $h(0,\pi)=\mu$ and $h(\pi,0)=-\mu$.
Viscous smoothing along the separatrices contributes
$\kappa\delta^{3/2}$ to the aspect defect, while detuning contributes
$8\Gamma\mu^2$. These terms are comparable when $|\mu|\approx\delta^{3/4}$.

Lemma~\ref{jl:graph} characterizes the profile $\chi_{\rm g}$ induced
by detuning. It is constant along the regular streamlines of $H$.
With $\mathsf S=(1+\Delta)^{-1}P$ and $B=-\Delta^2\mathsf S$, its
energy $\Gamma>0$ and the tangent $D_{\rm det}$ to the selected Euler
curve at $\mu=0$ are given by
\[
 \Gamma=\|B^{1/2}\chi_{\rm g}\|_2^2,\qquad
 D_{\rm det}=-Y-\mathsf S\chi_{\rm g}.
\]
Two stream functions are identified if one is a horizontal translate
of the other. For a nonzero first horizontal harmonic we choose its
unique phase with zero $\sin x$ coefficient and negative $\cos x$
coefficient. The laminar solution is $\psi=-Y$.

\begin{theorem}\label{fold:main}
Fix $M>\kappa$. There exists $Z_M>0$ such that for all sufficiently
small $\delta>0$, equation~\eqref{eq:F} admits a smooth curve
$\zeta\mapsto(\psi_{\delta,\zeta},\gamma_{\delta,\zeta})$,
$|\zeta|\le Z_M$, of nonlaminar solutions in $E^3$ with the chosen
phase. Uniformly on this interval,
\[
 \mu=\zeta\delta^{3/4},\qquad
 \gamma_{\delta,\zeta}=\delta^{3/2}\Sigma_0(\zeta)+o_M(\delta^{3/2}),
 \qquad \Sigma_0(\zeta)=\kappa+8\Gamma\zeta^2.
\]
Every real, mean-zero, nonlaminar $H^3$ solution of \eqref{eq:F} with
$0\le\gamma\le M\delta^{3/2}$ has a nonzero first horizontal harmonic
and, after a horizontal translation, lies on this curve.

The curve has a unique nondegenerate fold at
$\zeta_*=\zeta_*(\delta)=o(1)$. Its detuning is
$\mu_*=\delta^{3/4}\zeta_*$, and the corresponding aspect defect
$\gamma_*=\gamma_{\delta,\zeta_*}$ satisfies
\begin{equation}\label{fold:slope}
 \gamma_*(\delta)=(\kappa+o(1))\delta^{3/2},\qquad
 \gamma_*'(\delta)=\bigl(\tfrac32\kappa+o(1)\bigr)\delta^{1/2}.
\end{equation}
The number of nonlaminar solutions modulo horizontal translations satisfies
\begin{equation}\label{fold:count}
 n_{\rm nl}(\delta,\gamma)=
 \begin{cases}
 0 & 0\le\gamma<\gamma_*(\delta),\\
 1 & \gamma=\gamma_*(\delta),\\
 2 & \gamma_*(\delta)<\gamma\le M\delta^{3/2}.
 \end{cases}
\end{equation}
Above the fold, order the two representatives by $\mu_-<\mu_+$.
Uniformly over the entire two-solution interval, for each $s<3$,
\begin{equation}\label{fold:split}
 \frac{\mu_\pm-\mu_*}{\sqrt{\gamma-\gamma_*}}
  =\pm\frac{1}{\sqrt{8\Gamma}}+o(1),\qquad
 \frac{\psi^+-\psi^-}{\sqrt{\gamma-\gamma_*}}
  =\frac{D_{\rm det}}{\sqrt{2\Gamma}}+o_{H^s}(1).
\end{equation}
For each sufficiently small fixed physical viscosity $\nu>0$, the same
count holds on
$0\le\gamma\le M\nu^{3/2}$ with threshold
$\widehat\gamma_*(\nu)\sim\kappa\nu^{3/2}$ on the same fold curve.
\end{theorem}

Theorem~\ref{jm:family} constructs the family on any bounded interval
of $\zeta$. The fixed-$Y$ solution of Theorem~\ref{thm:main} lies on this curve
at $\mu_\delta=-\tfrac{\kappa}{2}\delta^{3/2}+o(\delta^{3/2})$
(Corollary~\ref{det:identification}).
The classification in Section~\ref{fold:section} requires no prior
assumption of symmetry or proximity to $H$.
Even when $\gamma-\gamma_*=o(\delta^{3/2})$, formula~\eqref{fold:split}
describes the separation of the two branches about $\mu_*$ without
assuming that $\mu_*=0$.

\subsection*{Continuation and coexistence}
Theorem~\ref{thm:bridge} continues both branches to fixed aspect ratios
$\alpha<1$ close to one. For each such $\alpha$ and sufficiently small
viscosity, the two solutions coincide with those of Gao and
Lin~\cite{GaoLin2026} and have distinct nonsmooth Euler limits.
Along the continued family, as
$(\delta,\mu)\to(0,0)$ with no restriction on their relative sizes,
\[
 \gamma=\kappa\delta^{3/2}+8\Gamma\mu^2+o(\delta^{3/2}+\mu^2).
\]
For $0\le\gamma\le\gamma_0$ with $\gamma_0>0$ small and fixed,
this family accounts for all centrally even, mean-zero solutions
in a fixed $C^2$ neighborhood of $H$.

A further nonlaminar solution appears near the laminar flow on the
larger scale $\gamma\approx\delta$. Theorem~\ref{thm:laminarco}
locates the simple bifurcation from $\psi=-Y$ at
\[
 \gamma_{\rm L}(\delta)=\delta+\frac{\pi^2}{6}\delta^2+O(\delta^{7/3}).
\]
For $\gamma_{\rm L}(\delta)<\gamma\le\gamma_0$ and all sufficiently
small $\delta>0$, at least three nonlaminar solutions coexist at the
same viscosity and aspect ratio, modulo horizontal translations.

{
\subsection*{Eddy viscosity and the selection law}
Consider the periodic cell problem of Novikov and Papanicolaou
\cite{NovikovPapanicolaou2001}. In the coordinates of
Section~\ref{jl:eddy-section}, the prescribed stream function is
$H-\lambda\mathcal C$, where $0\le\lambda<1$ is the channel parameter.
At $\lambda=0$ the two saddles lie on the same level and the cells
are closed. For $\lambda>0$ the saddle values split to $\pm\lambda$,
opening channels between neighboring cells. We write $\mathrm{Re}>0$
for the Reynolds number and $\nu'(\mathrm{Re},\lambda)$ for the
coefficient of the eddy viscosity tensor defined by this cell problem.

Projecting the cell problem onto the higher modes gives the same frozen
transport operator as in the selection problem, with
$\delta=\mathrm{Re}^{-1}$ and $\mu=-\lambda$. Under this identification,
the rescaled detuning $\zeta=\mu/\delta^{3/4}$ equals $-\xi$, where
$\xi=\lambda\,\mathrm{Re}^{3/4}$ is the rescaled channel parameter.
The same even function $\Sigma_0$ that governs the aspect defect
also determines the eddy viscosity at this scale.
For each fixed $\xi\ge0$, Theorem~\ref{jl:eddy-viscosity} gives
\[
 \lim_{\mathrm{Re}\to\infty}
 \frac{\nu'(\mathrm{Re},\xi\,\mathrm{Re}^{-3/4})}{\mathrm{Re}^{5/2}}
 =\frac{1}{2\Sigma_0(\xi)}
 =\frac{1}{2(\kappa+8\Gamma\xi^2)}.
\]
At $\xi=0$ this sharpens the two-sided bounds of Novikov and
Papanicolaou for closed cells to an asymptotic formula with leading
constant $1/(2\kappa)$. For each fixed $0<\lambda<1$, the eddy
viscosity grows linearly with $\mathrm{Re}$. Its growth coefficient
$c_{\mathrm{NP}}(\lambda)$ satisfies
\[
 c_{\mathrm{NP}}(\lambda)
 :=\lim_{\mathrm{Re}\to\infty}\frac{\nu'(\mathrm{Re},\lambda)}{\mathrm{Re}}
 \in(0,\infty),\qquad
 c_{\mathrm{NP}}(\lambda)\sim\frac{1}{16\Gamma\lambda^2}
 \quad(\lambda\downarrow0).
\]
Thus the energy $\Gamma$ of the streamline profile determines both
the quadratic term in the aspect defect and the leading behavior of
the growth coefficient as the channels close.
}

{\color{black}\hypersetup{linkcolor=black}
\subsection*{Outline of the proof}
In proving Theorem~\ref{thm:main}, we first regularize $Q_0$ by matching
the cell, edge and saddle profiles. After elliptic reconstruction, the
residual is $O(\delta^2)$ in $H^{-1}$. The linearized inverse can
amplify this residual by a factor of $\delta^{-1}$, so the resulting
$O(\delta)$ bound on the Newton correction is too coarse to identify
the first-order term $\delta\phi$.

To see how exchange symmetry enters the inverse estimate, suppose for
contradiction that unit perturbations in $H^3\times\R$ have linearized
residual $o(\delta)$ in $H^{-1}$. In the inviscid limit the variation of
$\psi+L_\gamma\psi$ is constant along streamlines of $H$. The regular
levels are connected, so this variation is symmetric in $x$ and $y$.
Its $Y$ coefficient is zero, so its $X$ coefficient, equal to minus
half the variation of $\gamma$, must vanish too. The normalization
and the linearized energy identity remove both first harmonics, so
the limiting perturbation of $\psi$ is symmetric as well.

Testing with the sum of the perturbation of $\psi$ and its image under
$L_\gamma$ cancels transport. A test against $Y$ controls the parameter
term after division by $\delta$. The limiting Jacobian is antisymmetric
and pairs to zero with $Q_0$. Coercivity on the higher modes gives
strong convergence to zero in $H^3$, a contradiction.

If the source converges strongly in $H^{-1}$ to an antisymmetric limit,
both source pairings tend to zero since the limiting tests, $H$ and a
first integral of $H$, are symmetric. The same argument then gives a
response of size $o(\delta^{-1})$ in $H^3\times\R$.

The residual divided by $\delta^2$ tends to $\phi-Q_0+J(\phi,Q_0)$
in $H^{-1}$. We cancel the symmetric part $\phi-Q_0$ mode by mode,
increasing the Fourier cutoff slowly enough to keep the correction
$o(\delta)$ in $H^3$. The remaining Jacobian is antisymmetric, so the Newton correction
is $o(\delta)$ and the quadratic remainder is $o(\delta^2)$ in $H^{-1}$,
enough for a contraction.

To determine the aspect defect $\gamma_\delta$ to leading order, we
apply the energy and enstrophy identities to the resulting solution.
They balance the contribution of the $X$ mode, asymptotic to
$\gamma_\delta/8$, against the dissipation of the higher modes.
We compute this dissipation from the $Y$ moment of the regularized scalar.

Since $Q_0$ is orthogonal to $Y$ and the edge corrections have zero
transverse integral, the two saddles give the leading term. Near each saddle
we use the product of the local coordinates divided by $\sqrt\delta$
as a variable. Integration in the other variable gives a logarithmic
weight. Its constant part drops out because the profile correction
has zero integral. We evaluate the remaining
logarithmic moment by Fourier transform. Both the correction and $Y$
change sign between the saddles, so the contributions add and the
moment is asymptotic to $(\kappa/8)\sqrt\delta$.

Testing the scalar equation against the regularized scalar eliminates
transport. To leading order the moment equals $\delta$ times the squared
$L^2$ norm of the scalar gradient. Elliptic reconstruction supplies
another factor of $\delta$, giving a dissipation of
$(\kappa/8)\delta^{3/2}$ to leading order. The higher modes have $H^3$
norm $O(\delta^{3/4})$, so the $o(\delta)$ correction preserves this
leading term. The balance with the $X$ mode gives
$\gamma_\delta\sim\kappa\delta^{3/2}$.

To prove Theorem~\ref{fold:main}, we eliminate the higher modes and
solve the two first-harmonic equations at fixed detuning. Once we fix
the horizontal phase, a priori estimates force every nonlaminar solution
in the critical range to be centrally even and to lie on the resulting
curve. The $C^2$ convergence of $\delta^{-3/2}\gamma_{\delta,\zeta}$
to $\kappa+8\Gamma\zeta^2$ yields a unique nondegenerate fold and
the solution count in~\eqref{fold:count}.
\par}
\smallskip\noindent

\subsection*{Notation}
$\langle f,g\rangle=\langle fg\rangle$ for real functions, with the same notation for Sobolev duality.
In particular, $\|f\|_{\dot H^3}=\|\nabla\Delta f\|_2$.
In estimates, $C$ and $c$ denote positive constants that may change from line to line.
They are independent of the limiting parameters unless otherwise indicated.
Subscripts indicate dependence on fixed data or the range of uniformity.
For example, $o_Z(1)$ tends to zero uniformly for $|\zeta|\le Z$,
and the constant in $O_Z(\cdot)$ may depend on $Z$.
For nonnegative quantities, $A\lesssim B$ (or $B\gtrsim A$) means $A\le CB$,
and $A\approx B$ means $cB\le A\le CB$. We write $A\sim B$ when $B$ is eventually nonzero and $A/B\to1$.

\section{Geometry, symmetries, and exact identities}\label{sec:geometry}

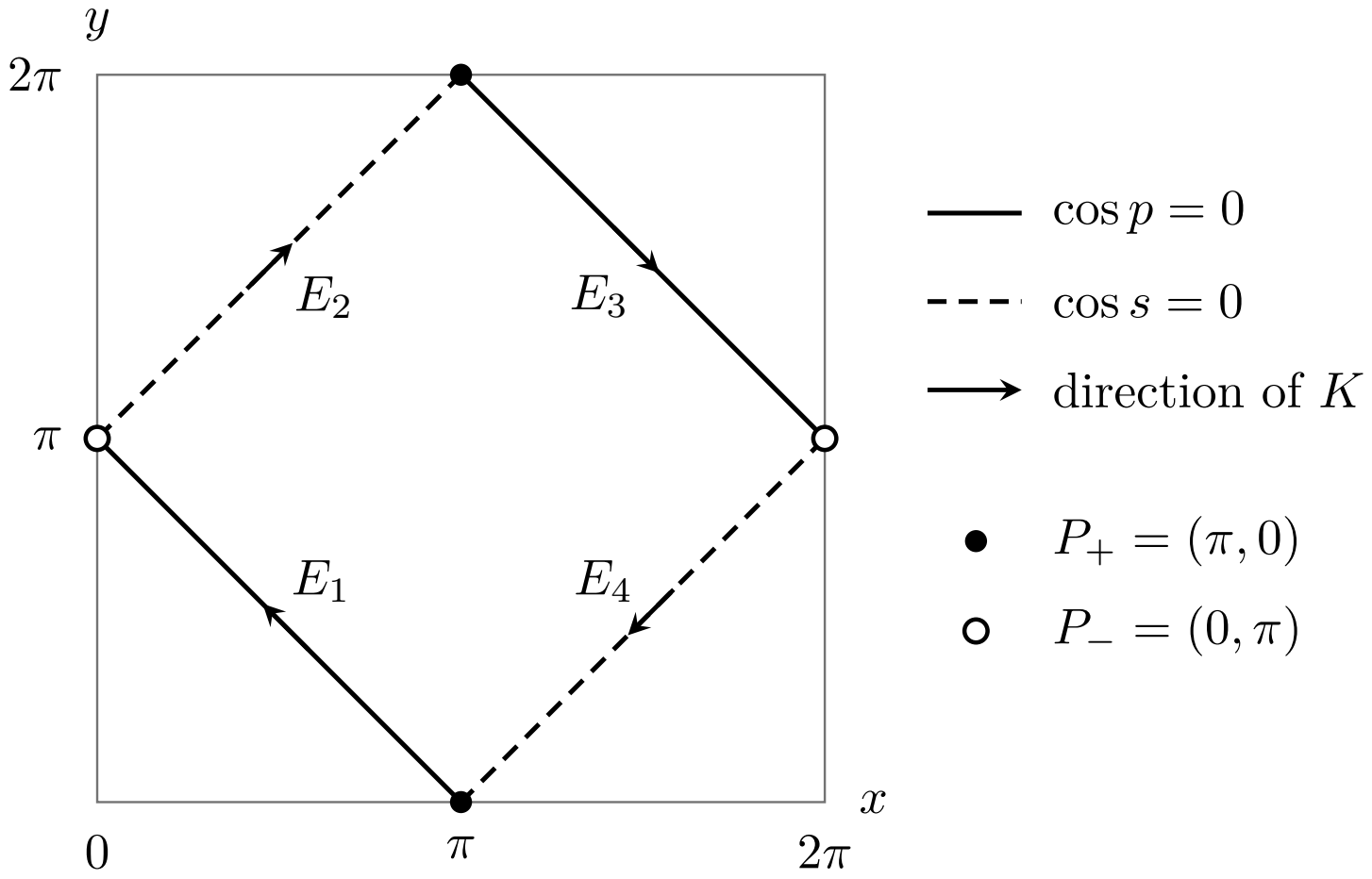
\begin{figure}[htbp]
\centering
\begin{tikzpicture}[x=1cm,y=1cm,>=stealth,font=\small,
    branchp/.style={line width=0.95pt},
    branchs/.style={line width=0.95pt,dash pattern=on 3.8pt off 2.4pt},
    edgearrow/.style={->,line width=0.9pt},
    keyof/.style={anchor=west,inner sep=0pt}]
  \def\h{2.55}
  \draw[black!55,line width=0.45pt] (0,0) rectangle (5.1,5.1);
  \draw[branchp] (\h,0) -- (0,\h);
  \draw[branchs] (0,\h) -- (\h,5.1);
  \draw[branchp] (\h,5.1) -- (5.1,\h);
  \draw[branchs] (5.1,\h) -- (\h,0);
  \draw[edgearrow] (1.48,1.07) -- (1.16,1.39);
  \draw[edgearrow] (1.05,3.60) -- (1.37,3.92);
  \draw[edgearrow] (3.62,4.03) -- (3.94,3.71);
  \draw[edgearrow] (4.04,1.49) -- (3.72,1.17);
  \node at (1.57,1.55) {$E_1$};
  \node at (1.59,3.54) {$E_2$};
  \node at (3.52,3.55) {$E_3$};
  \node at (3.55,1.55) {$E_4$};
  \foreach \yy in {0,5.1}
    \fill (\h,\yy) circle (2.2pt);
  \foreach \xx in {0,5.1}
    \draw[fill=white,line width=0.85pt] (\xx,\h) circle (2.3pt);
  \node[below=3pt] at (0,0) {$0$};
  \node[below=3pt] at (\h,0) {$\pi$};
  \node[below=3pt] at (5.1,0) {$2\pi$};
  \node[left=3pt] at (0,\h) {$\pi$};
  \node[left=3pt] at (0,5.1) {$2\pi$};
  \node[right=3pt] at (5.1,0) {$x$};
  \node[above=3pt] at (0,5.1) {$y$};
  \begin{scope}[shift={(5.82,0)}]
    \draw[branchp] (0,4.13) -- (0.66,4.13);
    \node[keyof] at (0.87,4.13) {$\cos p=0$};
    \draw[branchs] (0,3.51) -- (0.66,3.51);
    \node[keyof] at (0.87,3.51) {$\cos s=0$};
    \draw[edgearrow] (0,2.89) -- (0.66,2.89);
    \node[keyof] at (0.87,2.89) {direction of $K$};
    \fill (0.34,1.83) circle (2.2pt);
    \node[keyof] at (0.87,1.83) {$P_+=(\pi,0)$};
    \draw[fill=white,line width=0.85pt] (0.34,1.20) circle (2.3pt);
    \node[keyof] at (0.87,1.20) {$P_-=(0,\pi)$};
  \end{scope}
\end{tikzpicture}
\caption{The separatrix network $\{\psi_0=0\}$ in a period square.
After identifying opposite sides, each saddle has two representatives and the four
open segments $E_1,\ldots,E_4$ are distinct edges on the torus.
The transport $K=J(\psi_0,\cdot)$ points from $P_+$ to $P_-$ on
$E_1,E_3$ and from $P_-$ to $P_+$ on $E_2,E_4$.}
\label{fig:separatrix-network}
\end{figure}

Introduce
\begin{equation}\label{eq:ps}
 p=\frac{x+y}{2},\qquad s=\frac{x-y}{2},\qquad
 K=J(\psi_0,\cdot).
\end{equation}
Then
\begin{align}
 \psi_0&=-\cos p\cos s,
 &\Delta&=\tfrac12(\partial_p^2+\partial_s^2),\nonumber\\
 K&=\tfrac12\bigl(\cos p\sin s\,\partial_p
                 -\sin p\cos s\,\partial_s\bigr),
 &F_0&=\sin p\sin s.\label{eq:geometry}
\end{align}
The shifts $x\mapsto x+2\pi$ and $y\mapsto y+2\pi$ induce translations by $(\pi,\pi)$ and $(\pi,-\pi)$ in $(p,s)$. These vectors generate the period lattice for the fixed torus. The local Jacobian is $dx\,dy=2\,dp\,ds$, and a $2\pi$-periodic square in $(p,s)$ covers the torus twice.
The separatrix $\{\psi_0=0\}$ is the union of $\{\cos p=0\}$ and $\{\cos s=0\}$. The only critical points of \(\psi_0\) on the separatrix \(\{\psi_0=0\}\) are \(P_+=(\pi,0)\) and \(P_-=(0,\pi)\). \TrimText{{Indeed,
$\nabla\psi_0=\tfrac12(\sin x,\sin y)$,
so at a critical point each coordinate is either \(0\) or \(\pi\) modulo \(2\pi\). The condition \(\psi_0=0\) further requires \(\cos x+\cos y=0\), which leaves precisely \(P_+\) and \(P_-\). At both points the Hessian
\[
D^2\psi_0=\frac12
\begin{pmatrix}
\cos x & 0\\
0 & \cos y
\end{pmatrix}
\]
has eigenvalues \(\tfrac12\) and \(-\tfrac12\).}} Thus both points are nondegenerate saddles. Removing these points leaves four open edges, shown in Figure~\ref{fig:separatrix-network}. {Throughout the construction, incoming and outgoing refer to the direction of the transport field $K=-u_0\cdot\nabla$.}
{{We orient each edge along the trajectories of $K$, which satisfy}
$\dot{x}=-\frac12\sin y,\qquad \dot{y}=\frac12\sin x.$}

Let $\mathcal R(x,y)=(-y,x)$ and $\mathcal S(x,y)=(y,x)$. The rotation $\mathcal R$ preserves orientation and $\psi_0$, so it commutes with $K$ and $\Delta$. In $(p,s)$ it is $(p,s)\mapsto(s,-p)$. The functions $F_0,Q_0$ are odd under $\mathcal R$, while $Q_0$ and $\phi$ are even under $\mathcal S$. Since $\mathcal S$ reverses orientation,
\begin{equation}\label{eq:swapJ}
 J(f,g)\circ\mathcal S=-J(f\circ\mathcal S,g\circ\mathcal S).
\end{equation}
Direct differentiation, also valid in distributions, yields
\begin{equation}\label{eq:transportQ}
 KQ_0=-F_0,\qquad KX=S/2,\qquad KY=-S/2.
\end{equation}
Indeed, $\cos p\,\partial_p\log|\cos p|=-\sin p$ in distributions, and the corresponding identity holds in $s$. Applying \eqref{eq:geometry} to the difference of logarithms gives $KQ_0=-\sin p\sin s$ on the whole torus. {We use the classical Fourier expansion}
{in $L^2(0,2\pi)$,}
\[
\log|2\cos z|
=\sum_{n=1}^{\infty}\frac{(-1)^{n-1}}{n}\cos(2nz).
\]
{Subtracting the series at $s$ from the series at $p$ gives}
\begin{equation}\label{eq:QFourier}
 Q_0=\sum_{n=1}^\infty\frac{2(-1)^n}{n}\sin(nx)\sin(ny)
 \qquad\text{in }L^2.
\end{equation}
Here $2\sin(nx)\sin(ny)=\cos(n(x-y))-\cos(n(x+y))$. {All four frequencies have squared length $2n^2\ge2$, so $P$ retains every term.} Since $\|\sin(nx)\sin(ny)\|_2^2=(1/2)^2=1/4$ for $n\ge1$, orthogonality gives
\[
 \|Q_0\|_2^2=\sum_{n\ge1}\frac1{n^2},\qquad
 \sum_{k\in\Z^2}|k|^2|\widehat Q_{0,k}|^2
   =\sum_{n\ge1}\frac{2n^2}{n^2}=\infty.
\]
{Since $(1+\Delta)\phi=Q_0\notin H^1$, we have $\phi\notin H^3$.}

\begin{lemma}\label{lem:identities}
For $\psi\in E^3$, $|\gamma|<1/4$, and $\delta>0$,
\begin{equation}\label{eq:energy-offshell}
 \ip{\F_\delta(\psi,\gamma)}{\psi}
 =\delta\bigl(\norm{L_\gamma\psi}_2^2+\ip{Y}{\psi}\bigr).
\end{equation}
If $\F_\delta(\psi,\gamma)=0$, then
\begin{equation}\label{eq:energy-enstrophy}
 \norm{L_\gamma\psi}_2^2
 =\norm{(-L_\gamma)^{3/2}\psi}_2^2
 =-\ip{Y}{\psi}.
\end{equation}
{Consequently, if $\F_\delta(\psi,\gamma)=0$,} $\ip{\psi}{Y}=-1/4$ and
$\psi=-aX-\tfrac12Y+r$, $Pr=r$, then
\begin{equation}\label{eq:spectral-compat}
 \frac{\gamma(1-\gamma)^2a^2}{2}
 =\sum_{\mathrm{high}}\lambda_{\gamma,k}^2
 (\lambda_{\gamma,k}-1)|\widehat r_k|^2,
 \qquad \lambda_{\gamma,k}=(1-\gamma)k_x^2+k_y^2.
\end{equation}
Here and below the high-frequency sum means all lattice modes except
$0,\pm(1,0),\pm(0,1)$.
\end{lemma}
\begin{proof}
For periodic smooth functions, integration by parts gives
$\langle J(f,g),h\rangle=\langle J(g,h),f\rangle$.
{In particular,} $\langle J(f,g),g\rangle=\langle J(f,g),f\rangle=0$.
Testing $\F_\delta$ with $\psi$ therefore gives \eqref{eq:energy-offshell} by the self-adjointness of $L_\gamma$.

{Set $w=L_\gamma\psi\in H^1$. Testing the equation with $w$ and dividing by $\delta$ gives}
\[
0=\langle L_\gamma w,w\rangle+\langle Y,w\rangle.
\] 
The other two pairings can be read off mode by mode. Since $L_\gamma e_k=-\lambda_{\gamma,k}e_k$ and $\widehat w_k=-\lambda_{\gamma,k}\widehat\psi_k$,
\TrimText{{where 
\[
\widehat w_k
=\frac{1}{4\pi^2}\int_0^{2\pi}\!\!\int_0^{2\pi}
w(x,y)\,e^{-i(k_xx+k_yy)}\,dx\,dy,
\]
}}we have
\[
 -\langle L_\gamma w,w\rangle
 =\sum_k\lambda_{\gamma,k}|\widehat w_k|^2
 =\sum_k\lambda_{\gamma,k}^3|\widehat\psi_k|^2
 =\|(-L_\gamma)^{3/2}\psi\|_2^2 .
\]
Also $\langle Y,w\rangle=\langle L_\gamma Y,\psi\rangle=-\langle Y,\psi\rangle$.
These identities yield \eqref{eq:energy-enstrophy}. Smooth approximation justifies the tests for $\psi\in H^3$.

{The sign in the spectral balance also determines the side of the square on
which nontrivial flows can occur. The two tests giving
\eqref{eq:energy-enstrophy} apply for every $\alpha>0$. If $\alpha\ge1$,
subtracting the squared norms gives
$\sum_{k\ne0}\lambda_{\gamma,k}^2(\lambda_{\gamma,k}-1)|\widehat\psi_k|^2=0$
with all terms nonnegative. Hence $L_\gamma\psi=-\psi$ on the support
of $\widehat\psi$. Equation~\eqref{eq:F} now gives $\psi=-Y$, the
laminar flow.}

The normalization enters at this point. Since $\|X\|_2^2=\|Y\|_2^2=1/2$ and $X\perp Y$, it fixes the coefficient of $Y$ at $-1/2$ and $\|L_\gamma\psi\|_2^2=\|(-L_\gamma)^{3/2}\psi\|_2^2=\frac14$ in \eqref{eq:energy-enstrophy}.
Subtracting the two squared norms gives
$\sum_k\lambda_{\gamma,k}^2(\lambda_{\gamma,k}-1)|\widehat\psi_k|^2=0$.
The $Y$ term vanishes because its eigenvalue is one. The $X$ term equals $-\gamma(1-\gamma)^2a^2/2$. Moving it to the other side gives \eqref{eq:spectral-compat}. Every remaining weight is positive because $|k|^2\ge2$ and $|\gamma|<1/4$.
\end{proof}

\section{A global scalar approximation across the separatrix network}
\label{glue:sec}

The transport solution $Q_0$ has logarithmic singularities on the
separatrices $\{\psi_0=0\}=\{\cos p=0\}\cup\{\cos s=0\}$. To approximate the diffusive equation, we resolve these
singularities along the four edges and match the profiles at the two
saddles. All estimates are uniform for $0<\delta<\delta_0$. Set
\[
 p=\frac{x+y}{2},\qquad s=\frac{x-y}{2},\qquad
 \varepsilon=\sqrt\delta,\qquad \rho=\delta^{3/16},\qquad
 \Lambda_\delta=1+|\log\delta|.
\]
{In the edge profiles, $H=\psi_0/\varepsilon$ denotes the stretched transverse coordinate.
The one-variable profile $g(B)$ below is local to the saddle analysis.
In the selection problem we return to $H=\psi_0$ and $g=S/4$.}
%
\TrimText{
In the $(p,s)$ coordinates, taken modulo the lattice generated by
$(\pi,\pi)$ and $(\pi,-\pi)$, the separatrices are given by
$\cos p\cos s=0$, and
\begin{equation}\label{glue:operator}
 \psi_0=-\cos p\cos s,\quad
 K=\frac12\bigl(\cos p\sin s\,\partial_p
                 -\sin p\cos s\,\partial_s\bigr),\quad
 \Delta=\frac12(\partial_p^2+\partial_s^2).
\end{equation}
Write $F_0=\sin p\sin s=(\cos y-\cos x)/2$ and
$Q_0=\log|\cos p|-\log|\cos s|$.
Then $KQ_0=-F_0$ in distributions.
The rotation $\mathcal R(x,y)=(-y,x)$ becomes
$(p,s)\mapsto(s,-p)$, commutes with $K$ and $\Delta$,
and changes the signs of $F_0$ and $Q_0$.
We construct $q_\delta$ by matching the cell, edge and saddle
profiles on their overlaps.}

\begin{proposition}\label{glue:main}
There are real-valued functions $q_\delta\in H^2(\mathbb T^2)$ such that
\begin{align}
 q_\delta\circ\mathcal R&=-q_\delta,\label{glue:symmetry}\\
 \|q_\delta-Q_0\|_{L^4}
 &\le {\EstC}\delta^{1/8}\Lambda_\delta^{1/4},\label{glue:l4}\\
 \|(K+\delta\Delta)q_\delta+F_0\|_{H^{-1}}
 &\le {\EstC}\delta^{25/24}\Lambda_\delta.\label{glue:residual}
\end{align}
In particular, $q_\delta$ has zero mean and is centrally even $q_\delta(-x,-y)=q_\delta(x,y)$.
\end{proposition}

\subsection{The network heat profile}

For a prescribed cellular velocity, Novikov, Papanicolaou and Ryzhik \cite{NovikovPapanicolaouRyzhik2005} justified a heat equation along the separatrices and matched its edge solutions at the corners. Haynes and Vanneste \cite[Section~4]{HaynesVanneste2014} used heat propagation along the edges and matching at hyperbolic stagnation points to study passive-scalar dispersion. In our scalar equation the outer solution $Q_0$ prescribes logarithmic data, with opposite signs on successive edges. These signs determine the relation between the two endpoint values of the heat profile.

{Near the edge $p=\pi/2$, $|s|<\pi/2$, set
$H=-\cos p\cos s/\varepsilon$ and $T=\sin s$.
Since $KH=0$, the leading part of $2(K+\delta\Delta)$ acting on
$U(H,T)$ is $\cos^2s\,(\partial_H^2-\partial_T)$ for bounded $H$
away from the saddles. Here $\cos s>0$, so with $\ell(H)=\log|H|$ we have}
\[
Q_0=\ell(H)+\log\varepsilon-2\log(\cos s).
\]
Since \(KH=0\), the transport operator acts only on the last term, giving
\[
K[-2\log(\cos s)]=-\sin p\sin s=-F_0.
\]
Thus the term depending only on \(s\) accounts for the forcing in \(KQ_0+F_0=0\). The leading-order heat equation \(V_T=V_{HH}\) describes how diffusion smooths the transverse logarithmic singularity as the profile evolves along the edge.
{On the edge $p=\pi/2$, we have $2KT=-\cos^2s$, so heat time increases against
the drift $K$. Rotation to the adjacent edge reverses the sign of
the approximation. The two corrections to the outer profile at the
common saddle are therefore $V(H,1)-\ell(H)$ and $-[V(H,-1)-\ell(H)]$.
Equating them gives $V(H,-1)=2\ell(H)-G(H)$, where $G(H)=V(H,1)$.
Heat evolution from $T=-1$ to $T=1$ then requires
$e^{2\partial_H^2}(2\ell-G)=G$.}
Using $\widehat f(\xi)=\int_{\mathbb R}e^{-iH\xi}f(H)\,dH$, define
\begin{equation}\label{glue:network}
 \ell(H)=\log|H|,\qquad
 \widehat k(\xi)=\frac1{1+e^{2\xi^2}},\qquad
 G=2k*\ell,\qquad F=2\ell-G.
\end{equation}
The function $k$ is Schwartz, $\int k=\widehat k(0)=1/2$, and $G$ is smooth and even.
The identity
\[
 e^{-2\xi^2}\left(2-\frac{2}{1+e^{2\xi^2}}\right)
 =\frac{2}{1+e^{2\xi^2}}
\]
implies $e^{2\partial_H^2}F=G$ as tempered distributions.  Consequently
\begin{equation}\label{glue:vdef}
 V(H,T)=e^{(T+1)\partial_H^2}F(H),\qquad
 D(H,T)=V(H,T)-\ell(H),\qquad -1\le T\le1,
\end{equation}
satisfies
\begin{equation}\label{glue:heat}
 V_T=V_{HH},\qquad V(H,-1)=2\ell(H)-G(H),\qquad V(H,1)=G(H).
\end{equation}
We use this endpoint relation in both saddle matchings.

\begin{lemma}\label{glue:profilebounds}
The following expansions hold uniformly for $-1\le T\le1$ as
$|H|\to\infty$, and may be differentiated a fixed number of times:
\begin{align}
 G(H)&=\ell(H)-H^{-2}+O(H^{-6}),\label{glue:Gtail}\\
 D(H,T)&=-T H^{-2}+3(1-T^2)H^{-4}+O(H^{-6}).\label{glue:Dtail}
\end{align}
For every $1<r<\infty$,
\begin{equation}\label{glue:profilefirst}
 \|D\|_r+\|HD_H\|_r+\|H^2D_{HH}\|_r
       +\|H^2D+T\|_r\le {\EstC}_r,
\end{equation}
and, if $-1<T<1$ and $t^2=1-T^2$,
\begin{equation}\label{glue:profiletime}
 \|D_T\|_r+\|HD_{HT}\|_r+t^2\|D_{TT}\|_r
 \le {\EstC}_r t^{-2}.
\end{equation}
Norms in this lemma are on the $H$ line; products with derivatives of
$\ell$ are interpreted distributionally and have the displayed
locally integrable representatives.
\end{lemma}

\begin{proof}
The Taylor expansion of the multiplier in \eqref{glue:network} is
$\frac2{1+e^{2\xi^2}}=1-\xi^2+O(\xi^6)$.
Indeed, with $m=2k$, the Fourier convention gives
$\int z^j m(z)\,dz=i^j\widehat m^{(j)}(0)$.
{
The Taylor coefficients
} of $1,\xi^2,\xi^4$ therefore give the moments {
$\int m=1$, $\int z^2m(z)\,dz=2$, and $\int z^4m(z)\,dz=0$
}, respectively. Odd moments vanish by evenness.
{For $|z|\le |H|/2$, the fifth-order Taylor expansion of $\ell(H-z)$
has remainder $R_6(H,z)=-z^6/[6(H-\theta z)^6]$ for some $0<\theta<1$.
Hence $|R_6(H,z)|\le {\EstC}|z|^6|H|^{-6}$. On $|z|>|H|/2$, the rapid decay
of $m$ controls both the integrable logarithmic singularity at $z=H$
and the logarithmic growth at infinity. Thus}
$G(H)=\ell(H)+\ell''(H)+O(|H|^{-6})$, which is \eqref{glue:Gtail}. \TrimText{{Indeed, one has
\[
\begin{aligned}
G(H)
&=\ell(H)\int m
+\frac{\ell''(H)}{2!}\int z^2m(z)\,dz
+\frac{\ell^{(4)}(H)}{4!}\int z^4m(z)\,dz
+O(|H|^{-6})\\
&=\ell(H)+\ell''(H)+O(|H|^{-6})=\ell(H)-H^{-2}+O(|H|^{-6}).
\end{aligned}
\]
}}For differentiated versions use a smooth cutoff at $|z|\approx |H|$ and transfer derivatives to the rapidly decaying kernel near $z=H$.  {The}
{same argument applied to the Gaussian convolution in \eqref{glue:vdef}
gives, uniformly for $0\le T+1\le2$,}
\begin{align}\label{1}
 e^{(T+1)\partial_H^2}\ell
 =\ell-(T+1)H^{-2}-3(T+1)^2H^{-4}+O(H^{-6}).
\end{align}
{Write $a=T+1$. The sixth moment of the heat kernel is uniformly
bounded for $0<a\le2$, and at $a=0$ the heat operator is the identity.
The tail $H^{-2}$ in $F=\ell+H^{-2}+O(H^{-6})$}
contributes $H^{-2}+6aH^{-4}+O(H^{-6})$ after Gaussian convolution.
{To see this, let $P_a=e^{a\partial_H^2}$. By \eqref{glue:Gtail},
the initial profile satisfies}
\[
F(H)=\ell(H)+H^{-2}+O(|H|^{-6})
\qquad\text{as }|H|\to\infty.
\]
To compute the contribution of the \(H^{-2}\) term under heat evolution, choose a smooth function \(f\) that vanishes for \(|H|\le1\) and agrees with \(H^{-2}\) for \(|H|\ge2\). This cutoff allows us to take the Gaussian convolution while preserving the prescribed tail.

For \(a>0\), write
\[
(P_af)(H)=\int_{\mathbb R}\Gamma_a(z)f(H-z)\,dz,
\qquad
\Gamma_a(z)=\frac{1}{\sqrt{4\pi a}}e^{-z^2/(4a)}{{,\qquad f(H)=H^{-2}\quad (|H|\ge2)}}.
\]
If \(|H|\ge4\) and \(|z|\le |H|/2\), then \(|H-z|\ge2\), so \(f(H-z)=(H-z)^{-2}\). Taylor expansion about \(H\) gives
\[
(H-z)^{-2}
=H^{-2}+2zH^{-3}+3z^2H^{-4}+4z^3H^{-5}
+O\!\left(|z|^4|H|^{-6}\right).
\]
\TrimText{The remainder bound follows from \((u^{-2})^{(4)}=120u^{-6}\) and the inequality \(|H-\theta z|\ge |H|/2\) for \(0\le\theta\le1\).}

Since the Gaussian is even, the odd terms integrate to zero. Its total mass is \(1\), so the constant term contributes \(H^{-2}\). Its second moment is \(2a\), so the quadratic term contributes
\[
3H^{-4}\int_{\mathbb R}z^2\Gamma_a(z)\,dz
=6aH^{-4}.
\]
The fourth moment is \(12a^2\), which is uniformly bounded for \(0<a\le2\). Thus the integrated Taylor remainder is \(O(|H|^{-6})\). On \(|z|>|H|/2\), the Gaussian tail is exponentially small in \(|H|^2\), uniformly over the same range of \(a\). This also justifies replacing the truncated moments by their full-line values. Hence
\begin{align}\label{2}
(P_af)(H)=H^{-2}+6aH^{-4}+O(|H|^{-6})
\end{align}
uniformly for \(0\le a\le2\), with \(a=0\) following directly from \(P_0f=f\).
{Combining \eqref{1} and \eqref{2} in the definition of $D$ gives
the coefficient $6a-3a^2=3(1-T^2)$ of $H^{-4}$ in \eqref{glue:Dtail}.}


{On a fixed interval $|H|\le R$, the only singularity as $a\downarrow0$
comes from the heat evolution of $\log|H|$. Scaling gives}
\[
 e^{a\partial_H^2}\ell(H)
 =\frac12\log a+
   (e^{\partial_H^2}\ell)(H/\sqrt a),\qquad a>0.
\]
Put $B_1(z)=(e^{\partial_H^2}\ell)(z)-\ell(z)$. \TrimText{On the other hand, 
one has $\ell(H)=\tfrac12\log a+\ell(H/\sqrt a)$.}
The difference between $e^{a\partial_H^2}\ell(H)$ and $\ell(H)$ is $B_1(H/\sqrt a)$. Near zero, the singularity of $B_1$ is logarithmic and $zB_1',z^2B_1''$ are bounded. All three functions decay as $O(|z|^{-2})$ at infinity by the preceding expansion in \eqref{1} with $T=0$. The change of variable $H=\sqrt a\,z$ gives an $a^{1/(2r)}$ factor for each of the three $L^r$ norms. In particular, the difference has a uniformly
bounded $L^r$ norm.  Its first two derivatives, multiplied respectively
by $H$ and $H^2$, have the same property.  Gaussian scaling also gives,
for $0<a\le1$,
\[
 \|\partial_H^2 e^{a\partial_H^2}\ell\|_r
 +\|H\partial_H^3 e^{a\partial_H^2}\ell\|_r
 \le {\EstC}_r a^{-1+1/(2r)},\qquad
 \|\partial_H^4 e^{a\partial_H^2}\ell\|_r
 \le {\EstC}_r a^{-2+1/(2r)}.
\]
The terms involving $G$ are uniformly bounded on each fixed $H$-interval.  Since
$t^2=a(2-a)$, these estimates imply \eqref{glue:profiletime} near $T=-1$. \TrimText{{Indeed,
Since \(a=1+T\), we have
\[
t^2=1-T^2=(1+T)(1-T)=a(2-a).
\]
For \(0<a\le1\), this gives \(a\le t^2\le2a\). Hence
\[
t^2\|D_{TT}\|_r
\lesssim a\cdot a^{-2+1/(2r)}
=a^{-1+1/(2r)}.
\]
Thus the weighted second derivative satisfies the same bound as \(\|D_T\|_r\) and \(\|HD_{HT}\|_r\). Since
$a^{-1+1/(2r)}\le a^{-1}\le 2t^{-2}$,
we obtain
\[
\|D_T\|_r+\|HD_{HT}\|_r+t^2\|D_{TT}\|_r
\le {\EstC}_r t^{-2}.
\]
}}Away from that endpoint, the bound follows from smoothness. {For $a>0$ we have}
\[
D=P_aF-\ell
=2(P_a\ell-\ell)+\ell-P_aG
=2B_1(H/\sqrt a)+\ell(H)-(P_aG)(H),~~~|H|\leq R.
\]
{For $|H|>R$, the bounds follow from \eqref{glue:Dtail} and its
differentiated versions. Combining the two regions gives
\eqref{glue:profilefirst} and \eqref{glue:profiletime} on the whole line.}
{At $a=0$, \eqref{glue:heat} gives $D(\cdot,-1)=-D(\cdot,1)$.
In particular, $H^2D(H,-1)-1=-(H^2D(H,1)+1)$, so \eqref{glue:profilefirst} holds at this endpoint as well.}
This proves the lemma.
\end{proof}

\subsection{Outer and edge approximations}
\TrimText{{We construct two local approximations to the transport--diffusion equation
\[
(K+\delta\Delta)q+F_0=0.
\]
We use the outer approximation \(q_o\) away from the separatrix network and the edge approximation \(q_e\) along each separatrix edge outside the saddle neighborhoods.}}
In the outer region define
\begin{equation}\label{glue:outer}
 W=\frac{\sin p\sin s}{\cos^2p\cos^2s},\qquad
 q_o=Q_0-\delta W.
\end{equation}
A direct differentiation gives $KW=\Delta Q_0$.  Hence
\begin{equation}\label{glue:outerres}
 (K+\delta\Delta)q_o+F_0=-\delta^2\Delta W.
\end{equation}
We estimate the residuals in $L^r$, with $r=6/5$, using
$L^{6/5}(\mathbb T^2)\hookrightarrow H^{-1}(\mathbb T^2)$.  On
{$|\cos p|,|\cos s|\ge\rho$ we have}
\[
|\Delta W|
\le {\EstC}\bigl(|\cos p|^{-4}|\cos s|^{-2}+|\cos p|^{-2}|\cos s|^{-4}\bigr),
\]
{so the singular factors in $\Delta W$ have}
orders at most $(4,2)$ or $(2,4)$. {Each term of $\Delta W$ differentiates just one of the two factors in $W$ twice.} For $j=2,4$, integration near a simple zero of the cosine gives
$\|\mathbf1_{\{|\cos p|\ge\rho\}}|\cos p|^{-j}\|_{L^r(dp)}
\le {\EstC}\rho^{-j+1/r}$. Applying this estimate in each variable gives
\begin{equation}\label{glue:outerbound}
 \|\delta^2\Delta W\|_{L^r({\mathrm{outer}})}
 \le {\EstC}\delta^2\rho^{-6+2/r}={\EstC}\delta^{19/16}.
\end{equation}

Consider the canonical edge $p=\pi/2$, $-\pi/2<s<\pi/2$.  Set
\[
 u=\sin p,\quad c=\cos p,\quad v=\sin s,\quad t=\cos s,
 \qquad H=-\frac{ct}{\varepsilon},\quad T=v,
\]
so that $Q_0=\log\varepsilon+\ell(H)-2\log t$ on this chart.
The edge approximation is
\begin{equation}\label{glue:edge}
 q_e=Q_0+uD(H,T).
\end{equation}
{Here $u=1$ on the central streamline. By \eqref{glue:Dtail},}
\begin{align}\label{lead1}
D(H,T)=-\frac{T}{H^2}+O(|H|^{-4}).
\end{align}
  This leading factor also matches the
{outer correction because $-uT/H^2=-\delta W$. On the other edges
{we set $q_{\mathcal R^jE_1}(z)=(-1)^j q_e(\mathcal R^{-j}z)$, where $z=(x,y)$,} for $j=1,2,3$.}

For the full edge residual, put $\mathscr L=2(K+\delta\Delta)$. Then
\begin{align}
 \mathscr Lq_e+2uv
 ={}&\frac\delta{t^2}\left\{
 v(H^2D+v)+uH^2\left(v^2-\frac{ut^2}{1+u}\right)D_{HH}
 \right\}\notag\\
 &+\delta u\left\{-D-4HD_H-2vHD_{HT}
                      +t^2D_{TT}-vD_T\right\}.
 \label{glue:edgeidentity}
\end{align}
To verify this identity, use
\[
 H_p=ut/\varepsilon,\quad H_s=cv/\varepsilon,\quad
 (\partial_p^2+\partial_s^2)H=-2H,\quad KH=0,
\]
\[
 T_s=t,\quad T_{ss}=-v,\quad 2KT=-ut^2,
 \qquad c^2=1-u^2,
\]
and first consider $c\neq0$, where $D_T=D_{HH}-H^{-2}$.
After this substitution the coefficient of $D_{HH}$ is
$u(u^2t^2+c^2v^2)-u^2t^2=uc^2(v^2-ut^2/(1+u))$.
The singular terms combine as
$2\delta\Delta Q_0+u^2t^2/H^2=\delta v^2/t^2$.
The product rule gives the remaining terms of \eqref{glue:edgeidentity}.

On the support of an edge profile, $u\ge c_0>0$ and $t\ge c_0\rho$.



For fixed $s$,
$|dp|=\varepsilon(ut)^{-1}\,dH$.  Lemma~\ref{glue:profilebounds}
and \eqref{glue:edgeidentity} consequently imply
\begin{align}
 \|\mathscr Lq_e+2F_0\|_{L^r}^r
 &\le {\EstC}\delta^r\varepsilon
             \int_{t\ge c_0\rho}t^{-2r-1}\,ds
 \le {\EstC}\delta^r\varepsilon\rho^{-2r},\notag\\
 \|\mathscr Lq_e+2F_0\|_{L^r}
 &\le {\EstC}\delta^{1+1/(2r)}\rho^{-2}.\label{glue:edgebound}
\end{align}
Finally, substituting \(r=6/5\), \(\varepsilon=\delta^{1/2}\), and \(\rho=\delta^{3/16}\) into the preceding estimate gives
\begin{align}\label{3.19-1}
\|\mathscr L q_e+2F_0\|_{L^r}
\le {\EstC}\delta\,\varepsilon^{1/r}\rho^{-2}
= {\EstC}\delta^{\,1+5/12-3/8}
= {\EstC}\delta^{25/24}.
\end{align}
{Indeed, for each fixed $s$ the $L^r(dH)$ norm of the right side of \eqref{glue:edgeidentity} is at most ${\EstC}\delta t^{-2}$. Its $r$th power supplies $t^{-2r}$, and the Jacobian supplies the additional $t^{-1}$. Near $s=\pm\pi/2$, $t=\cos s$ is comparable to the distance to the endpoint. Integrating $t^{-2r-1}$ down to $t\approx\rho$ accounts for the factor $\rho^{-2r}$. Thus the transverse localization gives $\varepsilon^{1/r}=\delta^{5/12}$ and the endpoint cutoff costs $\rho^{-2}=\delta^{-3/8}$ in \eqref{3.19-1}.}

To extend the calculation across $c=0$, write
\begin{equation}\label{glue:edgeregular}
 q_e=(1-u)\log|c|-(1+u)\log|t|
       +uV(H,T)+\frac u2\log\delta.
\end{equation}
{Since $1-u=c^2/(1+u)$, the only singular term across the edge
is $c^2\log|c|/(1+u)$. Its first derivative extends continuously
across $c=0$, and its second weak derivative is locally square integrable.}
Thus $q_e\in H^2_{\rm loc}$ on this chart and \eqref{glue:edgeidentity}
holds distributionally.

\TrimText{{For each fixed $s$ near a saddle, \eqref{glue:edgeidentity} and
Lemma~\ref{glue:profilebounds} give}
$\bigl\|\mathscr Lq_e+2F_0\bigr\|_{L^r(dH)}\le \frac{{\EstC}\delta}{t^2}=\frac{{\EstC}\delta}{\cos^2s}$.
As \(s\to\pi/2\), this factor diverges. We therefore 
seek a single local approximation that matches the profiles on both the incoming and outgoing edges.}

\subsection{The saddle approximation and its cancellations}

Near the saddle $(x,y)=(\pi,0)$ put
\[
 a=p-\pi/2,\qquad b=s-\pi/2,\qquad
 H_0=-\frac{ab}{\varepsilon},\qquad B=\frac b\varepsilon.
\]
\TrimText{{In these coordinates the saddle lies at the origin.}}
The linear part of $2K$ is $-a\partial_a+b\partial_b$, so $H_0$
is constant along its {trajectories }\TrimText{(i.e., if
$\frac{da}{d\tau}=-a,~\frac{db}{d\tau}=b$, one has $H_0(a(\tau),b(\tau))=H_0(a_0,b_0)$)}. Moreover,
near the saddle, \(H_0\) is the leading-order approximation to the edge variable \(H\) introduced in the preceding subsection. Indeed, since \(p=\pi/2+a\) and \(s=\pi/2+b\), Taylor expansion of \(\sin a\) and \(\sin b\) gives
\[
H=-\frac{\cos p\cos s}{\varepsilon}
=-\frac{\sin a\sin b}{\varepsilon}
=H_0\left(1-\frac{a^2+b^2}{6}
+O\bigl((a^2+b^2)^2\bigr)\right)
\quad\text{as }(a,b)\to(0,0).
\]
 The scale $B$ resolves the incoming
smoothing of $\log|b|$. Define the smooth even function
\begin{equation}\label{glue:gdef}
 g(B)=e^{\frac12\partial_B^2}\ell(B).
\end{equation}
For $\tau>0$, Gaussian scaling gives
$e^{\tau\partial_B^2}\ell(B)=\log\sqrt{2\tau}+g(B/\sqrt{2\tau})$.
Differentiating in $\tau$ at $\tau=1/2$ and using the heat equation gives
\begin{equation}\label{glue:gODE}
 g''+Bg'=1.
\end{equation}
Let $f$ be the unique smooth even solution with $f(0)=f'(0)=0$ of
\begin{equation}\label{glue:fODE}
 f''+Bf'=\frac{B^2}3g''+\frac{2B^2}3.
\end{equation}
These functions satisfy
\begin{align}
 g(B)&=\log|B|-\frac1{2B^2}+O(B^{-4}),\notag\\
 f(B)-B^2/3&=O(\log(2+|B|)),\label{glue:fgbounds}\\
 |B^jg^{(j)}(B)|&\le {\EstC}_j\quad(j\ge1),\notag
\end{align}
with the corresponding differentiated bounds for $f-B^2/3$.
Let \(\varphi(z)=(2\pi)^{-1/2}e^{-z^2/2}\) denote the standard Gaussian density. By the definition of \(g\),
\[
g(B)=\int_{\mathbb R}\varphi(z)\log|B-z|\,dz.
\]
{For \(|z|\le |B|/2\), we have \(|z/B|\le 1/2\), so Taylor’s formula gives
\[
\log|B-z|
=\log|B|+\log(1-z/B)
=\log|B|-\frac zB-\frac{z^2}{2B^2}
-\frac{z^3}{3B^3}
+O\!\left(\frac{|z|^4}{|B|^4}\right).
\]
The odd terms integrate to zero because both the Gaussian density and the integration interval are symmetric. Since \(\int_{\mathbb R}z^2\varphi(z)\,dz=1\), the quadratic term contributes \(-1/(2B^2)\) up to an exponentially small error. The integrated Taylor remainder is \(O(|B|^{-4})\) because the Gaussian has finite fourth moment.

The contribution from \(|z|>|B|/2\) is exponentially small as \(|B|\to\infty\), so Gaussian decay gives the same bound. Combining the two regions yields
\[
g(B)=\log|B|-\frac{1}{2B^2}+O(|B|^{-4})
\qquad\text{as }|B|\to\infty.
\]}
{Applying this expansion through order $j+1$ to $g^{(j)}=\varphi^{(j)}*\ell$ and integrating the Gaussian moments by parts gives}
\[
g''(B)=-B^{-2}+O(|B|^{-4}),\qquad
g^{(j)}(B)=O(|B|^{-j})\quad (j\ge1)
\qquad\text{as }|B|\to\infty.
\]
\TrimText{Since \(g\) is smooth, its derivatives are bounded on every compact interval. Combining this with the far-field estimates gives the global bound in \eqref{glue:fgbounds}
\[
|B^j g^{(j)}(B)|\le {\EstC}_j
\qquad\text{for all }B\in\mathbb R,\quad j\ge1.
\]}
{To obtain the corresponding bounds for $f$, put
$\mathcal L=\partial_B^2+B\partial_B$ and $v=g''$.
Differentiating \eqref{glue:gODE} gives $\mathcal Lv=-2v$ and
$Bv'=-1+(1-B^2)v$. Thus $\mathcal L((B^2+3)v)=-4-4B^2v$.
It follows that
\[
 f(B)=\frac{B^2}{3}-g(B)-\frac{B^2+3}{12}g''(B)+g(0)+\frac14 .
\]
Indeed, the right-hand side satisfies \eqref{glue:fODE} and both initial conditions, since $g$ is even and $g''(0)=1$.
The estimates for $g$ now give \eqref{glue:fgbounds} and
$|\partial_B^j(f-B^2/3)|\le C_j(1+|B|)^{-j}$ for $j\ge1$.}

The terms $G(H_0)-2g(B)$ match the incoming and outgoing profiles at
leading order. Four corrections account for diffusion, the cubic terms
in the drift and the quadratic terms in the forcing. Set
\begin{align}
 q_c={}&-\frac12\log\delta+G(H_0)-2g(B)
       +\frac{a^2-b^2}{2}G''(H_0)\notag\\
 &-\frac{a^2+b^2}{6}H_0G'(H_0)
       -\frac{a^2+\delta}{4}g''(B)+\delta f(B).
 \label{glue:core}
\end{align}
\TrimText{At the saddle itself $H_0=B=0$, $g''(0)=1$ by \eqref{glue:gODE} and $f(0)=0$. Thus the value of the full core is
$q_c(0,0)=-\tfrac12\log\delta+G(0)-2g(0)-\delta/4$ in the $(a,b)$ chart.} At $(0,\pi)$ in the $(x,y)$ coordinates we use $-q_c\circ\mathcal R^{-1}$. Incoming and outgoing
refer to the direction of the drift $K$.

\TrimText{Moreover, in the overlap region where \(|H_0|\gg1\) and \(|B|\gg1\), the leading terms of the saddle profile give
\[
\begin{aligned}
q_{c,0}&=-\tfrac12\log\delta+G(H_0)-2g(B)\\
&=\log|a|-\log|b|+O(|H_0|^{-2}+|B|^{-2}).
\end{aligned}
\]
Near the same saddle, the outer solution satisfies
$Q_0=\log|\sin a|-\log|\sin b|=\log|a|-\log|b|+O(a^2+b^2)$.
Thus all terms involving \(\log\varepsilon\) cancel exactly, and the leading saddle profile recovers the logarithmic behavior of the outer solution.} 
The following lemma explains the choice of the remaining terms {in \eqref{glue:core}} by showing how they cancel the quadratic terms in the residual.
\begin{lemma}\label{glue:corelemma}
{Fix $A_{\rm box}\ge3$. For $|a|,|b|\le A_{\rm box}\rho$ and sufficiently small $\delta$,}
\begin{equation}\label{glue:corebound}
 \left|\left[\delta(\partial_a^2+\partial_b^2)
       -\sin a\cos b\,\partial_a
       +\cos a\sin b\,\partial_b\right]q_c
              +2\cos a\cos b\right|
 \le {C_{A_{\rm box}}}(\rho^4+\delta).
\end{equation}
\end{lemma}

\begin{proof}
Let \(\sigma=a^2+b^2\). {Expanding the two drift coefficients about \((a,b)=(0,0)\) through cubic order gives
\[
\begin{aligned}
-\sin a\cos b
=-a+\frac{a^3}{6}+\frac{ab^2}{2}
  +O\bigl(|a|\sigma^2\bigr),~~
\cos a\sin b
=b-\frac{a^2b}{2}-\frac{b^3}{6}
  +O\bigl(|b|\sigma^2\bigr).
\end{aligned}
\]}
Write the operator on the left in \eqref{glue:corebound} as $\mathscr L_0+V_3+V_{\ge5}$, where
\[
 \mathscr L_0=\delta(\partial_a^2+\partial_b^2)-a\partial_a+b\partial_b,~~~
 V_3=\left(\frac{a^3}{6}+\frac{ab^2}{2}\right)\partial_a
       -\left(\frac{a^2b}{2}+\frac{b^3}{6}\right)\partial_b.
\]
The two coefficients of $V_{\ge5}$ are bounded respectively by
${\EstC}|a|(a^2+b^2)^2$ and ${\EstC}|b|(a^2+b^2)^2$.
Note that $q_{c,0}=-\frac12\log\delta+G(H_0)-2g(B)$ and let ${q_{c,1}},{q_{c,2}},{q_{c,3}},{q_{c,4}}$
be the four subsequent terms of \eqref{glue:core}, in their written order.
Since $(-a\partial_a+b\partial_b)H_0=\Delta_{a,b}H_0=0$ and
$\delta|\nabla_{a,b}H_0|^2=a^2+b^2$, the chain rule gives
$\mathscr L_0[U(H_0)]=(a^2+b^2)U''(H_0)$ for every smooth $U$.
Together with \eqref{glue:gODE}, this yields
\[
 \mathscr L_0q_{c,0}+2=(a^2+b^2)G''.
\]
In ${q_{c,1}}$ the cross derivative vanishes because
$\nabla_{a,b}(a^2-b^2)\cdot\nabla_{a,b}H_0=0$. Thus
\[
 \mathscr L_0 {q_{c,1}}=-(a^2+b^2)G''+\frac{a^4-b^4}{2}G^{(4)}.
\]
The cubic drift on $G$ is
\[
 V_3G=\frac{b^2-a^2}{3}H_0G',
\]
whereas the transport part $-a\partial_a+b\partial_b$ of $\mathscr L_0{q_{c,2}}$ is
$(a^2-b^2)H_0G'/3$.  If $A(H)=HG'(H)$, the diffusion part $\delta\Delta_{a,b}{q_{c,2}}$ of $\mathscr L_0{q_{c,2}}$
is exactly
\begin{align}\label{d1}
 -\frac\delta6\{4A+8H_0A'\}
 -\frac{(a^2+b^2)^2}{6}A''.
\end{align}
This is bounded by ${\EstC}(\delta+\rho^4)$.

For the remaining terms, expand
$2\cos a\cos b=2-a^2-b^2+O(\rho^4)$ and use \eqref{glue:gODE}:
\[
 V_3(-2g)-a^2-b^2
 =-a^2g''-\delta\left(\frac{B^2}{3}g''+\frac{2B^2}{3}\right).
\]
Differentiating \eqref{glue:gODE} twice gives
$g^{(4)}+Bg'''+2g''=0$, and hence
\[
 \mathscr L_0{q_{c,3}}=a^2g'',\qquad
 \mathscr L_0{q_{c,4}}=\delta\left(\frac{B^2}{3}g''+\frac{2B^2}{3}\right).
\]
\TrimText{The matching conditions and the cancellations above explain the choice of every term in the saddle profile \(q_c\) {in \eqref{glue:core}}.}

It remains to bound the higher-order drift. Each application of
$a\partial_a$ or $b\partial_b$ to a function of $H_0$ gives
$H_0\partial_{H_0}$, and $b\partial_b$ acts as $B\partial_B$ on $g$.
The differentiated bounds \eqref{glue:Gtail} and \eqref{glue:fgbounds}
therefore give $V_{\ge5}q_{c,0}=O(\rho^4)$ and
$(V_3+V_{\ge5})({q_{c,1}}+{q_{c,2}}+{q_{c,3}})=O(\rho^4)$ uniformly on the whole core.
{The same bound for $(V_3+V_{\ge5}){q_{c,4}}$ follows from
$\delta|Bf'(B)|\le {\EstC}(b^2+\delta)$.}
Together with the diffusion remainders \eqref{d1} these estimates prove
\eqref{glue:corebound}.
\end{proof}

Since the core has area $O(\rho^2)$, Lemma~\ref{glue:corelemma} gives
\begin{equation}\label{glue:coreLr}
 \|\mathscr Lq_c+2F_0\|_{L^r(\mathrm{core})}
 \le {\EstC}(\rho^4+\delta)\rho^{2/r}
 ={\EstC}(\delta^{17/16}+\delta^{21/16}).
\end{equation}

\TrimText{{We have shown that \(q_o\), \(q_e\), and \(q_c\) each have a small residual in their respective regions. We now ask how closely two neighboring approximations agree at a point where their regions overlap.}}

\subsection{Matching on the overlaps}

\begin{figure}[htbp]
    \centering
\begingroup
\definecolor{netInk}{HTML}{203946}
\definecolor{netFrame}{HTML}{69818B}
\definecolor{netOuter}{HTML}{F2BF78}
\definecolor{netInner}{HTML}{85CBCC}
\definecolor{netCross}{HTML}{B59BCF}
\colorlet{netPlus}{black}
\definecolor{netMinus}{HTML}{51447D}
\resizebox{0.98\linewidth}{!}{%
\begin{tikzpicture}[x=1cm,y=1cm,>=stealth,
    font=\sffamily\fontsize{9}{11}\selectfont,
    net frame/.style={draw=netFrame,line width=.58pt},
    net drift/.style={draw=netInk,line width=.95pt},
    net dash/.style={dash pattern=on 4.6pt off 2.8pt},
    net title/.style={anchor=west,inner sep=0pt,font=\sffamily\bfseries\fontsize{10.95}{12}\selectfont},
    net label/.style={inner sep=.5pt,font=\fontsize{12}{12}\selectfont},
    net tag/.style={inner sep=.35pt,fill=white,font=\fontsize{10}{11}\selectfont}]
  \path[use as bounding box] (0,0) rectangle (18,10.41667);
  \foreach \xpos/\shadecol/\keyname in
    {3.13/netOuter/Edge--outer overlap,7.85/netInner/Core--edge overlap,12.54/netCross/All four profiles}{
    \fill[\shadecol] (\xpos,9.86) rectangle ++(.45,.27);
    \node[anchor=west,inner sep=0pt] at ({\xpos+.66},9.995) {\keyname};
  }
  \node[net title] at (1.35,9.1) {Period square};
  \node[net title] at (10.566,9.1) {Local coordinates at $P_+$};
  \def\netOverlap{%
    \fill[netInner] (-\netB,-\netB) rectangle (\netB,\netB);
    \fill[white] (-\netA,-\netA) rectangle (\netA,\netA);
    \foreach \xx in {-1,1}{
      \foreach \yy in {-1,1}{
        \fill[netCross] ({\xx*\netA},{\yy*\netA}) rectangle ({\xx*\netB},{\yy*\netB});
      }
    }
  }
  \begin{scope}[shift={(1.35,1.77083)}]
    \begin{scope}[x=3.46354cm,y=3.46354cm]
      \begin{scope}
        \clip (0,0) rectangle (2,2);
        \begin{scope}[x={(3.46354cm,3.46354cm)},y={(3.46354cm,-3.46354cm)}]
          \def\netA{0.04792737}\def\netB{0.09698668}
          \foreach \sgn in {-1,1}{
            \foreach \pc in {.5,1.5}{
              \fill[netOuter] ({\pc+\sgn*\netA},-1) --
                ({\pc+\sgn*\netB},-1) -- ({\pc+\sgn*\netB},1) --
                ({\pc+\sgn*\netA},1) -- cycle;
            }
            \foreach \scn in {-.5,.5}{
              \fill[netOuter] (0,{\scn+\sgn*\netA}) --
                (0,{\scn+\sgn*\netB}) -- (2,{\scn+\sgn*\netB}) --
                (2,{\scn+\sgn*\netA}) -- cycle;
            }
          }
          \foreach \pc in {.5,1.5}{
            \foreach \scn in {-.5,.5}{
              \begin{scope}[shift={(\pc,\scn)},cm={1,1,1,-1,(0,0)},x=3.46354cm,y=3.46354cm]
                \netOverlap
              \end{scope}
            }
          }
        \end{scope}
      \end{scope}
      \draw[net frame] (0,0) rectangle (2,2);
      \foreach \pval/\legend in {0/0,1/\pi,2/2\pi}{
        \draw[net frame] (\pval,0) -- ++(0,-.026) node[below=1pt] {$\legend$};
        \draw[net frame] (0,\pval) -- ++(-.026,0) node[left=1pt] {$\legend$};
      }
      \node[net label] at (1,-.22) {$x$};
      \node[net label,rotate=90] at (-.26,1) {$y$};
      \draw[net drift] (1,0) -- (0,1) (1,2) -- (2,1);
      \draw[net drift,net dash] (0,1) -- (1,2) (2,1) -- (1,0);
      \draw[net drift,->] (.56,.44) -- (.44,.56);
      \draw[net drift,->] (.44,1.44) -- (.56,1.56);
      \draw[net drift,->] (1.44,1.56) -- (1.56,1.44);
      \draw[net drift,->] (1.56,.56) -- (1.44,.44);
      \foreach \xpos/\ypos/\enum in {.65/.64/1,.65/1.36/2,1.35/1.36/3,1.35/.64/4}{
        \node[net label] at (\xpos,\ypos) {$E_{\enum}$};
      }
      \foreach \xx in {0,2}{
        \filldraw[fill=netPlus,draw=white,line width=.8pt] (1,\xx) circle[radius=2.6pt];
        \filldraw[fill=netMinus,draw=white,line width=.8pt] (\xx,1.035) --
           ({\xx+.035},1) -- (\xx,.965) -- ({\xx-.035},1) -- cycle;
      }
      \foreach \yy in {.065,1.935}{
        \node[net tag] at (1.33,\yy) {$P_+$};
      }
      \foreach \xx in {.10,1.90}{
        \node[net tag] at (\xx,1.35) {$P_-$};
      }
    \end{scope}
  \end{scope}
  \begin{scope}[shift={(14.02954,5.23437)}]
    \begin{scope}[x=1.215277cm,y=1.215277cm]
      \def\netA{1.00378849}\def\netB{2.03128436}
      \foreach \sgn in {-1,1}{
        \fill[netOuter] ({\sgn*\netA},-2.85) rectangle ({\sgn*\netB},2.85);
        \fill[netOuter] (-2.85,{\sgn*\netA}) rectangle (2.85,{\sgn*\netB});
      }
      \netOverlap
      \draw[net frame] (-2.85,-2.85) rectangle (2.85,2.85);
      \foreach \coord in {-2,-1,0,1,2}{
        \draw[net frame] (\coord,-2.85) -- ++(0,-.074) node[below=1pt] {$\coord$};
        \draw[net frame] (-2.85,\coord) -- ++(-.074,0) node[left=1pt] {$\coord$};
      }
      \node[net label] at (0,-3.48) {$a/\rho$};
      \node[net label,rotate=90] at (-3.60,0) {$b/\rho$};
      \draw[net drift,net dash] (-2.85,0) -- (2.85,0);
      \draw[net drift] (0,-2.85) -- (0,2.85);
      \foreach \sgn in {-1,1}{
        \draw[net drift,->] ({\sgn*2.74},0) -- ({\sgn*2.18},0);
        \draw[net drift,->] (0,{\sgn*2.17}) -- (0,{\sgn*2.75});
      }
      \filldraw[fill=netPlus,draw=white,line width=.8pt] (0,0) circle[radius=2.6pt];
      \node[net label,anchor=south west] at (.14,.13) {$P_+$};
      \node[net label] at (-.49,-.46) {$q_c$};
      \node[net label] at (-2.43,.33) {$q_{\rm in}$};
      \node[net label,anchor=west] at (.15,2.41) {$q_{\rm out}$};
      \node[net label] at (2.42,2.46) {$q_o$};
    \end{scope}
  \end{scope}
  \node[font=\sffamily\fontsize{8}{10}\selectfont] at (9.32,.34)
    {$a=p-\pi/2,\quad b=s-\pi/2,\quad\rho=0.15$ \quad $\bullet$ \quad
     Arrows indicate the direction of $K$.};
\end{tikzpicture}%
}
\endgroup
    \caption{Gluing near the separatrix network for $\rho=0.15$.
    The left panel shows the four edges $E_1,\ldots,E_4$ in one period
    square. The right panel shows the saddle $P_+$ in the scaled
    coordinates $(a/\rho,b/\rho)$, where $a=p-\pi/2$ and $b=s-\pi/2$.
    Along the drift $K$, the horizontal branches enter $P_+$ and the
    vertical branches leave it. Orange marks the edge--outer overlap,
    teal marks the core--edge overlap, and purple marks the regions
    where all four profiles overlap. In the right panel, the bands are
    bounded by the lines on which either $|\sin a|$ or $|\sin b|$
    equals $\rho$ or $2\rho$.}
    \label{fig:saddle-overlaps}
\end{figure}
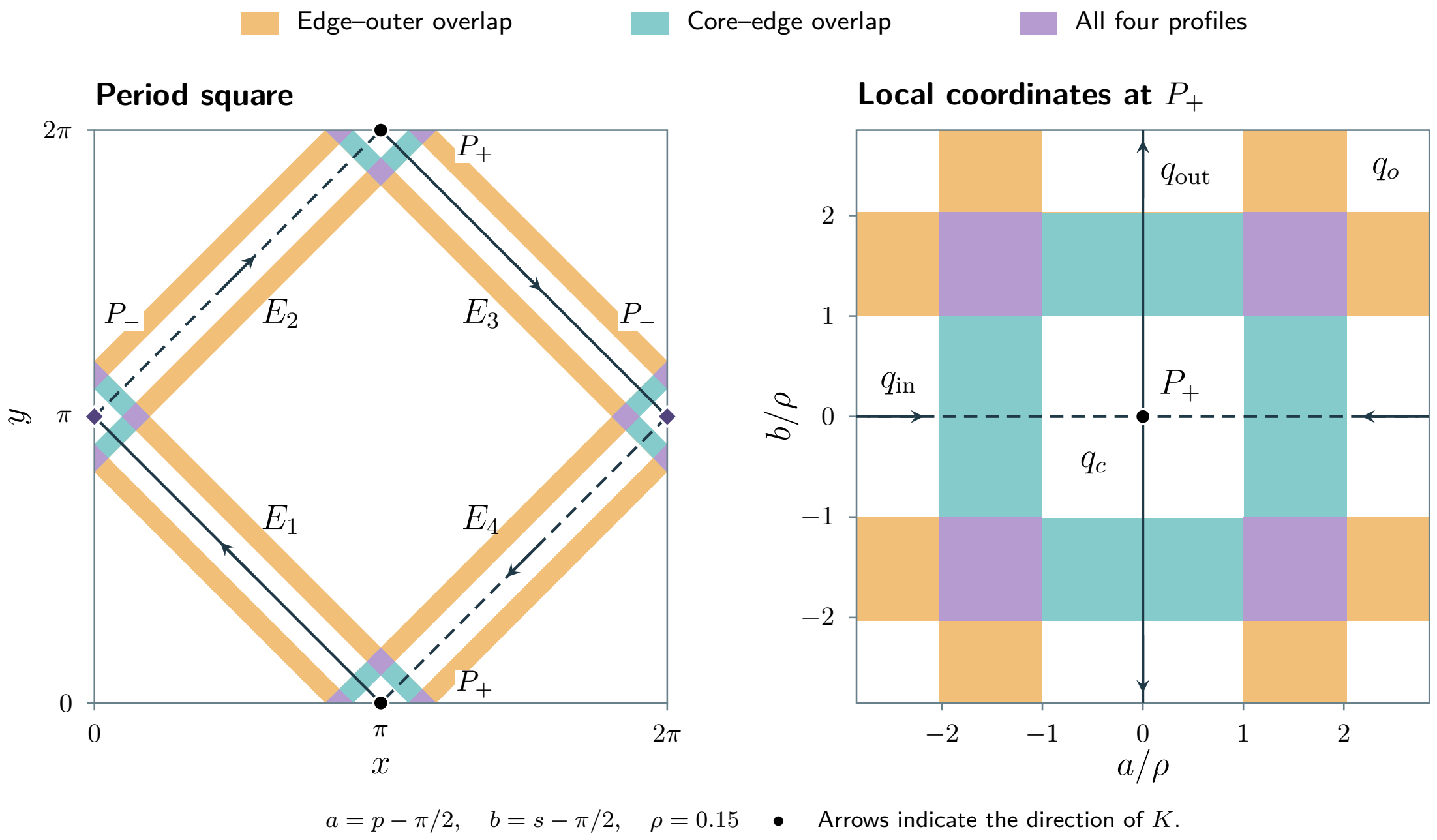
The partition in \eqref{glue:partition} joins profiles where
$|\cos p|$ or $|\cos s|$ lies between $\rho$ and $2\rho$
(Figure~\ref{fig:saddle-overlaps}). Where both cutoffs vary, all four
profiles may enter. The commutator estimate below uses only the
differences between adjacent profiles.

On an edge--outer overlap $|c|\approx\rho$, $|t|\ge c_0\rho$, one has
$|H|\gtrsim\rho^2/\varepsilon=\delta^{-1/8}\to\infty$. The leading term
$-uv/H^2$ in $uD(H,v)$ agrees with $-\delta W$, which was proved in \eqref{lead1}. Using $1-v^2=t^2$
in the remaining terms of \eqref{glue:Dtail} gives
\begin{equation}\label{glue:eo}
 |q_e-q_o|=|uD(H,v)+\delta W|
 \le {\EstC}\left(\frac{\delta^2}{|c|^4|t|^2}
             +\frac{\delta^3}{|c|^6|t|^6}\right).
\end{equation}
In particular,
\begin{equation}\label{glue:eoLr}
 \|q_e-q_o\|_r
 \le {\EstC}\left(\delta^2\rho^{-6+2/r}
            +\delta^3\rho^{-12+2/r}\right)
 \le {\EstC}(\delta^{19/16}+\delta^{17/16}).
\end{equation}

For the two core--edge overlaps define
\begin{equation}\label{glue:Ws}
 D_0=G-\ell,\qquad
 W_{\rm out}=1+\frac{H^2}{2}(G''+D_0),\qquad
 W_{\rm in}=H^2(G''-D_0).
\end{equation}
The cancellation of the constant terms at infinity, and
\eqref{glue:Gtail}, imply
\begin{equation}\label{glue:Wdecay}
 |W_{\rm out}(H)|+|W_{\rm in}(H)|\le \frac {\EstC}{1+H^2}.
\end{equation}
%
As $H\to0$, we have $H^2\log|H|\to0$. Since $G$ is smooth,
both functions extend continuously to $H=0$, with
\[
W_{\rm out}(0)=1,\qquad W_{\rm in}(0)=0.
\]

\begin{lemma}\label{glue:matching}
{Use the same fixed $A_{\rm box}$ as in Lemma~\ref{glue:corelemma}. The implicit constants may depend on $A_{\rm box}$ and on the fixed comparison constants in the overlap conditions.}
On the outgoing overlap $|b|\approx\rho$, $|a|\le {A_{\rm box}}\rho$,
\begin{equation}\label{glue:outmatch}
 q_{\rm out}-q_c
 =-\frac\delta{b^2}W_{\rm out}(H_0)
 +O\bigl(\rho^4\Lambda_\delta+\delta\Lambda_\delta
                     +\delta^2\rho^{-4}\bigr).
\end{equation}
On the incoming overlap $|a|\approx\rho$, $|b|\le {A_{\rm box}}\rho$,
\begin{equation}\label{glue:inmatch}
 q_{\rm in}-q_c
 =\frac\delta{2a^2}W_{\rm in}(H_0)
 +O\bigl(\rho^4\Lambda_\delta+\delta\Lambda_\delta\bigr).
\end{equation}
The remainder bounds are uniform, including at the central streamline.
\end{lemma}

\begin{proof}
Set $H_\delta=-\sin a\sin b/\varepsilon$.  Rotation of the canonical
edge formula gives exactly
\[
 q_{\rm out}=Q_0+\cos a\,D(H_\delta,\cos b),\qquad
 q_{\rm in}=Q_0-\cos b\,D(H_\delta,-\cos a).
\]
For the outgoing profile use
\begin{equation}\label{glue:outheat}
 V(H_\delta,\cos b)
       =e^{-(1-\cos b)\partial_H^2}G(H_\delta).
\end{equation}
For $\tau=1-\cos b$ the right-hand side equals
$e^{(2-\tau)\partial_H^2}F(H_\delta)$ at a positive time bounded away
from zero. Taylor expansion in $\tau$ therefore gives
$V(H_\delta,\cos b)=V(H_\delta,1-\tau)=G(H_\delta)-\tau G''(H_\delta)+O(\tau^2)$ uniformly in $H_\delta$.

{Set $A=a^2$.} Since
\[
\sin a\sin b
=ab\left(1-\frac{a^2+b^2}{6}+O(\rho^4)\right),
\]
we have
\[
H_\delta
=H_0\left(1-\frac{A+{b^2}}{6}+O(\rho^4)\right).
\]
Taylor expansion gives
\[
G(H_\delta)-G(H_0)
=-\frac{A+{b^2}}{6}H_0G'(H_0)+O(\rho^4).
\]
For $H_0\ne0$, we also have
\[
\ell(H_\delta)-\ell(H_0)
=\log\left|\frac{H_\delta}{H_0}\right|
=-\frac{A+{b^2}}{6}+O(\rho^4).
\]
Since $D_0=G-\ell$, subtraction gives
\[
D_0(H_\delta)
=D_0(H_0)-\frac{A+{b^2}}{6}\bigl(H_0G'(H_0)-1\bigr)
+O(\rho^4).
\]
The weighted derivative bounds for $G$ make the Taylor remainder
uniform in $H_0$. Using
\[
Q_0=\ell(a)-\ell(b)-\frac{A-{b^2}}{6}+O(\rho^4),
\qquad
\cos a=1-\frac A2+O(A^2),
\]
we obtain
\begin{align*}
q_{\rm out}-q_c
={}&2\bigl(g(B)-\ell(B)\bigr)+\frac {b^2}3-\delta f(B)
    -\frac A2\bigl(D_0(H_0)+G''(H_0)\bigr)\\
 &+\frac{A+\delta}{4}g''(B)+O(\rho^4\Lambda_\delta).
\end{align*}
On the outgoing overlap, $|B|\approx\rho/\varepsilon\to\infty$.
By \eqref{glue:fgbounds},
\[
2\bigl(g(B)-\ell(B)\bigr)=-B^{-2}+O(B^{-4}),
\qquad
\frac {b^2}3-\delta f(B)=O(\delta\Lambda_\delta),
\]
and
\[
(A+\delta)g''(B)=O(\delta+\delta^2\rho^{-2}).
\]
Since $B^{-2}=\delta/b^2$ and $A=\delta H_0^2/b^2$, the leading
terms combine to give
\[
\begin{aligned}
-\frac{\delta}{b^2}
-\frac A2\bigl(D_0(H_0)+G''(H_0)\bigr)
&=-\frac{\delta}{b^2}
  \left[1+\frac{H_0^2}{2}
  \bigl(D_0(H_0)+G''(H_0)\bigr)\right]\\
&=-\frac{\delta}{b^2}W_{\rm out}(H_0).
\end{aligned}
\]
As $B^{-4}=O(\delta^2\rho^{-4})$ on this overlap,
we obtain \eqref{glue:outmatch}.

On the incoming overlap, the heat evolution time satisfies
\[
\tau=1-\cos a\approx a^2\approx\rho^2\longrightarrow0
\qquad\text{as }\delta\downarrow0.
\]
The initial profile $V(z,-1)=2\log|z|-G(z)$ has a logarithmic
singularity at $z=0$, so a Taylor expansion in time at $T=-1$
is not uniform near $z=0$. We therefore retain the small heat time
in the logarithmic part of the profile. Writing
$P_\tau=e^{\tau\partial_z^2}$, we have the exact identity
\begin{align}
V(H_\delta,-\cos a)
={}&2\log\bigl(2|\sin(a/2)|\bigr)
   +2g\left(\frac{\cos(a/2)\sin b}{\varepsilon}\right)
   \notag\\
 &-(P_\tau G)(H_\delta).
\label{glue:inheat}
\end{align}
Indeed, $1-\cos a=2\sin^2(a/2)$, and Gaussian scaling gives
\[
(P_\tau\ell)(z)
=\log\sqrt{2\tau}
 +g\left(\frac{z}{\sqrt{2\tau}}\right).
\]
Evaluating this identity at $z=H_\delta$ and using the evenness
of $g$ gives \eqref{glue:inheat}.

Here
\[
1-\cos a=\frac A2+O(A^2),
\qquad
\frac{\cos(a/2)\sin b}{\varepsilon}
=B\left(1-\frac A8-\frac {b^2}6+O(\rho^4)\right).
\]
Write $D_g=g-\ell$ and
\[
q_{c,0}=-\log\varepsilon+G(H_0)-2g(B).
\]
In the incoming profile
\[
q_{\rm in}
=Q_0+\cos b\,\bigl[\ell(H_\delta)-V(H_\delta,-\cos a)\bigr],
\]
the expression in brackets is
\[
\ell(H_\delta)-2\log\bigl(2|\sin(a/2)|\bigr)
-2g\left(\frac{\cos(a/2)\sin b}{\varepsilon}\right)
+(P_\tau G)(H_\delta).
\]
Its leading term is $D_0(H_0)-2D_g(B)$. The explicit logarithms
contribute $-A/4$ at quadratic order, since
\begin{align*}
&\bigl(Q_0-\ell(a)+\ell(b)\bigr)
 +\bigl(\ell(H_\delta)-\ell(H_0)\bigr)
 -2\bigl(\log(2|\sin(a/2)|)-\ell(a)\bigr)\\
&\qquad=\frac{-A+{b^2}}{6}-\frac{A+{b^2}}{6}
        +\frac{A}{12}+O(\rho^4)
       =-\frac A4+O(\rho^4).
\end{align*}
Expanding the two smooth terms in \eqref{glue:inheat} gives
\begin{align*}
q_{\rm in}-q_{c,0}
={}&-\frac A4
   +\left(\frac A4+\frac {b^2}3\right)Bg'(B)
   -\frac{A+{b^2}}{6}H_0G'(H_0)\\
 &+\frac A2G''(H_0)
   -\frac {b^2}2\bigl(D_0(H_0)-2D_g(B)\bigr)
   +O(\rho^4\Lambda_\delta).
\end{align*}
Subtracting the corrections in \eqref{glue:core} and using
$Bg'(B)=1-g''(B)$ yields
\begin{align*}
q_{\rm in}-q_c
={}&\frac {b^2}2\bigl(G''(H_0)-D_0(H_0)\bigr)
   +{b^2}\bigl(g(B)-\ell(B)\bigr)+\frac {b^2}3-\delta f(B)\\
 &-\frac {b^2}3g''(B)+\frac\delta4g''(B)
   +O(\rho^4\Lambda_\delta).
\end{align*}
Since ${b^2}=\delta H_0^2/a^2$, the first term is
$\delta W_{\rm in}(H_0)/(2a^2)$. Also, ${b^2}=\delta B^2$, so the
bounds on $B^2D_g(B)$ and $B^2g''(B)$ give
${b^2} D_g(B)=O(\delta),~~{b^2} g''(B)=O(\delta)$.
Finally, \eqref{glue:fgbounds} gives
$\frac {b^2}3-\delta f(B)=\delta\left(\frac{B^2}{3}-f(B)\right)=O(\delta\Lambda_\delta)$.
Together these estimates give \eqref{glue:inmatch}.

The weighted derivative bounds make the relative Taylor expansions
in $B$ and $H_0$ uniform. On the incoming overlap, where
$|a|\approx\rho$, the singular logarithm in the fourth-order
remainder is multiplied by $b^4$, and
\[
\sup_{0<|b|\le {A_{\rm box}}\rho}
 |b|^4\bigl|\log|b|\bigr|
\lesssim \rho^4\Lambda_\delta.
\]
The same argument applies to $a^4\log|a|$ on the outgoing overlap.
These products extend continuously to $b=0$ on the incoming
overlap and to $a=0$ on the outgoing overlap, which proves the
uniform error estimates up to the respective central streamlines.

\end{proof}

For either leading mismatch in Lemma~\ref{glue:matching}, integrate
first in the variable transverse to the overlap and use
$|da|=\varepsilon |b|^{-1}|dH_0|$ or its incoming counterpart (i.e., $|db|=\frac{\varepsilon}{|a|}\,|dH_0|$).  By
\eqref{glue:Wdecay}, for $W\in\{W_{\rm out},W_{\rm in}\}$,
\begin{equation}\label{glue:leadingmismatch}
 \|\delta\rho^{-2}W(H_0)\|_{L^r}
 \le {\EstC}\delta^{1+1/(2r)}\rho^{-2},\qquad
 \|\delta\rho^{-2}W(H_0)\|_{L^2}
 \le {\EstC}\delta^{5/4}\rho^{-2}.
\end{equation}
The uniform remainders in \eqref{glue:outmatch}--\eqref{glue:inmatch}
gain a factor $O(\rho^{2/r})$ in $L^r$ and $O(\rho)$ in $L^2$.
On an edge--outer overlap \eqref{glue:eo} also gives
$\|q_e-q_o\|_2\le {\EstC}(\delta^2\rho^{-5}+\delta^3\rho^{-11})$.
\TrimText{With $\rho=\delta^{3/16}$, the powers contributed by
\eqref{glue:leadingmismatch} are $\delta^{1+1/(2r)}\rho^{-2}$
in $L^r$ and $\delta^{9/4}\rho^{-3}$ in the weighted $L^2$ estimate.}
For $r=6/5$ the individual bounds are recorded below. In the last row the pointwise remainder is $O(\rho^4\Lambda_\delta)$ on a set of area $O(\rho^2)$.
\begin{center}
\renewcommand{\arraystretch}{1.15}
\begin{tabular}{@{}lcc@{}}
\hline
Source of the difference $m$ & $\|m\|_{6/5}$ & $\delta\rho^{-1}\|m\|_2$ \\
\hline
Edge and outer profiles & $O(\delta^{17/16})$ & $O(\delta^{7/4})$ \\
Leading core--edge term & $O(\delta^{25/24})$ & $O(\delta^{27/16})$ \\
Core--edge remainder & $O(\delta^{17/16}\Lambda_\delta)$ & $O(\delta^{7/4}\Lambda_\delta)$ \\
\hline
\end{tabular}
\end{center}
Thus every adjacent difference $m$ (i.e., \(q_{\rm out}-q_c\), \(q_{\rm in}-q_c\) or \(q_e-q_o\)) on its overlap satisfies
\begin{align}
 \|m\|_{6/5}&\le {\EstC}\delta^{25/24}\Lambda_\delta,\label{glue:mr}\\
 \delta\rho^{-1}\|m\|_2
 &\le {\EstC}\delta^{27/16}\Lambda_\delta.\label{glue:m2}
\end{align}

\TrimText{{We now glue the outer, edge, and saddle profiles to obtain a single
approximation on the torus. The matching estimates from the previous
subsection control the errors produced when derivatives fall on the
cutoffs. We then estimate the difference from \(Q_0\) in each region
to complete the proof of {Proposition~\ref{glue:main}}.}}

\subsection{The partition, commutators, and convergence}

Choose an even $\chi\in C_c^\infty(\mathbb R)$, with $0\le\chi\le1$,
$\chi=1$ on $[-1,1]$ and $\chi=0$ outside $[-2,2]$, and put
\[
 \chi_p=\chi(\cos p/\rho),\qquad
 \chi_s=\chi(\cos s/\rho).
\]
The partition is
\begin{equation}\label{glue:partition}
 w_c=\chi_p\chi_s,\quad
 w_p=\chi_p(1-\chi_s),\quad
 w_s=(1-\chi_p)\chi_s,\quad
 w_o=(1-\chi_p)(1-\chi_s),
\end{equation}
and
\[
w_c+w_p+w_s+w_o
=[\chi_p+(1-\chi_p)][\chi_s+(1-\chi_s)]=1.
\]

\textbf{The proof of Proposition~\ref{glue:main}.}
Use $q_c$ on the two core components, the appropriately rotated edge
profiles $q_p,q_s$, and the outer profile $q_o$, and define
\begin{equation}\label{glue:qglobal}
 q_\delta=w_cq_c+w_pq_p+w_sq_s+w_oq_o.
\end{equation}
All products are understood only where their profiles are defined and
are extended by zero where the corresponding weight vanishes.
Evenness of $\chi$ makes the weights periodic on the $(p,s)$ lattice.
Rotation interchanges $w_p$ and $w_s$ and preserves $w_c,w_o$.
The assigned signs of the profiles therefore imply \eqref{glue:symmetry}.
The smoothness of the core and \eqref{glue:edgeregular} give
$q_\delta\in H^2$.

The four weights satisfy
\begin{equation}\label{glue:weightbounds}
 |Kw_j|\le {\EstC},\qquad |\nabla w_j|\le {\EstC}\rho^{-1},\qquad
 |\Delta w_j|\le {\EstC}\rho^{-2}.
\end{equation}
For the first bound, for example,
$K(\cos p)=-(\cos p)\sin p\sin s/2$; the factor $\cos p$ cancels
the apparent $\rho^{-1}$ loss on the support of $\chi'$.
\TrimText{{{In particular,}
\[
|K\chi_p|
=|-\frac12\chi'\!\left(\frac{\cos p}{\rho}\right)
\frac{\cos p}{\rho}\sin p\sin s|\leq {\EstC}.
\]
{The same argument applies to $\chi_s$. The derivative bounds follow from the chain rule.}}}
{Set $\mathcal P=K+\delta\Delta$. Since the $p,s$ coordinates are
orthogonal, $\nabla\chi_p\cdot\nabla\chi_s=0$. Thus the full commutator
sum is}
\begin{align}\label{glu1}
 \sum_j[\mathcal P,w_j]q_j
 ={}&(1-\chi_s)[\mathcal P,\chi_p](q_p-q_o)
       +\chi_s[\mathcal P,\chi_p](q_c-q_s)\nonumber\\
    &+(1-\chi_p)[\mathcal P,\chi_s](q_s-q_o)
       +\chi_p[\mathcal P,\chi_s](q_c-q_p).
\end{align}
Therefore, one has
\[
\mathcal Pq_\delta+F_0
=\sum_j w_j(\mathcal Pq_j+F_0)
+\sum_j[\mathcal P,w_j]q_j.
\]
{Each summand in \eqref{glu1}} is supported where both profiles in its difference are
defined. The prefactors may be retained inside the divergence in the
estimate below. For example,
$\chi_s\operatorname{div}(m\nabla\chi_p)
=\operatorname{div}(\chi_s m\nabla\chi_p)$ because the mixed scalar
product vanishes.

For any one difference $m$ and weight $w$, the identity
\begin{equation}\label{glue:commidentity}
 [K+\delta\Delta,w]m
 =(Kw)m+2\delta\operatorname{div}(m\nabla w)-\delta m\Delta w
\end{equation}
is valid distributionally.  The embeddings
$H^1(\mathbb T^2)\hookrightarrow L^6(\mathbb T^2)$ and
$L^{6/5}(\mathbb T^2)\hookrightarrow H^{-1}(\mathbb T^2)$,
and \eqref{glue:weightbounds}, give
\begin{equation}\label{glue:commbound}
 \|[K+\delta\Delta,w]m\|_{H^{-1}}
 \le {\EstC}\left\{(1+\delta\rho^{-2})\|m\|_{6/5}
                    +\delta\rho^{-1}\|m\|_2\right\}.
\end{equation}
Since $\delta\rho^{-2}=\delta^{5/8}$, equations
\eqref{glue:mr}--\eqref{glue:m2} bound the full commutator by
${\EstC}\delta^{25/24}\Lambda_\delta$.  The localized profile residuals
are bounded by \eqref{glue:outerbound}, \eqref{glue:edgebound} and
\eqref{glue:coreLr}.  All their exponents are at least $25/24$. 
{\TrimText{Indeed, 
{let $\Omega_j=\operatorname{supp}w_j$ and $R_j=(K+\delta\Delta)q_j+F_0$.} Since \(0\le w_j\le1\), we have
\[
\|w_jR_j\|_{L^{6/5}(\mathbb T^2)}
=\left(\int_{\Omega_j}|w_j|^{6/5}|R_j|^{6/5}\,\dd A\right)^{5/6}
\le \|R_j\|_{L^{6/5}(\Omega_j)},
\]
where \(\dd A\) denotes the normalized measure on \(\mathbb T^2\). Applying the outer, edge, and core residual estimates on the corresponding supports gives
\[
\begin{aligned}
\|w_oR_o\|_{6/5}
&\le {\EstC}\delta^{19/16}
&&{\text{by \eqref{glue:outerbound}}},\\
\|w_pR_p\|_{6/5}+\|w_sR_s\|_{6/5}
&\le {\EstC}\delta^{25/24}
&&{\text{by \eqref{3.19-1}}},\\
\|w_cR_c\|_{6/5}
&\le {\EstC}\bigl(\delta^{17/16}+\delta^{21/16}\bigr)
&&{\text{by \eqref{glue:coreLr}}}.
\end{aligned}
\]}
{Together with the commutator bound, these estimates prove \eqref{glue:residual}.}}

It remains to verify \eqref{glue:l4}.  In the outer region,
\begin{equation}\label{glue:outerl4}
 \|\delta W\|_4\le {\EstC}\delta\rho^{-7/2}
 ={\EstC}\delta^{11/32}.
\end{equation}
On an edge the Jacobian used in \eqref{glue:edgebound} and the uniform
$L^4_H$ bound for $D$ yield
\begin{equation}\label{glue:edgel4}
 \int_{\mathrm{edge}}|q_e-Q_0|^4
 \le {\EstC}\varepsilon\int_{t\ge c_0\rho}\frac{ds}{t}
 \le {\EstC}\varepsilon\Lambda_\delta.
\end{equation}
In the core, let $D_g=g-\ell$.  Equations
\eqref{glue:core} and \eqref{glue:fgbounds} imply
\begin{equation}\label{glue:corel4form}
 q_c-Q_0=D_0(-ab/\varepsilon)-2D_g(b/\varepsilon)
                  +O(\rho^2+\delta\Lambda_\delta).
\end{equation}
Both $D_0$ and $D_g$ belong to $L^4(\mathbb R)$; their fourth powers
remain integrable after multiplication by $1+|\log|H||$.
{For sufficiently small $\rho$, the core is contained in $[-3\rho,3\rho]^2$ because $\arcsin(2\rho)\le 3\rho$.}
Changing variables in the positive quadrant and then using evenness
gives the exact product-coordinate integral
\[
 \int_{[-{3}\rho,{3}\rho]^2}|D_0(ab/\varepsilon)|^4\,da\,db
 =4\varepsilon\int_0^{{9}\rho^2/\varepsilon}
  |D_0(H)|^4\log\left(\frac{{9}\rho^2}{\varepsilon H}\right)\,dH
 \le {\EstC}\varepsilon\Lambda_\delta.
\]
The integral of $|D_g(b/\varepsilon)|^4$ over the core is bounded by
${\EstC}\rho\varepsilon$. The fourth-power integral of the remainder in
\eqref{glue:corel4form} is at most
${\EstC}\rho^2(\rho^2+\delta\Lambda_\delta)^4=o(\varepsilon)$. Combining
these core estimates with \eqref{glue:outerl4}--\eqref{glue:edgel4}, the bounded partition and $
|q_\delta-Q_0|^4
=\left|\sum_jw_j(q_j-Q_0)\right|^4
\le\sum_jw_j|q_j-Q_0|^4$ proves \eqref{glue:l4}. Thus we complete the
proof of Proposition~\ref{glue:main}.

\section{The augmented inverse and its symmetry improvement}
\label{inv:section}

We linearize the steady equation with respect to both the stream
function and the aspect-ratio parameter. We use the normalized measure
on $\mathbb T^2$ and write $\langle\cdot,\cdot\rangle$ also for the
$H^{-1},H^1$ duality pairing. Recall that $X=\cos x$, $Y=\cos y$,
$S=\sin x\sin y$, and $K=J(\psi_0,\cdot)$, where $\psi_0=-(X+Y)/2$.
In particular,
\begin{equation}\label{inv:K-modes}
KX=S/2,\qquad KY=-S/2.
\end{equation}
\TrimText{For every real $s$, let $E^s$ be the closed subspace of $H^s(\mathbb T^2)$
consisting of zero-mean distributions invariant under $(x,y)\mapsto(-x,-y)$.
The symmetry is understood by duality when $s<0$.} We use the spaces
\begin{equation}\label{inv:spaces}
\mathcal X=\{h\in E^3:\langle h,Y\rangle=0\}\times\mathbb R,
\qquad \mathcal Y=E^{-1},
\qquad \|(h,\beta)\|_{\mathcal X}=\|h\|_{H^3}+|\beta|.
\end{equation}
The condition on $h$ is the derivative of the normalization
$\langle\psi,Y\rangle=-1/4$. The scalar $\beta$ is the variation of
$\gamma$. Central symmetry excludes the first sine modes, so the only
first Fourier mode that $h$ may contain is $X$. Throughout the section,
symmetry under \emph{exchange} refers to the separate map
$\mathcal S(x,y)=(y,x)$.

\begin{lemma}\label{inv:first-integrals}
If $q\in H^1(\mathbb T^2)$ and $Kq=0$ in distributions, then
$q(x,y)=q(y,x)$ almost everywhere.
\end{lemma}
\begin{proof}
{Write $Z=X+Y$ and $\Gamma_c=\{(x,y)\in\T^2:Z(x,y)=c\}$.} Every regular level $Z=c$, $0<c<2$, is connected.
Indeed, with $x_c=\arccos(c-1)$, it consists of the two graphs
\[
y=\pm\arccos(c-\cos x),\qquad -x_c\le x\le x_c,
\]
joined at their endpoints. Translation by $(\pi,\pi)$ gives the same
conclusion for $-2<c<0$.  \TrimText{{{Indeed, since}
\[
Z(x+\pi,y+\pi)
=\cos(x+\pi)+\cos(y+\pi)
=-Z(x,y),
\]
translation by \((\pi,\pi)\) maps the level set \(\Gamma_c\) bijectively onto \(\Gamma_{-c}\). As translation preserves connectedness, \(\Gamma_{-c}\) is connected for every \(0<c<2\).}}
{On a compact band of regular levels (i.e., $\{(x,y):c_1\le Z(x,y)\le c_2\},~{0<c_1<c_2<2\ \text{or}\ -2<c_1<c_2<0}$), the
vector field $K=\frac12(-\sin y\,\partial_x+\sin x\,\partial_y)$ is
nonzero and tangent to $Z=c$ by
\[
|K|=\frac12\sqrt{\sin^2x+\sin^2y}=\frac12|\nabla Z|\neq0
\]
and
 \[
\left(-\tfrac12\sin y,\tfrac12\sin x\right)
\cdot(-\sin x,-\sin y)=0.
\]}
Choose local coordinates \((c,\theta)\) so that \(c=Z(x,y)\) labels the level curve and \(\theta\) gives the position along it. Moving along \(K\) leaves \(c\) fixed and changes \(\theta\) at a nonzero rate. Thus \(K=v(c,\theta)\partial_\theta\), where \(v\) is smooth and nowhere zero in the chart.
\TrimText{{Indeed, near any point where \(\sin y\ne0\), take
\[
c=\cos x+\cos y,\qquad \theta=x.
\]
These are valid local coordinates because the Jacobian determinant is nonzero:
\[
\det\frac{\partial(c,\theta)}{\partial(x,y)}
=\det\begin{pmatrix}-\sin x&-\sin y\\1&0\end{pmatrix}
=\sin y\ne0.
\]
The action of \(K\) on the two coordinate functions is
\[
Kc=KZ=0,\qquad K\theta=Kx=-\frac12\sin y.
\]
Hence, by the chain rule,
\[
K=(Kc)\,\partial_c+(K\theta)\,\partial_\theta
=-\frac12\sin y\,\partial_\theta.
\]
Thus \(K\) is a smooth, nonvanishing multiple of \(\partial_\theta\) in this chart. At a regular point where \(\sin y=0\), we have \(\sin x\ne0\). Taking \(\theta=y\) then gives
\[
K=\frac12\sin x\,\partial_\theta.
\]

}}Writing $q$ in these coordinates as $\widetilde q$, we obtain $\partial_\theta \tilde{q}(c,\theta)=0$ weakly in
each chart. By Sobolev slicing, for almost every $c$ the restriction
of $q$ to each such arc is constant by
\[
\widetilde q(c,\theta_2)-\widetilde q(c,\theta_1)
=\int_{\theta_1}^{\theta_2}\partial_\theta\widetilde q(c,\theta)\,d\theta
=0.
\]
The constants agree on overlapping
arcs, since the level is connected. Exhausting the regular bands shows
that $q$ is constant on almost every regular level. Exchange takes
each point to a point of the same level. The levels $c=0,\pm2$ have
{Lebesgue measure zero}, which proves the claim on the whole torus.
\end{proof}

Here and below $L_\gamma=(1-\gamma)\partial_x^2+\partial_y^2$. The
following result is stated for general backgrounds so that its hypotheses
can be checked directly for the constructed approximation.

\begin{proposition}\label{inv:inverse}
Let $(\psi_\delta^a,\gamma_\delta^a)$, $0<\delta<\delta_0$, be a family
with $\psi_\delta^a\in E^3$ and
$\langle\psi_\delta^a,Y\rangle=-1/4$. Suppose, as $\delta\downarrow0$,
\begin{align}
&\gamma_\delta^a=o(\delta),\qquad
\|\psi_\delta^a-\psi_0\|_{H^2}=O(\delta),\qquad
\|\psi_\delta^a\|_{H^3}\le {\EstC}, \label{inv:hyp-background}\\
&Q_\delta^a:=\delta^{-1}(1+L_{\gamma_\delta^a})\psi_\delta^a
\longrightarrow Q_*\quad\hbox{strongly in }L^2,
\qquad Q_*(x,y)=Q_*(y,x), \label{inv:hyp-defect}\\
&R_\delta^a:=\mathcal F_\delta(\psi_\delta^a,\gamma_\delta^a)=\delta(L_{\gamma_\delta^a}^2\psi_\delta^a+Y)+J(\psi_\delta^a,L_{\gamma_\delta^a}\psi_\delta^a)
=o_{H^{-1}}(\delta). \label{inv:hyp-residual}
\end{align}
The derivative $\mathscr A_\delta=D\mathcal F_\delta
(\psi_\delta^a,\gamma_\delta^a):\mathcal X\to\mathcal Y$ is an
isomorphism for all sufficiently small $\delta$, and
\begin{equation}\label{inv:estimate}
\|(h,\beta)\|_{\mathcal X}
\le \frac {\EstC}\delta\|\mathscr A_\delta(h,\beta)\|_{H^{-1}}.
\end{equation}
Moreover, if $f_\delta\in\mathcal Y$, $f_\delta\to F$ strongly in
$H^{-1}$ and $F\circ\mathcal S=-F$, then
\begin{equation}\label{inv:parity-gain}
\delta\|\mathscr A_\delta^{-1}f_\delta\|_{\mathcal X}
\longrightarrow0.
\end{equation}
\end{proposition}

\begin{proof}
Write $\psi=\psi_\delta^a$, $\gamma=\gamma_\delta^a$ and
$L=L_\gamma$. Since $\partial_\gamma L_\gamma=-\partial_x^2$
commutes with $L_\gamma$, set
\[
\psi_t=\psi+th,\qquad \gamma_t=\gamma+t\beta,\qquad L_t=L_{\gamma_t}.
\]
By definition, the linearized operator at \((\psi,\gamma)\) acts on the perturbation \((h,\beta)\) by
\begin{align}\label{dif1}
\mathscr A_\delta(h,\beta)
=\left.\frac{d}{dt}\right|_{t=0}
\mathcal F_\delta(\psi_t,\gamma_t).
\end{align}
{Differentiating the equation term by term gives}
\begin{align}
\mathscr A_\delta(h,\beta)&=A_\delta h+\beta B_\delta,
\label{inv:linearization}\\
A_\delta h&=\delta L^2h+J(\psi,Lh)+J(h,L\psi),\nonumber\\
B_\delta&=-2\delta L\psi_{xx}-J(\psi,\psi_{xx}).\nonumber
\end{align}
For $q=(1+L)h$, substitute $L\psi=\delta Q_\delta^a-\psi$
and use $-J(h,\psi)=J(\psi,h)$. This gives
\begin{equation}\label{inv:defect-form}
A_\delta h=\delta L^2h+J(\psi,q)+\delta J(h,Q_\delta^a).
\end{equation}
The background assumptions imply
\begin{equation}\label{inv:B-expansion}
B_\delta=\delta X-\frac14S+\mathcal E_\delta,
\qquad \|\mathcal E_\delta\|_{H^{-1}}\le {\EstC}\delta.
\end{equation}
where
\[
\mathcal E_\delta
=-\delta\gamma X-2\delta L\eta_{xx}
-J(\eta,(\psi_0)_{xx})-J(\psi,\eta_{xx}),~~~\eta=\psi-\psi_0. 
\]
Indeed, $\partial_x^2\psi_0=X/2$, so the value of $B_\delta$ at
$\psi_0$ with the same $\gamma$ is $\delta(1-\gamma)X-S/4$.
The fourth-order term $-2\delta L\eta_{xx}$ is bounded by
${\EstC}\delta\|\eta\|_{H^3}$ in $H^{-1}$. For the Jacobian difference write
$J(\eta,\psi_{0,xx})+J(\psi,\eta_{xx})$. The first term has $L^2$
norm at most ${\EstC}\|\eta\|_{H^1}$. Integration by parts in the second
gives $\|J(\psi,\eta_{xx})\|_{H^{-1}}
\le\|\nabla\psi\|_\infty\|\eta_{xx}\|_2$. Now
\eqref{inv:hyp-background} gives \eqref{inv:B-expansion}.
We also have the exact orthogonality
\begin{equation}\label{inv:B-Y}
\langle B_\delta,Y\rangle=0.
\end{equation}
Indeed, the first term in $B_\delta$ has zero $x$ average, and
$J(\psi,\psi_{xx})=\partial_xJ(\psi,\psi_x)$ in distributions.
{Since \(Y=\cos y\) is independent of \(x\), integration by parts in \(x\) on the torus shows that both terms pair to zero with \(Y\).}

We first prove the estimate \eqref{inv:estimate} by contradiction. If it failed arbitrarily
close to zero, a subsequence, still indexed by $\delta$, would satisfy
\begin{equation}\label{inv:contradiction}
\|h_\delta\|_{H^3}+|\beta_\delta|=1,
\qquad f_\delta:=\mathscr A_\delta(h_\delta,\beta_\delta)
=o_{H^{-1}}(\delta).
\end{equation}
By compactness and passage to a subsequence,
\begin{align*}
h_\delta&\rightharpoonup h_*\ \hbox{in }H^3,
&h_\delta&\longrightarrow h_*\ \hbox{in }H^2\cap C^1,\\
\beta_\delta&\longrightarrow\beta_*,
&\vartheta_\delta:=(1+L)h_\delta&\rightharpoonup \vartheta_*=(1+\Delta)h_*
\ \hbox{in }H^1,
\end{align*}
and $\vartheta_\delta\to \vartheta_*$ in $L^2$. Here we use the compact embeddings $H^3\hookrightarrow\hookrightarrow H^{5/2}\hookrightarrow C^1.$
By \eqref{inv:linearization} and \eqref{inv:defect-form}, the sequence chosen in \eqref{inv:contradiction} satisfies
\[
\delta L^2h_\delta+J(\psi,\vartheta_\delta)
+\delta J(h_\delta,Q_\delta^a)+\beta_\delta B_\delta=f_\delta.
\]
The viscous term $\delta L^2h_\delta$ is $O(\delta)$ in $H^{-1}$, as is
$\delta J(h_\delta,Q_\delta^a)$ since $\nabla h_\delta$ is bounded
in $L^\infty$. Interpolating the two background bounds in
\eqref{inv:hyp-background} also gives $\psi\to\psi_0$ in $C^1$.
\TrimText{{Indeed,
\[
\|\psi-\psi_0\|_{H^{5/2}}
\le {\EstC}\|\psi-\psi_0\|_{H^2}^{1/2}
       \|\psi-\psi_0\|_{H^3}^{1/2}
=O(\delta^{1/2}).
\]
}}It follows by the divergence form of the Jacobian that
$J(\psi,\vartheta_\delta)\to K\vartheta_*$ in $H^{-1}$. {Moreover, by} \eqref{inv:B-expansion}, \(B_\delta\to -S/4\) strongly in \(H^{-1}(\mathbb T^2)\) as \(\delta\downarrow0\).
Thus $K\vartheta_*-\beta_*S/4=0$, or, by \eqref{inv:K-modes},
\begin{equation}\label{inv:limit-transport}
K\left(\vartheta_*-\frac{\beta_*}{2}X\right)=0.
\end{equation}
Set $w:=\vartheta_*-\frac{\beta_*}{2}X$.
Lemma~\ref{inv:first-integrals} says that the expression in parentheses
is invariant under interchange of $x,y$. Any such function has equal
pairings with $X$ and {$Y$ }\TrimText{(i.e., $w(x,y)=w(y,x),~\langle w,X\rangle=\langle w,Y\rangle$)}. Since $(1+\Delta)X=(1+\Delta)Y=0$,
$\vartheta_*=(1+\Delta)h_*$ is orthogonal to both $X$ and $Y$. Thus
\[
\langle w,X\rangle=-\frac{\beta_*}{2}\|X\|_2^2=-\frac{\beta_*}{4},
\qquad
\langle w,Y\rangle=0.
\]
Consequently $\beta_*=0$ and $\vartheta_*$ is symmetric. On the complement
of the constant and first modes, $(1+\Delta)^{-1}$ commutes with
exchange. Using $\langle h_*,Y\rangle=0$ we obtain
\begin{equation}\label{inv:h-limit}
h_*=aX+v_*,
\end{equation}
where \(v_*\) is symmetric under the exchange of \(x\) and \(y\) \TrimText{{(i.e., $v_*(x,y)=v_*(y,x)$)}} and has neither a constant mode nor any first Fourier modes.

To determine the remaining coefficient $a$, use the energy identity
of Lemma~\ref{lem:identities}. For every $\psi\in E^3$,
\begin{equation}\label{inv:energy}
\langle\mathcal F_\delta(\psi,\gamma),\psi\rangle
=\delta\bigl(\|L_\gamma\psi\|_2^2+\langle Y,\psi\rangle\bigr).
\end{equation}
Differentiating this identity at the background in the direction
$(h_\delta,\beta_\delta)$ {as in \eqref{dif1}} yields
\begin{equation}\label{inv:energy-derivative}
\langle f_\delta,\psi\rangle+\langle R_\delta^a,h_\delta\rangle
=\delta\left[2\langle L\psi,Lh_\delta-\beta_\delta\psi_{xx}\rangle
+\langle Y,h_\delta\rangle\right].
\end{equation}
After division by $\delta$, the left side tends to zero by
\eqref{inv:contradiction} and \eqref{inv:hyp-residual}. On the right,
$\beta_\delta\to0$, $L\psi\to\Delta\psi_0$ in $L^2$, and
$Lh_\delta\to\Delta h_*$ {in $L^2$. Also, $\langle Y,h_\delta\rangle=0$ for every $\delta>0$.} Hence
$2\langle\Delta\psi_0,\Delta h_*\rangle=0$. By
\eqref{inv:h-limit}, $\Delta h_*=-aX+\Delta v_*$ and $\Delta v_*$
has no first modes. Since $\Delta\psi_0=(X+Y)/2$ and
$\langle X,X\rangle=1/2$, the left side equals $-a/2$.
{Thus $a=0$, so $h_*=v_*$ is exchange-symmetric.}

We now show that the high-frequency part of \(h_\delta\) converges to zero in \(H^3\). Pair
\eqref{inv:defect-form} with $Y$ and use \eqref{inv:B-Y}. The viscous
term is zero because of $\langle L^2h_\delta,Y\rangle=\langle h_\delta,L^2Y\rangle=\langle h_\delta,Y\rangle=0$.
Writing $\eta=\psi-\psi_0$ gives
\begin{equation}\label{inv:low-mode}
\frac12\langle \vartheta_\delta,S\rangle
=\langle f_\delta,Y\rangle
-\langle J(\eta,\vartheta_\delta),Y\rangle
-\delta\langle J(h_\delta,Q_\delta^a),Y\rangle
=O(\delta).
\end{equation}
Here $\langle K\vartheta_\delta,Y\rangle=-\langle \vartheta_\delta,KY\rangle
=\langle \vartheta_\delta,S\rangle/2$ and
\[
\begin{aligned}
|\langle J(\eta,\vartheta_\delta),Y\rangle|
&\le\|\vartheta_\delta\|_2\|\nabla\eta\|_2\|\nabla Y\|_\infty
=O(\delta),\\
|\langle J(h_\delta,Q_\delta^a),Y\rangle|
&\le\|Q_\delta^a\|_2\|\nabla h_\delta\|_2\|\nabla Y\|_\infty
=O(1).
\end{aligned}
\]
\TrimText{The first bound is $O(\delta)$ and the second is bounded.}
In \eqref{inv:B-expansion} the $S$ pairing is now $O(\delta)$,
and $|\langle\mathcal E_\delta,\vartheta_\delta\rangle|
\le {\EstC}\delta\|\vartheta_\delta\|_{H^1}$. It follows that
\begin{equation}\label{inv:parameter-pairing}
\delta^{-1}\langle B_\delta,\vartheta_\delta\rangle=O(1),
\qquad
\beta_\delta\delta^{-1}\langle B_\delta,\vartheta_\delta\rangle\to0.
\end{equation}

Pair the full equation with $\vartheta_\delta/\delta$. Skew-adjointness of
$J(\psi,\cdot)$ gives
\begin{equation}\label{inv:high-energy}
\langle L^2h_\delta,\vartheta_\delta\rangle
-\langle Q_\delta^a,J(h_\delta,\vartheta_\delta)\rangle
+\frac{\beta_\delta}{\delta}\langle B_\delta,\vartheta_\delta\rangle
=\langle f_\delta/\delta,\vartheta_\delta\rangle.
\end{equation}
In deriving this identity we used
$\langle J(\psi,\vartheta_\delta),\vartheta_\delta\rangle=0$ and
$\langle J(h_\delta,Q_\delta^a),\vartheta_\delta\rangle
=-\langle Q_\delta^a,J(h_\delta,\vartheta_\delta)\rangle$.
Both follow by smooth approximation since $\vartheta_\delta\in H^1$ and
$\psi,h_\delta\in H^3$. For the pairing $\int_{\mathbb T^2}Q_\delta^a(-\partial_yh_\delta,\partial_xh_\delta)\cdot\nabla\vartheta_\delta$,
note that $Q_\delta^a\nabla h_\delta\to Q_*\nabla h_*$ strongly in $L^2$,
whereas $\nabla \vartheta_\delta$ converges weakly in $L^2$. Thus its limit is
\[
\langle Q_*,J(h_*,\vartheta_*)\rangle=0.
\]
\TrimText{{{The limit vanishes by symmetry.}}}
Indeed, $Q_*,h_*,\vartheta_*$ are symmetric under coordinate interchange,
and \eqref{eq:swapJ} makes $J(h_*,\vartheta_*)$ antisymmetric, 
\[
J(h_*,\vartheta_*)\circ\mathcal S
=-J(h_*\circ\mathcal S,\vartheta_*\circ\mathcal S)
=-J(h_*,\vartheta_*).
\]
Thus $\langle Q_*,J(h_*,\vartheta_*)\rangle=-\langle Q_*,J(h_*,\vartheta_*)\rangle=0$. By \eqref{inv:parameter-pairing} the parameter
term tends to zero, and the right side of \eqref{inv:high-energy}
tends to zero since $\|f_\delta\|_{H^{-1}}=o(\delta)$. We have proved
$\langle L^2h_\delta,\vartheta_\delta\rangle\to0$.

To make the coercivity explicit, write $h_\delta={a_\delta^{\rm lin}} X+{v_\delta^{\rm lin}}$,
where ${v_\delta^{\rm lin}}$ has no constant or first modes. With $Le_k=-\lambda_{\gamma,k}e_k,~\lambda_{\gamma,k}=(1-\gamma)k_x^2+k_y^2$,
Parseval gives
\begin{equation}\label{inv:spectral-identity}
\langle L^2h_\delta,(1+L)h_\delta\rangle
=\frac{\gamma(1-\gamma)^2{(a_\delta^{\rm lin})^2}}{2}
-\sum_{k\notin\{0,(\pm1,0),(0,\pm1)\}}
\lambda_{\gamma,k}^2(\lambda_{\gamma,k}-1)
|{\widehat{v_\delta^{\rm lin}}}(k)|^2.
\end{equation}
For $|\gamma|<1/4$ and $|k|^2\ge2$ we have
$\lambda_{\gamma,k}\ge3|k|^2/4$ and
$\lambda_{\gamma,k}-1\ge |k|^2/4$ and $\frac9{64}|k|^6\le\lambda_{\gamma,k}^2(\lambda_{\gamma,k}-1)\le\frac{125}{64}|k|^6$.
{Since ${v_\delta^{\rm lin}}$ has only high modes, the sum in
\eqref{inv:spectral-identity} is uniformly comparable to $\|{v_\delta^{\rm lin}}\|_{H^3}^2$.
Both the left-hand side and the first term on the right tend to zero,
so ${v_\delta^{\rm lin}}\to0$ in $H^3$. Since ${a_\delta^{\rm lin}}=2\langle h_\delta,X\rangle\to0$
by \eqref{inv:h-limit}, we obtain}
\[
\|h_\delta\|_{H^3}
\le |{a_\delta^{\rm lin}}|\,\|X\|_{H^3}+\|{v_\delta^{\rm lin}}\|_{H^3}\rightarrow 0.
\]
{Together with $\beta_\delta\to0$, this contradicts}
\eqref{inv:contradiction}, proving \eqref{inv:estimate}.

\TrimText{{{Estimate~\eqref{inv:estimate} implies that $\mathscr A_\delta$ is injective.}}}

It remains to prove surjectivity. Fix $\delta>0$ and $|\gamma|<1/4$,
and consider the comparison operator
\[
T_\delta^{\rm ref}(h,\beta)=\delta L_\gamma^2h+\beta Y,
\qquad (h,\beta)\in\mathcal X.
\]
We first show that $T_\delta^{\rm ref}$ is an isomorphism from $\mathcal X$
onto $\mathcal Y$. Given $g\in\mathcal Y$, we seek $(h,\beta)\in\mathcal X$
such that $T_\delta^{\rm ref}(h,\beta)=g$. \TrimText{Since $L_\gamma Y=-Y$ and
$\langle h,Y\rangle=0$, self-adjointness gives
\[
\langle L_\gamma^2h,Y\rangle
=\langle h,L_\gamma^2Y\rangle
=\langle h,Y\rangle=0.
\]
Thus the $Y$ component of $g$ must come entirely from $\beta Y$.}
Pairing the equation with $Y$ and using $\|Y\|_2^2=1/2$, we obtain
\[
\beta=2\langle g,Y\rangle.
\]
With this choice, $g_\perp:=g-\beta Y$ has zero mean and satisfies
$\langle g_\perp,Y\rangle=0$. It remains to solve
$\delta L_\gamma^2h=g_\perp$. Its unique zero-mean solution is given by
\[
\widehat h(0)=0,\qquad
\widehat h(k)=\frac{\widehat{g_\perp}(k)}
                    {\delta\lambda_{\gamma,k}^2},
\qquad k\ne0.
\]
This Fourier multiplier preserves central symmetry, and testing the
equation against $Y$ gives $\langle h,Y\rangle=0$. {Moreover,
$\lambda_{\gamma,k}\approx |k|^2$ for $k\ne0$, so
\[
\|h\|_{H^3}^2
=\frac{1}{\delta^2}\sum_{k\ne0}
  \frac{(1+|k|^2)^3}{\lambda_{\gamma,k}^4}
  |\widehat{g_\perp}(k)|^2
\le \frac{{\EstC}}{\delta^2}\|g_\perp\|_{H^{-1}}^2.
\]}
This gives a unique pair $(h,\beta)\in\mathcal X$ for every
$g\in\mathcal Y$ and shows that $(T_\delta^{\rm ref})^{-1}$ is bounded.

We now compare $T_\delta^{\rm ref}$ with the linearized operator.
By \eqref{inv:linearization},
\[
(\mathscr A_\delta-T_\delta^{\rm ref})(h,\beta)
=J(\psi,L_\gamma h)+J(h,L_\gamma\psi)+\beta(B_\delta-Y).
\]
For the fixed background $\psi\in H^3(\mathbb T^2)$, the embedding
$H^3(\mathbb T^2)\hookrightarrow W^{1,\infty}(\mathbb T^2)$ gives
\[
\begin{aligned}
\|J(\psi,L_\gamma h)\|_2
&\le \|\nabla\psi\|_\infty\|\nabla L_\gamma h\|_2,\\
\|J(h,L_\gamma\psi)\|_2
&\le \|\nabla h\|_\infty\|\nabla L_\gamma\psi\|_2.
\end{aligned}
\]
Both terms therefore map $H^3$ boundedly into $L^2$. Since
$L^2(\mathbb T^2)$ embeds compactly into $H^{-1}(\mathbb T^2)$,
their sum defines a compact operator into $\mathcal Y$.
The remaining term, $\beta(B_\delta-Y)$, has range contained in
$\operatorname{span}\{B_\delta-Y\}$ and is therefore also compact.

It follows that $\mathscr A_\delta$ is a compact perturbation of the
isomorphism $T_\delta^{\rm ref}$, and hence is Fredholm of index zero. \TrimText{In
particular, the codimension of its range equals the dimension of its
kernel (i.e., $\dim\ker\mathscr A_\delta=\operatorname{codim}_{\mathcal Y}\operatorname{Ran}\mathscr A_\delta$).} For all sufficiently small $\delta$, estimate
\eqref{inv:estimate} gives $\ker\mathscr A_\delta=\{0\}$.
Its range consequently has codimension zero and equals $\mathcal Y$.
This proves surjectivity and completes the proof of invertibility.

It remains to prove the improvement \eqref{inv:parity-gain}. Set
\[
(h_\delta,\beta_\delta)
=\delta\mathscr A_\delta^{-1}f_\delta,
\qquad \mathscr A_\delta(h_\delta,\beta_\delta)=\delta f_\delta.
\]
The estimate just proved makes this family bounded in $\mathcal X$. \TrimText{{Indeed, 
\[
\|(h_\delta,\beta_\delta)\|_{\mathcal X}\le {\EstC}\|f_\delta\|_{H^{-1}}\le {\EstC}.
\]
}}Since the source in the equation is now $\delta f_\delta=O_{H^{-1}}(\delta)$,
the transport limit and the $Y$ test still give \eqref{inv:limit-transport}
and \eqref{inv:parameter-pairing} on each convergent subsequence.
In particular $\beta_*=0$ and $\vartheta_*$ is exchange-symmetric. The two
energy tests involve the new source after division by $\delta$.
First, the source in \eqref{inv:energy-derivative} gives
$\langle f_\delta,\psi\rangle\to\langle F,\psi_0\rangle=0$,
because $\psi_0\circ\mathcal S=\psi_0$, $F\circ\mathcal S=-F$ and $\langle F,\psi_0\rangle=\langle F\circ\mathcal S,\psi_0\circ\mathcal S\rangle=-\langle F,\psi_0\rangle=0$.
This proves $a=0$, so the limiting Jacobian pairing in
\eqref{inv:high-energy} again vanishes. Second, the source in that
identity gives
\[
 \langle f_\delta,\vartheta_\delta\rangle
 =\langle f_\delta-F,\vartheta_\delta\rangle+\langle F,\vartheta_\delta\rangle
 \longrightarrow\langle F,\vartheta_*\rangle=0 .
\]
Here the first term tends to zero by strong $H^{-1}$ convergence and
the uniform $H^1$ bound. The second converges by weak $H^1$
convergence, and its limit vanishes by exchange symmetry of $\vartheta_*$.
Equation \eqref{inv:spectral-identity} now gives strong convergence
$h_\delta\to0$ in $H^3$ along this subsequence. Since every sequence
$\delta\downarrow0$ admits such a subsequence with $\|h_\delta\|_{H^3}+|\beta_\delta|\to0$,
we obtain \eqref{inv:parity-gain}.
\end{proof}

{The loss in \eqref{inv:estimate} can already be seen on the mode $X$. 
Writing $\psi=\psi_\delta^a$ and $\gamma=\gamma_\delta^a$, we have $(1+L_\gamma)X=\gamma X$, so \eqref{inv:defect-form} gives
\[
 \mathscr A_\delta(X,0)
 =\delta(1-\gamma)^2X+\gamma J(\psi,X)+\delta J(X,Q_\delta^a).
\]
The right side is $O(\delta)$ in $H^{-1}$ by
\eqref{inv:hyp-background}--\eqref{inv:hyp-defect}, whereas
$\|(X,0)\|_{\mathcal X}$ is independent of $\delta$.
Thus the norm of the full inverse is bounded below by $c/\delta$. \TrimText{Moreover, one has
\[
\frac c\delta\le
\|\mathscr A_\delta^{-1}\|_{\mathcal Y\to\mathcal X}
\le\frac {\EstC}\delta.
\]}
}The gain in \eqref{inv:parity-gain} uses the orthogonality of the
limiting source to both $\psi_0$ and $\vartheta_*$.

\begin{lemma}\label{inv:taylor}
For $0<\delta\le1$, $|\gamma|\le1/4$, and $\|\psi\|_{H^3}\le M$, the
map $\mathcal F_\delta:H^3\times\mathbb R\to H^{-1}$ has uniformly
{bounded first and second derivatives}. In particular,
when $z=(\psi,\gamma)$ lies in the normalized centrally even space,
$w\in\mathcal X$, and the segment from $z$ to $z+w$ stays in such a set,
\begin{align}
\|\mathcal F_\delta(z+w)-\mathcal F_\delta(z)
-D\mathcal F_\delta(z)w\|_{H^{-1}}
&\le {\EstC}_M\|w\|_{\mathcal X}^2,\label{inv:taylor-bound}\\
\|D\mathcal F_\delta(z+w)-D\mathcal F_\delta(z)\|_{\mathcal X\to\mathcal Y}
&\le {\EstC}_M\|w\|_{\mathcal X}.\label{inv:derivative-bound}
\end{align}
Let \(z_\delta^a=(\psi_\delta^a,\gamma_\delta^a)\) be a background satisfying the hypotheses of Proposition~\ref{inv:inverse}, and let \(w_\delta\in\mathcal X\) satisfy \(\|w_\delta\|_{\mathcal X}=o(\delta)\). For all sufficiently small \(\delta\), the linearization of \(\mathcal F_\delta\) with respect to both \(\psi\) and \(\gamma\) at the perturbed background \(z_\delta^a+w_\delta\) is invertible, with
\[
\bigl\|[D\mathcal F_\delta(z_\delta^a+w_\delta)]^{-1}
\bigr\|_{\mathcal Y\to\mathcal X}
\le \frac{2{\EstC}}{\delta}.
\]
The improved estimate \eqref{inv:parity-gain} also holds for this inverse.
\end{lemma}
\begin{proof}
The map \(\mathcal F_\delta\) is polynomial in $(\psi,\gamma)$. Its derivative bounds follow
from $H^3\hookrightarrow W^{1,\infty}$ and
\[
\|L_\gamma^2h\|_{H^{-1}}\le {\EstC}\|h\|_{H^3},\qquad
\|J(f,L_\gamma g)\|_2\le {\EstC}\|f\|_{H^3}\|g\|_{H^3}.
\]
\TrimText{{Indeed, for \(k=(k_x,k_y)\in\mathbb Z^2\), set
\[
\lambda_{\gamma,k}=(1-\gamma)k_x^2+k_y^2.
\]
Since \(L_\gamma\) acts on the \(k\)-th Fourier mode by multiplication by \(-\lambda_{\gamma,k}\), we have
\[
\widehat{L_\gamma^2h}(k)=\lambda_{\gamma,k}^2\widehat h(k).
\]
For \(|\gamma|\le 1/4\), the bound \(0\le\lambda_{\gamma,k}\le \tfrac54|k|^2\) gives
\[
\begin{aligned}
\|L_\gamma^2h\|_{H^{-1}}^2
&=\sum_{k\in\mathbb Z^2}
  \frac{\lambda_{\gamma,k}^4}{1+|k|^2}\,|\widehat h(k)|^2\le {\EstC}\sum_{k\in\mathbb Z^2}(1+|k|^2)^3|\widehat h(k)|^2
={\EstC}\|h\|_{H^3}^2.
\end{aligned}
\]
Taking square roots yields \(\|L_\gamma^2h\|_{H^{-1}}\le {\EstC}\|h\|_{H^3}\), uniformly for \(|\gamma|\le 1/4\).
On the other hand, one has
\[
\|J(f,L_\gamma g)\|_2
\le \|\nabla f\|_\infty\|\nabla L_\gamma g\|_2
\le {\EstC}\|f\|_{H^3}\|g\|_{H^3}.
\]
}}The same estimates apply after differentiating in $\gamma$. {{In particular,} if \(\|\psi\|_{H^3}\le M\), \(|\gamma|\le 1/4\), and \(0<\delta\le 1\), then
\[
\|D\mathcal F_\delta(\psi,\gamma)[h,\beta]\|_{H^{-1}}
\le {\EstC}_M\bigl(\|h\|_{H^3}+|\beta|\bigr),
\]
where \({\EstC}_M\) depends only on \(M\) and
\[
\|D^2\mathcal F_\delta(z)[w_1,w_2]\|_{H^{-1}}
\le {\EstC}_M\|w_1\|_{\mathcal X}\|w_2\|_{\mathcal X}.
\]}
Equations \eqref{inv:taylor-bound}--\eqref{inv:derivative-bound} follow
by the integral form of Taylor's theorem.
\TrimText{{Indeed, one has
\[
\mathcal F_\delta(z+w)-\mathcal F_\delta(z)-D\mathcal F_\delta(z)w
=\int_0^1(1-t)D^2\mathcal F_\delta(z+tw)[w,w]\,dt,
\]
thus
\[
\|\mathcal F_\delta(z+w)-\mathcal F_\delta(z)-D\mathcal F_\delta(z)w\|_{H^{-1}}
\le {\EstC}_M\|w\|_{\mathcal X}^2.
\]
On the other hand, fix \(v\in\mathcal X\). Applying the fundamental theorem of calculus to the map \(t\mapsto D\mathcal F_\delta(z+tw)v\) gives
\[
\bigl[D\mathcal F_\delta(z+w)-D\mathcal F_\delta(z)\bigr]v
=\int_0^1 D^2\mathcal F_\delta(z+tw)[w,v]\,dt.
\]
The uniform bound on the second derivative along this segment yields
\[
\bigl\|\bigl[D\mathcal F_\delta(z+w)-D\mathcal F_\delta(z)\bigr]v\bigr\|_{H^{-1}}
\le {\EstC}_M\|w\|_{\mathcal X}\|v\|_{\mathcal X}.
\]
Taking the supremum over all \(v\in\mathcal X\) with \(\|v\|_{\mathcal X}=1\), we obtain
\[
\|D\mathcal F_\delta(z+w)-D\mathcal F_\delta(z)\|_{\mathcal X\to\mathcal Y}
\le {\EstC}_M\|w\|_{\mathcal X}.
\]

}} If $\widetilde{\mathscr A}_\delta$
denotes the changed derivative, then
\[
\|\mathscr A_\delta^{-1}
(\widetilde{\mathscr A}_\delta-\mathscr A_\delta)\|_{\mathcal X\to\mathcal X}
=o(1).
\]
Set
\[
\mathsf E_\delta
=\mathscr A_\delta^{-1}
  (\widetilde{\mathscr A}_\delta-\mathscr A_\delta).
\]
Then \(\widetilde{\mathscr A}_\delta=\mathscr A_\delta(I+\mathsf E_\delta)\). 
Thus \(\|\mathsf E_\delta\|\le \tfrac12\) for all sufficiently small \(\delta\). \TrimText{The Neumann series
\[
(I+\mathsf E_\delta)^{-1}=\sum_{j=0}^{\infty}(-\mathsf E_\delta)^j
\]
converges in operator norm and gives
\[
\|(I+\mathsf E_\delta)^{-1}\|_{\mathcal X\to\mathcal X}
\le \frac{1}{1-\|\mathsf E_\delta\|_{\mathcal X\to\mathcal X}}
\le 2.
\]}
It follows that \(\widetilde{\mathscr A}_\delta\) is invertible, with
\[
\widetilde{\mathscr A}_\delta^{-1}
=(I+\mathsf E_\delta)^{-1}\mathscr A_\delta^{-1},
\qquad
\|\widetilde{\mathscr A}_\delta^{-1}\|_{\mathcal Y\to\mathcal X}
\le 2\|\mathscr A_\delta^{-1}\|_{\mathcal Y\to\mathcal X}
\le \frac{2{\EstC}}{\delta}.
\] Finally,
\TrimText{\[
\delta\widetilde{\mathscr A}_\delta^{-1}f_\delta
=\bigl[I+\mathscr A_\delta^{-1}
(\widetilde{\mathscr A}_\delta-\mathscr A_\delta)\bigr]^{-1}
\delta\mathscr A_\delta^{-1}f_\delta,
\]
and}
\[
\delta\|\widetilde{\mathscr A}_\delta^{-1}f_\delta\|_{\mathcal X}
\le 2\delta\|\mathscr A_\delta^{-1}f_\delta\|_{\mathcal X}
\longrightarrow0,
\]
which proves persistence of the symmetry improvement.
\end{proof}

\TrimText{{Starting from the scalar approximation \(q_\delta\) constructed in Section 3, we now recover an approximate stream function \(\psi_\delta^a\) and the corresponding parameter \(\gamma_\delta^a\). We obtain the higher Fourier modes of \(\psi_\delta^a\) by solving an elliptic equation, preserve the prescribed \(\cos y\) coefficient, and determine \(\gamma_\delta^a\) by matching the \(\cos x\) coefficient. We then identify the leading term in the residual of the steady equation and use it to construct an exact solution.}}

\section{Reconstruction and nonlinear closure}\label{sec:closure}

\subsection{Elliptic reconstruction of the scalar approximation}
\TrimText{The scalar equation gives an approximation to the first-order quantity
$(1+L_\gamma)\psi/\delta$. To recover the stream function, we first invert
$1+L_\gamma$ on the range of $P$. We then remove the \(\cos y\) component of the scalar approximation and choose \(\gamma_\delta^a\) so that the \(\cos x\) coefficients match on both sides of the reconstruction equation.}

Let $q_\delta$ be the real scalar approximation from Proposition~\ref{glue:main}, and put
\begin{equation}\label{close:scalar-residual}
 e_\delta=(K+\delta\Delta)q_\delta+F_0,
 \qquad m_\delta=\langle q_\delta,Y\rangle.
\end{equation}
The symmetry $q_\delta\circ\mathcal R=-q_\delta$ implies central evenness $q_\delta(-x,-y)=q_\delta(x,y)$, zero mean, and
$\langle q_\delta,X\rangle=\langle -q_\delta,Y\rangle=-m_\delta$. Hence
\begin{equation}\label{close:first-q}
 (1-P)q_\delta=-2m_\delta X+2m_\delta Y.
\end{equation}
{Pairing \eqref{close:scalar-residual} with $q_\delta$ gives
\[
\langle e_\delta,q_\delta\rangle
=\langle Kq_\delta,q_\delta\rangle
+\delta\langle\Delta q_\delta,q_\delta\rangle
+\langle F_0,q_\delta\rangle.
\]}
Since $K$ is skew-adjoint and $F_0=(Y-X)/2$, we have
$\langle Kq_\delta,q_\delta\rangle=0$ and
$\langle F_0,q_\delta\rangle=m_\delta$. So one has
\begin{equation}\label{close:scalar-energy}
 m_\delta=\delta\|\nabla q_\delta\|_2^2
       +\langle e_\delta,q_\delta\rangle.
\end{equation}
The convergence $q_\delta\to Q_0$ in $L^4$ and $\langle Q_0,Y\rangle=0$ imply $m_\delta\to0$ and
$\|q_\delta\|_2\to\|Q_0\|_2>0$. Poincar\'e's inequality therefore gives $\|\nabla q_\delta\|_2\ge\|q_\delta\|_2\ge c>0$ for small $\delta$.
Since $\|e_\delta\|_{H^{-1}}=o(\delta)$ and $q_\delta$ has zero mean,
\[
 |\langle e_\delta,q_\delta\rangle|
 \le o(\delta)\|\nabla q_\delta\|_2
 =o\bigl(\delta\|\nabla q_\delta\|_2^2\bigr).
\]
Using $m_\delta\to0$ in \eqref{close:scalar-energy}, we conclude that
\begin{equation}\label{close:scalar-small}
 m_\delta=\delta\|\nabla q_\delta\|_2^2(1+o(1))>0,\qquad
 \delta\|q_\delta\|_{H^1}=o(\sqrt\delta).
\end{equation}

We seek a stream function $\psi_\delta^a$ and a parameter $\gamma_\delta^a$
such that $(1+L_{\gamma_\delta^a})\psi_\delta^a=\delta Q_\delta^a$,
where $Q_\delta^a$ is obtained from $q_\delta$ as follows.
Since $1+L_\gamma$ is self-adjoint and $(1+L_\gamma)Y=0$, its range
is orthogonal to $Y$. Thus $Q_\delta^a$ must satisfy
$\langle Q_\delta^a,Y\rangle=0$.

To meet this condition, we add a multiple of $\psi_0$ to $q_\delta$.
This leaves the transport term unchanged because $K\psi_0=0$.
\TrimText{Since $\langle q_\delta,Y\rangle=m_\delta$ and
$\langle\psi_0,Y\rangle=-1/4$, we have
\[
 \langle q_\delta+c\psi_0,Y\rangle=m_\delta-\frac{c}{4}.
\]
Choosing $c=4m_\delta$ therefore removes the $Y$ component.}
Moreover, since $\psi_0=-(X+Y)/2$, equation \eqref{close:first-q} gives
\[
 q_\delta+4m_\delta\psi_0
 =Pq_\delta-2m_\delta X+2m_\delta Y-2m_\delta(X+Y)
 =Pq_\delta-4m_\delta X.
\]

We now determine $\gamma_\delta^a$ by comparing the $X$ coefficients.
Write $\psi_\delta^a=\psi_0+\delta\phi_\delta$, with
$\phi_\delta$ in the range of $P$. Then only $\psi_0$ contributes
to the $X$ coefficient on the left of the reconstruction equation.
Since $(1+L_\gamma)\psi_0=-\gamma X/2$, this coefficient is
$-\gamma/2$. On the right, the $X$ coefficient is $-4\delta m_\delta$.
Equating the two gives $\gamma=8\delta m_\delta$. We therefore set
\begin{equation}\label{close:reconstruct}
 \begin{gathered}
 \gamma_\delta^a=8\delta m_\delta,\qquad
 Q_\delta^a=q_\delta+4m_\delta\psi_0,\\
 \phi_\delta=(1+L_{\gamma_\delta^a})^{-1}Pq_\delta,\qquad
 \psi_\delta^a=\psi_0+\delta\phi_\delta,
 \end{gathered}
\end{equation}
where the inverse is taken on the range of $P$.

Indeed, applying $1+L_{\gamma_\delta^a}$ to $\psi_\delta^a$ gives
\begin{equation}\label{close:defect}
 (1+L_{\gamma_\delta^a})\psi_\delta^a
 =-\frac{\gamma_\delta^a}{2}X+\delta Pq_\delta
 =\delta Q_\delta^a,\qquad
 \langle Q_\delta^a,Y\rangle=0.
\end{equation}
\TrimText{Thus $Q_\delta^a$ is exactly the quantity defined in
\eqref{inv:hyp-defect} for this background. Since $\phi_\delta$ is
orthogonal to $Y$, the coefficient of $\cos y$ in $\psi_\delta^a$
remains equal to $-1/2$, as required by the normalization.}

\begin{proposition}\label{close:background}
The reconstructed background satisfies
\begin{align}
 &\gamma_\delta^a=o(\delta),\qquad
 \|\psi_\delta^a-\psi_0\|_{H^2}=O(\delta),\qquad
 \|\psi_\delta^a-\psi_0\|_{H^3}=o(\sqrt\delta),
 \label{close:background-bounds}\\
 &\phi_\delta\longrightarrow\phi\quad\hbox{in }W^{2,4},
 \qquad Q_\delta^a\longrightarrow Q_0\quad\hbox{in }L^4.
 \label{close:background-limit}
\end{align}
Its residual has the strong limit
\begin{equation}\label{close:residual-limit}
 \delta^{-2}\F_\delta(\psi_\delta^a,\gamma_\delta^a)
 \longrightarrow \phi-Q_0+J(\phi,Q_0)
 \quad\hbox{in }H^{-1}.
\end{equation}
\end{proposition}
\begin{proof}
For $|\gamma|<1/4$ and $|k|^2\ge2$, the multiplier
$|1-(1-\gamma)k_x^2-k_y^2|$ is comparable to $1+|k|^2$, uniformly in
$\gamma$. The periodic elliptic estimates for $(1+L_\gamma)^{-1}P$
are therefore uniform from $H^s$ to $H^{s+2}$ and from $L^4$ to
$W^{2,4}$, i.e., 
\[
\|(1+L_\gamma)^{-1}Pf\|_{H^{s+2}}\le {\EstC}\|f\|_{H^s},
\]
and
\begin{align}\label{elliptic1}
\|(1+L_\gamma)^{-1}Pf\|_{W^{2,4}}\le {\EstC}\|f\|_4.
\end{align}
Indeed, for $u=(1+L_\gamma)^{-1}Pf$, the periodic elliptic estimate gives
$\|u\|_{W^{2,4}}\lesssim\|Pf\|_4+\|u\|_4$ uniformly for $|\gamma|<1/4$.
The $H^2$ estimate gives $\|u\|_4\lesssim\|u\|_{H^2}\lesssim\|f\|_2\le\|f\|_4$.
The bounds in \eqref{close:background-bounds} follow from $\frac{\gamma_\delta^a}{\delta}=8m_\delta\longrightarrow0$,
\eqref{close:scalar-small}  and $
\|\psi_\delta^a-\psi_0\|_{H^2}
=\delta\|\phi_\delta\|_{H^2}
\le {\EstC}\delta\|q_\delta\|_2,~~
\|\psi_\delta^a-\psi_0\|_{H^3}
=\delta\|\phi_\delta\|_{H^3}
\le {\EstC}\delta\|q_\delta\|_{H^1}$.
Also $Q_\delta^a\to Q_0$ in $L^4$ by \eqref{glue:l4} and \eqref{close:reconstruct}. Since
$(1+\Delta)\phi=Q_0$ and $PQ_0=Q_0$,
\[
 (1+L_{\gamma_\delta^a})(\phi_\delta-\phi)
 = P(q_\delta-Q_0)+\gamma_\delta^a\phi_{xx}.
\]
The right side tends to zero in $L^4$, proving
\eqref{close:background-limit} by \eqref{elliptic1}. For each fixed $\delta>0$, the glued
scalar $q_\delta$ belongs to $H^2$, so its reconstruction $\phi_\delta$
belongs to {$H^4$.} Its limit satisfies $\phi\in W^{2,4}$ and $\phi\notin H^3$ by \eqref{eq:phi}.

For the residual calculation write $L=L_{\gamma_\delta^a}$ and suppress
the index $\delta$ on $\psi_\delta^a,Q_\delta^a$. By \eqref{close:defect},
\[
 L^2\psi^a=\psi^a-\delta Q^a+\delta LQ^a,\qquad
 J(\psi^a,L\psi^a)=\delta Kq_\delta+\delta^2J(\phi_\delta,Q^a).
\]
Here $KQ^a=Kq_\delta$ because $K\psi_0=0$. Substitution in
\eqref{eq:F}, followed by use of $\psi_0+Y=F_0$ and
\eqref{close:scalar-residual}, gives
\begin{equation}\label{close:residual-exact}
 \begin{split}
 \delta^{-2}\F_\delta(\psi_\delta^a,\gamma_\delta^a)
 ={}&\frac{e_\delta}{\delta}
  -\gamma_\delta^a\partial_x^2q_\delta
  +4m_\delta L_{\gamma_\delta^a}\psi_0\\
 &+\phi_\delta-Q_\delta^a+J(\phi_\delta,Q_\delta^a).
 \end{split}
\end{equation}
The first term tends to zero in $H^{-1}$ by Proposition~\ref{glue:main}.
The second is bounded there by ${\EstC}|\gamma_\delta^a|\|q_\delta\|_{H^1}=o(1)$
by \eqref{close:scalar-small} and \eqref{close:reconstruct}. The third
tends to zero because $m_\delta\to0$. For the nonlinear term we use
\begin{equation}\label{close:jacobian-bound}
 \|J(f,g)\|_{H^{-1}}
 \le {\EstC}\|\nabla f\|_\infty\|g\|_2.
\end{equation}
Indeed, $J(f,g)=\partial_y(f_xg)-\partial_x(f_yg)$ in distributions.
Apply \eqref{close:jacobian-bound} to
$J(\phi_\delta-\phi,Q_\delta^a)+J(\phi,Q_\delta^a-Q_0)$.
By \eqref{close:background-limit} and $W^{2,4}\hookrightarrow C^1$,
this sum tends to zero in $H^{-1}$. This proves \eqref{close:residual-limit}.
\end{proof}

Proposition~\ref{close:background} shows that the reconstructed approximation has a residual
of order $\delta^2$. The general inverse estimate therefore gives a
correction of order $O(\delta)$, whereas we need a correction of size
$o(\delta)$ to preserve the first-order expansion. To obtain this
improvement, we remove the symmetric part of the limiting residual
one Fourier mode at a time. We construct a trigonometric polynomial
whose transport derivative cancels the first $N$ modes exactly and
show that the remaining symmetric error tends to zero as $N\to\infty$.

\subsection{An explicit finite Fourier correction}
Both $\phi$ and $Q_0$ are invariant under the exchange $\mathcal S(x,y)=(y,x)$.
Consequently $\phi-Q_0$ is exchange-symmetric and $J(\phi,Q_0)$ is
exchange-antisymmetric by \eqref{eq:swapJ}. {To apply} the improved inverse estimate \eqref{inv:parity-gain}, we first need to cancel the exchange-symmetric part \(\phi-Q_0\) of the leading residual in \eqref{close:residual-limit}. To do so, we construct trigonometric polynomials \(\chi_N\) such that \(K\chi_N\to Q_0-\phi\) in \(L^2\) as \(N\to\infty\). Let
\begin{equation}\label{close:fN}
 f=Q_0-\phi=\sum_{n\ge1}c_n\sin(nx)\sin(ny),
 \qquad c_n=\frac{4(-1)^nn}{2n^2-1},
 \qquad f_N=\sum_{n=1}^Nc_n\sin(nx)\sin(ny).
\end{equation}
Since $|c_n|\le {\EstC}/n$, orthogonality gives $\|f-f_N\|_2\le {\EstC}N^{-1/2}$.
In the variables $z=X+Y$, $w=X-Y$, we have $Kz=0$, $Kw=S$ and hence
$K\chi=S\partial_w\chi$ for each polynomial $\chi(z,w)$.
Writing $\sin(nx)=\sin x\,U_{n-1}(\cos x)$ with the Chebyshev polynomial
$U_{n-1}$ of the second kind factors the same $S=\sin x\sin y$ out of
each summand in $f_N$, so we have
\[
f_N
=S\underbrace{\sum_{n=1}^N c_n
U_{n-1}\!\left(\frac{z+w}{2}\right)
U_{n-1}\!\left(\frac{z-w}{2}\right)}_{P_N(z,w)}.
\]
Integrating the remaining polynomial in $w$ gives
\begin{equation}\label{close:chi}
 \chi_N(z,w)=\int_0^w\sum_{n=1}^Nc_n
 U_{n-1}\left(\frac{z+t}{2}\right)
 U_{n-1}\left(\frac{z-t}{2}\right)\dd t.
\end{equation}
This formula defines a trigonometric polynomial on the whole torus, including the set where $S=0$.

\begin{lemma}\label{close:primitive}
The polynomial \eqref{close:chi} is centrally even, mean zero, and antisymmetric under $x\leftrightarrow y$. It satisfies
\begin{equation}\label{close:chi-bounds}
 K\chi_N=f_N,\qquad
 \|\chi_N\|_2\le {\EstC}N^2,\qquad
 \|\chi_N\|_{H^1}\le {\EstC}N^4.
\end{equation}
Moreover,
\begin{equation}\label{close:dN}
 (1-P)\chi_N=d_N(X-Y),\qquad
 d_N=-4\sum_{n=1}^N\frac1{2n^2-1}.
\end{equation}
\end{lemma}
\begin{proof}
The integrand in \eqref{close:chi} is even in $t$, $P_N(z,-t)=P_N(z,t)$, hence the primitive is odd in $w$. Interchanging $x,y$ changes $w$ to $-w$ and leaves $z$ fixed, proving antisymmetry and zero mean. Separate evenness in $x$ and $y$ gives central evenness $\chi_N(-x,-y)=\chi_N(x,y)$. Since $Kz=0$ and $Kw=S$, the chain rule proves $K\chi_N=f_N$.

For $t$ between $0$ and $w$, the two arguments $(z\pm t)/2$ are convex combinations of $X,Y$, hence belong to $[-1,1]$. On this interval
{$\|U_{n-1}\|_\infty\le n$. \TrimText{The polynomials satisfy the recurrence}}
\TrimText{\[
U_{k+1}(u)=2u\,U_k(u)-U_{k-1}(u).
\]
{For example,}
\[
U_2(u)=4u^2-1,\qquad U_3(u)=8u^3-4u.
\]}
{\TrimText{The recurrence gives $\deg U_k=k$.} For any polynomial $p$ of
degree $m$, Markov's inequality gives}
\[
\max_{u\in[-1,1]} |p'(u)|
\le m^2 \max_{u\in[-1,1]} |p(u)|.
\] 
{Applying this inequality to $U_{n-1}$ yields}
\[
\|U'_{n-1}\|_\infty
\le \underbrace{(n-1)^2}_{(\deg U_{n-1})^2}\,
\|U_{n-1}\|_\infty\le {\EstC}n^3.
\]
Thus the integrand is bounded by
${\EstC}\sum_{n\le N}n=O(N^2)${. In particular, $\|\chi_N\|_2\le {\EstC}N^2$. The $z$ derivative of the integrand} is bounded by
${\EstC}\sum_{n\le N}n^3=O(N^4)$, while the $w$ derivative of the primitive is
the integrand at $t=w$,
\[
|\partial_w\chi_N|=|P_N(z,w)|\le {\EstC}N^2.
\]
Since $|w|\le2$,
\[
\nabla_{x,y}\chi_N
=(\partial_z\chi_N)\nabla z+(\partial_w\chi_N)\nabla w,
\]
and $\nabla z,\nabla w$ are
bounded, these estimates give \eqref{close:chi-bounds}. Exchange
antisymmetry and separate evenness imply $(1-P)\chi_N=d_N(X-Y)$. \TrimText{{Indeed,
since \(\chi_N\) has zero mean and is even in each variable, its constant Fourier coefficient and its coefficients of \(\sin x\) and \(\sin y\) all vanish. Thus only the two cosine modes can occur in \((I-P)\chi_N\), so we may write
\[
(I-P)\chi_N=a_NX+b_NY.
\]

The projection \(I-P\) commutes with the exchange of \(x\) and \(y\), so \((I-P)\chi_N\) inherits the exchange antisymmetry of \(\chi_N\). Interchanging \(x\) and \(y\) therefore gives
\[
a_NY+b_NX=-a_NX-b_NY.
\]
Comparing the coefficients of \(X\) and \(Y\), we obtain \(b_N=-a_N\). Setting \(d_N=a_N\), we conclude that
\[
(I-P)\chi_N=d_N(X-Y).
\]
}}Using $KQ_0=(X-Y)/2$ and $\|X-Y\|_2^2=1$, we obtain
\[
 -\frac{d_N}{2}
 =-\frac12\langle\chi_N,X-Y\rangle=\langle K\chi_N,Q_0\rangle
 =\langle f_N,Q_0\rangle
 =2\sum_{n=1}^N\frac1{2n^2-1},
\]
where the last equality follows from the Fourier series for $Q_0$ and
$\|\sin(nx)\sin(ny)\|_2^2=1/4$. The integration by parts is legitimate
because $\chi_N$ is smooth and \eqref{eq:transportQ} holds
distributionally. This proves \eqref{close:dN} and, in particular,
$\sup_N|d_N|<\infty$.
\end{proof}

Take $N=\lfloor\delta^{-1/16}\rfloor$ and put
\begin{equation}\label{close:outer-correction}
 \beta_N=-4\delta^2d_N,
 \qquad h_N=\delta^2(1+\Delta)^{-1}P\chi_N-\beta_NX.
\end{equation}
Then $(h_N,\beta_N)\in\mathcal X$ and
\begin{equation}\label{close:outer-size}
 \|h_N\|_{H^2}=O(\delta^{15/8}),\qquad
 \|h_N\|_{H^3}+|\beta_N|=O(\delta^{7/4})=o(\delta).
\end{equation}
For
$T_\delta=\delta\Delta^2+K(1+\Delta)$ and
$B_\delta^0=\delta X-S/4$, direct calculation gives
\begin{equation}\label{close:bare-response}
 T_\delta h_N+\beta_N B_\delta^0
 =\delta^2f_N+\delta^3\Delta^2(1+\Delta)^{-1}P\chi_N,
\end{equation}
where we have used the fact
\[
\begin{aligned}
T_\delta h_N+\beta_NB_\delta^0
={}&
\underbrace{\delta^2f_N-\delta^2d_NS}_{K(1+\Delta)h_N}+\underbrace{\delta^3\Delta^2(1+\Delta)^{-1}P\chi_N
-\delta\beta_NX}_{\delta\Delta^2h_N}+\underbrace{\delta\beta_NX-\frac{\beta_N}{4}S}_{\beta_NB_\delta^0}.
\end{aligned}
\]
To see the role of the two first-mode terms, observe that
$K P\chi_N=f_N-d_NS$ and $(1+\Delta)X=0$. The two additional terms proportional to \(S\) cancel. Also $\Delta^2X=X$, so the viscous response
of $-\beta_NX$ cancels $\delta\beta_NX$ from the parameter derivative.

\begin{proposition}\label{close:symmetry-correction}
Let $z_\delta^b=(\psi_\delta^a+h_N,\gamma_\delta^a+\beta_N)$. Then
\begin{equation}\label{close:antisymmetric-limit}
 \F_\delta(z_\delta^b)=\delta^2F_\delta,
 \qquad F_\delta\longrightarrow F:=J(\phi,Q_0)
 \quad\hbox{strongly in }H^{-1},
\end{equation}
and $F\circ\mathcal S=-F$.
\end{proposition}
\begin{proof}
Write $z_\delta^a=(\psi_\delta^a,\gamma_\delta^a)$,
$\eta=\psi_\delta^a-\psi_0$, and $\gamma=\gamma_\delta^a$. Write the
derivative as $D\F_\delta(z_\delta^a)(h,\beta)=A_\delta h+\beta B_\delta$. The identity \eqref{close:defect} $(1+L_\gamma)\psi_\delta^a=\delta Q_\delta^a$ yields
\[
 A_\delta h=\delta L_\gamma^2h
  +J(\psi_\delta^a,(1+L_\gamma)h)
  +\delta J(h,Q_\delta^a).
\]
Subtracting $T_\delta h$ leaves a viscous difference, the two terms
$J(\eta,(1+L_\gamma)h)$ and $-\gamma J(\psi_0,h_{xx})$, and
$\delta J(h,Q_\delta^a)$. Applying \eqref{close:jacobian-bound} to
these three Jacobians gives
\begin{equation}\label{close:operator-difference}
 \begin{split}
 \|(A_\delta-T_\delta)h\|_{H^{-1}}
 \le {\EstC}\bigl[&\delta|\gamma|\|h\|_{H^3}
 +(\|\nabla\eta\|_\infty+|\gamma|)\|h\|_{H^2}+\delta\|Q_\delta^a\|_2\|h\|_{H^3}\bigr].
 \end{split}
\end{equation}
Also $\|B_\delta-B_\delta^0\|_{H^{-1}}\le {\EstC}\delta$, as in the proof of Proposition~\ref{inv:inverse}. By \eqref{close:background-limit}, $\|\nabla\eta\|_\infty
=\delta\|\nabla\phi_\delta\|_\infty=O(\delta)$.
The elliptic estimates and \eqref{close:chi-bounds} give
$\|h_N\|_{H^2}\le {\EstC}\delta^2N^2$ and $\|h_N\|_{H^3}\le {\EstC}\delta^2N^4$.
In \eqref{close:bare-response}, the viscous error $\delta^3\Delta^2(1+\Delta)^{-1}P\chi_N$ has $H^{-1}$ norm at
most ${\EstC}\delta^3\|\chi_N\|_{H^1}\le {\EstC}\delta^3N^4$.
Using these bounds in \eqref{close:operator-difference} gives
\begin{equation}\label{close:actual-response}
\begin{split}
A_\delta h_N+\beta_N B_\delta
&= \delta^2(Q_0-\phi)
   + \delta^2\bigl(f_N-(Q_0-\phi)\bigr) \\
&\quad + \delta^3\Delta^2(1+\Delta)^{-1}P\chi_N \\
&\quad + (A_\delta-T_\delta)h_N
       + \beta_N(B_\delta-B_\delta^0) \\
&= \delta^2(Q_0-\phi)+o_{H^{-1}}(\delta^2).
\end{split}
\end{equation}
Indeed, the error after division by $\delta^2$ is bounded by
\[
 {\EstC}\bigl(N^{-1/2}+\delta N^4+|\gamma|N^2+\delta\bigr)=o(1)
\]
for $N=\lfloor\delta^{-1/16}\rfloor$ and $\gamma=o(\delta)$.
Here the first term bounds $f-f_N$ and the last bounds the difference
of the two parameter derivatives times $\beta_N/\delta^2$.

\TrimText{Set
\[
z_\delta^b=z_\delta^a+(h_N,\beta_N).
\]}
Taylor’s formula at \(z_\delta^a\) gives
\[
\mathcal F_\delta(z_\delta^b)
=\mathcal F_\delta(z_\delta^a)
+\bigl(A_\delta h_N+\beta_N B_\delta\bigr)
+\mathcal R_\delta,
\]
where \(\mathcal R_\delta\) denotes the quadratic remainder.
\TrimText{On a bounded $H^3\times\mathbb R$ set with $|\gamma|<1/4$, the second derivative of $\F_\delta$ as a map into $H^{-1}$ is bounded independently of $0<\delta\le1$. This follows from \eqref{close:jacobian-bound}, $H^3\hookrightarrow W^{1,\infty}$, and the polynomial dependence of $L_\gamma^2$ on $\gamma$.} Taylor's formula and \eqref{close:outer-size} show that the quadratic remainder is $O(\delta^{7/2})=o(\delta^2)$.
\TrimText{{Indeed, let $v_N=(h_N,\beta_N)$. By Taylor's formula with integral
remainder,
\[
\mathcal R_\delta
=\int_0^1 (1-t)\,
  D^2\mathcal F_\delta(z_\delta^a+t v_N)[v_N,v_N]\,dt.
\]
By Lemma~\ref{inv:taylor}, the second derivative is uniformly bounded along
this segment. Hence
\[
\|\mathcal R_\delta\|_{H^{-1}}
\le {\EstC}\|v_N\|_{\mathcal X}^2
= {\EstC}\bigl(\|h_N\|_{H^3}+|\beta_N|\bigr)^2.
\]
By \eqref{close:outer-size}, $\|v_N\|_{\mathcal X}=O(\delta^{7/4})$, so
$\|\mathcal R_\delta\|_{H^{-1}}=O(\delta^{7/2})$.}} 
Combining this with \eqref{close:residual-limit} and \eqref{close:actual-response} proves \eqref{close:antisymmetric-limit}. Both $\phi$ and $Q_0$ are exchange-symmetric, so \eqref{eq:swapJ} proves the final assertion.
\end{proof}

\subsection{The final contraction}
\begin{proposition}\label{close:existence}
For each sufficiently small $\delta>0$, equation \eqref{eq:F} has a solution
$(\psi_\delta,\gamma_\delta)\in E^3\times(-1/4,1/4)$ with
$\langle\psi_\delta,Y\rangle=-1/4$. It satisfies
\begin{equation}\label{close:error}
 \|\psi_\delta-\psi_\delta^a\|_{H^3}
 +|\gamma_\delta-\gamma_\delta^a|=o(\delta).
\end{equation}
In particular,
\begin{equation}\label{close:exact-limits}
 \psi_\delta=\psi_0+\delta\phi+o_{H^2}(\delta),
 \quad \|\psi_\delta-\psi_0\|_{H^3}=o(\sqrt\delta),
 \quad \gamma_\delta=o(\delta).
\end{equation}
\end{proposition}
\begin{proof}
Set $\mathscr A_\delta^a=D\F_\delta(z_\delta^a)$ and
$\mathscr A_\delta^b=D\F_\delta(z_\delta^b)$, both acting on normalized
perturbations in $\mathcal X$. At $z_\delta^a$,
\eqref{close:background-bounds} gives the required size estimates,
\[
\gamma_\delta^a=o(\delta),\qquad
\|\psi_\delta^a-\psi_0\|_{H^2}=O(\delta),\qquad
\|\psi_\delta^a-\psi_0\|_{H^3}=o(\sqrt\delta).
\]
\eqref{close:defect} and \eqref{close:background-limit} give the symmetric
limit $Q_0$ (i.e., $\delta^{-1}(1+L_{\gamma_\delta^a})\psi_\delta^a=Q_\delta^a\longrightarrow Q_0\quad\text{in}~L^4$), and \eqref{close:residual-limit} gives a residual estimate
$O_{H^{-1}}(\delta^2)$. Thus Proposition~\ref{inv:inverse} applies to
$\mathscr A_\delta^a$. {Fix $C_{\rm inv}$ independent of $\delta$ with $\|(\mathscr A_\delta^a)^{-1}\|\le C_{\rm inv}/\delta$.} Let $M$ bound $\|D^2\F_\delta\|$ on a fixed
neighborhood of these backgrounds. By $z_\delta^b=z_\delta^a+(h_N,\beta_N)$ and \eqref{close:outer-size},
\[
 \|\mathscr A_\delta^b-\mathscr A_\delta^a\|
 \le M\|z_\delta^b-z_\delta^a\|_{\mathcal X}=o(\delta),\qquad
 \|(\mathscr A_\delta^a)^{-1}
       (\mathscr A_\delta^b-\mathscr A_\delta^a)\|\le \frac {C_{\rm inv}}\delta\,o(\delta)=o(1).
\]
Consequently the first factor on the right in
\[
 (\mathscr A_\delta^b)^{-1}
 =\bigl[I+(\mathscr A_\delta^a)^{-1}
         (\mathscr A_\delta^b-\mathscr A_\delta^a)\bigr]^{-1}
       (\mathscr A_\delta^a)^{-1}
\]
is given by a convergent Neumann series and has uniformly bounded norm. \TrimText{{Indeed,
set
\[
\mathsf E_\delta
= (\mathscr A_\delta^a)^{-1}
  (\mathscr A_\delta^b-\mathscr A_\delta^a).
\]
Since
\[
\|(\mathscr A_\delta^a)^{-1}\|_{\mathcal Y\to\mathcal X}
\le \frac{{C_{\rm inv}}}{\delta}
\quad\text{and}\quad
\|\mathscr A_\delta^b-\mathscr A_\delta^a\|_{\mathcal X\to\mathcal Y}
= o(\delta),
\]
we have $\|\mathsf E_\delta\|_{\mathcal X\to\mathcal X}=o(1)$.
Thus, for all sufficiently small $\delta>0$,
$\|\mathsf E_\delta\|_{\mathcal X\to\mathcal X}\le 1/2$.
The Neumann series then gives
\[
\|(I+\mathsf E_\delta)^{-1}\|_{\mathcal X\to\mathcal X}
\le \frac{1}{1-\|\mathsf E_\delta\|_{\mathcal X\to\mathcal X}}
\le 2.
\]
Since $\mathscr A_\delta^b=\mathscr A_\delta^a(I+\mathsf E_\delta)$,
it follows that $\mathscr A_\delta^b$ is invertible, with
\[
(\mathscr A_\delta^b)^{-1}
= (I+\mathsf E_\delta)^{-1}(\mathscr A_\delta^a)^{-1}.
\]
Consequently,
\[
\|(\mathscr A_\delta^b)^{-1}\|_{\mathcal Y\to\mathcal X}
\le \frac{2{C_{\rm inv}}}{\delta}.
\]
}}This proves $\|(\mathscr A_\delta^b)^{-1}\|\le {2C_{\rm inv}}/\delta$. {It also
transfers \eqref{inv:parity-gain} to $\mathscr A_\delta^b$.} 
\TrimText{The improved estimate \eqref{inv:parity-gain} also holds at \(z_\delta^b\).
Indeed, if \(F_\delta \to F\) strongly in \(H^{-1}\) and
\(F\circ\mathcal S=-F\), then the inverse formula above gives
\[
\delta\bigl\|(\mathscr A_\delta^b)^{-1}F_\delta\bigr\|_{\mathcal X}
\le 2\delta\bigl\|(\mathscr A_\delta^a)^{-1}F_\delta\bigr\|_{\mathcal X}
\longrightarrow 0
\]
by \eqref{inv:parity-gain}.}

By \eqref{close:antisymmetric-limit},
$\F_\delta(z_\delta^b)=\delta^2 F_\delta$, where $F_\delta$ converges
strongly in $H^{-1}$ to an exchange-antisymmetric distribution \(J(\phi,Q_0)\). For this
particular source, \eqref{inv:parity-gain} gives
$\delta\|(\mathscr A_\delta^b)^{-1}F_\delta\|_{\mathcal X}\to0$.
The first Newton correction therefore satisfies
\[
 w_\delta^{(1)}=-(\mathscr A_\delta^b)^{-1}\F_\delta(z_\delta^b),
 \qquad
 \frac{\|w_\delta^{(1)}\|_{\mathcal X}}{\delta}
 =\delta\|(\mathscr A_\delta^b)^{-1}F_\delta\|_{\mathcal X}\longrightarrow0.
\]
At $z_\delta^c=z_\delta^b+w_\delta^{(1)}$, the constant and linear
terms in Taylor's formula cancel, so
\[
 R_\delta^c:=\F_\delta(z_\delta^c),\qquad
 \|R_\delta^c\|_{H^{-1}}\le \tfrac{M}{2}
               \|w_\delta^{(1)}\|_{\mathcal X}^2=o(\delta^2),
\]
where we have used the fact
\[
\begin{aligned}
R_\delta^c
={}&\mathcal F_\delta(z_\delta^b)
+\mathscr A_\delta^b w_\delta^{(1)}+\int_0^1(1-t)
D^2\mathcal F_\delta(z_\delta^b+t w_\delta^{(1)})
[w_\delta^{(1)},w_\delta^{(1)}]\,dt.
\end{aligned}
\]
Since $\|D\F_\delta(z_\delta^c)-\mathscr A_\delta^b\|\le
M\|w_\delta^{(1)}\|_{\mathcal X}=o(\delta)$, the same Neumann argument
gives $\|\mathscr A_\delta^{-1}\|\le {\EstC}_*/\delta$ for
$\mathscr A_\delta=D\F_\delta(z_\delta^c)$.
{Taking the norm of the second Neumann perturbation at most $1/2$, we may fix $C_*=4C_{\rm inv}$ for the contraction argument.}

Define the nonlinear remainder and the fixed-point map by
\[
 N_\delta(w)=\F_\delta(z_\delta^c+w)-R_\delta^c-\mathscr A_\delta w,
 \qquad
 \mathcal T_\delta(w)=-\mathscr A_\delta^{-1}
                           \bigl(R_\delta^c+N_\delta(w)\bigr).
\]
Then $w=\mathcal T_\delta(w)$ is equivalent to
$\F_\delta(z_\delta^c+w)=0$. If $R_\delta^c=0$ take $w_\delta^{(2)}=0$.
Otherwise choose
\[
 {r_\delta^{\rm fp}}=\frac{2{\EstC}_*}{\delta}\|R_\delta^c\|_{H^{-1}}=o(\delta).
\]
This choice gives  \[
\|\mathcal T_\delta(0)\|_{\mathcal X}
=\|\mathscr A_\delta^{-1}R_\delta^c\|_{\mathcal X}
\le\frac{{\EstC}_*}{\delta}\|R_\delta^c\|_{H^{-1}}
=\frac{{r_\delta^{\rm fp}}}{2}.
\]
On the closed ball $\mathbb B_{{r_\delta^{\rm fp}}}=\{w\in\mathcal X:\|w\|_{\mathcal X}\le{r_\delta^{\rm fp}}\}$, Taylor's formula
and $DN_\delta(0)=0$ give
\[
 \|N_\delta(w)\|_{H^{-1}}\le \tfrac{M}{2}\|w\|_{\mathcal X}^2,
 \qquad
 \|N_\delta(w)-N_\delta(v)\|_{H^{-1}}
    \le M {r_\delta^{\rm fp}}\|w-v\|_{\mathcal X}.
\]
\TrimText{{Indeed, since \(\mathbb B_{{r_\delta^{\rm fp}}}\) is convex, the line segment
\(v+t(w-v)\), \(0\le t\le 1\), lies in \(\mathbb B_{{r_\delta^{\rm fp}}}\) whenever
\(w,v\in \mathbb B_{{r_\delta^{\rm fp}}}\). Applying the fundamental theorem of calculus
along this segment and using
\(\|DN_\delta(u)\|_{\mathcal X\to H^{-1}}\le M{r_\delta^{\rm fp}}\)
for \(u\in \mathbb B_{{r_\delta^{\rm fp}}}\), we obtain
\[
\begin{aligned}
\|N_\delta(w)-N_\delta(v)\|_{H^{-1}}
&\le \int_0^1
\|DN_\delta(v+t(w-v))\|_{\mathcal X\to H^{-1}}\,
\|w-v\|_{\mathcal X}\,dt \\
&\le M{r_\delta^{\rm fp}}\|w-v\|_{\mathcal X}.
\end{aligned}
\]
}}It follows that
\[
 \|\mathcal T_\delta(w)\|_{\mathcal X}
 \le \frac{{r_\delta^{\rm fp}}}{2}
       +\frac{{\EstC}_*M}{2\delta}{(r_\delta^{\rm fp})^2},\qquad
 \|\mathcal T_\delta(w)-\mathcal T_\delta(v)\|_{\mathcal X}
 \le\frac{{\EstC}_*M {r_\delta^{\rm fp}}}{\delta}\|w-v\|_{\mathcal X}.
\]
Because ${r_\delta^{\rm fp}}/\delta\to0$, the map takes this ball into itself and
is a strict contraction for all sufficiently small $\delta$. Its fixed
point satisfies $\|w_\delta^{(2)}\|_{\mathcal X}\le {r_\delta^{\rm fp}}=o(\delta)$.

The exact solution is
$z_\delta=z_\delta^a+(h_N,\beta_N)+w_\delta^{(1)}+w_\delta^{(2)}$.
Each correction belongs to $\mathcal X$ and therefore preserves the
normalization and central evenness of the stream function. Adding the
three estimates in $\mathcal X$ proves \eqref{close:error}.
Equations \eqref{close:reconstruct} and \eqref{close:background-limit}
then give the $H^2$ expansion, and \eqref{close:background-bounds}
gives the remaining estimates in \eqref{close:exact-limits}.

%
\end{proof}

\begin{remark}\label{r5.6}
Local uniqueness also holds in the affine ball of radius $c\delta$
around $z_\delta^c$ for any fixed sufficiently small $c>0$.
Indeed, the Lipschitz estimate for $\mathcal T_\delta$ on that ball is
${\EstC}_*Mc<1$, which gives equality of any two fixed points there.
The ball is taken among perturbations with the prescribed mean,
central symmetry and $Y$ coefficient. The cutoff
$N=\lfloor\delta^{-1/16}\rfloor$ is chosen separately for each
$\delta$, and all estimates above hold through its jumps.
\end{remark}

\section{The sharp parameter law and dissipation asymptotics}
\label{sec:sharp}

The leading term of the signed Fourier moment $\langle q_\delta,\cos y\rangle$
comes from the two saddle regions. On each regular edge the transverse
profile has zero integral, so the edges contribute only a lower-order
term to this moment. Testing the scalar equation against $q_\delta$
relates the moment to its total dissipation. We transfer that estimate
to the exact stream function and use \eqref{eq:spectral-compat} to
determine $\gamma_\delta$. We use $(4\pi^2)^{-1}\,dx\,dy$ on $\mathbb T^2$
and Lebesgue measure on $\mathbb R$. Proposition~\ref{glue:main} gives
\begin{equation}
 \|q_\delta\|_{L^2}\le {\EstC},\qquad
 e_\delta=(K+\delta\Delta)q_\delta+F_0,
 \qquad
 \|e_\delta\|_{H^{-1}}
 \le {\EstC}\delta^{25/24}(1+|\log\delta|).
 \label{sharp:inputs}
\end{equation}
Set
\[
 \varepsilon=\sqrt\delta,\qquad \rho=\delta^{3/16},
 \qquad \eta=\frac{\varepsilon}{\rho^2}=\delta^{1/8},
 \qquad \Lambda_\delta=1+|\log\delta|.
\]
In particular, $\eta\to0$, $\rho^4=o(\varepsilon)$, and
$\delta\rho^{-2}=o(\varepsilon)$.

\subsection{A renormalized logarithmic moment}

Our Fourier transform convention on $\mathbb R$ is
\[
 \widehat f(\xi)=\int_{\mathbb R}e^{-iH\xi}f(H)\,dH,
 \qquad
 f(H)=\frac1{2\pi}\int_{\mathbb R}e^{iH\xi}\widehat f(\xi)\,d\xi.
\]
Recall the network profiles
\begin{equation}
 \ell(H)=\log|H|,\qquad
 \widehat k(\xi)=\frac1{1+e^{2\xi^2}},\qquad
 G=2k*\ell,\qquad D_0=G-\ell.
 \label{sharp:profiles}
\end{equation}
The function $G$ is smooth and \eqref{glue:Gtail} gives
\begin{equation}
 D_0(H)=-H^{-2}+O(H^{-6})\qquad (|H|\to\infty).
 \label{sharp:D-tail}
\end{equation}
At the origin $D_0(H)=-\log|H|+O(1)$. Together these bounds give
\[
 D_0\in L^1(\mathbb R)\cap L^2(\mathbb R),\qquad
 D_0\ell\in L^1(\mathbb R).
\]

\begin{lemma}
\label{sharp:log-moment}
The function $D_0$ satisfies
\begin{equation}
 \int_{\mathbb R}D_0(H)\,dH=0,
 \qquad
 I:=\int_{\mathbb R}D_0(H)\log|H|\,dH
 =-2\pi\int_0^\infty\operatorname{sech}^2(\xi^2)\,d\xi.
 \label{sharp:I}
\end{equation}
In particular, $I$ is finite and strictly negative.
\end{lemma}

\begin{proof}
Since $\ell'=\operatorname{pv}(1/H)$ and $-2i\int_0^\infty\frac{\sin(H\xi)}H\,dH=-i\pi\,\operatorname{sgn}\xi$, we have
$i\xi\widehat\ell=-i\pi\operatorname{sgn}\xi$ in distributions. Note that $\widehat D_0=(2\widehat k-1)\widehat\ell.$
For $\xi\ne0$ we may therefore multiply $-\pi/|\xi|$ by
$2\widehat k(\xi)-1=-\tanh(\xi^2)$ to compute $\widehat D_0$.
As $D_0\in L^1(\mathbb R)$, its Fourier transform is continuous at zero,
and we obtain
\begin{equation}
 \widehat D_0(\xi)=\pi\frac{\tanh(\xi^2)}{|\xi|}\quad(\xi\ne0),
 \qquad \widehat D_0(0)=0.
 \label{sharp:D-Fourier}
\end{equation}
\TrimText{Thus 
\[
\int_{\mathbb R}D_0(H)\,dH
=\widehat D_0(0)
=\lim_{\xi\to0}\widehat D_0(\xi)=0.
\]
This proves the zero-mass assertion.}

To evaluate the logarithmic moment, for $0<a<b<\infty$ put
\[
 \ell_{a,b}(H)
 =\frac12\int_a^b\frac{e^{-t}-e^{-tH^2}}{t}\,dt.
\]
The integrand has the sign of $\log|H|$, and the full integral over
$(0,\infty)$ equals $\log|H|$.
\TrimText{Indeed, fix \(H\ne0\). For each \(t>0\), integrating \(e^{-ut}\) with respect
to \(u\) gives
\[
\int_1^{H^2} e^{-ut}\,du
=\left[-\frac{e^{-ut}}{t}\right]_{u=1}^{u=H^2}
=\frac{e^{-t}-e^{-tH^2}}{t}.
\]
Since \(e^{-ut}\ge0\), Tonelli's theorem allows us to interchange
the order of integration, reversing the \(u\)-limits first if
\(0<H^2<1\). Thus,
\[
\begin{aligned}
\frac12\int_0^\infty \frac{e^{-t}-e^{-tH^2}}{t}\,dt
&=\frac12\int_1^{H^2}
  \left(\int_0^\infty e^{-ut}\,dt\right)du=\frac12\int_1^{H^2}\frac{du}{u}
=\frac12\log(H^2)
=\log|H|.
\end{aligned}
\]}
Hence
$|\ell_{a,b}(H)|\le |\log|H||$ and dominated convergence applies to
$D_0\ell_{a,b}$.  By the zero-mass identity,
\[
 \int D_0\ell_{a,b}
 =-\frac12\int_a^b\frac1t
       \left(\int_{\mathbb R}D_0(H)e^{-tH^2}\,dH\right)dt.
\]
Fourier inversion for the Gaussian and Fubini's theorem give
\[
 \int_{\mathbb R}D_0(H)e^{-tH^2}\,dH
 =\frac1{2\pi}\sqrt{\frac\pi t}
   \int_{\mathbb R}\widehat D_0(\xi)e^{-\xi^2/(4t)}\,d\xi.
\]
The last integrand is nonnegative by \eqref{sharp:D-Fourier}.
We may integrate first in $t$ by Tonelli's theorem. Using
\[
 \int_0^\infty t^{-3/2}e^{-\xi^2/(4t)}\,dt
 =\frac{2\sqrt\pi}{|\xi|}\qquad (\xi\ne0),
\]
and 
\[
I=\lim_{\substack{a\downarrow0\\b\uparrow\infty}}
\int_{\mathbb R}D_0(H)\ell_{a,b}(H)\,dH,
\]   
we obtain
\begin{equation}
 I=-\frac12\int_{\mathbb R}\frac{\widehat D_0(\xi)}{|\xi|}\,d\xi
 =-\frac\pi2\int_{\mathbb R}
                   \frac{\tanh(\xi^2)}{\xi^2}\,d\xi.
 \label{sharp:I-Fourier}
\end{equation}
The integrand in the last integral is bounded at zero and is
$O(|\xi|^{-2})$ at infinity. Finally, integration by parts yields
\[
 \int_0^\infty\frac{\tanh(\xi^2)}{\xi^2}\,d\xi
 =2\int_0^\infty\operatorname{sech}^2(\xi^2)\,d\xi,
\]
with both boundary terms equal to zero. This proves \eqref{sharp:I}.
\end{proof}

\subsection{The first-mode moment of the global approximation}

Write
\[
 m_\delta=\langle q_\delta,Y\rangle,
 \qquad
 \mathfrak E=-\frac{2I}{\pi^2}
 =\frac4\pi\int_0^\infty\operatorname{sech}^2(\xi^2)\,d\xi>0.
\]
Because $\langle Q_0,Y\rangle=0$, the moment is the integral of
$(q_\delta-Q_0)Y$ against the four weights in \eqref{glue:partition},
summed over the partition, so
\[
m_\delta
=\sum_{j\in\{c,p,s,o\}}
\int_{\mathbb T^2}w_j(q_j-Q_0)Y\,\dd A.
\]

\begin{proposition}
\label{sharp:scalar-dissipation}
The approximation $q_\delta$ of Proposition~\ref{glue:main} satisfies
\begin{equation}
 m_\delta=\mathfrak E\sqrt\delta+o(\sqrt\delta),
 \qquad
 \sqrt\delta\,\|\nabla q_\delta\|_2^2\longrightarrow\mathfrak E.
 \label{sharp:scalar-limits}
\end{equation}
\end{proposition}

\begin{proof}
\emph{Outer region.}
In the coordinates $p=(x+y)/2$, $s=(x-y)/2$, let
$c=\cos p$, $t=\cos s$. The outer correction is
\[
 q_o-Q_0=-\delta W,
 \qquad W=\frac{\sin p\sin s}{\cos^2p\cos^2s}.
\]
On the support of the outer weight, $|c|,|t|\ge\rho$. Integrating
$|\sin p|/\cos^2p$ over $|\cos p|\ge\rho$ gives $O(\rho^{-1})$, and
the same bound holds for the integral in $s$. Thus

\begin{equation}
 \left|\int w_o(q_o-Q_0)Y\,\dd A\right|
\le\|\delta W\|_{L^1(\mathrm{outer})}
 \le {\EstC}\delta\rho^{-2}=o(\varepsilon).
 \label{sharp:outer-moment}
\end{equation}

\emph{Edge regions.}
Consider the canonical edge $p=\pi/2$, with $-\pi/2<s<\pi/2$,
and put $u=\sin p$, $v=\sin s$.  The edge profile is
\[
 q_e-Q_0=uD(H,T),\qquad
 H=-\frac{ct}{\varepsilon},\quad T=v,\qquad
 D(H,T)=V(H,T)-\ell(H),
\]
where
\[
 V(H,T)=e^{(T+1)\partial_H^2}(2\ell-G),\qquad -1\le T\le1.
\]
The functions $D(\cdot,T)$ are even. The bounds
\eqref{glue:Dtail} and \eqref{glue:profilefirst} give
\begin{equation}
 \sup_{|T|\le1}\int_{|H|\le1}|D(H,T)|\,dH\le {\EstC},
 \qquad |D(H,T)|\le {\EstC}|H|^{-2}\quad (|H|\ge1).
 \label{sharp:edge-L1}
\end{equation}
In particular, $D(\cdot,T)\in L^1$. As in the proof of
\eqref{sharp:D-Fourier}, the heat multiplier of $V$
\[
\widehat V(\xi,T)
=e^{-(T+1)\xi^2}
\frac{e^{\xi^2}}{\cosh(\xi^2)}\widehat\ell(\xi)
=\frac{e^{-T\xi^2}}{\cosh(\xi^2)}\widehat\ell(\xi)
\]
gives
\[
 \widehat D(\xi,T)
 =-\frac\pi{|\xi|}
       \left(\frac{e^{-T\xi^2}}{\cosh(\xi^2)}-1\right)\quad(\xi\ne0),
 \qquad \widehat D(0,T)=0.
\]
Here continuity at zero gives $\int_\mathbb R D(H,T)\,dH=0$.

Let $\chi$ be the even cutoff used in the gluing, equal to one on
$[-1,1]$ and zero outside $[-2,2]$. The edge weight is
$\chi(c/\rho)(1-\chi(t/\rho))$.  In this chart,
\[
 Y=ct+uv,\qquad |dp|=\frac{\varepsilon}{ut}\,dH,
\]
and
\[
(q_e-Q_0)Y\,dp
=uD(H,v)(ct+uv)\frac{\varepsilon}{ut}\,dH
=\frac{\varepsilon}{t}D(H,v)(ct+uv)\,dH.
\]
The contribution involving $ct=-\varepsilon H$ vanishes exactly,
by evenness of $D$ and $\chi$. Note that 
\[
u=\sqrt{1-c^2}
=\sqrt{1-\frac{\varepsilon^2H^2}{t^2}},
\] after factoring out $1-\chi(t/\rho)$,
the remaining integral in $p$ is
\[
 \frac{\varepsilon v}{t}\int_{\mathbb R}
 \chi\left(\frac{\varepsilon H}{\rho t}\right)
 \left(1-\frac{\varepsilon^2H^2}{t^2}\right)^{1/2}
 D(H,v)\,dH.
\]
The square root is used only on the support of the cutoff. Put
$M=\rho t/\varepsilon$. On the edge support $t\ge\rho$, so
$M\ge\rho^2/\varepsilon\to\infty$. By \eqref{sharp:edge-L1},
$\int_{|H|>M}|D(H,v)|\,dH\le {\EstC}/M$ and
$\int_{|H|\le2M}H^2|D(H,v)|\,dH\le {\EstC}M$. Subtracting the zero integral
of $D$ 
\[
\begin{aligned}
&\int_{\mathbb R}
\chi(H/M)\sqrt{1-\varepsilon^2H^2/t^2}\,D(H,v)\,dH\\
={}&\int_{\mathbb R}\bigl(\chi(H/M)-1\bigr)D(H,v)\,dH+\int_{\mathbb R}\chi(H/M)
\left(\sqrt{1-\varepsilon^2H^2/t^2}-1\right)D(H,v)\,dH.
\end{aligned}
\]
Using $|\sqrt{1-z^2}-1|\le {\EstC}z^2$ for $|z|\le2\rho$, we
bound the absolute value of the transverse integral by
\[
 {\EstC}\frac{\varepsilon |v|}{t}
 \left(M^{-1}+\frac{\varepsilon^2}{t^2}M\right)
 \le {\EstC}\delta|v|\left(\frac1{\rho t^2}+\frac\rho{t^2}\right)={\EstC}\delta\bigl(\rho^{-1}+\rho\bigr)
\frac{|v|}{t^2}.
\]
Since $\int_{t\ge\rho}|v|t^{-2}\,ds\le {\EstC}\rho^{-1}$,
the full canonical edge contribution is
\begin{equation}
 O(\delta\rho^{-2}+\delta)=o(\varepsilon).
 \label{sharp:edge-moment}
\end{equation}
Rotation carries the other edges to this chart, replacing $Y$ by $X$
or $Y$. The formulas $X=ct-uv$ and $Y=ct+uv$ give the same cancellation
and bound on all four edges.

\emph{Saddle regions.}
At $P_+=(\pi,0)$, set $a=p-\pi/2$ and $b=s-\pi/2$. By
\eqref{glue:corel4form},
\begin{equation}
 q_c-Q_0
 =D_0\left(-\frac{ab}{\varepsilon}\right)
       -2D_g\left(\frac b\varepsilon\right)
       +O(\rho^2+\delta\Lambda_\delta),
 \qquad
 D_g=e^{\frac12\partial_B^2}\ell-\ell,
 \label{sharp:core-reduction}
\end{equation}
with the indicated remainder uniform for $|a|,|b|\le {3}\rho$ away
from the coordinate axes. The function $D_g$ is integrable because
it has a logarithmic singularity at zero and an $O(B^{-2})$ tail by
\eqref{glue:fgbounds}. Integrating first in $b$ bounds its contribution
by ${\EstC}\rho\varepsilon\|D_g\|_{L^1}=o(\varepsilon)$.
The last term in \eqref{sharp:core-reduction} contributes at most
\begin{equation}
 {\EstC}(\rho^4+\delta\rho^2\Lambda_\delta)=o(\varepsilon).
 \label{sharp:core-errors}
\end{equation}

It remains to integrate the first term in
\eqref{sharp:core-reduction}. Introduce
\[
 W_\chi(t)=\int_0^\infty\chi(A)\chi(t/A)\,\frac{dA}{A}.
\]
For $0<t<1$, the integrand equals $1/A$ on $[t,1]$.
On $[t/2,t]$ and $[1,2]$ the integrands are $\chi(t/A)/A$ and $\chi(A)/A$,
respectively. Substituting $A\mapsto t/A$ in the first integral shows that the two contributions agree. Hence
\begin{equation}
 W_\chi(t)=\log(1/t)+c_\chi,
 \qquad c_\chi=2\int_1^2\chi(A)\,\frac{dA}{A}.
 \label{sharp:Mellin}
\end{equation}
Also $0\le W_\chi(t)\le\log 4$ for $1\le t\le4$, and $W_\chi(t)=0$
for $t\ge4$. By evenness it suffices to integrate over the first quadrant and multiply by four.
Setting $A=a/\rho$ and $H=ab/\varepsilon$ gives $da\,db=\varepsilon\,dA\,dH/A$. Thus
\begin{align}
 &\int_{\mathbb R^2}\chi(a/\rho)\chi(b/\rho)
                   D_0(ab/\varepsilon)\,da\,db=4\varepsilon\int_0^\infty D_0(H)W_\chi(\eta H)\,dH\notag\\
 &=4\varepsilon\Bigg[\bigl(\log(1/\eta)+c_\chi\bigr)
       \int_0^\infty D_0(H)\,dH\notag-\int_0^\infty D_0(H)\log H\,dH+O(\eta)\Bigg]\\
&=-2\varepsilon I+O(\varepsilon\eta).
 \label{sharp:core-Mellin-integral}
\end{align}
Indeed, set
\[
\begin{aligned}
E_\eta
&:=\int_0^\infty D_0(H)
\left[
W_\chi(\eta H)-\left(\log\frac1{\eta H}+c_\chi\right)
\right]dH\\
&=\int_{\eta^{-1}}^\infty D_0(H)
\left[
W_\chi(\eta H)-\left(\log\frac1{\eta H}+c_\chi\right)
\right]dH.
\end{aligned}
\]
One has
\[
 |E_\eta|\leq {\EstC}\int_{\eta^{-1}}^\infty H^{-2}\bigl(1+|\log(\eta H)|\bigr)\,dH
 \le {\EstC}\eta,
\]
by \eqref{sharp:Mellin} and \eqref{sharp:D-tail}. In the resulting
integral over $(0,\infty)$, the constant $\log(1/\eta)+c_\chi$ drops
out because $D_0$ is even and has zero mass. The remaining integral is
$-\int_0^\infty D_0(H)\log H\,dH=-I/2$. 

On the full saddle box the
same change of variables gives a weight
$\log({9}/(\eta H))$ for $0<H<{9}/\eta$. Since both $D_0$ and
$D_0\ell$ {are integrable and}  
\(\log(1/\eta)=O(\Lambda_\delta)\), this yields
\begin{equation}
 \int_{|a|,|b|\le {3}\rho}|D_0(ab/\varepsilon)|\,da\,db=
4\varepsilon\int_0^{{9}/\eta}
|D_0(H)|\log\frac{{9}}{\eta H}\,dH
 \le {\EstC}\varepsilon\Lambda_\delta.
 \label{sharp:core-absolute}
\end{equation}
The core weight in \eqref{glue:partition} is
$\chi(\sin a/\rho)\chi(\sin b/\rho)$. On its support and on the
support of $\chi(a/\rho)\chi(b/\rho)$ we have $|a|+|b|\le {6}\rho$.
The bound $|\sin a-a|\le {\EstC}|a|^3$ and the mean value theorem
give an $O(\rho^2)$ difference between the two weights. Also
$Y=\cos(a-b)=1+O(\rho^2)$.
\TrimText{The absolute error is bounded by
\[
\int_{\mathrm{core}}\left|\chi(\sin a/\rho)\chi(\sin b/\rho)Y-\chi(a/\rho)\chi(b/\rho)\right|
\left|D_0(ab/\varepsilon)\right|\,da\,db.
\]}
By \eqref{sharp:core-absolute}, the resulting error is at most
${\EstC}\rho^2\varepsilon\Lambda_\delta=o(\varepsilon)$.
The Jacobian on this torus chart is $dx\,dy=2\,da\,db$. Thus
\eqref{sharp:core-Mellin-integral} gives the contribution of $P_+$ as
\[
 \frac{2}{4\pi^2}(-2\varepsilon I)+o(\varepsilon)
 =-\frac{I}{\pi^2}\varepsilon+o(\varepsilon).
\]
The rotation $\mathcal R$ maps $P_+$ to the other saddle
$P_-=(0,\pi)$. The profile difference changes sign, and
$Y=-1+O(\rho^2)$ near $P_-$. Its leading contribution therefore
has the same sign and magnitude as that of $P_+$. Together with
\eqref{sharp:outer-moment} and \eqref{sharp:edge-moment}, this proves
\[
m_\delta=-\frac{2I}{\pi^2}\varepsilon+o(\varepsilon)
=\mathfrak E\sqrt\delta+o(\sqrt\delta).
\]
Finally, $\langle q_\delta,X\rangle=-m_\delta$ by rotation antisymmetry,
so $\langle F_0,q_\delta\rangle=m_\delta$. Testing \eqref{sharp:inputs}
against $q_\delta$ and using the skew-adjointness of $K$ gives
\begin{equation}
 m_\delta=\delta\|\nabla q_\delta\|_2^2
                       +\langle e_\delta,q_\delta\rangle.
 \label{sharp:scalar-energy}
\end{equation}
{The mean of $q_\delta$ is zero. By Poincaré's inequality and Young's
inequality,
\[
 \frac{\delta}{2}\|\nabla q_\delta\|_2^2
 \le |m_\delta|+{\EstC}\delta^{-1}\|e_\delta\|_{H^{-1}}^2
 \le {\EstC}\sqrt{\delta}+{\EstC}\delta^{13/12}\Lambda_\delta^2.
\]
Thus $\|q_\delta\|_{H^1}\le {\EstC}\delta^{-1/4}$ and
\[
 |\langle e_\delta,q_\delta\rangle|
 \le {\EstC}\delta^{19/24}\Lambda_\delta=o(\sqrt\delta).
\]
Substitution in \eqref{sharp:scalar-energy} proves} 
\[
\sqrt\delta\,\|\nabla q_\delta\|_2^2
=\frac{m_\delta}{\sqrt\delta}
-\frac{\langle e_\delta,q_\delta\rangle}{\sqrt\delta}
\longrightarrow\mathfrak E.
\]
\end{proof}
The same constant is the integrated dissipation of the edge profile,
\begin{equation}
 \mathfrak E
 =\frac1{\pi^2}\int_{-1}^1\int_{\mathbb R}|V_H(H,T)|^2\,dH\,dT.
 \label{sharp:edge-energy-constant}
\end{equation}
Indeed, for $-1<T\le1$ the distributional derivative $V_H$ has Fourier
transform $-i\pi\operatorname{sgn}(\xi)e^{-T\xi^2}/\cosh(\xi^2)$.
It belongs to $L^2(\mathbb R)$ for every such $T$. Plancherel's theorem
and Tonelli's theorem yield
\[
 \int_{-1}^1\|V_H(\cdot,T)\|_2^2\,dT
 =\frac{\pi}{2}\int_\mathbb R
      \frac{\int_{-1}^1e^{-2T\xi^2}\,dT}{\cosh^2(\xi^2)}\,d\xi
 =\pi\int_\mathbb R\frac{\tanh(\xi^2)}{\xi^2}\,d\xi
 =-2I
\]
by \eqref{sharp:I-Fourier}. The endpoint $T=-1$ has measure zero in
this identity.

\subsection{Transfer of the leading dissipation to the exact solution}

For a function $r$ with vanishing constant and first Fourier modes,
define
\begin{equation}
 \mathscr D_\gamma(r)
 =\sum_{\mathrm{high}}\lambda_{\gamma,k}^2
       (\lambda_{\gamma,k}-1)|\widehat r_k|^2,
 \qquad
 \lambda_{\gamma,k}=(1-\gamma)k_x^2+k_y^2.
 \label{sharp:quadratic-form}
\end{equation}
For $|\gamma|\le1/4$ and $|k|^2\ge2$,
$\lambda_{\gamma,k}\ge3|k|^2/4\ge3/2$. Thus both
$\lambda_{\gamma,k}$ and $\lambda_{\gamma,k}-1$ are comparable to
$|k|^2$ uniformly, and $\mathscr D_\gamma(r)\approx\|r\|_{H^3}^2$.
The derivative in $\gamma$ of its weight is
$-k_x^2(3\lambda_{\gamma,k}^2-2\lambda_{\gamma,k})$, of absolute
value at most ${\EstC}|k|^6$, i.e.,
\[
\left|
\lambda_{\gamma,k}^2(\lambda_{\gamma,k}-1)
-\lambda_{\widetilde\gamma,k}^2(\lambda_{\widetilde\gamma,k}-1)
\right|
\le {\EstC}|\gamma-\widetilde\gamma|\,|k|^6.
\]
It follows that, for
$|\gamma|,|\widetilde\gamma|\le1/4$,
\begin{equation}
 |\mathscr D_\gamma(r)-\mathscr D_{\widetilde\gamma}(r)|
 \le {\EstC}|\gamma-\widetilde\gamma|\,\|r\|_{H^3}^2.
 \label{sharp:parameter-Lipschitz}
\end{equation}

Recall the basic reconstruction
\[
 \gamma_\delta^a=8\delta m_\delta,
 \qquad
 r_\delta^a=\delta(1+L_{\gamma_\delta^a})^{-1}Pq_\delta,
 \qquad \psi_\delta^a=\psi_0+r_\delta^a.
\]
On high modes its spectral identity is
\begin{align}
 \mathscr D_{\gamma_\delta^a}(r_\delta^a)
 &=\delta^2\sum_{\mathrm{high}}
       \frac{\lambda_{\gamma_\delta^a,k}^2}
            {\lambda_{\gamma_\delta^a,k}-1}|\widehat q_{\delta,k}|^2
       \notag\\
 &=\delta^2\sum_{\mathrm{high}}
       \left(\lambda_{\gamma_\delta^a,k}+1+
                   \frac1{\lambda_{\gamma_\delta^a,k}-1}\right)
                  |\widehat q_{\delta,k}|^2.
 \label{sharp:reconstruction-energy}
\end{align}
The uniform $L^2$ bound on $q_\delta$ bounds the contribution of
$1+(\lambda_{\gamma_\delta^a,k}-1)^{-1}$ by ${\EstC}\delta^2$. 
To express the sum as a gradient norm, we first restore the first Fourier modes omitted by \(P\). By \eqref{close:first-q}, one has
\[
(1-P)q_\delta=-2m_\delta X+2m_\delta Y.
\]
The modes \(X\) and \(Y\) are orthogonal, with \(\|X\|_2^2=\|Y\|_2^2=1/2\), and their eigenvalues under \(-L_{\gamma_\delta^a}\) are \(1-\gamma_\delta^a\) and \(1\), respectively. Their combined contribution is therefore
\[
\delta^2\left[
(1-\gamma_\delta^a)\frac{4m_\delta^2}{2}
+\frac{4m_\delta^2}{2}\right]
=2(2-\gamma_\delta^a)\delta^2m_\delta^2
=O(\delta^3),
\]
where the last estimate follows from \(m_\delta=O(\sqrt{\delta})\) and \(\gamma_\delta^a\to0\).
The resulting sum is
$\delta^2\sum_k\lambda_{\gamma_\delta^a,k}|\widehat q_{\delta,k}|^2=\delta^2\bigl(\|\nabla q_\delta\|_2^2
-\gamma_\delta^a\|\partial_x q_\delta\|_2^2\bigr)$.
Since $\gamma_\delta^a=8\delta m_\delta=O(\delta^{3/2})$,
Proposition~\ref{sharp:scalar-dissipation} gives
\begin{equation}
 \mathscr D_{\gamma_\delta^a}(r_\delta^a)
       =\mathfrak E\delta^{3/2}+o(\delta^{3/2}),
 \qquad \|r_\delta^a\|_{H^3}=O(\delta^{3/4}).
 \label{sharp:approximate-energy}
\end{equation}

Write the exact solution as
\[
 \psi_\delta=-a_\delta X-\tfrac12Y+r_\delta,
 \qquad Pr_\delta=r_\delta,
 \qquad a_\delta\longrightarrow\tfrac12.
\]
The nonlinear error bound \eqref{close:error} gives
\begin{equation}
 \|r_\delta-r_\delta^a\|_{H^3}
           +|\gamma_\delta-\gamma_\delta^a|=o(\delta).
 \label{sharp:exact-error}
\end{equation}
To compare the quadratic forms, first change $r_\delta^a$ to $r_\delta$
at fixed $\gamma_\delta$ and then use \eqref{sharp:parameter-Lipschitz}
at $r_\delta^a$. {
The triangle inequality and polarization give
}
\begin{align}
 &{\bigl|\mathscr D_{\gamma_\delta}(r_\delta)
       -\mathscr D_{\gamma_\delta^a}(r_\delta^a)\bigr|} \notag\\
 &\quad\le {\EstC}\|r_\delta-r_\delta^a\|_{H^3}
       \bigl(\|r_\delta^a\|_{H^3}
                   +\|r_\delta-r_\delta^a\|_{H^3}\bigr)
       +{\EstC}|\gamma_\delta-\gamma_\delta^a|
                          \|r_\delta^a\|_{H^3}^2 \notag\\
 &\quad=o(\delta^{7/4})+o(\delta^2)+o(\delta^{5/2})
       =o(\delta^{3/2}).
 \label{sharp:transfer}
\end{align}
Thus
\begin{equation}
 \mathscr D_{\gamma_\delta}(r_\delta)
       =\mathfrak E\delta^{3/2}+o(\delta^{3/2}).
 \label{sharp:true-energy}
\end{equation}

\begin{proposition}
\label{sharp:parameter}
The solution constructed in Proposition~\ref{close:existence} satisfies
\begin{equation}
 \gamma_\delta=\kappa\delta^{3/2}+o(\delta^{3/2}),
 \qquad
 \kappa=8\mathfrak E
       =\frac{32}{\pi}\int_0^\infty
                     \operatorname{sech}^2(\xi^2)\,d\xi>0,
 \label{sharp:gamma-law}
\end{equation}
and
\begin{equation}
 a_\delta=\frac12+\frac\kappa2\delta^{3/2}
                       +o(\delta^{3/2}).
 \label{sharp:first-mode}
\end{equation}
Furthermore,
\begin{equation}
 \delta^{-3/2}\|\nabla\Delta(\psi_\delta-\psi_0)\|_2^2
          \longrightarrow\mathfrak E,
 \qquad
 \|\psi_\delta-\psi_0\|_{H^3}\approx\delta^{3/4}.
 \label{sharp:H3}
\end{equation}
\end{proposition}

\begin{proof}
The energy and enstrophy identities \eqref{eq:energy-enstrophy} and
the fixed $Y$ coefficient give
\[
 \|L_{\gamma_\delta}\psi_\delta\|_2^2
 =\|(-L_{\gamma_\delta})^{3/2}\psi_\delta\|_2^2
 =-\langle Y,\psi_\delta\rangle=\frac14.
\]
\TrimText{Note that 
\[
\psi_\delta=-a_\delta X-\tfrac12Y+r_\delta.
\]}
Subtracting the two Fourier sums as in \eqref{eq:spectral-compat} yields
\begin{equation}
 \frac{\gamma_\delta(1-\gamma_\delta)^2a_\delta^2}{2}
 =\mathscr D_{\gamma_\delta}(r_\delta).
 \label{sharp:compatibility}
\end{equation}
Since $a_\delta\to1/2$ and $\gamma_\delta\to0$, the coefficient of
$\gamma_\delta$ on the left tends to $1/8$.
Dividing \eqref{sharp:true-energy} by this coefficient proves
\eqref{sharp:gamma-law}.

The energy identity separately gives
\[
 \frac{(1-\gamma_\delta)^2a_\delta^2}{2}
       +\|L_{\gamma_\delta}r_\delta\|_2^2=\frac14-\left\|L_{\gamma_\delta}\!\left(-\tfrac12Y\right)\right\|_2^2=\frac{1}{8}.
\]
Applying $P$ to \eqref{close:exact-limits} gives
$r_\delta=\delta\phi+o_{H^2}(\delta)$, and hence
$\|L_{\gamma_\delta}r_\delta\|_2^2=O(\delta^2)$.
\TrimText{{Taking
the positive square root gives $(1-\gamma_\delta)a_\delta=1/2+O(\delta^2)$.
Since $\gamma_\delta=O(\delta^{3/2})$, expansion of 
$(1-\gamma_\delta)^{-1}
=1+\gamma_\delta+O(\gamma_\delta^2),
~\gamma_\delta=O(\delta^{3/2})$
yields
\[
 a_\delta=\frac12+\frac{\gamma_\delta}{2}+O(\delta^2).
\]
This is \eqref{sharp:first-mode}.}}
{
The same identity resolves the next dependence on the selected aspect
defect. Indeed $r_\delta/\delta\to\phi$ in $H^2$, so that
$L_{\gamma_\delta}r_\delta/\delta\to\Delta\phi$ in $L^2$.
Taking the positive square root in the exact energy equality yields
\[
 (1-\gamma_\delta)a_\delta
 =\tfrac12\sqrt{1-8\|L_{\gamma_\delta}r_\delta\|_2^2}
 =\tfrac12-2\delta^2\|\Delta\phi\|_2^2+o(\delta^2).
\]
Since $\gamma_\delta^2=o(\delta^2)$, it follows that
\[
 a_\delta=\tfrac12+\tfrac12\gamma_\delta
       -2\|\Delta\phi\|_2^2\delta^2+o(\delta^2).
\]
Here the term $\gamma_\delta/2$ uses the exact selected parameter.
}

Finally, the weight in $\|\nabla\Delta r_\delta\|_2^2$ is $|k|^6$,
whereas that in $\mathscr D_0(r_\delta)$ is $|k|^6-|k|^4$.
Using \eqref{sharp:parameter-Lipschitz} and
$\|r_\delta\|_{H^3}=O(\delta^{3/4})$ from
\eqref{sharp:approximate-energy} and \eqref{sharp:exact-error} gives
\begin{align}
 \left|\|\nabla\Delta r_\delta\|_2^2
                    -\mathscr D_{\gamma_\delta}(r_\delta)\right|
                    &\le |\mathscr D_{\gamma_\delta}(r_\delta)-\mathscr D_0(r_\delta)|+|\|\nabla\Delta r_\delta\|_2^2-\mathscr D_0(r_\delta)|\notag\\
                    &\le {\EstC}\left(\|r_\delta\|_{H^2}^2
              +|\gamma_\delta|\,\|r_\delta\|_{H^3}^2\right)
              =o(\delta^{3/2}).
\end{align}
\TrimText{Note that
\[
\psi_\delta-\psi_0
=-\left(a_\delta-\tfrac12\right)X+r_\delta.
\]}
The first-mode component $-(a_\delta-1/2)X$ is Fourier orthogonal to
$r_\delta$ and has squared $H^3$ norm $O(\delta^3)$ by
\eqref{sharp:first-mode}. The limit in \eqref{sharp:H3} now follows
from \eqref{sharp:true-energy}. Since $\psi_\delta-\psi_0$ has zero
mean, its $H^3$ norm is equivalent to $\|\nabla\Delta(\psi_\delta-\psi_0)\|_2$.
{
The positive limit
$\delta^{-3/2}\|\nabla\Delta(\psi_\delta-\psi_0)\|_2^2\to\mathfrak E$
therefore gives $\|\psi_\delta-\psi_0\|_{H^3}\approx\delta^{3/4}$.
}
\end{proof}

In the physical parameters $\alpha_\delta=\sqrt{1-\gamma_\delta}$
and $\nu_\delta=\delta\alpha_\delta$, one has
$\nu_\delta/\delta\to1$. Consequently
\begin{equation}
 1-\alpha_\delta^2\sim\kappa\nu_\delta^{3/2},
 \qquad
 1-\alpha_\delta\sim\frac\kappa2\nu_\delta^{3/2}.
 \label{sharp:physical-law}
\end{equation}
These asymptotics hold along the family with $\langle\psi_\delta,Y\rangle=-1/4$.

{
\subsection{\texorpdfstring{{Singularities of the first correction along the separatrices}}{Singularities of the first correction along the separatrices}}
\label{sec:profile-geometry}

{
\begin{proposition}\label{prop:profile-geometry}
Let $U$ be the $\pi$-periodic solution of
$U+\tfrac12 U''=\log|2\cos t|$. In the coordinates \eqref{eq:ps},
the first correction in \eqref{eq:phi} satisfies
\[
 \phi(x,y)=U(p)-U(s),\qquad
 \phi\in W^{2,p_0}(\T^2)\cap C^{1,\beta}(\T^2)
 \quad (1\le p_0<\infty,\ 0<\beta<1).
\]
Its Hessian is unbounded in every neighborhood of each point of
the separatrix, including the saddles. In particular, $\phi\notin C^{1,1}$.
\end{proposition}

\begin{proof}
On the modes $e^{2int}$ the eigenvalues of $1+\tfrac12\partial_t^2$
are $1-2n^2\ne0$. Since $\log|2\cos t|\in L^2(0,\pi)$, there is a
unique $\pi$-periodic solution $U\in H^2$. By \eqref{eq:Q0},
$(1+\Delta)(U(p)-U(s))=Q_0$. The constant terms cancel, and all
remaining frequencies are of the form $(n,\pm n)$ with $n\ne0$.
Thus \eqref{eq:phi} gives the stated representation.
Since $U$ is bounded and $\log|2\cos t|$ belongs to every finite $L^{p_0}$,
the equation gives $U\in W^{2,p_0}$ for all $1\le p_0<\infty$.
Taking $p_0>1/(1-\beta)$ and applying the one-dimensional Sobolev
embedding yields $U\in C^{1,\beta}$.

Let $t_0\in\pi/2+\pi\Z$ and write $U(t_0+a)=a^2\log|a|+R(a)$,
with the singular term extended by zero at $a=0$. In distributions,
\[
 R''(a)=2\log\left|\frac{2\sin a}{a}\right|-3-2U(t_0+a).
\]
The logarithm on the right extends smoothly across zero, so
$R\in C^{3,\beta}$ locally. Reflection about $t_0$ preserves the
equation. By uniqueness $U$ is even about $t_0$, so $R'(0)=0$ and
\[
 U'(t_0+a)=2a\log|a|+O(|a|),\qquad U''(t_0+a)=2\log|a|+O(1).
\]

Near a saddle, set $a=p-t_0$ and $b=s-t_1$, where
$t_0,t_1\in\pi/2+\pi\Z$. Then
\[
 \phi=a^2\log|a|-b^2\log|b|+R_*(a,b),\qquad R_*\in C^{3,\beta}.
\]
At a regular point of either edge only the corresponding singular
term occurs, since $U$ is smooth away from the zeros of $\cos t$.
Near a saddle, the chain rule gives, for $ab\ne0$,
\[
 \phi_{xx}=\phi_{yy}=\tfrac12(\log|a|-\log|b|)+O(1),\qquad
 \phi_{xy}=\tfrac12(\log|a|+\log|b|)+O(1).
\]
The logarithms add in $\phi_{xy}$ even when $|a|=|b|$. Thus
$\phi_{xy}$ is essentially unbounded near every separatrix point,
and $\phi\notin C^{1,1}$.
\end{proof}
}}

\subsection{The first correction at the critical Sobolev index}
\label{sharp:sobolev-section}

We use the Fourier norm
$\|f\|_{H^s}^2=\sum_{k\in\mathbb Z^2}(1+|k|^2)^s|\widehat f_k|^2$
for the normalized measure $\dd A=\frac{1}{4\pi^2}dxdy$. 
\begin{proposition}\label{sharp:sobolev-profile}
For every $s<5/2$, the family in Theorem~\ref{thm:main} satisfies
\begin{equation}\label{sharp:subcritical-limit}
 \frac{\psi_\delta-\psi_0}{\delta}\longrightarrow\phi
 \qquad\text{strongly in }H^s(\mathbb T^2).
\end{equation}
At the endpoint,
\begin{equation}\label{sharp:critical-log}
 \lim_{\delta\downarrow0}
 \frac{\| (\psi_\delta-\psi_0)/\delta\|_{H^{5/2}}^2}
      {\log(1/\delta)}
 =\frac{1}{\sqrt{2}}.
\end{equation}
\end{proposition}

\begin{proof}
{Recall that $\varepsilon=\sqrt\delta$, $\rho=\delta^{3/16}$ and
$\Lambda_\delta=1+\log(1/\delta)$. We first estimate
$\|q_\delta-Q_0\|_1$. The outer region contributes
$O(\delta\rho^{-2})$ by \eqref{sharp:outer-moment}. On each saddle square,
the three terms in \eqref{sharp:core-reduction} contribute at most
${\EstC}\varepsilon\Lambda_\delta$, ${\EstC}\rho\varepsilon$ and
${\EstC}(\rho^4+\delta\rho^2\Lambda_\delta)$, respectively, by
\eqref{sharp:core-absolute}, the integrability of $D_g$ and
\eqref{sharp:core-errors}. On the canonical edge, $q_e-Q_0=uD(H,T)$
and $u\,|dp|=\varepsilon\,|dH|/\cos s$. Hence \eqref{sharp:edge-L1} gives
\[
 \int_{\rm edge}|q_e-Q_0|\,dp\,ds
 \le {\EstC}\varepsilon\int_{\cos s\ge c\rho}\frac{ds}{\cos s}
 \le {\EstC}\varepsilon\Lambda_\delta .
\]
The other edges satisfy the same bound by rotation. Summing with the
weights in \eqref{glue:qglobal} and interpolating with \eqref{glue:l4}, we obtain
\begin{equation}\label{sharp:scalar-l2-rate}
 \begin{aligned}
 \|q_\delta-Q_0\|_1&\le {\EstC}\varepsilon\Lambda_\delta,\\
 \|q_\delta-Q_0\|_2
 &\le \|q_\delta-Q_0\|_1^{1/3}\|q_\delta-Q_0\|_4^{2/3}
 \le {\EstC}\delta^{1/4}\Lambda_\delta^{1/2}.
 \end{aligned}
\end{equation}

Recall from \eqref{close:reconstruct} that
$(1+L_{\gamma_\delta^a})(\phi_\delta-\phi)
=P(q_\delta-Q_0)+\gamma_\delta^a\partial_x^2\phi$.
Since $\gamma_\delta^a=O(\delta^{3/2})$ by
Proposition~\ref{sharp:scalar-dissipation} and $r_\delta^a=\delta\phi_\delta$,
the elliptic estimate on $\Ran P$ and \eqref{sharp:approximate-energy}
give, respectively,
\begin{equation}\label{sharp:sobolev-inputs}
 \|\phi_\delta-\phi\|_{H^2}\le {\EstC}\delta^{1/4}\Lambda_\delta^{1/2},
 \qquad \|\phi_\delta\|_{H^3}\le {\EstC}\delta^{-1/4}.
\end{equation}
For the exact solution, \eqref{close:error} gives
\begin{equation}\label{sharp:newton-normalized}
 \Phi_\delta:=\frac{\psi_\delta-\psi_0}{\delta},\qquad
 \|\Phi_\delta-\phi_\delta\|_{H^3}=o(1).
\end{equation}

Let $\Pi_N$ retain the modes $|k|\le N$. Each $\sin(nx)\sin(ny)$ has
squared $L^2$ norm $1/4$ and four frequencies of length $\sqrt2\,n$.
By Parseval's identity and \eqref{eq:phi},
\begin{equation}\label{sharp:endpoint-harmonic-sum}
 \|\Pi_N\phi\|_{H^{5/2}}^2
 =\sum_{1\le n\le N/\sqrt2}
 \frac{(1+2n^2)^{5/2}}{n^2(1-2n^2)^2}
 =\sqrt2\log N+O(1).
\end{equation}
Indeed, the summand is $\sqrt2/n+O(n^{-3})$. The same calculation
gives $\|(I-\Pi_N)\phi\|_{H^s}\le {\EstC}_s N^{s-5/2}$ for $s<5/2$.

Choose $N=\lfloor\delta^{-1/2}\Lambda_\delta^{-1/2}\rfloor$.
For $2\le s\le5/2$, apply \eqref{sharp:sobolev-inputs} to the low and
high frequencies separately to obtain
\[
 \begin{aligned}
 \|\phi_\delta-\Pi_N\phi\|_{H^s}
 &\le {\EstC}\bigl(N^{s-2}\|\phi_\delta-\phi\|_{H^2}
            +N^{s-3}\|\phi_\delta\|_{H^3}\bigr)\\
 &\le {\EstC} N^{s-5/2}\Lambda_\delta^{1/4}.
 \end{aligned}
\]
For $2\le s<5/2$ the last bound tends to zero. Together with the
tail estimate for $\phi$ and \eqref{sharp:newton-normalized}, this proves
\eqref{sharp:subcritical-limit}. The case $s<2$ follows by inclusion.

At $s=5/2$, the reverse triangle inequality gives
\[
 \bigl|\|\Phi_\delta\|_{H^{5/2}}-\|\Pi_N\phi\|_{H^{5/2}}\bigr|
 \le o(1)+{\EstC}\Lambda_\delta^{1/4}
 =o\bigl(\sqrt{\log(1/\delta)}\bigr).
\]
Since $\log N\sim\tfrac12\log(1/\delta)$, \eqref{sharp:endpoint-harmonic-sum}
yields $\|\Phi_\delta\|_{H^{5/2}}/\sqrt{\log(1/\delta)}\to2^{-1/4}$,
which proves \eqref{sharp:critical-log}.}
\end{proof}

\subsection{Diagonal Fourier modes of the exact solutions}\label{sec:diag-window}

On the fixed torus we use the coefficients
$\widehat f_k=\int_{\T^2}f(x,y)e^{-ik\cdot(x,y)}\,\dd A$.
\TrimText{The expansion \eqref{eq:main-expansion} determines every fixed Fourier
coefficient. The reconstruction gives a relative estimate on a growing
set of diagonal modes, even though the coefficient of $\phi$ tends to
zero as the mode number increases.}

\begin{proposition}\label{diag:window}
Let $N_\delta\ge1$ be an integer such that
$N_\delta\sqrt\delta\,(1+|\log\delta|)\to0$. For
$k=(\sigma n,\tau n)$, $\sigma,\tau\in\{-1,1\}$, one has
\begin{equation}\label{diag:relative}
 \sup_{\substack{1\le n\le N_\delta\\ \sigma,\tau\in\{-1,1\}}}
 \left|\frac{\widehat{\psi_\delta}_{(\sigma n,\tau n)}}
 {\delta\,\sigma\tau(-1)^n/[2n(2n^2-1)]}-1\right|\longrightarrow0 .
\end{equation}
In particular, if $n=n(\delta)\to\infty$ in this range, then
\[
  \frac{n^3}{\delta}\widehat{\psi_\delta}_{(\sigma n,\tau n)}
     =\frac{\sigma\tau(-1)^n}{4}+o(1).
\]
\end{proposition}

\begin{proof}
Recall from \eqref{sharp:scalar-l2-rate} that
\begin{equation}\label{diag:scalar-l1}
 \|q_\delta-Q_0\|_{L^1}\le {\EstC}\varepsilon\Lambda_\delta,
 \qquad \varepsilon=\sqrt\delta,\quad
 \Lambda_\delta=1+|\log\delta|.
\end{equation}
\TrimText{On the support of the outer weight, \eqref{glue:outer} gives
$\int|q_o-Q_0|\le {\EstC}\delta\rho^{-2}$, by integrating
$|\sin p|/\cos^2p$ and $|\sin s|/\cos^2s$ separately where $|\cos p|,|\cos s|\ge\rho$.
On a canonical edge, $q_e-Q_0=uD(H,T)$ and
$|dp|=\varepsilon(ut)^{-1}{\,|dH|}$, where $t=\cos s$.
Using the uniform $L^1_H$ bound \eqref{sharp:edge-L1}, we obtain
\[
 \int_{\operatorname{supp}w_p}|q_e-Q_0|\,dp\,ds
 \le {\EstC}\varepsilon\int_{t\ge c\rho}\frac{ds}{t}
 \le {\EstC}\varepsilon(1+|\log\rho|).
\]
Here the integral is taken on the canonical edge chart, and the
other three contributions obey the same bound by rotation.
On each saddle square $|a|,|b|\le {3}\rho$ use
\eqref{sharp:core-reduction}. Put $M={9}\rho^2/\varepsilon$.
The contribution of its first term to the $L^1$ norm is
\[
 4\varepsilon\int_0^M |D_0(H)|\log(M/H)\,dH
 \le {\EstC}\varepsilon(1+\log M)
\]
{for $M\ge1$, since} $D_0=G-\ell$ has at most logarithmic growth at
zero and decays as $O(H^{-2})$ at infinity. The next term contributes
$O(\rho\varepsilon)$, and the uniform error contributes
$O(\rho^4+\delta\rho^2\Lambda_\delta)$ by
\eqref{sharp:core-errors}. Since $\rho=\delta^{3/16}$, all these
terms satisfy \eqref{diag:scalar-l1}. Summing with the partition
weights proves the estimate.}

{For $k=(\sigma n,\tau n)$ with $n\ge1$ and $\sigma,\tau\in\{-1,1\}$,
\eqref{eq:QFourier} and \eqref{eq:phi} give}
\[
 \widehat{Q_0}_k=-\frac{\sigma\tau(-1)^n}{2n},\qquad
 \widehat\phi_k=\frac{\sigma\tau(-1)^n}{2n(2n^2-1)} .
\]
{The projection $P$ retains these modes, and $\widehat{\psi_0}_k=0$.}
The reconstruction \eqref{close:reconstruct} therefore gives
\[
 \frac{\widehat{\psi_\delta^a}_k}{\delta\widehat\phi_k}
 =\frac{1-2n^2}{1-(2-\gamma_\delta^a)n^2}
  \left(1+\frac{\widehat{q_\delta-Q_0}_k}{\widehat{Q_0}_k}\right).
\]
{Since} $\frac{1-2n^2}{1-(2-\gamma_\delta^a)n^2}-1=\frac{\gamma_\delta^a n^2}{(2-\gamma_\delta^a)n^2-1}$,
the first factor equals $1+O(|\gamma_\delta^a|)$ uniformly for
$n\ge1$. 
{For the second factor, \eqref{diag:scalar-l1} and
$|\widehat{Q_0}_k|=1/(2n)$ give}
\[
\left|
\frac{\widehat{q_\delta-Q_0}_k}{\widehat{Q_0}_k}
\right|
\le \frac{{\EstC}\varepsilon\Lambda_\delta}{1/(2n)}
=2{\EstC}n\varepsilon\Lambda_\delta.
\]
Finally \eqref{close:error} yields
\[
 |\widehat{\psi_\delta-\psi_\delta^a}_k|
 \le (1+2n^2)^{-3/2}\|\psi_\delta-\psi_\delta^a\|_{H^3}
 =o(\delta)n^{-3}
\]
uniformly for $n\ge1$. Since $|\widehat\phi_k|\ge(4n^3)^{-1}$,
{it follows that
$|\widehat{\psi_\delta-\psi_\delta^a}_k|/(\delta|\widehat\phi_k|)\to0$
uniformly in $n$. Combining the three estimates gives}
\[
\left|
\frac{\widehat{\psi_\delta}_k}{\delta\widehat\phi_k}-1
\right|
\le {\EstC}\left(
|\gamma_\delta^a|
+n\sqrt\delta\,\Lambda_\delta
+\frac{\|\psi_\delta-\psi_\delta^a\|_{H^3}}{\delta}
\right){.}
\]
{The hypothesis on $N_\delta$ now gives \eqref{diag:relative}.
The final assertion follows since $n^2/[2(2n^2-1)]\to1/4$ as $n\to\infty$.}
\end{proof}

\section{Completion in physical variables}\label{sec:physical}
Proposition~\ref{close:existence} gives an exact $H^3$ solution and the expansion \eqref{eq:main-expansion}. Proposition~\ref{sharp:parameter} yields $0<\gamma_\delta<1$ for small $\delta$, together with \eqref{eq:main-H3} and \eqref{eq:main-first}. Taking $\alpha_\delta=\sqrt{1-\gamma_\delta}$ and $\nu_\delta=\delta\alpha_\delta$ gives the parameter family in \eqref{eq:main-parameter}. {Proposition~\ref{sharp:sobolev-profile} gives the Sobolev limits. Theorem~\ref{app:theorem} gives the estimates for $R_\delta$ and the weak convergence of the normalized remainder.}

Fix one such $\delta$. Since $H^3(\T^2)\hookrightarrow W^{1,\infty}(\T^2)$ and $L_{\gamma_\delta}\psi_\delta\in H^1$, the Jacobian $J(\psi_\delta,L_{\gamma_\delta}\psi_\delta)$ belongs to $L^2$. By \eqref{eq:F}, the fourth-order elliptic operator $\delta L_{\gamma_\delta}^2$ therefore gives $\psi_\delta\in H^4$. More generally, if $m\ge4$ and $\psi_\delta\in H^m$, the Sobolev product estimate implies the Jacobian belongs to $H^{m-3}$, and elliptic regularity gives $\psi_\delta\in H^{m+1}$. {
Iteration proves smoothness for each fixed viscosity.
} The elliptic constants in this last argument may depend on $\delta$.
{

To prove spatial analyticity at this fixed $\delta$, set
$A_0=\sum_k (1+|k|)^3|\widehat\psi_{\delta,k}|<\infty$.
For $M\ge1$ and $\lambda\ge0$, set $A_M(\lambda)=\sum_k(1+|k|)^3e^{\lambda\min\{|k|,M\}}|\widehat\psi_{\delta,k}|$.
{The weight $w_M(k)=e^{\lambda\min\{|k|,M\}}$ satisfies
$w_M(p+q)\le w_M(p)w_M(q)$. Let $\widehat J_k$ denote the Fourier
coefficients of $J(\psi_\delta,L_{\gamma_\delta}\psi_\delta)$.
The two factors involve one and three derivatives, respectively, so
$|\widehat J_k|\le {\EstC}\sum_{p+q=k}|p|\,|\widehat\psi_{\delta,p}|\,
|q|^3|\widehat\psi_{\delta,q}|$. Summing with the weight $w_M$ gives}
\[
\begin{aligned}
\sum_k w_M(k)|\widehat J_k|
&\le {\EstC}
\left(\sum_p w_M(p)|p|\,|\widehat\psi_{\delta,p}|\right)
\left(\sum_q w_M(q)|q|^3|\widehat\psi_{\delta,q}|\right)\le {\EstC} A_M(\lambda)^2.
\end{aligned}
\]
{The forcing is supported on $|k|=1$. Thus, for $|k|>K\ge2$,
\eqref{eq:F} gives $\delta\ell_\delta(k)^2\widehat\psi_{\delta,k}
=-\widehat J_k$, where $\ell_\delta(k)=(1-\gamma_\delta)k_1^2+k_2^2$.
Since $\ell_\delta(k)\ge c|k|^2$,
$(1+|k|)^3/(\delta\ell_\delta(k)^2)\le {\EstC}/(\delta K)$ on these modes.}
{{In particular,}
$\sum_{|k|>K}(1+|k|)^3w_M(k)|\widehat\psi_{\delta,k}|
\le \frac{{\EstC}}{\delta K}\sum_{|k|>K}w_M(k)|\widehat J_k|
\le\frac{{\EstC}}{\delta K}A_M(\lambda)^2$.}
{Combining this with the bound on $|k|\le K$ yields}
\[
 A_M(\lambda)\le e^{\lambda K}A_0+
               \frac{{C_{\rm an}}}{\delta K}A_M(\lambda)^2 .
\]
{Here $C_{\rm an}$ is fixed independently of $K$, $M$ and $\lambda$.}
{Choose $K$ so large that $16{C_{\rm an}}A_0/(\delta K)<1$.
Then $e^{\lambda K}\le2$ for $0\le\lambda\le\lambda_*:=(\log2)/K$.
If $A_M(\lambda)=4A_0$ at any point in this interval, the preceding
inequality would give}
\[
\begin{aligned}
4A_0
&\le 2A_0+\frac{{C_{\rm an}}}{\delta K}(4A_0)^2=2A_0+\underbrace{\frac{16{C_{\rm an}}A_0}{\delta K}}_{<1}A_0
<3A_0,
\end{aligned}
\]
{a contradiction. Since $A_M$ is continuous and $A_M(0)=A_0$,
we have $A_M(\lambda)<4A_0$ throughout $[0,\lambda_*]$.}
{Taking $\lambda=\lambda_*$ and letting $M\to\infty$, we obtain
by monotone convergence}
\[
\sum_{k\in\mathbb Z^2}
(1+|k|)^3e^{\lambda_*|k|}
|\widehat\psi_{\delta,k}|
\le 4A_0<\infty.
\]
{The Fourier series therefore extends holomorphically to
$|\operatorname{Im}(x,y)|<\lambda_*$, proving spatial real analyticity.}
}
\begin{proof}[\textbf{Proof of the velocity expansion~\eqref{eq:velocity-expansion}}]
{Define} the stream function and
velocity in the physical variables by
\[
 \Psi_\delta(\xi,y)=\psi_\delta(\alpha_\delta\xi,y),
 \qquad
 u_\delta=(\partial_y\Psi_\delta,-\partial_\xi\Psi_\delta).
\]
The periods of $\Psi_\delta$ are $2\pi/\alpha_\delta$ in $\xi$ and
$2\pi$ in $y$. Since each component of $u_\delta$ is a derivative of
a periodic function, $u_\delta$ has zero mean. Equality of the mixed
derivatives gives $\operatorname{div}u_\delta=0$.

We now recover the pressure. Set
\[
 V_\delta=-\nu_\delta\Delta u_\delta
 +(u_\delta\cdot\nabla)u_\delta-\nu_\delta\sin y\,e_1,
\]
where all derivatives are taken in $(\xi,y)$. Writing
$x=\alpha_\delta\xi$ and using $\alpha_\delta^2=1-\gamma_\delta$,
we obtain
\[
 \omega_\delta:=\partial_\xi u_{\delta,2}-\partial_yu_{\delta,1}
 =-\Delta\Psi_\delta
 =-(L_{\gamma_\delta}\psi_\delta)(x,y).
\]
Since $u_\delta$ is divergence-free, the curl of its convection term
is $u_\delta\cdot\nabla\omega_\delta$. Thus the chain rule and
$\nu_\delta=\delta\alpha_\delta$ give
\[
 \begin{aligned}
 \operatorname{curl}V_\delta
 &= -\nu_\delta\Delta\omega_\delta
    +u_\delta\cdot\nabla\omega_\delta+\nu_\delta\cos y\\
 &=\alpha_\delta\bigl[
     \delta L_{\gamma_\delta}^2\psi_\delta
     +J(\psi_\delta,L_{\gamma_\delta}\psi_\delta)
     +\delta\cos y\bigr](x,y)
 =0
 \end{aligned}
\]
by \eqref{eq:F}.

The field $V_\delta$ also has zero mean. Indeed, the diffusion and
forcing terms integrate to zero over a period cell, and so does the
convection term because
$(u_\delta\cdot\nabla)u_\delta
=\operatorname{div}(u_\delta\otimes u_\delta)$.
A periodic curl-free field with zero mean is the gradient of a
periodic function. Hence there is a smooth periodic pressure
$\mathsf p_\delta$, uniquely determined by the normalization
$\int\mathsf p_\delta=0$ over the period cell, such that
$V_\delta=-\nabla\mathsf p_\delta$. This proves \eqref{eq:physical}.

\TrimText{{In physical coordinates the vorticity
$\omega_\delta=\partial_\xi(u_\delta)_2-\partial_y(u_\delta)_1$ satisfies
$-\Delta_{\xi,y}\omega_\delta+
(u_\delta/\nu_\delta)\cdot\nabla_{\xi,y}\omega_\delta=-\cos y$.
For this stationary drift--diffusion equation on a fixed flat
two-dimensional torus, the deterministic estimate of Glatt-Holtz,
{\v S}ver\'ak and Vicol \cite[Theorem~5.1]{GlattHoltzSverakVicol2015}
gives a logarithmic modulus of continuity independent of the size of the
divergence-free drift. This estimate concerns the physical vorticity
$\omega_\delta$ before subtraction and rescaling.}}

Finally, \eqref{sharp:physical-law} gives the stated aspect-ratio law.
Pulling the velocity back to the fixed torus, we obtain
\[
 \bar u_\delta(x,y)
 :=u_\delta(x/\alpha_\delta,y)
 =\bigl(\partial_y\psi_\delta,-\alpha_\delta\partial_x\psi_\delta\bigr).
\]
Since $\|\psi_\delta\|_{H^2}$ is uniformly bounded and
$1-\alpha_\delta=O(\delta^{3/2})$, replacing $\alpha_\delta$ by $1$
in the second component produces an $O(\delta^{3/2})$ error in $H^1$.
Differentiating \eqref{eq:main-expansion} therefore gives
\[
 \bar u_\delta
 =\bar u_0+\delta(\partial_y\phi,-\partial_x\phi)+o_{H^1}(\delta),
 \qquad
 \bar u_0=\bigl(\tfrac12\sin y,-\tfrac12\sin x\bigr).
\]
Since $\delta-\nu_\delta=\delta(1-\alpha_\delta)=O(\delta^{5/2})$
and $\nu_\delta/\delta\to1$, the same expansion holds with $\nu_\delta$
in place of $\delta$. This proves \eqref{eq:velocity-expansion}.

\TrimText{{For the pressure, impose the zero-mean normalization and set
$P_\delta(x,y)=\mathsf p_\delta(x/\alpha_\delta,y)$.
Taking the divergence of the momentum equation and pulling it back
to the fixed torus gives, for each $k=(k_x,k_y)\ne0$,
\[
 \widehat P_\delta(k)
 =-\sum_{i,j=1}^2
   \frac{k_i^{(\alpha_\delta)}k_j^{(\alpha_\delta)}}
        {|k^{(\alpha_\delta)}|^2}
   \widehat{\bar u_{\delta,i}\bar u_{\delta,j}}(k),
 \qquad k^{(\alpha)}=(\alpha k_x,k_y).
\]
The convergence $\bar u_\delta\to \bar u_0$ in $H^1$ and the embedding
$H^1(\mathbb T^2)\hookrightarrow L^4(\mathbb T^2)$ imply that
$\bar u_{\delta,i}\bar u_{\delta,j}\to \bar u_{0,i}\bar u_{0,j}$ in $L^2$.
The multiplier symbols depend smoothly on $\alpha$ and on the direction
$k/|k|$, so they converge uniformly over $k\ne0$ as $\alpha_\delta\to1$.
Parseval's identity therefore gives $P_\delta\to P_0$ in $L^2$.
Finally, substituting $\bar u_0$ into the steady Euler equation gives
\[
 \nabla P_0=-(\bar u_0\cdot\nabla)\bar u_0
 =\tfrac14(\sin x\cos y,\cos x\sin y).
\]
The zero-mean normalization thus yields
$P_0=-\tfrac14\cos x\cos y$.}}
\end{proof}

\section{The frozen transport equation and its two response scales}
\label{jl:section-main}
To construct the family in Theorem~\ref{fold:main}, we first freeze
the transport field and examine how the response to the forcing
$\sin x\sin y/4$ depends on the detuning $\mu$ between the two first
cosine coefficients.
The odd--odd component carries the logarithmic profile $Q_0$,
while detuning produces an even--even component whose leading profile
is constant along the regular streamlines of $H$. {These components
reveal two distinct scales. A moment of the rescaled even--even
component detects detuning already at $|\mu|\approx\delta$
(Proposition~\ref{jl:allpaths}), whereas the leading response in
the forced mode changes at $|\mu|\approx\delta^{3/4}$.}

{In Section~\ref{jn:section-main} we use these estimates to solve the
nonlinear equation for the high modes and then impose the two remaining
first-harmonic equations. This gives the selection law
$1-\alpha^2=\kappa\delta^{3/2}+8\Gamma\mu^2+o_Z(\delta^{3/2})$
for $|\mu|\le Z\delta^{3/4}$ and yields two steady flows with opposite
detunings at the same viscosity and aspect ratio in the range stated
in Theorem~\ref{jm:family}. Section~\ref{sec:detuning} identifies the
fixed-$Y$ solutions constructed earlier within this family and shows
that they share the first correction $\delta\phi$ with the solutions
on the curve $\mu=0$. We also compute the third-derivative energy
that remains throughout the family after the leading response to
detuning is subtracted.}

\subsection{Compressed transport and its forced direction}
\label{jl:section}

Throughout Sections~\ref{jl:section-main}--\ref{sec:detuning} and Appendix~\ref{jc:section},
$PH^s$ denotes $PE^s$, the real, centrally even high-mode space.
This space splits as $U\oplus V$. The Fourier modes in $U$ are
$\sin(mx)\sin(ny)$ for $m,n\ge1$, and those in $V$ are
$\cos(mx)\cos(ny)$ for $m,n\ge0$ with $m^2+n^2\ge2$.
The decomposition into odd--odd and even--even components extends to
negative orders by duality. Put $t=\sqrt\delta$, $H=\psi_0$,
$\mathcal C=(X-Y)/2=-F_0$ and $g=\sin x\sin y/4$. Use
$\mathsf{S}=(1+\Delta)^{-1}P$, $B=-\Delta^2\mathsf{S}$, $K=J(H,\cdot)$ and
$T_\mu=PJ(H+\mu {\mathcal C},\cdot)P$. If $\lambda=|k|^2\ge2$, the Fourier symbol
of $B$ is
\[
 b_\lambda=\frac{\lambda^2}{\lambda-1}
           =\lambda+1+(\lambda-1)^{-1},\qquad
 \lambda\le b_\lambda\le2\lambda.
\]
{Since $T_\mu$ is skew-symmetric, the bounded bilinear form
$a(w,z)=t^2\langle B^{1/2}w,B^{1/2}z\rangle-\langle T_\mu w,z\rangle$
on $PH^1$ satisfies $a(w,w)\ge ct^2\|w\|_{H^1}^2$.
The Lax--Milgram theorem therefore gives an inverse for
$T_\mu-t^2B:PH^1\to PH^{-1}$ with norm at most ${\EstC}t^{-2}$.
Elliptic regularity gives smooth solutions for smooth data. Define}
\[
 q_{t,\mu}=(T_\mu-t^2B)^{-1}g=u_{t,\mu}+v_{t,\mu},\qquad
 u_{t,\mu}\in U,\quad v_{t,\mu}\in V,\quad
 d_t(\mu)=-8\langle g,q_{t,\mu}\rangle .
\]
{Testing the equation with $q_{t,\mu}$ gives}
$t^2\|B^{1/2}q_{t,\mu}\|_2^2=d_t(\mu)/8$.

Let $D=PK|_U$, ${\mathsf N}=PJ({\mathcal C},\cdot)|_U$, $A_0=B^{-1/2}D$ and
${\mathsf R}=B^{-1/2}{\mathsf N}${. Then $PJ(H+\mu {\mathcal C},w)=(D+\mu {\mathsf N})w$ for $w\in U$.} Both $A_0$ and ${\mathsf R}$ act boundedly from ${U\cap L^2}$
to ${V\cap L^2}$ by the divergence form of transport. {Indeed, 
$J(h,w)=\partial_y(h_xw)-\partial_x(h_yw).$ Since \(h\) is smooth, it follows that
$\|J(h,w)\|_{H^{-1}}\le {\EstC}_h\|w\|_2~\text{for every }w\in L^2.$
Moreover, the Fourier multiplier of \(B^{-1/2}\) satisfies \(b_\lambda^{-1/2}\approx\lambda^{-1/2}\) for \(\lambda\ge2\), so
\(B^{-1/2}\) maps \(PH^{-1}\) boundedly into \(PL^2\). Applying these estimates with \(h=H\) and \(h={\mathcal C}\) yields
$\|A_0w\|_2+\|{\mathsf R}w\|_2\le {\EstC}\|w\|_2~\text{for all }w\in U\cap L^2.$}

{Set $E(w)=\|B^{1/2}w\|_2^2$ and ${\mathsf L}=D+\mu {\mathsf N}$. Writing
$u=u_{t,\mu}$ and $v=v_{t,\mu}$, we obtain}
\[
\begin{cases}
-{\mathsf L}^*v-t^2Bu=g,\\[2mm]
{\mathsf L}u-t^2Bv=0.
\end{cases}
\]
Eliminating \(v\) from the system gives
$\bigl(t^2B+t^{-2}{\mathsf L}^*B^{-1}{\mathsf L}\bigr)u=-g.$
Introduce the positive quadratic form
\[
 \mathcal D_{t,\mu}(w)=t^2E(w)+t^{-2}\|(A_0+\mu {\mathsf R})w\|_2^2 .
\]
For $z\in PH^1$ in the first estimate and $z\in U\cap H^1$ in the second, we have
\begin{equation}\label{jl:blocks-1}
E(z)\approx\|z\|_{H^1}^2,\qquad
\|A_0z\|_2=\|B^{-1/2}Dz\|_2\approx\|Dz\|_{H^{-1}}.
\end{equation}
Write $w_{11}=\langle w,2\sin x\sin y\rangle$, so that
$\langle g,w\rangle=w_{11}/8$. \TrimText{{Eliminating the $V$ block of the
resolvent gives the positive Schur operator associated with
$\mathcal D_{t,\mu}$ on $U\cap H^1$. Its equation for $u_{t,\mu}$
has right-hand side $-g$.}} Consequently the constrained minimum
$m_t(\mu)={\min_{w\in U\cap H^1,\,w_{11}=-1}}\mathcal D_{t,\mu}(w)$ is attained
at a unique $w=w_{t,\mu}$, and
\begin{equation}\label{jl:blocks}
 d_t(\mu)=\frac1{8m_t(\mu)},\quad
 u_{t,\mu}=d_t(\mu)w,\quad
 v_{t,\mu}=d_t(\mu)t^{-2}B^{-1}(D+\mu {\mathsf N})w.
\end{equation}
Indeed $\frac{d_t(\mu)}8=\langle g,(-u_{t,\mu})\rangle
=\sup_{z\ne0}|\langle g,z\rangle|^2/\mathcal D_{t,\mu}(z)
=1/(64m_t(\mu))$. The saddle moment computed in Section~\ref{sec:sharp}
also determines the leading transfer coefficient on the square torus.
Indeed, Proposition~\ref{jc:capacity} gives
\begin{equation}\label{jl:square-cap}
 m_t(0)/t\longrightarrow J_\infty,\qquad
 J_\infty=\frac4\pi\int_0^\infty\sech^2(p^2)\,\dd p
         =\frac{\kappa}{8}.
\end{equation}
The forcing \(g=\tfrac14\sin x\sin y\) is a multiple of the single sine--sine basis vector $e_{11}$.
Set $\ell=-Q_0$, where $Q_0$ is defined in
\eqref{eq:Q0}. In the orthonormal basis $e_{mn}=2\sin(mx)\sin(ny)$,
$\ell=\sum_{n\ge1}(-1)^{n-1}e_{nn}/n$, $\ell_{11}=1$ and
$K\ell=-{\mathcal C}$ in distributions.

\TrimText{We estimate perturbations \(z\in U\cap H^1\) with \(z_{11}=0\), which preserve the constraint \(w_{11}=-1\), and the solution \(q_{t,0}=(T_0-t^2B)^{-1}g\) of the frozen equation when the two first cosine coefficients are equal (\(\mu=0\)). The constants in these estimates can be chosen uniformly for all \(0<t<t_0\), for some fixed \(t_0>0\).}
\begin{lemma}\label{jl:tangent}
For $z\in H^1\cap U$ with $z_{11}=0$,
\[
 \mathcal D_{t,0}(z)\ge c\bigl(t^2 E(z)+\|z\|_2^2/\log(2/t)\bigr).
\]
At \(\mu=0\), the constrained minimizer \(w_{t,0}\) and the solution \(q_{t,0}\) of \((T_0-t^2B)q_{t,0}=g\) satisfy the following estimate.
\[
 \|w_{t,0}+\ell\|_2+
 \|t q_{t,0}+t d_t(0)\ell\|_2\le {\EstC}\sqrt{t\log(2/t)}.
\]
For $f\in U\cap L^2$, one has
\[
 \|(T_0-t^2 B)^{-1}f\|_{H^1}
 \le {\EstC}\bigl(t^{-3/2}|\langle f,\ell\rangle|
        +t^{-1}\sqrt{\log(2/t)}\|f\|_2\bigr).
\]
\end{lemma}
\begin{proof}
{For $z\in U\cap H^1$, the high-mode part of $Kz$ is $Dz$.
Since $KH=0$ and $K{\mathcal C}=2g$, testing $Kz$ against $H$ and ${\mathcal C}$
gives $Kz=Dz-z_{11}{\mathcal C}$.}
For \(0<e<1/10\), let \(F_e(s)\) equal \(\log e\) when \(|\tan(s/2)|\le e\), \(\log|\tan(s/2)|\) when \(e<|\tan(s/2)|<1/e\), and \(\log(1/e)\) when \(|\tan(s/2)|\ge 1/e\). 

{On each rectangle bounded by the lines $x\in\pi\Z$ and $y\in\pi\Z$, set
$a_e=\operatorname{sgn}(\sin x\sin y)[F_e(y)-F_e(x)]$.
Let $\chi_e$ be the indicator of $\{s:e<|\tan(s/2)|<1/e\}$.
Since $F'_e(s)=\chi_e(s)/\sin s$ almost everywhere, we have
\[
 Ka_e=\tfrac12\left(
 \chi_e(y)\left|\frac{\sin x}{\sin y}\right|+
 \chi_e(x)\left|\frac{\sin y}{\sin x}\right|\right)\ge0
\]
in the interior of each rectangle. Outside the strips
${S_e=}\{\min(\operatorname{dist}(x,\pi\Z),\operatorname{dist}(y,\pi\Z))\le 2e\}$,
both indicators equal one, so $Ka_e\ge1$ by the arithmetic--geometric
mean inequality.

The trace of $z$ vanishes on each boundary line by oddness.
Hardy's inequality gives
$\|z/\sin x\|_2+\|z/\sin y\|_2\le {C}\|z\|_{H^1}$.
Together with $\|a_e\|_\infty\le2\log(1/e)$ this implies
$\|a_ez\|_{H^1}\le {C}\log(2/e)\|z\|_{H^1}$.
Integrating from the zero traces gives
${\int_{S_e}} |z|^2\dd A\le {C}e^2\|z\|_{H^1}^2$.
Integration by parts on each rectangle yields
\[
 \int_{\T^2}(Ka_e)z^2\dd A
 =-2\langle Dz,a_ez\rangle+2z_{11}\langle {\mathcal C},a_ez\rangle .
\]
The zero traces remove the boundary terms. {The bound $|F_e(s)|\le|\log|\tan(s/2)||$ gives $\|a_e\|_2\le C$ uniformly in $e$, since the logarithmic singularities are square integrable.} Using the strip estimate
and $\|{\mathcal C}a_e\|_2\le {C}$, we obtain}
\begin{equation}\label{jl:odd-test}
 \|z\|_2^2\le {C}|z_{11}|\|z\|_2+
 {C}\log(2/e)\|Dz\|_{H^{-1}}\|z\|_{H^1}+{C}e^2\|z\|_{H^1}^2 .
\end{equation}
{By \eqref{jl:blocks-1},
$\|Dz\|_{H^{-1}}\|z\|_{H^1}
\le {\EstC}(t^{-1}\|A_0z\|_2)(tE(z)^{1/2})
\le {\EstC}\mathcal D_{t,0}(z)$.
Taking $e=t$ and $z_{11}=0$ in \eqref{jl:odd-test} proves the first claim.}

{A similar Fourier cutoff was used by Novikov and Papanicolaou
\cite[Appendix~A]{NovikovPapanicolaou2001} to obtain a lower bound
for the eddy viscosity of closed cellular flows.}
{For an integer $M\ge2$, put $\alpha_n=\min(1,(2-n/M)_+)$ and
$\ell_M=\sum_{n\ge1}\alpha_n(-1)^{n-1}e_{nn}/n$. Then}
\[
 (\ell_M)_{11}=1,\quad \|\ell_M\|_{H^1}\le {\EstC}\sqrt M,\quad
 \|A_0\ell_M\|_2\le {\EstC}M^{-3/2},\quad
 \|\ell_M-\ell\|_2\le {\EstC}M^{-1/2}.
\]
{For the third estimate, write $c_j(s)=\cos(js)$. Direct differentiation gives
\[
\begin{aligned}
 K e_{nn}=\tfrac n2\big[&
 (c_{n-1}(x)-c_{n+1}(x))c_n(y)\\
 &-c_n(x)(c_{n-1}(y)-c_{n+1}(y))\big].
\end{aligned}
\]
The terms with indices $n$ and $n+1$ contribute with opposite signs
to the same pair of modes. Thus $PK\ell_M$ has coefficients of magnitude
$|\alpha_n-\alpha_{n+1}|/4$ in the normalized basis
$2c_n(x)c_{n+1}(y)$ and $2c_{n+1}(x)c_n(y)$, and no others.
These coefficients vanish unless $M\le n<2M$. 
{On this range $|\alpha_n-\alpha_{n+1}|=1/M$, and the squared $H^{-1}$ weight of each mode is at most $M^{-2}$. Hence by \eqref{jl:blocks-1},}
\[
 \|A_0\ell_M\|_2^2\le {\EstC}\|PK\ell_M\|_{H^{-1}}^2
 \le {\EstC}M^{-2}{\sum_{M\le n<2M}M^{-2}}\le {\EstC}M^{-3}.
\]
Since $K\ell_M=PK\ell_M-{\mathcal C}$ and $\ell_M\to\ell$ in $L^2$,
we recover $K\ell=-{\mathcal C}$ in $H^{-1}$.}

We shall use the same estimate with detuning. {Fix $M_0>0$. If $w_{11}=-1$,}
$|\mu|\le Zt^{3/2}$ and $\mathcal D_{t,\mu}(w)\le {M_0} t$, then
\[
 \|w\|_{H^1}\le {\EstC}t^{-1/2},~~
 \|A_0w\|_2\le \|(A_0+\mu {\mathsf R})w\|_2+|\mu|\|{\mathsf R}w\|_2
\le  {\EstC}t^{3/2}(1+\|w\|_2).
\] Here the constants may depend on $ {M_0}$ and $Z$.
Apply \eqref{jl:odd-test} with $e=t$ to $z=w+\ell_M$,
{$M=\lceil t^{-1}\rceil$. Then $z_{11}=0$,
$\|z\|_{H^1}\le {\EstC}t^{-1/2}$ and
$\|Dz\|_{H^{-1}}\le {\EstC}\|A_0z\|_2\le {\EstC}t^{3/2}(1+\|z\|_2)$.
Thus $\|z\|_2^2\le {\EstC}t\log(2/t)(1+\|z\|_2)$.
Solving this inequality and using $\|\ell_M-\ell\|_2\le {\EstC}\sqrt t$ gives}
\begin{equation}\label{jl:trace}
 \|w+\ell\|_2\le {\EstC}_{{M_0},Z}\sqrt{t\log(2/t)}.
\end{equation}
{In particular, \eqref{jl:square-cap} allows us to take $w=w_{t,0}$.}

{To estimate the even--even component at $\mu=0$, set
$z=t v_{t,0}$, $x_0=\|z\|_2$ and $y_0=\|z\|_{H^1}$.
By \eqref{jl:blocks} and \eqref{jl:square-cap},
$t^2E(q_{t,0})=d_t(0)/8\approx t^{-1}$. Hence
$\|tq_{t,0}\|_{H^1}\le {\EstC}t^{-1/2}$, and in particular $y_0\le {\EstC}t^{-1/2}$.
Interchanging $x$ and $y$ preserves the minimization problem at $\mu=0$,
so uniqueness gives $w_{t,0}(y,x)=w_{t,0}(x,y)$. Since $D$ changes
sign under this interchange, \eqref{jl:blocks} gives $z(y,x)=-z(x,y)$.
On the covering torus with $\xi=(x+y)/2$ and $\eta=(x-y)/2$, this
antisymmetry and central evenness make $z$ odd in each variable.
Here $K=(\cos\xi\sin\eta\,\partial_\xi-
\sin\xi\cos\eta\,\partial_\eta)/2$. Use the multiplier}
$a(\xi,\eta)=\operatorname{sgn}(\sin\xi\sin\eta)
[\widetilde F_e(\xi)-\widetilde F_e(\eta)]$, 
{where $\widetilde F_e(s)$ is $\log|\tan s|$ truncated to
$[\log e,\log(1/e)]$ and extended by continuity at the zeros and poles of $\tan s$.}
{Set $\theta_e=\arctan e$. In each coordinate, taken modulo $\pi$, let
\[
 I_e=(\theta_e,\tfrac\pi2-\theta_e)
       \cup(\tfrac\pi2+\theta_e,\pi-\theta_e),\qquad
 G_e=I_e\times I_e,\qquad S_e=\T^2\setminus G_e .
\]
Thus $S_e$ consists of strips about the zeros of the sines and cosines.
Inside the rectangles bounded by the sine zeros,
\[
 Ka=\tfrac12\left(
 \mathbf1_{I_e}(\xi)\left|\frac{\sin\eta}{\sin\xi}\right|+
 \mathbf1_{I_e}(\eta)\left|\frac{\sin\xi}{\sin\eta}\right|
 \right)\ge0
\]
almost everywhere, and $Ka\ge1$ on $G_e$.

For $0<\xi<\pi/4$, the trace $z(0,\eta)=0$ and Hardy's
inequality give
\[
 \int_0^{\pi/4}|z\,\partial_\xi a|^2\dd\xi
 \le {\EstC}\int_0^{\pi/4}\frac{|z|^2}{\xi^2}\dd\xi
 \le {\EstC}\int_0^{\pi/4}|\partial_\xi z|^2\dd\xi .
\]
For $3\pi/4<\xi<\pi$ we use the trace at $\pi$ and the distance
$\pi-\xi$. On $[\pi/4,3\pi/4]$, the truncation gives
$|\widetilde F'_e(\xi)|\le 2/e$ almost everywhere.
The same estimates hold in $\eta$. Since $\|a\|_\infty\le2\log(1/e)$,
the product rule gives}
\begin{equation}\label{lem8.1}
\|az\|_{H^1}\le \|az\|_2+\|a\nabla z\|_2+\|z\nabla a\|_2
\le {\EstC}\bigl(\log(2/e)y_0+e^{-1}x_0\bigr).
\end{equation}
Each strip \(S\) satisfies \(\int_S |z|^2\,\mathrm dA\le {\EstC}e\,x_0(x_0+y_0)\). {To see this, consider the vertical strip
\[
S=\bigl[\pi/2-\arctan e,\,\pi/2+\arctan e\bigr]\times(0,\pi).
\]
For almost every \(\eta\), apply the one-dimensional trace inequality
\[
\|\varphi\|_{L^\infty(0,\pi)}^2
\le {\EstC}\|\varphi\|_{L^2(0,\pi)}
\bigl(\|\varphi\|_{L^2(0,\pi)}+\|\varphi'\|_{L^2(0,\pi)}\bigr)
\]
to \(\varphi(\xi)=z(\xi,\eta)\). Multiplying by the strip width \(2\arctan e\le 2e\), integrating in \(\eta\), and applying Cauchy–Schwarz gives
\[
\int_S |z|^2\,\mathrm dA
\le {\EstC}e\,\|z\|_2\bigl(\|z\|_2+\|\partial_\xi z\|_2\bigr)
\le {\EstC}e\,x_0(x_0+y_0).
\]
The same argument applies to every vertical strip and, with \(\xi\) and \(\eta\) interchanged, to every horizontal strip.}
{Since truncation decreases $|\log|\tan s||$, we have $\|a\|_2\le {\EstC}$.
If $Kz=f+r$, integration by parts as above, the strip estimate
and \eqref{lem8.1} give}
\begin{align*}
 x_0^2&=\int_{G_e}z^2\,\mathrm dA+\int_{S_e}z^2\,\mathrm dA\\
&\le \int_{\mathbb T^2}(Ka)z^2\,\mathrm dA
  +{\EstC}e\,x_0(x_0+y_0)=-2\langle f,az\rangle-2\langle r,az\rangle+{\EstC}e\,x_0(x_0+y_0)\\&
 \leq {\EstC}\|f\|_\infty x_0+{\EstC}\|r\|_{H^{-1}}\bigl(\log(2/e)y_0+e^{-1}x_0\bigr)
 +{\EstC}e x_0(x_0+y_0).
\end{align*}
{The odd--odd equation gives $f=tg$ and $r=t^2B(tu_{t,0})$.
The energy bound for the full solution yields
$\|r\|_{H^{-1}}\le {\EstC}t^2\|tq_{t,0}\|_{H^1}\le {\EstC}t^{3/2}$.
Taking $e=t$ and absorbing the terms in $x_0$ gives
$x_0\le {\EstC}\sqrt{t\log(2/t)}$.
Since $tq_{t,0}+td_t(0)\ell=td_t(0)(w_{t,0}+\ell)+tv_{t,0}$,
the second claim follows from \eqref{jl:trace} and $td_t(0)=O(1)$.}

{Finally, let $q_f=(T_0-t^2B)^{-1}f=u_f+v_f$ for $f\in U\cap L^2$.
Write $u_f=aw_{t,0}+z$, where $a=-(u_f)_{11}$, so $z_{11}=0$.
Let $\mathfrak d$ be the symmetric bilinear form associated with
$\mathcal D_{t,0}$. Since $w_{t,0}+\varepsilon z$ preserves the
constraint, minimality gives
$2\mathfrak d(w_{t,0},z)=
\left.\frac{\mathrm d}{\mathrm d\varepsilon}
\mathcal D_{t,0}(w_{t,0}+\varepsilon z)\right|_{\varepsilon=0}=0$.}
 Testing the Schur equation against $z$ and using the
form-orthogonality of $w_{t,0}$ and $z$, we obtain
$ \mathcal D_{t,0}(z) =-\langle f,z\rangle\le \|f\|_2\|z\|_2.$
Since $z_{11}=0$, the first estimate of this lemma gives
$ \|z\|_2\le {\EstC}\sqrt{\log(2/t)}\mathcal D_{t,0}(z)^{1/2}.$
Combining these two inequalities yields
$\mathcal D_{t,0}(z)\le {\EstC}\log(2/t)\|f\|_2^2.$
{Testing the same equation against $w_{t,0}$ gives}
{$a=-\langle f,w_{t,0}\rangle/m_t(0)$. Since
$v_f=t^{-2}B^{-1}Du_f$, we have $t^2E(v_f)=t^{-2}\|A_0u_f\|_2^2$.
Orthogonality of the two parity components and the preceding
decomposition therefore give
\[
\begin{aligned}
 t^2E(q_f)&=t^2E(u_f)+t^2E(v_f)=\mathcal D_{t,0}(u_f)\\
 &=\frac{|\langle f,w_{t,0}\rangle|^2}{m_t(0)}+\mathcal D_{t,0}(z)\\
 &\le {\EstC}\bigl(t^{-1}|\langle f,w_{t,0}\rangle|^2
            +\log(2/t)\|f\|_2^2\bigr).
\end{aligned}
\]
By \eqref{jl:blocks-1}, $E(q_f)\approx\|q_f\|_{H^1}^2$.
Taking square roots and using
$|\langle f,w_{t,0}\rangle|\le|\langle f,\ell\rangle|
+{\EstC}\sqrt{t\log(2/t)}\,\|f\|_2$ from \eqref{jl:trace}
proves the last assertion.}
\end{proof}

\subsection{The streamline projection and the two frozen components}\label{8.2}

Freidlin and Wentzell \cite{FreidlinWentzell1993} obtained diffusion
on a graph by averaging small random perturbations of Hamiltonian motion.
The points of the graph represent connected components of level sets.
For a prescribed cellular velocity, Iyer, Komorowski, Novikov and Ryzhik
\cite{IyerKomorowskiNovikovRyzhik2014} quantified the transition between
averaging along streamlines and homogenization across many cells.

Equip $\mathcal G_H=\{v\in V\cap H^1:Kv=0\}$ with the inner product
$(v,w)_{\mathcal G_H}=\langle B^{1/2}v,B^{1/2}w\rangle$.
{We describe its energy
because the order-zero and nonlocal parts of $B$ ($B=-\Delta+\underbrace{I}_{\text{order zero}}+\underbrace{(-\Delta-1)^{-1}}_{\text{nonlocal}}$) affect the coefficient
of detuning. Set
\[
 \varrho(h)=\langle\delta_{\rm D}(H-h)\rangle,\qquad
 a(h)=\langle |\nabla H|^2\delta_{\rm D}(H-h)\rangle ,
\]
where $\delta_{\rm D}$ is the Dirac distribution. {For regular values $h$, the coarea formula gives}
$\varrho(h)=\frac1{4\pi^2}\int_{\Sigma_h}\frac1{|\nabla H|}\,d\sigma,~~~a(h)=\frac1{4\pi^2}\int_{\Sigma_h}|\nabla H|\,d\sigma,$ where 
$\Sigma_h=\{(x,y):H(x,y)=h\}$.}
{For $0<|h|<1$, the level set $\{H=h\}$ is connected.
It follows that each $v\in{\mathcal G_H}$ is of the form $F(H)$ almost
everywhere.} {{{Indeed, in local coordinates $(h,\tau)$,
$h$ labels the streamline and $\tau$ is time along the flow of $K$.
Writing $v(x,y)=\widetilde v(h,\tau)$ gives
$\partial_\tau\widetilde v=Kv=0$ in distributions.}
The coarea formula now yields}
\begin{align}\label{coa1}
 \|B^{1/2}F(H)\|_2^2&=\|\nabla F(H)\|_2^2+\|F(H)\|_2^2
+\langle F(H),(-\Delta-1)^{-1}F(H)\rangle\nonumber\\
&=\int_{-1}^1(a|F'|^2+\varrho |F|^2)\,\dd h
       +\langle F(H),(-\Delta-1)^{-1}F(H)\rangle,\nonumber\\
\|F(H)\|_{H^1(\mathbb T^2)}^2&=\int_{-1}^1\left(a(h)|F'(h)|^2+\varrho(h)|F(h)|^2\right)\,dh.
\end{align}
The inverse (i.e., nonlocal part) in this formula acts on high modes. The product
$H=-\cos((x+y)/2)\cos((x-y)/2)$ gives
\[
 \varrho(h)=\frac2{\pi^2}\int_0^{\pi/2}
    \frac{\dd\theta}{\sqrt{1-(1-h^2)\sin^2\theta}},
 \qquad a(h)=\int_{|h|}^1 s\varrho(s)\,\dd s .
\]
The density follows by multiplying two independent arcsine variables
on the covering torus. The second identity follows by integrating
$\operatorname{div}(G(H)\nabla H)$ and using $\Delta H=-H$.
In particular $a\approx1$ near zero and $a\approx1-|h|$ at the
endpoints. {Since $F(H)\in H^1(\T^2)$,} the traces of $F$ from both sides of zero agree across
every regular segment of the separatrix, i.e., 
$F(0^-)=F(0^+)$. At the endpoints \(h=\pm1\), a finite
energy graph has no imposed boundary value. {We show that smooth
functions of $H$ in ${\mathcal G_H}$ are dense in ${\mathcal G_H}$ for the $H^1$ norm.
Near $h=1$, set $f(s)=F(1-s)$ and replace $f$ by $f(e)$ on $(0,e)$.
Weighted Cauchy--Schwarz and integration give
\[
 \int_0^e|f(s)-f(e)|^2\dd s\le e\int_0^e s|f'(s)|^2\dd s .
\]
Since $\varrho$ is bounded near $1$ and $a(1-s)\approx s$, the change
tends to zero in the norm in \eqref{coa1}. Repeat the construction
at $h=-1$ and mollify the resulting function of $h$, extended
constantly past the endpoints. For each fixed $e$, this gives convergence
in $H^1(-1,1)$ and hence uniformly. As $a$ is bounded and $\varrho$
is integrable, \eqref{coa1} gives convergence in $H^1(\T^2)$.
Finally apply $P$. By exchange symmetry and evenness in both
coordinates, $P$ removes only the mean and the $H$ component, so the
approximants remain functions of $H$.}} {For odd $F$, take the odd parts of the approximants in $h$. Translation by $(\pi,\pi)$ reverses $H$, preserves the $H^1$ norm and commutes with $P$.}

\begin{lemma}\label{jl:graph}
There is a unique $\chi_{\rm g}\in{\mathcal G_H}$ satisfying
\[
 \langle B^{1/2}\chi_{\rm g},B^{1/2}v\rangle
 =\langle {\mathsf N}\ell,v\rangle
 =-\langle J(\mathcal C,Q_0),v\rangle\qquad(v\in{\mathcal G_H}).
\]
{Under the translation $(x,y)\mapsto(x+\pi,y+\pi)$, $\chi_{\rm g}$
changes sign. Its energy $\Gamma=\|B^{1/2}\chi_{\rm g}\|_2^2$ satisfies
$8/109\le\Gamma\le\pi^2/12$. Let $U_a\subset U$ and $V_s\subset V$
consist of the functions that are antisymmetric and symmetric,
respectively, under interchange of $x$ and $y$.
Let $\mathcal P$ be the orthogonal projection in $V_s$ onto
$\overline{A_0(H^1\cap U_a)}^{\,\perp}$, with closure taken in $L^2$. Then}
\[
 \mathcal P {\mathsf R}\ell=B^{1/2}\chi_{\rm g},\qquad
 \inf_{z\in H^1\cap U_a}\|A_0z-{\mathsf R}\ell\|_2^2=\Gamma .
\]
\end{lemma}
\begin{proof}
{The divergence form of $J({\mathcal C},\ell)$ and $\|\ell\|_2^2=\pi^2/6$ give
$|\langle {\mathsf N}\ell,v\rangle|\le\|\ell\nabla {\mathcal C}\|_2\|\nabla v\|_2
\le(\pi/\sqrt{12})\|B^{1/2}v\|_2$.
The Riesz representation theorem on the closed subspace ${\mathcal G_H}$
gives existence, uniqueness and the upper bound for $\Gamma$.
The translation $\mathcal T v(x,y)=v(x+\pi,y+\pi)$ preserves ${\mathcal G_H}$,
commutes with $B$ and fixes $\ell$. Since
$\mathcal T J({\mathcal C},v)=-J({\mathcal C},\mathcal T v)$, uniqueness gives
$\mathcal T\chi_{\rm g}=-\chi_{\rm g}$.
For a smooth odd function $F$, integration by parts in distributions gives}
\begin{equation}\label{jl:graph-source}
 \langle {\mathsf N}\ell,PF(H)\rangle
 =\langle {\mathcal C}^2 F'(H)\rangle-\langle HF(H)\rangle .
\end{equation}
Indeed $K({\mathcal C}\ell)=2g\ell-{\mathcal C}^2$. Testing against the invariant $F'(H)$ (i.e., $K(F'(H))=0$)
and integrating the Jacobian by parts gives
\[
 \langle J({\mathcal C},\ell),F(H)\rangle
 =2\langle g\ell,F'(H)\rangle=\langle {\mathcal C}^2,F'(H)\rangle .
\]
{By symmetry, the only possible low-mode component of $F(H)$ is
a multiple of $H$. Thus $PF(H)=F(H)-4\langle HF(H)\rangle H$.
Since $\langle J({\mathcal C},\ell),H\rangle=2\langle g,\ell\rangle=1/4$,
this proves \eqref{jl:graph-source}.}
\TrimText{{{For $PF(H)=F(H)$ and $F$ odd, the same pairing equals
$\int_{-1}^1a(h)F(h)\,\dd h/h$.
Indeed, in the coordinates of \eqref{eq:ps}, the distributional identity
$\cos p\,\partial_p\log|\cos p|=-\sin p$ and its analogue in $s$ give
$H J({\mathcal C},\ell)=|\nabla H|^2$. For smooth odd $F$ we can test this
identity against $F(H)/H$ and apply the coarea formula.
The integral representation extends by density to odd finite-energy profiles satisfying
$P F(H) = F(H)$.
The common trace at zero vanishes, so
$|F(h)|\le |h|^{1/2}\|F'\|_{L^2(-|h|,|h|)}$ near zero,
{which gives absolute convergence. The same bound for differences gives continuity in \eqref{coa1} near zero, where $a\approx1$. Elsewhere use Cauchy--Schwarz and $a\le\|\nabla H\|_\infty^2\varrho$.}}}}
{For $v_3=P(H^3)=H^3-9H/16$, \eqref{jl:graph-source} gives
$\langle {\mathsf N}\ell,v_3\rangle=-3/32$.
Only the shells $|k|^2=5,9$ occur in $v_3$, and summing their
contributions gives $E(v_3)=981/8192$. Cauchy--Schwarz now yields
$\Gamma\ge|\langle {\mathsf N}\ell,v_3\rangle|^2/E(v_3)=8/109$.

For $w\in V_s$ and $z\in H^1\cap U_a$ we have
$\langle A_0z,w\rangle=-\langle z,KB^{-1/2}w\rangle$.
Since $KB^{-1/2}w\in U_a$, this pairing vanishes for every such $z$
exactly when $B^{-1/2}w\in{\mathcal G_H}$. Thus the range of $\mathcal P$
is $B^{1/2}{\mathcal G_H}$. For $v\in{\mathcal G_H}$,
\[
 \langle\mathcal P {\mathsf R}\ell,B^{1/2}v\rangle
 =\langle {\mathsf N}\ell,v\rangle
 =\langle B^{1/2}\chi_{\rm g},B^{1/2}v\rangle ,
\]
which proves the projection identity.}
Since $(I-\mathcal P){\mathsf R}\ell\in\overline{A_0(H^1\cap U_a)}$,
the Pythagorean identity gives
\[
 \inf_{z\in H^1\cap U_a}\|A_0z-{\mathsf R}\ell\|_2^2
 =\|\mathcal P {\mathsf R}\ell\|_2^2
 =\|B^{1/2}\chi_{\rm g}\|_2^2
 =\Gamma.
\]
\end{proof}

\begin{proposition}\label{jl:crossover}
For $\mu=\zeta t^{3/2}$ and $|\zeta|\le Z$, uniformly as $t\downarrow0$,
\[
 t^{-1}m_t(\mu)=J_\infty+\Gamma\zeta^2+o_Z(1),\qquad
 t d_t(\mu)=D_*(\zeta)+o_Z(1),\qquad
 D_*(\zeta)=\frac1{8(J_\infty+\Gamma\zeta^2)} .
\]
The two rescaled components converge in \(L^2\) as follows:
\[
tu_{t,\mu}\to-D_*(\zeta)\ell,\qquad
t^{3/2}v_{t,\mu}\to-\zeta D_*(\zeta)\chi_{\rm g}.
\]
Moreover,
\[
\|q_{t,\mu}\|_{H^1}=O_Z(t^{-3/2}).
\]
\end{proposition}
\begin{proof}
Write $w=w_s+w_a$ for the exchange-even and exchange-odd parts of $w\in H^1\cap U,~w_{11}=-1$. 
\TrimText{{Indeed, we just choose $w_s(x,y)=\frac{w(x,y)+w(y,x)}2$ and $w_a(x,y)=\frac{w(x,y)-w(y,x)}2$.}}
{Under interchange of $x$ and $y$, $Dw_s$ and ${\mathsf N}w_a$ change sign,
while $Dw_a$ and ${\mathsf N}w_s$ remain unchanged. Thus
$Y_a=A_0w_s+\mu {\mathsf R}w_a$ and $Y_s=A_0w_a+\mu {\mathsf R}w_s$ are orthogonal.
Set $w_0=w_{t,0}$. For any smooth $z\in U_a$, antisymmetry gives
$z_{11}=0$. Hence $w_0+\mu z$ satisfies the constraint and has energy}
\begin{equation}\label{jl:recovery}
 \mathcal D_{t,\mu}(w_0+\mu z)=t^2 E(w_0)+t^2\mu^2 E(z)+t^{-2}\|A_0w_0+\mu^2{\mathsf R}z\|_2^2
           +t^{-2}\mu^2\|A_0z+{\mathsf R}w_0\|_2^2 .
\end{equation}
{By \eqref{jl:square-cap} and Lemma~\ref{jl:tangent},
$\|A_0w_0\|_2=O(t^{3/2})$ and $w_0\to-\ell$ in $L^2$.
Since $\mu=\zeta t^{3/2}$, the sum of the first three terms in
\eqref{jl:recovery} is $m_t(0)+o_Z(t)$ for fixed $z$.
Given $e>0$, Lemma~\ref{jl:graph} and density allow us to choose
a smooth $z\in U_a$ with $\|A_0z-{\mathsf R}\ell\|_2^2\le\Gamma+e$.
As ${\mathsf R}w_0\to-{\mathsf R}\ell$ in $L^2$, we obtain
\[
 m_t(\mu)\le m_t(0)+t\zeta^2(\Gamma+e)+o_Z(t).
\]
Dividing by $t$ and letting first $t\downarrow0$ and then $e\downarrow0$
gives the uniform upper bound.}

For the minimizer $w$, the upper bound gives $\mathcal D_{t,\mu}(w)=m_t(\mu)=O_Z(t)$.
By \eqref{jl:trace}, $w_s\to-\ell$, $w_a\to0$ uniformly in $L^2$.
{The energy bound gives $\|Y_a\|_2=O_Z(t^{3/2})$. Since
$\|\mu {\mathsf R}w_a\|_2=o_Z(t^{3/2})$, we obtain
$t^{-2}\|Y_a\|_2^2=t^{-2}\|A_0w_s\|_2^2+o_Z(t)$.}
Also $\mathcal P Y_s=\mu\mathcal P {\mathsf R}w_s$ has squared $L^2$ norm
$\mu^2(\Gamma+o_Z(1))$ by $\mathcal P{\mathsf R}\ell=B^{1/2}\chi_{\rm g}$. Thus the energy $m_t(\mu)$ equals
\[
 \mathcal D_{t,0}(w_s)+t^2E(w_a)
 +t^{-2}\|(I-\mathcal P)Y_s\|_2^2+t\zeta^2\Gamma+o_Z(t).
\]
{Since $(w_s)_{11}=-1$, we have $\mathcal D_{t,0}(w_s)\ge m_t(0)$.
The other two squared terms are nonnegative. This gives the matching
lower bound, so \eqref{jl:square-cap} yields
$t^{-1}m_t(\mu)=J_\infty+\Gamma\zeta^2+o_Z(1)$.
The formula for $td_t(\mu)$ follows from \eqref{jl:blocks}.}
Comparing the above energy decomposition with
$m_t(\mu)=m_t(0)+t\zeta^2\Gamma+o_Z(t)$,
and using the nonnegativity of the three remaining terms, we obtain
\[
\mathcal D_{t,0}(w_s)-m_t(0)=o_Z(t),\qquad
t^2E(w_a)=o_Z(t),\qquad
t^{-2}\|(I-\mathcal P)Y_s\|_2^2=o_Z(t).
\]
{Since $(w_s-w_0)_{11}=0$, the variational equation for $w_0$ gives
$\mathcal D_{t,0}(w_s)-m_t(0)=\mathcal D_{t,0}(w_s-w_0)$.
Hence $\|A_0(w_s-w_0)\|_2=o_Z(t^{3/2})$.
Combining this with $\mathcal P Y_s=\mu\mathcal P {\mathsf R}w_s$ and the
preceding bounds gives}
\[
 t^{-3/2}Y_s+\zeta B^{1/2}\chi_{\rm g}\longrightarrow0,\qquad
 t^{-3/2}(Y_a-A_0w_0)\longrightarrow0\quad\text{in }L^2 .
\]
{It remains to control the contribution of $A_0w_0$ to the
even--even component. By \eqref{jl:blocks}, \eqref{jl:square-cap}
and Lemma~\ref{jl:tangent},}
\[
t^{-3/2}B^{-1/2}A_0w_0
=\frac{t^{1/2}}{td_t(0)}\,tv_{t,0}
\longrightarrow0
\quad\text{in }L^2.
\]
Substitution in \eqref{jl:blocks} proves
both profile limits. The $H^1$ bound follows from the energy identity.
\end{proof}

\begin{corollary}\label{jl:frozen}
Let $h=\sigma H+\mu {\mathcal C}$ with $\mu=\zeta t^{3/2}$,
$\gamma=\Sigma t^3$, $\sigma=1+\mu+s t^3$. On any fixed box with
$|\zeta|,|s|$ bounded and $\Sigma$ in a compact positive interval,
set
\[
 q^0=\gamma(\sigma^2-\mu^2)(PJ(h,\cdot)P-t^2 B)^{-1}g .
\]
Uniformly on this box, one has
\[
 t^{-2}(q^0)_U+\Sigma D_*(\zeta)\ell\longrightarrow0,\qquad
 t^{-3/2}(q^0)_V+\Sigma\zeta D_*(\zeta)\chi_{\rm g}\longrightarrow0
 \quad\text{in }L^2,\qquad
 \|q^0\|_{H^1}=O(t^{3/2}).
\]
\end{corollary}
\begin{proof}
{Set $\widetilde t=t/\sqrt\sigma$ and $\widetilde\mu=\mu/\sigma$.
Since $PJ(h,\cdot)P-t^2B=\sigma(T_{\widetilde\mu}-\widetilde t^2B)$,
we have $q^0=\Sigma t^3(\sigma^2-\mu^2)q_{\widetilde t,\widetilde\mu}/\sigma$.
Now $\widetilde\mu/\widetilde t^{3/2}=\zeta\sigma^{-1/4}$ and
$\sigma\to1$ uniformly, so Proposition~\ref{jl:crossover} gives
all three assertions.}
\end{proof}

{\subsection{Transfer and first graph moment away from the crossover}

\TrimText{The transfer of the frozen linear equation also has an asymptotic law
for arbitrary paths $(t,\mu)\to(0,0)$ with $t>0$. For this statement,
$\mu/t^{3/2}$ need not stay bounded.}
\begin{proposition}\label{jl:allpaths}
As \((t,\mu)\to(0,0)\) along any path with \(t>0\), we have
\[
 m_t(\mu)=J_\infty t+\Gamma\mu^2t^{-2}
               +o(t+\mu^2t^{-2}),\qquad
 d_t(\mu)=\frac{t^2}{8(J_\infty t^3+\Gamma\mu^2)}(1+o(1)).
\]
For $v_3=P(H^3)$ and $s_3=\langle {\mathsf N}\ell,v_3\rangle=-3/32$,
along $0<|\mu|=o(t^{3/2})$, one also has
\[
 \frac{t^2}{\mu}\langle t v_{t,\mu},Bv_3\rangle
 \longrightarrow-\frac{s_3}{8J_\infty}.
\]
Thus, for \(\mu=\xi t^2\) with fixed \(\xi\ne0\), the moment \(\langle tv_{t,\mu},Bv_3\rangle\) already has a nonzero limit, while \(td_t(\mu)\) still has the same limit $\frac1\kappa$ as in the case \(\mu=0\). The leading-order behavior of \(d_t(\mu)\) changes only when \(|\mu|\) reaches the larger scale \(t^{3/2}\).
\end{proposition}
\begin{proof}
{When $|\mu|/t^{3/2}$ stays bounded, the first two formulas follow
from Proposition~\ref{jl:crossover}. Now consider a sequence along
which $|\mu|/t^{3/2}\to\infty$. Fix a smooth $z\in U_a$ and set
$w_0=w_{t,0}$. Dividing the trial energy in \eqref{jl:recovery}
by $\mu^2/t^2$ gives
$\frac{t^2m_t(\mu)}{\mu^2}\le \frac{t^2m_t(0)}{\mu^2}+t^4E(z) +2\langle A_0w_0,{\mathsf R}z\rangle+\mu^2\|{\mathsf R}z\|_2^2+\|A_0z+{\mathsf R}w_0\|_2^2$.
Here $t^2m_t(0)/\mu^2=O(t^3/\mu^2)=o(1)$ by \eqref{jl:square-cap}.
Since $\|A_0w_0\|_2=O(t^{3/2})$ and $w_0\to-\ell$ in $L^2$,
we obtain $\limsup t^2m_t(\mu)/\mu^2\le\|A_0z-{\mathsf R}\ell\|_2^2$.
Taking the infimum over smooth $z\in U_a$ and using density
and Lemma~\ref{jl:graph} gives the upper bound $\Gamma$.}
For the lower bound, choose {a smooth odd function $F$ with $PF(H)=F(H)$} and set
$G=F(H+\mu {\mathcal C})$, extending $F$ smoothly beyond $[-1,1]$ if necessary.
Write ${a_\mu(F)}=4\langle {\mathcal C}-\mu H,G\rangle$. Since
$J(H+\mu {\mathcal C},G)=0$, we have $T_\mu PG=-2{a_\mu(F)} g$.
{If ${a_\mu(F)}\ne0$, then $v=-PG/(2{a_\mu(F)})$ solves $T_\mu v=g$.
For $z\in H^1\cap U$, integration by parts gives
$|\langle g,z\rangle|=|\langle v,(D+\mu {\mathsf N})z\rangle|
\le t E(v)^{1/2}\mathcal D_{t,\mu}(z)^{1/2}$.
Taking the supremum as in \eqref{jl:blocks} yields
$d_t(\mu)\le8t^2E(v)=2t^2E(PG)/{a_\mu(F)}^2$.
Expanding $G=F(H)+\mu {\mathcal C}F'(H)+O_F(\mu^2)$ in $H^1$
and using \eqref{jl:graph-source}, we find
${a_\mu(F)}=4\mu\langle {\mathsf N}\ell,F(H)\rangle+o(\mu)$
and $E(PG)\to E(F(H))$.}
For each fixed smooth odd function $F$ satisfying
$PF(H)=F(H)$ and $\langle {\mathsf N}\ell,F(H)\rangle\ne0$,
the preceding estimates yield
$\limsup\frac{\mu^2d_t(\mu)}{t^2}\le\frac{E(F(H))}{8|\langle {\mathsf N}\ell,F(H)\rangle|^2}$.
By density, we may choose smooth odd functions $F_n$ satisfying
$PF_n(H)=F_n(H)$ such that $F_n(H)\to\chi_{\rm g}$ in $H^1$. Since
$ E(\chi_{\rm g})=\langle {\mathsf N}\ell,\chi_{\rm g}\rangle=\Gamma>0$,
the source moment is nonzero for all sufficiently large $n$.
Taking $F=F_n$ in the preceding inequality and letting $n\to\infty$ gives
$\limsup\frac{\mu^2d_t(\mu)}{t^2}\le\frac{E(\chi_{\rm g})}{8|\langle {\mathsf N}\ell,\chi_{\rm g}\rangle|^2}=\frac1{8\Gamma}$.
By \eqref{jl:blocks}, $d_t(\mu)=1/(8m_t(\mu))$, so the
preceding estimate implies
$ \liminf\frac{t^2m_t(\mu)}{\mu^2}\ge\Gamma$.
Combining this with the upper bound yields
$\frac{t^2m_t(\mu)}{\mu^2}\longrightarrow\Gamma~\text{whenever }|\mu|/t^{3/2}\to\infty$.
{To combine the two cases, take any sequence $(t_n,\mu_n)\to(0,0)$
with $t_n>0$. Every subsequence has a further subsequence on which
$|\mu_n|/t_n^{3/2}$ either stays bounded or tends to infinity.
In the first case Proposition~\ref{jl:crossover} applies.
In the second, $t_n=o(\mu_n^2/t_n^2)$, so the limit just proved
gives the same conclusion. In both cases,
\[
 \frac{m_{t_n}(\mu_n)-J_\infty t_n-\Gamma\mu_n^2/t_n^2}
      {t_n+\mu_n^2/t_n^2}\longrightarrow0 .
\]
The quotient therefore tends to zero along the original sequence.
Since $J_\infty,\Gamma>0$, taking reciprocals in
$d_t(\mu)=1/(8m_t(\mu))$ gives the asserted asymptotic formula
for $d_t(\mu)$.}

{{Finally, let $w=w_{t,\mu}$ and pair} the formula for $v_{t,\mu}$ in \eqref{jl:blocks} with
$Bv_3$. Since $Kv_3=0$, we have $\langle Dw,v_3\rangle=0$.
Also $\langle {\mathsf N}w_a,v_3\rangle=0$ by exchange symmetry. Thus
\[
 \frac{t^2}{\mu}\langle tv_{t,\mu},Bv_3\rangle
 =td_t(\mu)\langle {\mathsf N}w_s,v_3\rangle .
\]
When $0<|\mu|=o(t^{3/2})$, \eqref{jl:trace} gives $w_s\to-\ell$
in $L^2$. As $v_3$ is smooth, the pairing tends to $-s_3$.
The result follows from $td_t(\mu)\to1/(8J_\infty)$.}
\end{proof}}

{\normalcolor
\subsection{Eddy viscosity of cellular flows}\label{jl:eddy-section}

We use the normalization of Novikov and Papanicolaou
\cite[Section~3]{NovikovPapanicolaou2001}. Write $\mathrm{Re}>0$ for
the Reynolds number and $\lambda$ for their channel parameter $\delta$.
Set
\[
 \Phi_\lambda(\theta_1,\theta_2)
 =\sin\theta_1\sin\theta_2+\lambda\cos\theta_1\cos\theta_2,\qquad
 M=\partial_{\theta_1}\partial_{\theta_2}\Phi_\lambda,\qquad 0\le\lambda<1.
\]
The coefficient $\nu'$ of the eddy viscosity tensor is defined by
$\nu'(\mathrm{Re},\lambda)=-4\langle M,\Psi\rangle$, with normalized
torus average, where $\Psi$ is a mean-zero periodic solution of
\[
 \frac{1}{\mathrm{Re}}\Delta_\theta^2\Psi
 -J_\theta\!\left(\Phi_\lambda,(\Delta_\theta+2)\Psi
                       -\frac{\mathrm{Re}}{2}M\right)=0.
\]

\begin{theorem}
\label{jl:eddy-viscosity}
Let $\kappa$ and $\Gamma$ be as in Theorem~\ref{thm:main}
and Lemma~\ref{jl:graph}, respectively.
As $\mathrm{Re}\to\infty$ and $\lambda\to0$, with no restriction on
their relative rates,
\begin{equation}\label{jl:eddy-joint}
 \nu'(\mathrm{Re},\lambda)\sim
 \frac{\mathrm{Re}^{5/2}}{2\bigl(\kappa+8\Gamma\lambda^2\mathrm{Re}^{3/2}\bigr)}.
\end{equation}
In particular, for closed cells,
\[
 \lim_{\mathrm{Re}\to\infty}
 \frac{\nu'(\mathrm{Re},0)}{\mathrm{Re}^{5/2}}=\frac{1}{2\kappa}.
\]
For every fixed $0<\lambda<1$ there is a constant
$c_{\mathrm{NP}}(\lambda)\in(0,\infty)$ such that
\begin{equation}\label{jl:eddy-fixed}
 \lim_{\mathrm{Re}\to\infty}
 \frac{\nu'(\mathrm{Re},\lambda)}{\mathrm{Re}}=c_{\mathrm{NP}}(\lambda),
 \qquad
 \lim_{\lambda\downarrow0}\lambda^2c_{\mathrm{NP}}(\lambda)
 =\frac{1}{16\Gamma}.
\end{equation}
\end{theorem}

The transition in \eqref{jl:eddy-joint} occurs at
$\lambda\approx\mathrm{Re}^{-3/4}$. When $\lambda\to0$ and
$\lambda\mathrm{Re}^{3/4}\to\infty$, it gives
$\nu'\sim\mathrm{Re}/(16\Gamma\lambda^2)$, in agreement with
the small-$\lambda$ behavior in \eqref{jl:eddy-fixed}.

\begin{proof}
\emph{Reduction to the frozen equation.}
Averaging $\Psi$ under $\theta\mapsto\theta+(\pi,\pi)$ and
$\theta\mapsto-\theta$ preserves both the cell problem and $\nu'$.
The first symmetry allows us to regard $\Psi$ as a function of
$x=\theta_2-\theta_1+\pi$ and $y=\theta_1+\theta_2$ on $\T^2$.
The second gives central evenness in $(x,y)$. This twofold covering
preserves normalized averages, and
\[
 \Delta_\theta=2\Delta,\qquad J_\theta=-2J,\qquad
 \Phi_\lambda=H-\lambda {\mathcal C},\qquad M=\lambda H-{\mathcal C}.
\]
Since $J(H,{\mathcal C})=2g$, we have $J(\Phi_\lambda,M)=-2(1-\lambda^2)g$.
With $w=(1+\Delta)\Psi=(1+\Delta)P\Psi$, the cell problem becomes
\begin{equation}\label{jl:eddy-cell}
 \mathrm{Re}^{-1}\Delta^2\Psi+J(H-\lambda {\mathcal C},w)
 =-\tfrac12\mathrm{Re}(1-\lambda^2)g.
\end{equation}
Applying $P$ and using $P\Psi=\mathsf S w$, we obtain
\[
 (T_{-\lambda}-\mathrm{Re}^{-1}B)w=-\tfrac12\mathrm{Re}(1-\lambda^2)g,
 \qquad
 w=-\tfrac12\mathrm{Re}(1-\lambda^2)q_{t,-\lambda},
 \qquad t=\mathrm{Re}^{-1/2}.
\]
Conversely, $w$ determines $P\Psi=\mathsf S w$ and
$(I-P)\Psi=-\mathrm{Re}\,(I-P)J(H-\lambda {\mathcal C},w)$, since the Jacobian
has zero mean and $\Delta^2$ acts as the identity on the first harmonics.
Thus a mean-zero solution exists and is unique in this symmetry class.
The averaging argument shows that all solutions give the same $\nu'$.

Testing \eqref{jl:eddy-cell} against $M$ before projection and using
$\Delta^2M=M$ and $\langle g,M\rangle=0$, we find
\[
 \mathrm{Re}^{-1}\langle M,\Psi\rangle
 =\langle w,J(\Phi_\lambda,M)\rangle
 =-2(1-\lambda^2)\langle g,w\rangle.
\]
By the definition of $d_t$ and \eqref{jl:blocks},
\begin{equation}\label{jl:eddy-transfer}
 \nu'(\mathrm{Re},\lambda)
 =\tfrac12\mathrm{Re}^2(1-\lambda^2)^2 d_t(-\lambda)
 =\frac{\mathrm{Re}^2(1-\lambda^2)^2}{16m_t(-\lambda)} .
\end{equation}
As $(t,\lambda)\to(0,0)$, Proposition~\ref{jl:allpaths} and
$8J_\infty=\kappa$ give
\[
 8t^2m_t(-\lambda)=\kappa t^3+8\Gamma\lambda^2+o(t^3+\lambda^2).
\]
Substituting this into \eqref{jl:eddy-transfer} and using
$(1-\lambda^2)^2\to1$ proves \eqref{jl:eddy-joint}.
Setting $\lambda=0$ gives the closed-cell limit.

\smallskip
\noindent\emph{Fixed channel parameter.}
Fix $0<\lambda<1$ and set $\mu=-\lambda$. The variational formula
in Section~\ref{jl:section} gives
\[
 t^2m_t(\mu)
 =\inf_{\substack{z\in U\cap H^1\\ z_{11}=-1}}
 \left\{t^4E(z)+\|B^{-1/2}(D+\mu {\mathsf N})z\|_2^2\right\}.
\]
As $t\downarrow0$, this quantity decreases to
\[
 m_*(\mu):=\inf_{\substack{z\in U\cap H^1\\ z_{11}=-1}}
                 \|B^{-1/2}(D+\mu {\mathsf N})z\|_2^2 .
\]
Dropping $t^4E(z)$ gives the lower bound. For the upper bound,
first let $t\downarrow0$ with $z$ fixed and then take the infimum
over $z$. The choice $z=-2\sin x\sin y$ shows that $m_*(\mu)$ is finite.

To prove positivity, take $G=(H+\mu {\mathcal C})^3$. The identities
$\langle H^4\rangle=\langle {\mathcal C}^4\rangle=9/64$ and
$\langle H^2{\mathcal C}^2\rangle=1/64$, together with symmetry under
$x\leftrightarrow y$, yield
\[
 a_\mu:=4\langle {\mathcal C}-\mu H,G\rangle=-\tfrac38\mu(1-\mu^2)\ne0 .
\]
Since $J(H+\mu {\mathcal C},G)=0$ and
$(I-P)G=4\langle H,G\rangle H+4\langle {\mathcal C},G\rangle {\mathcal C}$,
we have $T_\mu PG=-2a_\mu g$. Thus $v=-PG/(2a_\mu)\in V$ solves
$T_\mu v=g$. For any admissible $z$, skew-symmetry gives
\[
 \frac18=|\langle g,z\rangle|
 =|\langle v,(D+\mu {\mathsf N})z\rangle|
 \le E(v)^{1/2}\|B^{-1/2}(D+\mu {\mathsf N})z\|_2 .
\]
It follows that $m_*(\mu)\ge 1/(64E(v))>0$. Dividing
\eqref{jl:eddy-transfer} by $\mathrm{Re}=t^{-2}$ now gives
\[
 c_{\mathrm{NP}}(\lambda)
 =\lim_{t\downarrow0}\frac{(1-\lambda^2)^2}{16t^2m_t(-\lambda)}
 =\frac{(1-\lambda^2)^2}{16m_*(-\lambda)} .
\]

\smallskip
\noindent\emph{Closing the channels.}
By Proposition~\ref{jl:allpaths}, for every $\varepsilon>0$ there
exists $\eta>0$ such that for all $0<t,\lambda<\eta$,
\[
 \big|t^2m_t(-\lambda)-J_\infty t^3-\Gamma\lambda^2\big|
 \le\varepsilon(t^3+\lambda^2).
\]
Holding any such $\lambda$ fixed and sending $t\downarrow0$ gives
$|m_*(-\lambda)-\Gamma\lambda^2|\le\varepsilon\lambda^2$.
Hence $m_*(-\lambda)/\lambda^2\to\Gamma$ as $\lambda\downarrow0$,
which proves the second limit in \eqref{jl:eddy-fixed}.
\end{proof}
}

\section{Nonlinear construction and selection of the first harmonics}
\label{jn:section-main}
\label{det:section}
We now construct the solution curve in Theorem~\ref{fold:main}.
To separate the first harmonics of $\psi\in E^3$ from the higher
modes, write
\[
 h=(I-P)\psi=\sigma H+\mu\mathcal C,\qquad
 q=(1+\Delta)P\psi=q_U+q_V,\qquad \psi=h+\mathsf S q,
\]
where $q_U$ and $q_V$ are the odd--odd and even--even components
defined by the splitting in Section~\ref{jl:section}.
Set $T_h=PJ(h,\cdot)P$ and recall that $g=\sin x\sin y/4$.
For the profile $\chi_{\rm g}$ of Lemma~\ref{jl:graph}, put
\[
 E_{\rm g}=\|\Delta\mathsf S\chi_{\rm g}\|_2^2,\quad
 \Sigma_0(\zeta)=\kappa+8\Gamma\zeta^2,\quad
 s_E(\zeta)=\Sigma_0(\zeta)-(2+4E_{\rm g})\zeta^2.
\]
%
\begin{theorem}\label{jm:family}
For every $Z>0$, all sufficiently small $\delta>0$ and every
$|\zeta|\le Z$ there is a spatially real analytic solution
$\psi_{\delta,\zeta}\in E^3$ of \eqref{eq:F}, depending on both
coordinates. The solutions and their selected parameters depend smoothly
on $(\delta,\zeta)$ for $\delta>0$. Uniformly on $|\zeta|\le Z$,
\begin{equation}\label{det:inputs}
\begin{aligned}
 \mu&=\zeta\delta^{3/4},\qquad
 \gamma=\Sigma_0(\zeta)\delta^{3/2}+o_Z(\delta^{3/2}),
 ~~~~~~~\sigma=1+\mu+s_E(\zeta)\delta^{3/2}+o_Z(\delta^{3/2}),\\&
 \|\delta^{-1}q_U-Q_0\|_2
   +\|\delta^{-3/4}q_V+\zeta\chi_{\rm g}\|_2=o_Z(1),\qquad
 \|q\|_{H^1}=O_Z(\delta^{3/4}).
\end{aligned}
\end{equation}
{In particular, the stream function admits the expansion
\[
  \psi_{\delta,\zeta}
  = H-\mu\bigl(Y+\mathsf{S}\chi_{\rm g}\bigr)+\delta\phi
    +r_{\delta,\zeta}^{\mathrm{oo}}+r_{\delta,\zeta}^{\mathrm{ee}},
\]
where, using \(H+{\mathcal C}=-Y\) and \(\phi=\mathsf{S}Q_0\), the odd--odd
and even--even remainders are given by
\[
\begin{aligned}
  r_{\delta,\zeta}^{\mathrm{oo}}
    &= \mathsf{S}(q_U-\delta Q_0),\\
  r_{\delta,\zeta}^{\mathrm{ee}}
    &= (\sigma-1-\mu)H+\mathsf{S}(q_V+\mu\chi_{\rm g}).
\end{aligned}
\]
Uniformly for \(|\zeta|\le Z\), these remainders satisfy
$ \|r_{\delta,\zeta}^{\mathrm{oo}}\|_{H^2}=o_Z(\delta),~~\|r_{\delta,\zeta}^{\mathrm{ee}}\|_{H^2}=o_Z(\delta^{3/4})$.
}
For fixed $(\delta,\zeta)$, these solutions are locally unique in the
specified central symmetry and cosine phase. More precisely, set
$t=\sqrt\delta$, $\gamma=\Sigma t^3$, $\sigma=1+\mu+s t^3$ and
\[
 q^0=\gamma(\sigma^2-\mu^2)(T_h-t^2 B)^{-1}g,\qquad
 \|v\|_{X_t}=t^{-3/2}\|v\|_{H^1}+t^{-2}\|v_U\|_2 .
\]
There exist $r_Z,\epsilon_Z>0$ such that uniqueness holds for
$\|q-q^0\|_{X_t}<r_Z$ and
\begin{equation}\label{jm:near}
 |\Sigma-\Sigma_0(\zeta)|<\epsilon_Z,\qquad
 |s-\Sigma+2\zeta^2+4(\Sigma\zeta/\Sigma_0(\zeta))^2E_{\rm g}|<\epsilon_Z .
\end{equation}

{Write $G_\delta(\zeta)=\delta^{-3/2}\gamma_{\delta,\zeta}$
and $s_\delta(\zeta)=\delta^{-3/2}(\sigma_{\delta,\zeta}-1-\mu)$.
For all integers $j,m\ge0$,
\begin{equation}\label{fold:cm}
 \lim_{\delta\downarrow0}
 \big\|(\delta\partial_\delta)^j
 (G_\delta-\Sigma_0,\,s_\delta-s_E)\big\|_{C^m([-Z,Z])}=0 .
\end{equation}
Here $\partial_\delta$ holds $\zeta$ fixed.
For every compact interval $I\subset(\kappa,\kappa+8\Gamma Z^2)$,
each level $\gamma=\tau\delta^{3/2}$, $\tau\in I$, has exactly two
members of this family for all sufficiently small $\delta$.
They have opposite detunings and the same physical parameters
$\alpha=(1-\tau\delta^{3/2})^{1/2}$ and $\nu=\alpha\delta$.}
\end{theorem}

\subsection{The nonlinear high-mode equation at fixed parameters}
\label{jn:section}

Set $t=\sqrt\delta$ and fix a compact box
$|\zeta|\le Z$, $0<\Sigma_-\le\Sigma\le\Sigma_+$, $|s|\le s_+$.
Throughout this subsection $\mu=\zeta t^{3/2}$, $\gamma=\Sigma t^3$
and $\sigma=1+\mu+st^3$. All small remainders are uniform on this box.
With $h=\sigma H+\mu\mathcal C$ and $\psi=h+\mathsf S q$, we have
$J(\psi,\Delta\psi)=J(h,q)+J(\mathsf S q,q)$. On the high-mode space set
\[
 B_\gamma=-L_\gamma^2\mathsf S,\qquad L=T_h-t^2B_\gamma,\qquad R=L^{-1}.
\]
{Since $T_h$ is skew-symmetric and $B_\gamma(k)\approx |k|^2$
for $|k|^2\ge2$, {the form $\langle -Lq,q\rangle=t^2\langle B_\gamma q,q\rangle$ is coercive on $PH^1$. Lax--Milgram therefore shows that}
$L:PH^1\to PH^{-1}$ is an isomorphism and
$\|Rf\|_{H^1}\le {\EstC}t^{-2}\|f\|_{H^{-1}}$.}
The equality $L_\gamma\psi=q-\psi-\gamma\psi_{xx}$ and
$J(h,h_{xx})=(\sigma^2-\mu^2)g$ give the exact projected equation
\begin{align}
 \mathcal G(q)&=Lq-\gamma(\sigma^2-\mu^2)g+N(q)-\gamma A_h(q)=0,
 \label{jn:equation}\\
 N(q)&=PJ(\mathsf{S}q,q),\qquad
 {A_h(q)=P\big[J(h,(\mathsf{S}q)_{xx})+J(\mathsf{S}q,h_{xx})
 +J(\mathsf{S}q,(\mathsf{S}q)_{xx})\big].}
 \nonumber
\end{align}
\TrimText{Here \(T_hq\) describes transport by the velocity field generated by the first harmonics, while \(-t^2B_\gamma q\) represents viscous diffusion on the rectangular torus. The two first harmonics interact to produce the forcing term \(\gamma(\sigma^2-\mu^2)g\), which vanishes on the square torus. The term \(N(q)\) accounts for nonlinear interactions among the high modes, and \(-\gamma A_h(q)\) collects the anisotropic corrections involving at least one high mode.}

{As a first approximation, we omit $N(q)-\gamma A_h(q)$ in
\eqref{jn:equation} and replace $B_\gamma$ by the diffusion operator
$B$ on the square torus. This gives
$q^0=\gamma(\sigma^2-\mu^2)(T_h-t^2B)^{-1}g$.}
The two scales in Corollary~\ref{jl:frozen} {lead us to equip $X_t=PH^1$ and $Y_t=(U\cap L^2)\oplus(V\cap H^{-1})$ with the respective norms}
\[
 \|q\|_{X_t}=t^{-3/2}\|q\|_{H^1}+t^{-2}\|q_U\|_2,\qquad
 \|f\|_{Y_t}=t^{-3}\|f_U\|_2+t^{-7/2}\|f_V\|_{H^{-1}}.
\]
{{Thus $Y_t$ requires $f_U\in L^2$ and $f_V\in H^{-1}$.
The powers of $t$ in this norm reflect the different sizes of
the two components of $N(q)$, as shown below. For general weak
sources we use the $H^{-1}$ norm.}}

\begin{lemma}\label{jn:weighted}
{Let $\ell=-Q_0$ and set $\mathcal G_H=\{v\in PH^1:J(H,v)=0\}$.
This is {the space} of high-mode $H^1$ functions that
are constant along each regular streamline of $H$, introduced in
Section~\ref{8.2}.}
For $\mathcal B(q,r)=P[J(\mathsf{S}q,r)+J(\mathsf{S}r,q)]$, one has
\[
 \|Rf\|_{X_t}\le {\EstC}\|f\|_{Y_t},\qquad
 {\|Rf\|_{X_t}\le Ct^{-7/2}\|f\|_{H^{-1}}},\qquad
 \|\mathcal B(q,r)\|_{Y_t}\le {\EstC}\|q\|_{X_t}\|r\|_{X_t}.
\]
{Along any sequence $t\downarrow0$ with $\|f\|_{Y_t}$ bounded,
we can pass to a subsequence on which $y=Rf$ satisfies}
\[
 t^{-2}y_U\to a\ell\text{ in }L^2,\qquad
 t^{-3/2}y_V\to V_0\text{ in }L^2\text{ and weakly in }H^1,
 \qquad V_0\in\mathcal G_H .
\]
{If, along the original sequence,} $t^{-3}f_U\rightharpoonup F$ in $L^2$ and
$t^{-7/2}f_V\to G$ strongly in $H^{-1}$, and
\begin{equation}\label{jn:moments}
 \langle F,\ell\rangle=0,\qquad
 \langle G,W\rangle=0\quad(W\in\mathcal G_H),
\end{equation}
then $\|Rf\|_{X_t}\to0$.
\end{lemma}

\begin{proof}
{Set $\Lambda_t=\log(2/t)$ and $D_h=T_h|_U$.
{Write $B_{\gamma,U}$ and $B_{\gamma,V}$ for the restrictions of $B_\gamma$ to the two parity spaces.}
For a source $f_U\in U$, eliminating the even--even component of
$Rf_U$ gives
$(t^2 B_{\gamma,U}+t^{-2}D_h^*B_{\gamma,V}^{-1}D_h)u=-f_U$
for $u=(Rf_U)_U$. The associated quadratic form on $U\cap H^1$ is}
\[
 s_L(u)=t^2\|B_{\gamma,U}^{1/2}u\|_2^2+
         t^{-2}\|B_{\gamma,V}^{-1/2}D_hu\|_2^2 .
\]
{Write $d(u)=-8\langle g,u\rangle$ and let $w_L$ minimize $s_L$
under the constraint $d(u)=1$. We first estimate $s_L$ on
perturbations $z$ with $d(z)=0$. Since $D_hz=\sigma Dz+\mu PJ({\mathcal C},z)$,
$B_\gamma\approx B$ and $\|J({\mathcal C},z)\|_{H^{-1}}\le {\EstC}\|z\|_2$, we have
\[
 s_L(z)\ge c\mathcal D_{t,0}(z)-{\EstC}t^{-2}\mu^2\|z\|_2^2
 \ge c\mathcal D_{t,0}(z)-{\EstC}t\|z\|_2^2.
\]
As $d(z)=-z_{11}=0$ and $t\Lambda_t\to0$, Lemma~\ref{jl:tangent}
allows us to absorb the last term. Hence
$s_L(z)\ge c(t^2\|z\|_{H^1}^2+\Lambda_t^{-1}\|z\|_2^2)$.}
{Let $s_\square$ be the form obtained by replacing $B_\gamma$ by
$B$ in $s_L$. Since $D_h=\sigma D+ \mu PJ({\mathcal C},\cdot)|_U$, we have
$s_\square=\sigma\mathcal D_{t/\sqrt{\sigma},\mu/\sigma}$.
Its minimizer under the same constraint is
$w_\square=w_{t/\sqrt{\sigma},\mu/\sigma}$.
By Proposition~\ref{jl:crossover} and its proof,
$s_\square(w_\square)\approx t$ and $w_\square\to-\ell$ in $L^2$.
The symbol estimate $B_\gamma/B=1+O(|\gamma|)$ gives
$|s_L(u)-s_\square(u)|\le {\EstC}|\gamma|s_\square(u)$, so
$m_L:=s_L(w_L)\approx t$.}
{Since $d(w_\square-w_L)=0$, the variational equation for $w_L$
and the minimality of $w_\square$ give
\[
 s_L(w_\square-w_L)=s_L(w_\square)-s_L(w_L)
 \le {\EstC}|\gamma|t.
\]
The preceding estimate on perturbations yields
$\|w_\square-w_L\|_2^2\le {\EstC}|\gamma|t\Lambda_t\to0$.
Thus $w_L\to-\ell$ in $L^2$.}
{Now write $u=(Rf_U)_U=d(u)w_L+z$ with $d(z)=0$.
Testing the reduced equation against $w_L$ and $z$ as in the proof
of Lemma~\ref{jl:tangent}, we obtain
\[
 t^2\|B_\gamma^{1/2}Rf_U\|_2^2=s_L(u)
 =\frac{|\langle f_U,w_L\rangle|^2}{m_L}+s_L(z),
 \qquad s_L(z)\le {\EstC}\Lambda_t\|f_U\|_2^2.
\]
Since $m_L\approx t$, it follows that}
\[
 \|Rf_U\|_{H^1}
 \le {\EstC}\big[t^{-3/2}|\langle f_U,w_L\rangle|
        +t^{-1}{\sqrt{\Lambda_t}}\,\|f_U\|_2\big].
\]
{For any even--even source $f_V\in PE^{-1}$ we use
$\|Rf_V\|_{H^1}\le {\EstC}t^{-2}\|f_V\|_{H^{-1}}$.
Combining these estimates and using the definition of $Y_t$ gives
$\|y\|_{H^1}\le {\EstC}t^{3/2}\|f\|_{Y_t}$ for $y=Rf$.}
The even component of \(Ly=f\) reads
$D_hy_U-t^2B_{\gamma,V}y_V=f_V$.
Applying \(B_{\gamma,V}^{-1/2}\) gives
$\|B_{\gamma,V}^{-1/2}D_hy_U\|_2\le {\EstC}(t^2\|y_V\|_{H^1}+\|f_V\|_{H^{-1}})\le {\EstC}t^{7/2}\|f\|_{Y_t}$.
Together with \(\|y\|_{H^1}\le {\EstC}t^{3/2}\|f\|_{Y_t}\), this yields
$s_L(y_U)\le {\EstC}t^5\|f\|_{Y_t}^2$.

To estimate the coefficient \(d(y)\) in the decomposition \(y_U=d(y)w_L+z\), where \(d(z)=0\), we consider the adjoint equation \(L^*v=g\).
{Let $\mathscr R_xf(x,y)=f(-x,y)$. Since
$L^*=\mathscr R_x L\mathscr R_x$ and $\mathscr R_xg=-g$,}
{we have $(L^*)^{-1}g=(Rg)_U-(Rg)_V$.
Let $R_\square=(T_h-t^2B)^{-1}$. By Corollary~\ref{jl:frozen},}
$q^0=\gamma(\sigma^2-\mu^2)R_{\square}g$.
{Since $\gamma=\Sigma t^3$ and $\sigma^2-\mu^2\to1$, the $L^2$
limits and the $H^1$ bound for $q^0$ imply that along any
convergent sequence of parameters,}
\[
\begin{aligned}
t(R_{\square}g)_U
&\longrightarrow-D_*(\zeta)\ell
&&\text{strongly in }L^2,\\
t^{3/2}(R_{\square}g)_V
&\rightharpoonup-\zeta D_*(\zeta)\chi_{\rm g}
&&\text{weakly in }H^1,
\end{aligned}
\]
{where $\zeta$ denotes the limiting parameter and
$D_*(\zeta)=(\kappa+8\Gamma\zeta^2)^{-1}$.
The same limits hold for $R$. Indeed,
$R-R_\square=t^2R(B_\gamma-B)R_\square$ and
$\|B_\gamma-B\|_{H^1\to H^{-1}}\le {\EstC}|\gamma|$ imply
$\|(R-R_\square)g\|_{H^1}\le {\EstC}|\gamma|\|R_\square g\|_{H^1}
=O_Z(t^{3/2})$.}
{By duality,
\[
 |d(y)|=8|\langle f,(L^*)^{-1}g\rangle|
 \le 8\|f_U\|_2\|(Rg)_U\|_2
   +8\|f_V\|_{H^{-1}}\|(Rg)_V\|_{H^1}
 \le {\EstC}t^2\|f\|_{Y_t}.
\]
Since $s_L(y_U-d(y)w_L)\le s_L(y_U)$ by orthogonality, the bound
on $s_L(y_U)$ and the estimate for perturbations give}
\[
 \|y_U-d(y)w_L\|_2\le {\EstC}t^{5/2}{\sqrt{\Lambda_t}}\,\|f\|_{Y_t}.
\]
{This proves the $X_t$ estimate and the asserted subsequential
convergence of $t^{-2}y_U$.}
\TrimText{{{Indeed, $\|w_L\|_2$ is bounded, so
$\|y_U\|_2\le |d(y)|\|w_L\|_2+\|y_U-d(y)w_L\|_2\le {\EstC}t^2\|f\|_{Y_t}$.
If $\|f\|_{Y_t}$ stays bounded, we may pass to a subsequence
with $-d(y)/t^2\to a$. Since $w_L\to-\ell$ in $L^2$ and
$t^{1/2}\sqrt{\Lambda_t}\to0$, we obtain $t^{-2}y_U\to a\ell$
strongly in $L^2$.}}}

{For arbitrary $f\in PE^{-1}$, coercivity and the even--even
equation give, with $y=Rf$,
\[
 \|y\|_{H^1}\le Ct^{-2}\|f\|_{H^{-1}},\qquad
 \|D_hy_U\|_{H^{-1}}\le C\bigl(t^2\|y_V\|_{H^1}
                  +\|f_V\|_{H^{-1}}\bigr)\le C\|f\|_{H^{-1}}.
\]
Thus $s_L(y_U)\le Ct^{-2}\|f\|_{H^{-1}}^2$. In the orthogonal
decomposition for $s_L$, write $y_U=d(y)w_L+z$. Using
$m_L\approx t$, $\|w_L\|_2\le C$ and the bound on the subspace $d(z)=0$ gives
\[
 \|y_U\|_2\le C(t^{-1/2}+\sqrt{\Lambda_t})s_L(y_U)^{1/2}
 \le Ct^{-3/2}\|f\|_{H^{-1}}.
\]
It follows that $\|Rf\|_{X_t}\le Ct^{-7/2}\|f\|_{H^{-1}}$.
We return to sources bounded in $Y_t$.}
{Since $\|t^{-3/2}y_V\|_{H^1}\le {\EstC}\|f\|_{Y_t}$ and $H^1$
embeds compactly into $L^2$, we may pass to a further subsequence
on which $t^{-3/2}y_V\to V_0$ strongly in $L^2$ and weakly in $H^1$.}
Since \(J(h,y_V)\) is odd in both variables, it has no low Fourier modes. Dividing the odd component of \(Ly=f\) by \(t^{3/2}\) and passing to the limit, we obtain \(J(H,V_0)=0\) in the sense of distributions.
We also claim that $t^2RG\to0$ strongly in $H^1$ whenever
$\langle G,W\rangle=0$ for all $W\in\mathcal G_H$.
Indeed, $z_t=t^2RG$ is bounded in $H^1$, and passing to the limit
in $T_hz_t-t^2B_\gamma z_t=t^2G$ shows that every weak limit
belongs to $\ker T_H\cap PH^1=\mathcal G_H$.

To verify the last equality, note that $T_Hv=J(H,v)$ for
$v\in V\cap H^1$, since $J(H,v)$ has no low Fourier modes.
If $u\in U\cap H^1$ satisfies $T_Hu=0$, then
$J(H,u)=d(u){\mathcal C}$. Since $J(H,\ell)=-{\mathcal C}$, we have
{$J(H,u+d(u)\ell)=0$ in distributions.
On a regular band use local coordinates $(h,s)$ with $h=H$ and $s$ the flow time of $J(H,\cdot)$.
The absolute Jacobian is one, so the $L^2$ function $u+d(u)\ell$ has zero distributional $s$-derivative.
By Fubini and connectedness, it is constant on almost every regular level and hence even in both variables.
It also belongs to $U$, so it vanishes. Since $\ell\notin H^1$ and $u\in H^1$, we get $d(u)=0$ and $u=0$.}
Finally, the orthogonality assumption gives
$\|B_\gamma^{1/2}z_t\|_2^2=-\langle G,z_t\rangle\to0$,
which proves the claim.

Set $F_t=t^{-3}f_U$ and $G_t=t^{-7/2}f_V$. Since
$F_t\rightharpoonup F$ and $w_L\to-\ell$ in $L^2$,
\eqref{jn:moments} gives $\langle F_t,w_L\rangle\to0$.
The preceding estimate for $Rf_U$ therefore yields
$t^{-3/2}\|Rf_U\|_{H^1}\le {\EstC}(|\langle F_t,w_L\rangle|
+\sqrt{t\Lambda_t}\|F_t\|_2)\to0$.
Similarly, since $G_t\to G$ in $H^{-1}$ and $t^2RG\to0$ in $H^1$,
we have $t^{-3/2}\|Rf_V\|_{H^1}\le
\|t^2RG\|_{H^1}+{\EstC}\|G_t-G\|_{H^{-1}}\to0$.

{For varying parameters, pass from any subsequence to one on which $(\zeta,\Sigma,s)$ converges in the compact box.}
Using the above limits for $t(Rg)_U$ and $t^{3/2}(Rg)_V$,
together with \eqref{jn:moments} and $\chi_{\rm g}\in\mathcal G_H$,
we obtain $t^{-2}d(y)=-8\langle F_t,t(Rg)_U\rangle
+8\langle G_t,t^{3/2}(Rg)_V\rangle\to0$.
{The limit is zero for every such parameter limit, hence for the full sequence.}
Finally, the estimate
$\|y_U-d(y)w_L\|_2\le {\EstC}t^{5/2}\sqrt{\Lambda_t}\|f\|_{Y_t}$
implies $\|y_U\|_2=o(t^2)$. Hence $\|Rf\|_{X_t}\to0$.

It remains to estimate $\mathcal B(q,r)$. If $a,b$ both belong to
$U$ or both to $V$, then $J(\mathsf Sa,b)\in U$. By Sobolev embedding
and elliptic regularity,
$\|J(\mathsf Sa,b)\|_2\le \|\nabla\mathsf Sa\|_\infty\|\nabla b\|_2
\le {\EstC}\|a\|_{H^1}\|b\|_{H^1}$.

If $a\in U$ and $b\in V$, then $\mathcal B(a,b)\in V$.
Writing $J(\mathsf Sa,b)=\partial_y(b\partial_x\mathsf Sa)
-\partial_x(b\partial_y\mathsf Sa)$ and similarly for
$J(\mathsf Sb,a)$, we obtain
\[
\|\mathcal B(a,b)\|_{H^{-1}}
\le {\EstC}\big(\|b\|_4\|\nabla\mathsf Sa\|_4
+\|a\|_2\|\nabla\mathsf Sb\|_\infty\big)
\le {\EstC}\|a\|_2\|b\|_{H^1}.
\]
{If $a_n\to a$ and $b_n\to b$ strongly in $L^2$ with $(b_n)$
bounded in $H^1$, then $b_n\to b$ strongly in $H^{1/2}$ by
interpolation. Thus $b_n\to b$ in $L^4$,
$\nabla\mathsf Sa_n\to\nabla\mathsf Sa$ in $L^4$ and
$\nabla\mathsf Sb_n\to\nabla\mathsf Sb$ in $L^\infty$.
Both products in the divergence formula therefore converge
strongly in $L^2$, which gives}
\begin{align}\label{check-9.2}
\mathcal B(a_n,b_n)
\longrightarrow\mathcal B(a,b)
\quad\text{strongly in }H^{-1}.
\end{align}
Finally, using $\|q\|_{H^1}\le t^{3/2}\|q\|_{X_t}$ and
$\|q_U\|_2\le t^2\|q\|_{X_t}$, and the analogous bounds for $r$,
we obtain
\[
\|\mathcal B(q,r)_U\|_2\le {\EstC}t^3\|q\|_{X_t}\|r\|_{X_t},
\qquad
\|\mathcal B(q,r)_V\|_{H^{-1}}
\le {\EstC}t^{7/2}\|q\|_{X_t}\|r\|_{X_t}.
\]
The desired estimate follows from the definition of $Y_t$.
%
\end{proof}

\begin{lemma}\label{jn:residual}
Set $q^1=-R\mathcal G(q^0)$ and $q^a=q^0+q^1$. Uniformly on the box, one has
\[
 \|RN(q^0)\|_{X_t}=o(1),\qquad
 \|q^1\|_{X_t}=o(1),\qquad \|\mathcal G(q^a)\|_{Y_t}=o(1).
\]
\end{lemma}
\begin{proof}
Write $q^0=u+v$, where $u=(q^0)_U$ is odd in each coordinate
and $v=(q^0)_V$ is even in each coordinate. Since the parameter
box is compact, we may pass to a subsequence along which
$(\zeta,\Sigma,s)$ converges as $t\downarrow0$.
By Corollary~\ref{jl:frozen},
$t^{-2}u\to A\ell$ and $t^{-3/2}v\to B_0\chi_{\rm g}$ in $L^2$,
where $A=-\Sigma D_*(\zeta)$ and $B_0=\zeta A$.
Both $q^0/t^{3/2}$ and $v/t^{3/2}$ are bounded in $H^1$.

{Since $\mathsf S$ preserves parity, we have
\[
 (N(q^0))_U=PJ(\mathsf Su,u)+PJ(\mathsf Sv,v),\qquad
 (N(q^0))_V=\mathcal B(u,v).
\]}
By Corollary~\ref{jl:frozen}, $t^{-3/2}v\to B_0\chi_{\rm g}$
strongly in $L^2$ and $\|t^{-3/2}v\|_{H^1}\le {\EstC}$. Thus the
convergence is weak in $H^1$ and, by interpolation, strong in
$H^{1/2}$. Since
$\|\nabla\mathsf Sf\|_\infty\le {\EstC}\|f\|_{H^{1/2}}$, we obtain
$t^{-3/2}\nabla\mathsf Sv\to B_0\nabla\mathsf S\chi_{\rm g}~\text{in }L^\infty,~t^{-3/2}\nabla v\rightharpoonup B_0\nabla\chi_{\rm g}~\text{in }L^2$.
Combining these two limits yields
$t^{-3}PJ(\mathsf Sv,v)\rightharpoonup B_0^2PJ(\mathsf S\chi_{\rm g},\chi_{\rm g})~\text{in }L^2$.
{The same argument gives $t^{-3}PJ(\mathsf Su,u)\to0$ strongly
in $L^2$, since $t^{-3/2}u\to0$ in $L^2$ and $t^{-3/2}u$ is
bounded in $H^1$.}
{For the even--even component, $t^{-2}u\to A\ell$ and
$t^{-3/2}v\to B_0\chi_{\rm g}$ strongly in $L^2$, with
$t^{-3/2}v$ bounded in $H^1$. Applying \eqref{check-9.2} yields
$t^{-7/2}\mathcal B(u,v)=\mathcal B(t^{-2}u,t^{-3/2}v)
\to AB_0\mathcal B(\ell,\chi_{\rm g})$ strongly in $H^{-1}$.}

Recall that $\ell$ and every $W\in\mathcal G_H$ are symmetric
under the interchange of $x$ and $y$. Since $P$ and $\mathsf S$
preserve this symmetry and the Jacobian of two symmetric functions
is antisymmetric, we obtain
\[
 \langle PJ(\mathsf S\chi_{\rm g},\chi_{\rm g}),\ell\rangle=0,
 \qquad
 \langle\mathcal B(\ell,\chi_{\rm g}),W\rangle=0
 \quad(W\in\mathcal G_H).
\]
To justify the second identity, we first smooth both factors by
$e^{\varepsilon\Delta}$, which preserves their symmetry, and then
let $\varepsilon\to0$ using
$\|\mathcal B(a,b)\|_{H^{-1}}\le {\EstC}\|a\|_2\|b\|_{H^1}$.
Thus both moment conditions in \eqref{jn:moments} are satisfied.
Moreover, by Corollary~\ref{jl:frozen} and Lemma~\ref{jn:weighted},
\[
 \|N(q^0)\|_{Y_t}
 =\tfrac12\|\mathcal B(q^0,q^0)\|_{Y_t}
 \le {\EstC}\|q^0\|_{X_t}^2=O(1).
\]
Applying Lemma~\ref{jn:weighted} to $f=N(q^0)$ now yields
$\|RN(q^0)\|_{X_t}=o(1)$. {This holds uniformly by compactness of the box, since both moments vanish at every parameter limit.}

Since $(T_h-t^2B)q^0=\gamma(\sigma^2-\mu^2)g$, we have
$\mathcal G(q^0)=N(q^0)-t^2(B_\gamma-B)q^0-\gamma A_h(q^0)$.
It remains to estimate the last two terms.

Recall that $\|B_\gamma-B\|_{H^1\to H^{-1}}\le {\EstC}|\gamma|$
and $\|q^0\|_{H^1}=O(t^{3/2})$ by Corollary~\ref{jl:frozen}.
Since $\gamma=O(t^3)$, we obtain
$\|t^2(B_\gamma-B)q^0\|_{H^{-1}}\le {\EstC}t^2|\gamma|\|q^0\|_{H^1}
=O(t^{13/2})$.
{The $H^{-1}$ estimate in Lemma~\ref{jn:weighted} now gives
$\|t^2R(B_\gamma-B)q^0\|_{X_t}=O(t^3)$.}

We next estimate $A_h(q)$. Since $h$ is smooth and
$\|\mathsf Sq\|_{H^3}\le {\EstC}\|q\|_{H^1}$, its linear part $A_h^{\rm lin}(q)$ satisfies
$\|P[J(h,(\mathsf Sq)_{xx})+J(\mathsf Sq,h_{xx})]\|_2
\le {\EstC}\|q\|_{H^1}$.
After multiplication by $\gamma$, its $Y_t$ norm is bounded by
${\EstC}|\gamma|t^{-7/2}\|q\|_{H^1}\le {\EstC}t\|q\|_{X_t}$.

For the quadratic term $A^{\rm quad}(q):=PJ(\mathsf Sq,Mq)$, where
$M=\partial_x^2\mathsf S$, we use the same argument as in the
proof of Lemma~\ref{jn:weighted}. Since $M$ is a Fourier multiplier
of order zero and maps $U$ and $V$ into themselves, we estimate
the terms of the same parity in $L^2$ and write the mixed terms
in divergence form to estimate them in $H^{-1}$. This gives
$\|PJ(\mathsf Sq,Mq)\|_{Y_t}\le {\EstC}\|q\|_{X_t}^2$.

Since $\|q^0\|_{X_t}=O(1)$, it follows that
$\|\gamma A_h(q^0)\|_{Y_t}=O(t)$.
Combining these estimates with
$\|Rf\|_{X_t}\le {\EstC}\|f\|_{Y_t}$ and
$\|RN(q^0)\|_{X_t}=o(1)$, we conclude that
$\|q^1\|_{X_t}\le\|RN(q^0)\|_{X_t}+{O(t^3)}+O(t)=o(1)$.
Finally, substituting $q^a=q^0+q^1$ into $\mathcal G$ and using
$Lq^1=-\mathcal G(q^0)$, we obtain
$\mathcal G(q^a)=N(q^0+q^1)-N(q^0)
-\gamma[A_h(q^0+q^1)-A_h(q^0)]$.
Since $N(q^0+q^1)-N(q^0)=\mathcal B(q^0,q^1)+N(q^1)$,
Lemma~\ref{jn:weighted} gives
$\|N(q^0+q^1)-N(q^0)\|_{Y_t}
\le {\EstC}(\|q^0\|_{X_t}+\|q^1\|_{X_t})\|q^1\|_{X_t}$.
Applying the preceding estimates to the linear and quadratic
terms of $A_h$ and recalling that $\|q^0\|_{X_t}=O(1)$, we obtain
$\|\mathcal G(q^a)\|_{Y_t}
\le {\EstC}(1+t+\|q^1\|_{X_t})\|q^1\|_{X_t}=o(1)$,
since $\|q^1\|_{X_t}=o(1)$.
\end{proof}

\begin{theorem}\label{jn:high}
For sufficiently small $t>0$, at each point of the compact parameter
box, the projected equation \eqref{jn:equation} has a smooth solution
$q^{\rm H}$ with $\|q^{\rm H}-q^0\|_{X_t}=o(1)$. For some $r_Z>0$
independent of $t$, it is the unique solution in
$\|q-q^0\|_{X_t}<r_Z$. The solutions depend smoothly on the parameters
at positive $t$. The high Jacobian
$\mathfrak J=D\mathcal G(q^{\rm H}):PH^1\to PH^{-1}$ is invertible and
\[
 \|\mathfrak J^{-1}f\|_{X_t}\le {\EstC}\|f\|_{Y_t},\qquad
 {\|\mathfrak J^{-1}f\|_{X_t}\le Ct^{-7/2}\|f\|_{H^{-1}}.}
\]
\end{theorem}

\begin{proof}
Set $K_t=R\mathcal B(q^0,\cdot)$. By
Corollary~\ref{jl:frozen} and Lemma~\ref{jn:weighted},
$\|K_tz\|_{X_t}\le {\EstC}\|\mathcal B(q^0,z)\|_{Y_t}
\le {\EstC}\|q^0\|_{X_t}\|z\|_{X_t}\le {\EstC}\|z\|_{X_t}$.
Although this estimate alone does not guarantee the invertibility
of $I+K_t$, it suffices to prove that
\begin{equation}\label{jn:square}
 \sup_{\rm box}\|K_t^2\|_{X_t\to X_t}=o(1).
\end{equation}

Consider any sequence $t\downarrow0$, with parameters in the box
and $\|z\|_{X_t}\le1$. Passing to a subsequence, we may assume that
$(\zeta,\Sigma,s)$ converges. Set $y=K_tz$, so that
$Ly=\mathcal B(q^0,z)$ with
$\|\mathcal B(q^0,z)\|_{Y_t}\le {\EstC}$.
By Lemma~\ref{jn:weighted}, after passing to a further subsequence,
$t^{-2}y_U\to a\ell$ and $t^{-3/2}y_V\to V_0$ strongly in $L^2$,
where $a\in\mathbb R$ and $V_0\in\mathcal G_H$.

Write $q^0=u+v$ with $u\in U$ and $v\in V$.
Recall from Corollary~\ref{jl:frozen} that
$t^{-2}u\to A\ell$ and $t^{-3/2}v\to B_0\chi_{\rm g}$
strongly in $L^2$, where $A=-\Sigma D_*(\zeta)$ and
$B_0=\zeta A$, with the parameters on the right evaluated at
their limits. Moreover, both $t^{-3/2}q^0$ and $t^{-3/2}y$
are bounded in $H^1$.

We now consider $f=\mathcal B(q^0,y)$, so that $K_t^2z=Rf$.
By Lemma~\ref{jn:weighted},
$\|f\|_{Y_t}\le {\EstC}\|q^0\|_{X_t}\|y\|_{X_t}\le {\EstC}$.
Separating the odd--odd and even--even components, we have
$f_U=\mathcal B(u,y_U)+\mathcal B(v,y_V)$ and
$f_V=\mathcal B(u,y_V)+\mathcal B(v,y_U)$.
As in the proof of Lemma~\ref{jn:residual},
$t^{-3/2}u,t^{-3/2}y_U\to0$ in $L^2$ with bounded $H^1$ norms,
so $t^{-3}\mathcal B(u,y_U)\to0$ strongly in $L^2$.
Applying the same interpolation argument to the remaining
odd--odd term and the divergence form of the Jacobians to the
mixed terms, we obtain
{\[
\begin{aligned}
 t^{-3}f_U &\rightharpoonup B_0\mathcal B(\chi_{\rm g},V_0)
      &&\text{in }L^2,\\
 t^{-7/2}f_V &\to A\mathcal B(\ell,V_0)+aB_0\mathcal B(\ell,\chi_{\rm g})
      &&\text{in }H^{-1}.
\end{aligned}
\]}

Since $V_0\in\mathcal G_H$, it is a function of $H$ and hence
satisfies $V_0(x,y)=V_0(y,x)$, regardless of whether $z$ has
this symmetry. The same symmetry holds for $\ell$,
$\chi_{\rm g}$ and every $W\in\mathcal G_H$.
Since exchanging $x$ and $y$ changes the sign of the Jacobian,
both limiting expressions above are antisymmetric under this
exchange. Consequently, their pairings with $\ell$ and
$W\in\mathcal G_H$, respectively, vanish.
Thus \eqref{jn:moments} holds, and Lemma~\ref{jn:weighted} yields
$\|K_t^2z\|_{X_t}=\|Rf\|_{X_t}\to0$.
If \eqref{jn:square} failed, there would exist a sequence of
parameters and functions $\|z\|_{X_t}\le1$ such that
$\|K_t^2z\|_{X_t}\ge\varepsilon_0$ for some $\varepsilon_0>0$,
{contradicting the preceding subsequence argument. This proves \eqref{jn:square}.}

Applying $R$ to \eqref{jn:equation}, we obtain the equivalent
equation $\Phi(q)=0$, where
\[
 \Phi(q)=R\mathcal G(q)
 =q-\gamma(\sigma^2-\mu^2)Rg+RN(q)-\gamma RA_h(q).
\]
By the preceding product estimates, $\Phi$ is a smooth quadratic
map from $X_t$ into itself. Since $\|K_t^2\|_{X_t\to X_t}=o(1)$,
the Neumann series gives the invertibility of $I-K_t^2$ for
all sufficiently small $t$. Using
$(I+K_t)^{-1}=(I-K_t)(I-K_t^2)^{-1}$, we obtain
$\|(I+K_t)^{-1}\|\le(1+\|K_t\|)/(1-\|K_t^2\|)\le {\EstC}$.

Recall that $DN(q)z=\mathcal B(q,z)$ and $q^a=q^0+q^1$.
Hence
\[
 D\Phi(q^a)-(I+K_t)
 =R\mathcal B(q^1,\cdot)-\gamma RDA_h(q^a).
\]
By Lemma~\ref{jn:weighted} and the estimates for the linear
and quadratic terms of $A_h$ in the proof of
Lemma~\ref{jn:residual}, we have
$\|R\mathcal B(q^1,z)\|_{X_t}
\le {\EstC}\|q^1\|_{X_t}\|z\|_{X_t}$ and
$\|\gamma RDA_h(q^a)z\|_{X_t}
\le {\EstC}(t+t^3\|q^a\|_{X_t})\|z\|_{X_t}$.
Since $\|q^a\|_{X_t}=O(1)$ and $\|q^1\|_{X_t}=o(1)$,
it follows that
$\|D\Phi(q^a)-(I+K_t)\|_{X_t\to X_t}
\le {\EstC}(t+\|q^1\|_{X_t})=o(1)$.
Another application of the Neumann series shows that
$D\Phi(q^a)$ is uniformly invertible.
The same argument applies to $D\Phi(q^0)$.

Let $J_a=D\mathcal G(q^a)$. Since $D\Phi(q^a)=RJ_a$,
we have $J_a^{-1}=D\Phi(q^a)^{-1}R$.
By Lemma~\ref{jn:weighted}, there exists a constant $M>0$,
independent of $t$, such that
$\|J_a^{-1}f\|_{X_t}\le M\|f\|_{Y_t}$.
\TrimText{Moreover, if $z=J_a^{-1}f$ with $f\in Y_t$, then
$Lz=f-\mathcal B(q^a,z)+\gamma DA_h(q^a)z\in Y_t$.}

We seek a solution of the form $q=q^a+z$.
Expanding $\mathcal G(q^a+z)$ at $q^a$, we obtain
\[
 z=-J_a^{-1}\mathcal G(q^a)
   -J_a^{-1}\mathcal Q_\gamma(z)=:\mathcal T(z),
\]
where $\mathcal Q_\gamma(z)
=P[J(\mathsf Sz,z)-\gamma J(\mathsf Sz,(\mathsf Sz)_{xx})]$.
{Fix a common constant $C_{\rm q}$ for the next two bounds, uniformly on the parameter box.}
Since $PJ(\mathsf Sz,z)=\frac12\mathcal B(z,z)$,
Lemma~\ref{jn:weighted} and the quadratic estimate in the proof
of Lemma~\ref{jn:residual} give
$\|\mathcal Q_\gamma(z)\|_{Y_t}
\le {\EstC}(1+t^3)\|z\|_{X_t}^2\le {C_{\rm q}\|z\|_{X_t}^2}$.
By bilinearity, we also have
\[
 \|\mathcal Q_\gamma(z_1)-\mathcal Q_\gamma(z_2)\|_{Y_t}
 \le {C_{\rm q}}(\|z_1\|_{X_t}+\|z_2\|_{X_t})
       \|z_1-z_2\|_{X_t}.
\]

Set $e_t=\sup_{\rm box}\|\mathcal G(q^a)\|_{Y_t}=o(1)$
by Lemma~\ref{jn:residual}.
If $e_t>0$, consider the closed ball
$\|z\|_{X_t}\le2Me_t$. On this ball,
$\|\mathcal T(z)\|_{X_t}
\le Me_t+{C_{\rm q}}M(2Me_t)^2\le2Me_t$
for all sufficiently small $t$. Moreover,
$\|\mathcal T(z_1)-\mathcal T(z_2)\|_{X_t}
\le4{C_{\rm q}}M^2e_t\|z_1-z_2\|_{X_t}$.
Since $4{C_{\rm q}}M^2e_t<1$ for small $t$, the contraction mapping
theorem gives a unique fixed point in this ball.
If $e_t=0$, we simply take $z=0$.
Thus $q^{\rm H}=q^a+z$ solves \eqref{jn:equation} and satisfies
$\|q^{\rm H}-q^0\|_{X_t}
\le\|q^1\|_{X_t}+2Me_t=o(1)$.

{As in Remark~\ref{r5.6}, we now prove uniqueness in a ball
whose radius is independent of $t$.}
Let $q_1,q_2$ be two solutions satisfying
$\|q_i-q^0\|_{X_t}<r_Z$ for $i=1,2$.
Expanding $\Phi$ at $q^0$ and subtracting the two equations gives
\[
 D\Phi(q^0)(q_1-q_2)
 =-R[\mathcal Q_\gamma(q_1-q^0)
       -\mathcal Q_\gamma(q_2-q^0)].
\]
Using the uniform bound on $D\Phi(q^0)^{-1}$,
Lemma~\ref{jn:weighted} and the preceding quadratic estimate,
{we obtain, with a fixed $C_{\rm u}(Z)$ independent of $t$ and $r_Z$,}
$\|q_1-q_2\|_{X_t}\le {C_{\rm u}(Z)}r_Z\|q_1-q_2\|_{X_t}$.
Choosing $r_Z>0$ sufficiently small so that ${C_{\rm u}(Z)}r_Z<1$,
we conclude that $q_1=q_2$.

Since $\|q^{\rm H}-q^0\|_{X_t}=o(1)$, the same perturbation
{argument gives $\|D\Phi(q^{\rm H})^{-1}\|_{X_t\to X_t}\le {\EstC}$.}
The identity $\mathfrak J^{-1}=D\Phi(q^{\rm H})^{-1}R$,
together with Lemma~\ref{jn:weighted}, yields
$\|\mathfrak J^{-1}f\|_{X_t}\le {\EstC}\|f\|_{Y_t}$ and
{$\|\mathfrak J^{-1}f\|_{X_t}\le Ct^{-7/2}\|f\|_{H^{-1}}$.}

For each fixed $t>0$, the $X_t$ norm is equivalent to the
$H^1$ norm on the high-mode space. Since
$R=(T_h-t^2B_\gamma)^{-1}$ depends smoothly on the parameters
as an operator from $PH^{-1}$ to $PH^1$, the implicit function
theorem gives the smooth dependence of $q^{\rm H}$ on the
parameters. Local uniqueness ensures that these solutions
agree wherever their parameter neighborhoods overlap.

Finally, since $h$ is smooth and $q^{\rm H}\in H^1$,
we have $\mathsf Sq^{\rm H}\in H^3$ and
$\nabla\mathsf Sq^{\rm H}\in L^\infty$.
It follows from \eqref{jn:equation} that
$B_\gamma q^{\rm H}\in L^2$.
The ellipticity of $B_\gamma$ then gives $q^{\rm H}\in H^2$.
More generally, if $q^{\rm H}\in H^m$ for some $m\ge1$,
the Sobolev product estimates give
$B_\gamma q^{\rm H}\in H^{m-1}$, and elliptic regularity
yields $q^{\rm H}\in H^{m+1}$.
Iteration proves that $q^{\rm H}$ is smooth in space.
\end{proof}

\subsection{The two first-harmonic equations}
\label{jm:modulation}
Fix $t=\sqrt\delta>0$ sufficiently small and $\zeta\in[-Z,Z]$.
{Theorem~\ref{jn:high} solves the high-mode equation.
It remains to choose $\Sigma$ and $s$ so that the two
first-harmonic components of the residual vanish.}
Recall that $\mu=\zeta t^{3/2}$, $\gamma=\Sigma t^3$,
$\sigma=1+\mu+st^3$ and
\[
 h=aX+bY=\sigma H+\mu {\mathcal C},\qquad
 a=\frac{-\sigma+\mu}{2},\qquad
 b=\frac{-\sigma-\mu}{2}.
\]
We choose a compact rectangle in $(0,\infty)\times\mathbb R$
whose interior contains $(\Sigma_0(\zeta),s_E(\zeta))$ for every
$|\zeta|\le Z$. For each $(\Sigma,s)$ in this rectangle,
let $q$ denote the solution of the high-mode equation given by
Theorem~\ref{jn:high} and set $\psi=h+\mathsf Sq$.
Recall that $g=\sin x\sin y/4$ and $d(q)=-8\langle g,q\rangle$.
By \eqref{eq:QFourier}, we have $d(Q_0)=1$.
For brevity, write $D_*=1/\Sigma_0(\zeta)$.

Let $\mathcal F=\F_\delta(\psi,\gamma)$.
Since $H$ and ${\mathcal C}$ form an orthogonal basis of the first-harmonic
space, we can write
$(I-P)\mathcal F=L_HH+L_{\mathcal C}{\mathcal C}$.
Moreover, $\|H\|_2^2=\|{\mathcal C}\|_2^2=1/4$, so that
$L_H=4\langle\mathcal F,H\rangle$ and
$L_{\mathcal C}=4\langle\mathcal F,{\mathcal C}\rangle$.

We first compute $L_{\mathcal C}$. Since $(1+\Delta)h=0$ and
$q=(1+\Delta)P\psi$, we have
$L_\gamma\psi=q-\psi-\gamma\psi_{xx}$.
Consequently,
$J(\psi,L_\gamma\psi)=J(h,q)+J(\mathsf Sq,q)
-\gamma J(\psi,\psi_{xx})$.
Using $J(H,{\mathcal C})=2g$ and integration by parts, we obtain
$4\langle J(h,q),{\mathcal C}\rangle
=4\langle J({\mathcal C},h),q\rangle
=-8\sigma\langle g,q\rangle=\sigma d(q)$.
On the other hand, since $L_\gamma^2X=(1-\gamma)^2X$,
$L_\gamma^2Y=Y$ and $\langle L_\gamma^2\mathsf Sq,{\mathcal C}\rangle=0$,
we have $4\langle L_\gamma^2\psi+Y,{\mathcal C}\rangle
=(1-\gamma)^2a-b-1$.
Combining these identities gives
\begin{equation}\label{jm:LC}
 \begin{aligned}
 L_{\mathcal C}={}&t^2V_{\mathcal C}+\sigma d(q)
 +4\langle J(\mathsf Sq,q),{\mathcal C}\rangle
 -4\gamma\langle J(\psi,\psi_{xx}),{\mathcal C}\rangle,~
 V_{\mathcal C}=(1-\gamma)^2a-b-1.
 \end{aligned}
\end{equation}
For the second scalar equation, we use the energy identity
\eqref{eq:energy-offshell}.
By the orthogonality of the first harmonics and the high modes,
$\|L_\gamma\psi\|_2^2
=\frac12(1-\gamma)^2a^2+\frac12b^2
+\|L_\gamma\mathsf Sq\|_2^2$ and
$\langle Y,\psi\rangle=b/2$.
Hence $\langle\mathcal F,\psi\rangle=t^2E/2$, where
$E=(1-\gamma)^2a^2+b^2+b+2\|L_\gamma\mathsf Sq\|_2^2$.
On the other hand, recalling that
$\psi=\sigma H+\mu {\mathcal C}+\mathsf Sq$, we obtain
$\langle\mathcal F,\psi\rangle
=(\sigma L_H+\mu L_{\mathcal C})/4
+\langle P\mathcal F,\mathsf Sq\rangle$.
Combining the two expressions gives the exact identity
$\sigma L_H+\mu L_{\mathcal C}+4\langle P\mathcal F,\mathsf Sq\rangle=2t^2E$.
Since $P\mathcal F=0$ by Theorem~\ref{jn:high} and
$\sigma\to1$ uniformly as $t\downarrow0$, we have
$L_H=(2t^2E-\mu L_{\mathcal C})/\sigma$ for all sufficiently small $t$.
Thus the two first-harmonic equations $L_H=L_{\mathcal C}=0$
are equivalent to $L_{\mathcal C}=E=0$.
%
\begin{lemma}\label{jm:scalar}
{On every fixed parameter box and for all integers $j,m\ge0$,
\[
 \big\|(t\partial_t)^j(\mathbf F_t-\mathbf F_0)
       \big\|_{C^m_{(\zeta,\Sigma,s)}}\longrightarrow0
 \qquad(t\downarrow0),
\]
where $\mathbf F_t=(t^{-2}L_{\mathcal C},t^{-3}E)$ and}
\begin{equation}\label{jm:map}
 {\mathbf F_0}(\Sigma,s;\zeta)=
 \left(-1+\Sigma D_*,\;
 \frac{s-\Sigma}{2}+\zeta^2+2(\Sigma\zeta D_*)^2E_{\rm g}\right).
\end{equation}
\end{lemma}

\begin{proof}
By Corollary~\ref{jl:frozen} and Theorem~\ref{jn:high},
\[
 t^{-2}q_U\to\Sigma D_*Q_0,\qquad
 t^{-3/2}q_V\to-\Sigma\zeta D_*\chi_{\rm g}
 \quad\text{in }L^2,\qquad
 \|q\|_{H^1}=O_Z(t^{3/2}).
\]
Since $d(q)=d(q_U)$ and $d(Q_0)=1$, we have
$t^{-2}d(q)\to\Sigma D_*$. Also, $V_{\mathcal C}\to-1$ since
$a,b\to-1/2$ and $\gamma\to0$.
Integration by parts gives
$|\langle J(\mathsf Su,v),{\mathcal C}\rangle|
=|\langle J({\mathcal C},\mathsf Su),v\rangle|
\le {C}\|u\|_2\|v\|_2$.
Hence the quadratic term $4\langle J(\mathsf Sq,q),{\mathcal C}\rangle$
in \eqref{jm:LC} is $O_Z(t^3)$.
Since $J(h,h_{xx})=(\sigma^2-\mu^2)g$ is orthogonal to ${\mathcal C}$,
expanding $\psi=h+\mathsf Sq$ and using the $L^2$ boundedness
of $\partial_x^2\mathsf S$, we similarly obtain
$|\gamma\langle J(\psi,\psi_{xx}),{\mathcal C}\rangle|
\le {C}|\gamma|(\|q\|_2+\|q\|_2^2)=O_Z(t^{9/2})$.
Substituting these estimates into \eqref{jm:LC} yields
$t^{-2}L_{\mathcal C}\to-1+\Sigma D_*$.

For the second component, substituting
$a=-1/2-st^3/2$, $b=-1/2-\zeta t^{3/2}-st^3/2$
and $\gamma=\Sigma t^3$ gives
$(1-\gamma)^2a^2+b^2+b=t^3\left(\frac{s-\Sigma}{2}+\zeta^2\right)+o_Z(t^3)$.
Moreover, $t^{-3/2}q_U\to0$ in $L^2$, $t^{-3/2}q
\longrightarrow-\Sigma\zeta D_*\chi_{\rm g}~\text{in}~L^2$ and
$\|(L_\gamma-\Delta)\mathsf S\|_{L^2\to L^2}
\le {C}|\gamma|\to0$.
It follows that $t^{-3/2}L_\gamma\mathsf Sq
\to-\Sigma\zeta D_*\Delta\mathsf S\chi_{\rm g}$ strongly in $L^2$.
Recalling that $E_{\rm g}=\|\Delta\mathsf S\chi_{\rm g}\|_2^2$,
we conclude that
$t^{-3}E\to(s-\Sigma)/2+\zeta^2
+2(\Sigma\zeta D_*)^2E_{\rm g}$.

{
We prove the derivative bounds before passing to the limit.
Write $\partial^\beta$ for a product of the commuting derivatives
$t\partial_t,\partial_\zeta,\partial_\Sigma,\partial_s$.
For $k\in\operatorname{span}\{X,Y\}$, the transport $T_k$ exchanges
$U$ and $V$. The divergence form of $J(k,w_U)$ gives
\begin{equation}\label{fold:transport}
 \|t^{3/2}T_kw\|_{Y_t}
 \le C\|k\|_{C^1}
 \big(t^{-3/2}\|w_V\|_{H^1}+t^{-2}\|w_U\|_2\big)
 \le C\|k\|_{C^1}\|w\|_{X_t}.
\end{equation}
In particular this controls $\partial_\zeta T_h=-t^{3/2}T_Y$.
We claim that for $q=q^{\rm H}$,
\begin{equation}\label{fold:derivatives}
 \|\partial^\beta q\|_{X_t}\le C_\beta .
\end{equation}
The case $|\beta|=0$ follows from Corollary~\ref{jl:frozen} and
Theorem~\ref{jn:high}. Assume the bound at lower orders. In
$\partial^\beta\mathcal G(q)=0$ move all terms containing
$\partial^\beta q$ to the left to obtain
\[
 \mathfrak J\partial^\beta q=f_\beta+g_\beta,\qquad
 \mathfrak J=D_q\mathcal G(q).
\]
Here $g_\beta$ collects terms in which a derivative hits $t^2B_\gamma$.
For $1\le|\eta|\le|\beta|$ the multiplier formula and
$h=H-\zeta t^{3/2}Y+st^3H$ give
\[
 \|\partial^\eta(t^2B_\gamma)\|_{H^1\to H^{-1}}\le C_\eta t^2,
 \qquad \|\partial^\eta h\|_{C^3}\le C_\eta t^{3/2}.
\]
Consequently $\|g_\beta\|_{H^{-1}}\le C_\beta t^{7/2}$.
Estimate~\eqref{fold:transport} controls the differentiated transport
terms in $Y_t$. Derivatives of $\gamma(\sigma^2-\mu^2)g$ are
$O_\beta(t^3)$ in $U\cap L^2$, and the remaining terms from $N$ are
bounded in $Y_t$ by the bilinear estimate of Lemma~\ref{jn:weighted}.
For the terms from $\gamma A_h$, use
\[
 \|A_k^{\rm lin}(u)\|_2\le C\|k\|_{C^3}\|u\|_{H^1},\qquad
 \|PJ(\mathsf Su,(\mathsf Sv)_{xx})\|_2
 \le C\|u\|_{H^1}\|v\|_{H^1},
\]
where $A_k^{\rm lin}$ is the part of $A_k$ linear in its argument.
Since every derivative of $\gamma$ is $O_\beta(t^3)$ and
$\|f\|_{Y_t}\le Ct^{-7/2}\|f\|_2$, their total contribution is
$O_\beta(t)$ in $Y_t$. Thus $\|f_\beta\|_{Y_t}\le C_\beta$.
The two inverse bounds of Theorem~\ref{jn:high} yield
\[
 \|\partial^\beta q\|_{X_t}
 \le C\big(\|f_\beta\|_{Y_t}+t^{-7/2}\|g_\beta\|_{H^{-1}}\big)
 \le C_\beta ,
\]
which closes the induction.

In particular $\partial^\beta d(q)=O_\beta(t^2)$.
The two Jacobian pairings in \eqref{jm:LC}, including their prefactors,
remain $O_\beta(t^3)$ and $O_\beta(t^{9/2})$ after differentiation
by the same integration by parts as above. The identity
\[
 (1-\gamma)^2a^2+b^2+b
 =t^3\big((s-\Sigma)/2+\zeta^2\big)+O(t^{9/2})
\]
is a polynomial expansion in $t^{3/2}$, so its remainder has the same
order after any $\partial^\beta$. Also
$\partial^\beta\|L_\gamma\mathsf Sq\|_2^2=O_\beta(t^3)$.
Thus $\|\partial^\beta\mathbf F_t\|_\infty\le C_\beta$.

For $r\downarrow0$ consider $\mathbf F_{r e^\theta}$,
$|\theta|\le1$, on a slightly enlarged parameter box.
The convergence already proved is uniform there, with limit
$\mathbf F_0$ independent of $\theta$. Since $\partial_\theta=t\partial_t$,
the bounds of all orders and compactness of $C^{n+1}$ in $C^n$
give convergence in every finite $C^n$ on the smaller box.
Evaluation at $\theta=0$ proves the assertion.\par}
\end{proof}
\begin{proof}[\textbf{Proof of Theorem~\ref{jm:family}}]
To solve the two scalar equations ${\mathbf F_t}(\Sigma,s;\zeta)=0$, we
introduce the new variables
$u=\Sigma-\Sigma_0(\zeta),\qquad v=s-\Sigma+2\zeta^2+4(\Sigma\zeta D_*)^2E_{\rm g}$.
Both this change of variables and its inverse have uniformly bounded
derivatives on the parameter box. Since $\Sigma_0(\zeta)D_*=1$,
the limiting map in \eqref{jm:map} takes the simple form
$A_\zeta(u,v)=(D_*u,v/2)$. Moreover,
$\inf_{|\zeta|\le Z}D_*>0$, so that
$\|A_\zeta^{-1}\|\le {\EstC}_Z$.

Choose $\epsilon_Z>0$ sufficiently small so that the closed square
$|u|,|v|\le\epsilon_Z$ lies in the transformed parameter box for
every $|\zeta|\le Z$. By Lemma~\ref{jm:scalar}, in these variables
we have ${\mathbf F_t}=A_\zeta(u,v)+e_t(u,v)$ with
$\|e_t\|_{C^1}=o_Z(1)$. Thus solving ${\mathbf F_t}=0$ is equivalent to
finding a fixed point of the map
$(u,v)\mapsto-A_\zeta^{-1}e_t(u,v)$.
For sufficiently small $t$, this map sends the square into its
interior and has Lipschitz constant at most $1/2$. The contraction
mapping theorem therefore gives a unique solution satisfying
$|u|+|v|=o_Z(1)$.

For each fixed $(\Sigma,s)$, Theorem~\ref{jn:high} gives a unique
high-mode solution in $\|q-q^0\|_{X_t}<r_Z$. Together with the
uniqueness of $(u,v)$ just proved, this establishes local uniqueness
under \eqref{jm:near} and the prescribed high-mode bound.
Since $A_\zeta+De_t$ is uniformly invertible for small $t$, the
implicit function theorem gives smooth dependence on
$(\delta,\zeta)$ for $\delta>0$. The same conclusion holds at
$|\zeta|=Z$ by taking a slightly larger parameter box.

{For the derivative assertion, apply the implicit function
theorem on the same boxes with $t=r e^\theta$, $|\theta|\le1$.
The inverse of $D_{(\Sigma,s)}\mathbf F_t$ is uniformly bounded
there near the limiting zeros, since
$\det D_{(\Sigma,s)}\mathbf F_0=D_*/2$.
Differentiating the implicit equations successively, each derivative
of the solution is obtained by applying this inverse to products of
derivatives of $\mathbf F_t$ and lower derivatives of the solution.
Lemma~\ref{jm:scalar} and induction thus give
\[
 (\Sigma,s)\longrightarrow(\Sigma_0,s_E)
 \quad\text{in every finite }C^m_{(\theta,\zeta)} .
\]
Since $\delta\partial_\delta=\tfrac12t\partial_t$, this proves
\eqref{fold:cm}.}
Since $P\mathcal F=0$ and $L_{\mathcal C}=E=0$, the identity
$\sigma L_H+\mu L_{\mathcal C}=2t^2E$, together with $\sigma\to1$, gives
$L_H=0$. Hence $\psi_{\delta,\zeta}=h+\mathsf Sq$ solves the
full equation \eqref{eq:F}.

Using $\Sigma D_*=1+o_Z(1)$, Corollary~\ref{jl:frozen} and
$\|q-q^0\|_{X_t}=o_Z(1)$ yield
\[
 t^{-2}q_U\to Q_0,\qquad
 t^{-3/2}q_V+\zeta\chi_{\rm g}\to0
 \quad\text{in }L^2,\qquad
 \|q\|_{H^1}=O_Z(t^{3/2}).
\]
Recalling that $\gamma=\Sigma t^3$, $\sigma=1+\mu+st^3$
and $t=\sqrt\delta$, we obtain \eqref{det:inputs}.
{Moreover,
$\|\mathsf Sq\|_{H^3}\le {\EstC}\|q\|_{H^1}=O_Z(t^{3/2})$ and
$\|h-H\|_{H^3}\le {\EstC}(|\sigma-1|+|\mu|)=O_Z(t^{3/2})$.}
Since both first cosine coefficients $a$ and $b$ tend to $-1/2$,
the resulting solutions depend on both spatial variables.

For each fixed $t>0$, elliptic regularity yields smoothness.
Writing $w=L_\gamma\psi$, we can express \eqref{eq:F} as
\[
 L_\gamma\psi=w,\qquad
 t^2L_\gamma w+J(\psi,w)=-t^2Y.
\]
This system has a diagonal elliptic principal part and analytic
coefficients and nonlinearities. Spatial real analyticity therefore
follows from analytic elliptic regularity \cite{Morrey1958}.

{
{We next derive the expansion of the stream function from
\eqref{det:inputs}. Recalling that $H+{\mathcal C}=-Y$ and
$\phi=\mathsf SQ_0$, we write
\[
\begin{aligned}
 \psi_{\delta,\zeta}
 &=\sigma H+\mu {\mathcal C}+\mathsf S(q_U+q_V)=H-\mu(Y+\mathsf S\chi_{\rm g})+\delta\phi
   +r_{\delta,\zeta}^{\mathrm{oo}}
   +r_{\delta,\zeta}^{\mathrm{ee}},
\end{aligned}
\]
where
$r_{\delta,\zeta}^{\mathrm{oo}}=\mathsf S(q_U-\delta Q_0),~r_{\delta,\zeta}^{\mathrm{ee}}=(\sigma-1-\mu)H+\mathsf S(q_V+\mu\chi_{\rm g})$.}
Since $\mathsf S$ commutes with reflection in each coordinate,
$Q_0\in U$, $\chi_{\rm g}\in V$ and $H$ is even in both
coordinates, the two remainders are odd--odd and even--even,
respectively.

For any $f=Pf$, Parseval's identity gives
\[
 \|\mathsf Sf\|_{H^2}^2
 =\sum_{|k|^2\ge2}
   \left(\frac{1+|k|^2}{|k|^2-1}\right)^2
   |\widehat f(k)|^2
 \le9\|f\|_2^2.
\]
By \eqref{det:inputs}, $|\sigma-1-\mu|=O_Z(\delta^{3/2})$.
Applying the above estimate to the two remainders and recalling
that $\mu=\zeta\delta^{3/4}$, we obtain
\[
\begin{aligned}
 \delta^{-1}\|r_{\delta,\zeta}^{\mathrm{oo}}\|_{H^2}
 &\le3\|\delta^{-1}q_U-Q_0\|_2=o_Z(1),\\
 \delta^{-3/4}\|r_{\delta,\zeta}^{\mathrm{ee}}\|_{H^2}
 &\le {\EstC}_Z\delta^{3/4}
    +3\|\delta^{-3/4}q_V+\zeta\chi_{\rm g}\|_2
 =o_Z(1).
\end{aligned}
\]
}

{Finally \eqref{fold:cm} gives $G_\delta''=16\Gamma+o_Z(1)>0$.
For a compact $I\subset(\kappa,\kappa+8\Gamma Z^2)$ we have
$G_\delta(0)<\min I$ and $\min\{G_\delta(-Z),G_\delta(Z)\}>\max I$.
Each level in $I$ therefore has exactly one preimage on either side
of zero. The two solutions cannot be horizontal translates, since
their $Y$ coefficient is strictly decreasing along the curve,
\[
 \partial_\zeta b=-\delta^{3/4}
 -\tfrac12\delta^{3/2}s_\delta'(\zeta)<0.
\]
Their physical parameters agree by \eqref{eq:parameters}.\par}
\end{proof}

\section{Distinguished curves in the selected family}
\label{sec:detuning}
We compare two curves in the family of Theorem~\ref{jm:family}.
The condition $\mu=0$ makes the coefficients of $X$ and $Y$ equal,
whereas fixing the coefficient of $Y$ at $-1/2$ gives $\sigma+\mu=1$.
Both curves have the first-order expansion $H+\delta\phi+o_{H^2}(\delta)$.
We first estimate the error for $|\mu|=O(\delta^{3/2})$
(Proposition~\ref{jz:profile}). Corollary~\ref{det:identification}
then identifies the fixed-$Y$ solutions of Theorem~\ref{thm:main}
within this range.

\subsection{\texorpdfstring{{Quantitative convergence for small detuning}}{Quantitative convergence for small detuning}}
\label{jz:section}

{Fix $M>0$. We consider the solutions of Theorem~\ref{jm:family}
with $|\mu|\le Mt^3$, where $t=\sqrt\delta$. Set $L_t=\log(2/t)$,
$q=(1+\Delta)P\psi_{\delta,\zeta}$ and
\[
 p_{\delta,\zeta}=\frac{\psi_{\delta,\zeta}-H}{\delta},
 \qquad
 d(q)=-8\langle g,q\rangle,\qquad g=\tfrac14\sin x\sin y .
\]
In this range, $\sigma=1+O_M(t^3)$ and $\gamma=O_M(t^3)$ by
\eqref{det:inputs}. The bound $\|q_V\|_2=o(t^{3/2})$ from that
formula does not suffice to control the error at order $t^2$.
We compare the frozen equation with the one obtained by replacing
$h$ by $\sigma H$ in the transport term. 
All constants below may
depend on $M$.}

\begin{proposition}\label{jz:profile}
{Let $q^0=\gamma(\sigma^2-\mu^2)(T_h-t^2B)^{-1}g$ at the selected
parameters. Uniformly for $|\mu|\le Mt^3$, we have}
\begin{equation}\label{jz:high-estimate}
{ \|q-q^0\|_{H^1}+\|q_V\|_2\le {\EstC}t^{5/2}\sqrt{L_t},
 \qquad d(q)/t^2=1+O(t^2).}
\end{equation}
{For every $0\le r<1/2$, we also have}
\begin{equation}\label{jz:rate}
{ \|p_{\delta,\zeta}-\phi\|_{H^{2+r}}
     \le {\EstC}_r t^{1/2-r}\sqrt{L_t}.}
\end{equation}
\end{proposition}

\begin{proof}
{Put $c=\sigma^2-\mu^2$ and define
$ \widetilde R=(T_{\sigma H}-t^2B)^{-1},~~~\widetilde q=\gamma c\,\widetilde Rg=\frac{\gamma c}{\sigma}q_{t/\sqrt\sigma,0}$.
Lemma~\ref{jl:tangent}, \eqref{jl:blocks} and \eqref{jl:square-cap}
give $|d(\widetilde q)|\le {\EstC}t^2$ and
$\|\widetilde q-d(\widetilde q)Q_0\|_2\le {\EstC}t^{5/2}\sqrt{L_t}$.
In particular $\|\widetilde q\|_2\le {\EstC}t^2$, and the energy identity
gives $\|\widetilde q\|_{H^1}\le {\EstC}t^{3/2}$.
Subtracting the two frozen equations yields
$(T_h-t^2B)(q^0-\widetilde q)=-\mu PJ({\mathcal C},\widetilde q)$.
The divergence form of the Jacobian and the weak inverse estimate imply
$\|q^0-\widetilde q\|_{H^1}\le {\EstC}t^{-2}|\mu|\,\|\widetilde q\|_2\le {\EstC}t^3$.
{Since $|d(f)|\le8\|g\|_2\|f\|_2$,} it follows that}
\begin{equation}\label{jz:square}
{ \|q^0\|_{H^1}\le {\EstC}t^{3/2},\qquad
 \|q^0-d(q^0)Q_0\|_2\le {\EstC}t^{5/2}\sqrt{L_t},\qquad
 |d(q^0)|\le {\EstC}t^2 .}
\end{equation}
Write $q^0=u^0+v^0$ with $u^0\in U$ and $v^0\in V$. Since $Q_0\in U$,
we have $\|u^0\|_2\le {\EstC}t^2$ and $\|v^0\|_2\le {\EstC}t^{5/2}\sqrt{L_t}$.

{To avoid a loss in the power of $t$ in the nonlinear estimate, we
first show that $\|q^0\|_{H^{1/4}}\le {\EstC}t^2$. Indeed,
$Q_0\in H^{1/4}$ by \eqref{eq:QFourier}. {Split the Fourier series of $q^0$} at frequency $t^{-1}$.
On the low modes subtract $d(q^0)Q_0$, and on the high modes use
the $H^1$ bound in \eqref{jz:square}. This gives
$\|q^0\|_{H^{1/4}}\le |d(q^0)|\,\|Q_0\|_{H^{1/4}}+{\EstC}t^{-1/4}\|q^0-d(q^0)Q_0\|_2+{\EstC}t^{3/4}\|q^0\|_{H^1}\le {\EstC}(t^2+t^{9/4}\sqrt{L_t})\le {\EstC}t^2$.
In two dimensions, $H^{1/4}\hookrightarrow L^{8/3}$ and
$H^{5/4}\hookrightarrow L^\infty$. Thus
$\|u^0\|_{8/3}+\|\nabla\mathsf Su^0\|_\infty+
\|\nabla\mathsf S q^0\|_\infty\le {\EstC}t^2$.
Similarly, elliptic regularity and embedding inequality yield $\|\nabla\mathsf Sv^0\|_8\le {\EstC}\|v^0\|_2$.
For $F=N(q^0)$, the divergence form of the mixed terms gives
\[
\begin{aligned}
 \|F_U\|_2
 &\le \|\nabla\mathsf S q^0\|_\infty\|q^0\|_{H^1}
 \le {\EstC}t^{7/2},\\
 \|F_V\|_{H^{-1}}
 &\le {\EstC}\bigl(\|u^0\|_{8/3}\|\nabla\mathsf Sv^0\|_8
          +\|v^0\|_2\|\nabla\mathsf Su^0\|_\infty\bigr)
 \le {\EstC}t^{9/2}\sqrt{L_t}.
\end{aligned}
\]

Under interchange of $x$ and $y$, $\widetilde q_U$ is symmetric
and $\widetilde q_V$ is antisymmetric by the proof of
Lemma~\ref{jl:tangent}. Thus $(N(\widetilde q))_U$ is antisymmetric
and is orthogonal to $\ell$. The same-parity estimate in
Lemma~\ref{jn:weighted} gives
$|\langle F_U,\ell\rangle|\le {\EstC}(\|q^0\|_{H^1}+\|\widetilde q\|_{H^1})\|q^0-\widetilde q\|_{H^1}\le {\EstC}t^{9/2}$.
Applying Lemma~\ref{jl:tangent} at $t/\sqrt\sigma$ now yields
$\|\widetilde R F_U\|_{H^1}\le {\EstC}(t^{-3/2}|\langle F_U,\ell\rangle|+t^{-1}\sqrt{L_t}\|F_U\|_2)\le {\EstC}t^{5/2}\sqrt{L_t}$.
For $R=(T_h-t^2B_\gamma)^{-1}$ the resolvent identity reads
$R-\widetilde R= R\big[t^2(B_\gamma-B)-\mu PJ({\mathcal C},\cdot)P\big]\widetilde R$.
The operator preceding $\widetilde R$ on the right has norm at most
${\EstC}(|\gamma|+t^{-2}|\mu|)=O(t)$ on $PH^1$. It follows that
$\|RF_U\|_{H^1}\le {\EstC}t^{5/2}\sqrt{L_t}$. Set $q^1=-R\mathcal G(q^0)$ as in Lemma~\ref{jn:residual}.}
The proof of Lemma~\ref{jn:residual} gives
$\|R(\mathcal G(q^0)-F)\|_{X_t}\le {\EstC}t$.
{Since $\|RF_V\|_{H^1}\le {\EstC}t^{-2}\|F_V\|_{H^{-1}}$ and
$\|w\|_{H^1}\le t^{3/2}\|w\|_{X_t}$, we conclude that
$\|q^1\|_{H^1}\le\|RF_U\|_{H^1}
+\|RF_V\|_{H^1}+\|R(\mathcal G(q^0)-F)\|_{H^1}\le {\EstC}\bigl(t^{5/2}\sqrt{L_t}+t^{-2}\|F_V\|_{H^{-1}}+t^{5/2}\bigr)\le {\EstC}t^{5/2}\sqrt{L_t}$.}

Set $q^a=q^0+q^1$ and $w=q^a+q^0$. Then $\|w\|_2=O(t^2)$ and
$\|w\|_{H^1}=O(t^{3/2})$. 
If $a$ and $b$ have opposite parity, the divergence estimate used
in the proof of Lemma~\ref{jn:weighted} gives
$\|\mathcal B(a,b)\|_{H^{-1}}\le {\EstC}\|a\|_2\|b\|_{H^1}$.
\TrimText{The same estimate holds for $\mathcal B(b,a)$.}
Taking $a$ from $w$ in each mixed term, we obtain
$\|\mathcal B(w,q^1)\|_{Y_t}\le {\EstC}\bigl(t^{-3}\|w\|_{H^1}+t^{-7/2}\|w\|_2\bigr)\|q^1\|_{H^1}\le {{\EstC}t\sqrt{L_t}}$.
Since $Lq^1=-\mathcal G(q^0)$, we have
$\mathcal G(q^a)=\tfrac12\mathcal B(w,q^1)
-\gamma[A_h(q^a)-A_h(q^0)]$.
The last term is $O(t\|q^1\|_{X_t})$ in $Y_t$ by
Lemma~\ref{jn:residual}, and $\|q^1\|_{X_t}\le {\EstC}t^{-2}\|q^1\|_{H^1}$.
{Hence $\|\mathcal G(q^a)\|_{Y_t}\le {\EstC}t\sqrt{L_t}$.}

To compare $q^a$ with the exact solution, put $z=q^a-q$.
{The preceding estimate gives $\|q^1\|_{X_t}\le {\EstC}t^{1/2}\sqrt{L_t}=o(1)$,
while Theorem~\ref{jn:high} gives $\|q-q^0\|_{X_t}=o(1)$.
Hence $\|z\|_{X_t}=o(1)$.}
Expanding at $q$ gives $\mathcal G(q^a)=\mathfrak Jz+\mathcal Q_\gamma(z)$.
The inverse and quadratic estimates of Theorem~\ref{jn:high} yield
$\|z\|_{X_t}\le {{\EstC}t\sqrt{L_t}}+{\EstC}\|z\|_{X_t}^2$.
Absorbing the last term gives $\|z\|_{H^1}\le t^{3/2}\|z\|_{X_t}
\le {{\EstC}t^{5/2}\sqrt{L_t}}$.
Now $q-q^0=q^1-z$ and $\|q_V\|_2\le\|v^0\|_2+\|q-q^0\|_2$,
which proves the norm estimate in \eqref{jz:high-estimate}.

{In particular, $\|q\|_2\le\|q^0\|_2+\|q-q^0\|_2=O(t^2)$. Since $|a+1/2|+|b+1/2|=O(t^3)$ and
$\gamma=O(t^3)$, we have $V_{\mathcal C}=-1+O(t^3)$ in \eqref{jm:LC}. The estimates in
Lemma~\ref{jm:scalar} bound the quadratic and aspect terms in
\eqref{jm:LC} by $O(t^4)$ and $O(t^5)$, respectively.
Thus $0=-t^2+\sigma d(q)+O(t^4)$, which proves the second part
of \eqref{jz:high-estimate}. 

Since $|d(q^0)-d(q)|\le {\EstC}\|q^0-q\|_2$,
\eqref{jz:square} and \eqref{jz:high-estimate} give
$\|q-t^2 Q_0\|_2\le\|q-q^0\|_2+\|q^0-d(q^0)Q_0\|_2+|d(q^0)-t^2|\,\|Q_0\|_2\le {\EstC}t^{5/2}\sqrt{L_t}$.
For $|k|\le t^{-1}$ the $H^r$ norm of $q/t^2-Q_0$ is at most
${\EstC}t^{-r}$ times its $L^2$ norm. {Above} this cutoff the $H^r$
tails of $q/t^2$ and $Q_0$ are both $O_r(t^{1/2-r})$, by
$\|q/t^2\|_{H^1}=O(t^{-1/2})$ and \eqref{eq:QFourier}.
Since $p_{\delta,\zeta}-\phi=(h-H)/t^2+\mathsf S(q/t^2-Q_0)$
and $\|(h-H)/t^2\|_{H^{2+r}}=O(t)$, this proves \eqref{jz:rate}.}
\end{proof}
\begin{corollary}\label{jz:critical}
Let $M>0$. With the normalized measure and the Fourier Sobolev norm
of Theorem~\ref{thm:main}, uniformly for $|\mu|\le M\delta^{3/2}$,
we have
\[
 \frac{\|p_{\delta,\zeta}\|_{H^{5/2}}^2}{\log(1/\delta)}
 =\frac1{\sqrt2}+o_M(1),
 \qquad
 \frac{\log\|p_{\delta,\zeta}\|_{H^s}}{\log(1/\delta)}
 =\frac{s-5/2}{2}+{o_{M,s}(1)}
 {\quad\text{for each fixed }5/2<s\le3.}
\]
\end{corollary}

\begin{proof}
Write $p=p_{\delta,\zeta}$. All estimates are uniform for
$|\mu|\le Mt^3$. By Proposition~\ref{jz:profile},
\eqref{jz:square} and $|\sigma-1|\le {\EstC}t^3$,
$\|p-\phi\|_{H^2}\le {\EstC}t^{1/2}\sqrt{L_t},~\|p\|_{H^3}\le {\EstC}t^{-2}(|\sigma-1|+|\mu|+\|q\|_{H^1})\le {\EstC}t^{-1/2}$.
Let $\Pi_{N}^{\square}$ be the Fourier projection onto $|k|_\infty\le N$.
By \eqref{eq:QFourier}, $\|\Pi_{N}^{\square}\phi\|_{H^s}^2=\sum_{n=1}^N\frac{(1+2n^2)^s}{n^2(1-2n^2)^2}$.
Thus
$\|\Pi_{N}^{\square}\phi\|_{H^{5/2}}^2=\sqrt2\log N+O(1),~~\|\Pi_{N}^{\square}\phi\|_{H^s}\approx_s N^{s-5/2}~~(5/2<s\le3)$.
Taking $N=\lfloor t^{-1}\rfloor$ and using
$\|(I-\Pi_{N}^{\square})\phi\|_{H^2}\le {\EstC}N^{-1/2}$, we obtain
$\|p-\Pi_{N}^{\square}\phi\|_{H^2}\le {\EstC}t^{1/2}\sqrt{L_t},~\|p-\Pi_{N}^{\square}\phi\|_{H^3}\le {\EstC}t^{-1/2}$.
Interpolation gives
$\|p-\Pi_{N}^{\square}\phi\|_{H^{5/2}}\le {\EstC}L_t^{1/4}$. Hence
$\|p\|_{H^{5/2}}^2=\sqrt2\log(1/t)+o(L_t)=\frac1{\sqrt2}\log(1/\delta)+o(L_t)$.

For $5/2<s\le3$, interpolation between $H^{5/2}$ and $H^3$ gives
$\|p\|_{H^s}\le {\EstC}_st^{5/2-s}L_t^{3-s}$.
For the lower bound, take $K=\lfloor t^{-1}L_t^{-2}\rfloor$.
Since $\|\Pi_{K}^{\square}(p-\phi)\|_{H^s}\le {\EstC}_sK^{s-2}t^{1/2}\sqrt{L_t}\le {\EstC}_sK^{s-5/2}L_t^{-1/2}$,
we have
$\|p\|_{H^s}\ge \|\Pi_{K}^{\square}\phi\|_{H^s}-\|\Pi_{K}^{\square}(p-\phi)\|_{H^s}\ge c_sK^{s-5/2}$.
Thus
$\log\|p\|_{H^s}=(s-5/2)\log(1/t)+O_s(\log L_t)$,
which proves the second assertion.
\end{proof}

\subsection{Identification of the normalized solutions and Fourier support of the family}
\label{det:identification-section}

\begin{proposition}\label{det:uniqueness-entry}
For the fixed-$Y$ solutions of Theorem~\ref{thm:main}, let
$\mu=\tfrac12-a_\delta$, $\zeta_\delta=\mu/\delta^{3/4}$ and
$q=(1+\Delta)P\psi_\delta$. Evaluate $\Sigma,s$ and the frozen response
$q^0$ at these parameters as in Theorem~\ref{jm:family}. Then
\[
 \zeta_\delta\to0,\qquad (\Sigma,s)\to(\kappa,\kappa),\qquad
 \|q-q^0\|_{X_{\sqrt\delta}}\to0 .
\]
\end{proposition}

\begin{proof}
For the solution in Theorem~\ref{thm:main}, write
$h=-a_\delta X-\tfrac12Y$, $w=P\psi_\delta$ and $q=(1+\Delta)w$.
Then $\mu=1/2-a_\delta$ and $\sigma=1-\mu$. Hence
\eqref{eq:main-first} and \eqref{eq:main-parameter} give
\[
 \zeta_\delta=-\frac{\kappa}{2}\delta^{3/4}
+o(\delta^{3/4})\longrightarrow0,\qquad
 \Sigma:=\gamma_\delta/\delta^{3/2}\longrightarrow\kappa,\qquad
 s:=\frac{\sigma-1-\mu}{\delta^{3/2}}
     =-\frac{2\mu}{\delta^{3/2}}\longrightarrow\kappa.
\]
To check the high-mode uniqueness condition, take the frozen response
at these parameters,
$q^0=\frac{\gamma_\delta(\sigma^2-\mu^2)}4(T_h-\delta B)^{-1}(\sin x\sin y)$.
Here $B=-\Delta^2(1+\Delta)^{-1}$ on $\Ran P$ and
$T_h v=PJ(h,v)$ there. Put
$B_\gamma=-L_\gamma^2(1+\Delta)^{-1}$ on $\Ran P$ and write
$\gamma=\gamma_\delta$. Since
$L_\gamma\psi_\delta=q-\psi_\delta-\gamma\partial_x^2\psi_\delta$
and $J(h,h_{xx})=(\sigma^2-\mu^2)\sin x\sin y/4$,
the high projection of \eqref{eq:F} gives
\[
 \begin{aligned}
 (T_h-\delta B)(q-q^0)
  ={}&-PJ(w,q)+\delta(B_\gamma-B)q+\gamma P\bigl[J(h,w_{xx})+J(w,h_{xx})+J(w,w_{xx})\bigr].
 \end{aligned}
\]
{We use only the subcritical convergence already established in
Proposition~\ref{sharp:sobolev-profile}. For $2<m<5/2$, this convergence
and $H^m(\T^2)\hookrightarrow W^{1,\infty}(\T^2)$ imply}
$\|w\|_{H^2}+\|\nabla w\|_\infty+\|q\|_2=O(\delta)$.
Equation~\eqref{eq:main-H3} also gives $\|q\|_{H^1}=O(\delta^{3/4})$.
By \eqref{close:jacobian-bound}, the first Jacobian on the right is
$O(\delta^2)$ in $H^{-1}$ and the bracket is $O(\delta)$ there.
The Fourier symbols give
$\|(B_\gamma-B)q\|_{H^{-1}}\le {\EstC}|\gamma|\|q\|_{H^1}$.
Thus the entire right-hand side is $O(\delta^2)$ in $H^{-1}$.
The transport $T_h$ is skew and
$\langle Bv,v\rangle\ge c\|v\|_{H^1}^2$ on $\Ran P$.
Pairing with $q-q^0$ therefore yields $\|q-q^0\|_{H^1}=O(\delta)$.

It remains to control the odd--odd part, denoted by a subscript $U$.
Equation~\eqref{eq:main-expansion} gives
$q_U/\delta\to(1+\Delta)\phi=Q_0$ in $L^2$. The frozen-response
asymptotic in Corollary~\ref{jl:frozen} gives
$(q^0)_U/\delta-(\Sigma/\Sigma_0(\zeta_\delta))Q_0\to0$ there.
Since $\Sigma/\Sigma_0(\zeta_\delta)\to1$, we have
$\delta^{-3/4}\|q-q^0\|_{H^1} +\delta^{-1}\|(q-q^0)_U\|_2\longrightarrow0$.
The left-hand side is $\|q-q^0\|_{X_{\sqrt\delta}}$.
\end{proof}

\begin{corollary}\label{det:identification}
For each sufficiently small $\delta>0$, the solution $\psi_\delta$ of
Theorem~\ref{thm:main} coincides, in the same horizontal phase, with
$\psi_{\delta,\zeta_\delta}$ of Theorem~\ref{jm:family}, where
\[
 \mu_\delta=\tfrac12-a_\delta
   =-\tfrac{\kappa}{2}\delta^{3/2}+o(\delta^{3/2}),
 \qquad \zeta_\delta=\mu_\delta/\delta^{3/4}.
\]
Its selected aspect defect $\gamma_\delta=1-\alpha_\delta^2$ satisfies
\[
 \mu_\delta+\tfrac12\gamma_\delta
   =2\|\Delta\phi\|_2^2\delta^2+o(\delta^2).
\]
On this curve, the first-harmonic component
\(h=(I-P)\psi_\delta=aX+bY=\sigma_\delta H+\mu_\delta {\mathcal C}\)
{has coefficients
\[
\begin{aligned}
 a&=-a_\delta=-\tfrac12-\tfrac\kappa2\delta^{3/2}+o(\delta^{3/2}),
 & b&=-\tfrac12,\\
 \sigma_\delta&=a_\delta+\tfrac12
 =1+\tfrac\kappa2\delta^{3/2}+o(\delta^{3/2}),
 &\mu_\delta&=\tfrac12-a_\delta
 =-\tfrac\kappa2\delta^{3/2}+o(\delta^{3/2}).
\end{aligned}
\]}
In particular, \(\sigma_\delta+\mu_\delta=1\) and
\(h=H+\mu_\delta X\) hold exactly.
\end{corollary}
\begin{proof}
By Proposition~\ref{det:uniqueness-entry}, the normalized solution lies
in the high-mode uniqueness ball. Since $\Sigma_0(0)=s_E(0)=\kappa$,
the same proposition places its parameters in \eqref{jm:near} for all
sufficiently small $\delta$. The solution has the prescribed central
symmetry and cosine phase. Local uniqueness in Theorem~\ref{jm:family}
therefore identifies $\psi_\delta$ with $\psi_{\delta,\zeta_\delta}$ at
the same selected aspect defect $\gamma$. Equation~\eqref{eq:main-first} gives the
stated expansion of $\mu_\delta=\tfrac12-a_\delta$.
By the energy identity in the proof of Proposition~\ref{sharp:parameter},
we have $(1-\gamma_\delta)a_\delta
=\tfrac12-2\|\Delta\phi\|_2^2\delta^2+o(\delta^2)$.
Substituting $a_\delta=\tfrac12-\mu_\delta$ and noting that
$\mu_\delta\gamma_\delta=O(\delta^3)=o(\delta^2)$, we obtain
$\mu_\delta+\tfrac12\gamma_\delta
=2\|\Delta\phi\|_2^2\delta^2+o(\delta^2)$.
\end{proof}
{\emph{\textbf{Upper bound for the full remainder in
Theorem~\ref{thm:main}.}}
For the fixed-$Y$ solution, the identification uses the estimates on $\psi_\delta$
from Sections~\ref{sec:closure}--\ref{sec:sharp}, the frozen response from
Section~\ref{jl:section-main} and local uniqueness from Section~\ref{jn:section-main}.
Since $\mu_\delta=-(\kappa/2)t^3+o(t^3)$, we may use
Proposition~\ref{jz:profile} with any fixed $M>\kappa/2$.
Taking $r=0$ in \eqref{jz:rate} gives
\[
 \|R_\delta\|_{H^2}
 =t^2\|p_{\delta,\zeta_\delta}-\phi\|_{H^2}
 \le {\EstC}t^{5/2}\sqrt{L_t}
 \le {\EstC}'\delta^{5/4}\sqrt{\log(1/\delta)} .
\]
The matching lower bound follows by restricting to the high
frequencies in Appendix~\ref{app:next-profile}.
\par}
\begin{corollary}\label{det:mode-selection}
Every solution $\psi$ in Theorem~\ref{jm:family}, including the
fixed-$Y$ solutions of Theorem~\ref{thm:main}, satisfies
$\psi(x+\pi,\pi-y)=-\psi(x,y)$.
In its real Fourier expansion, $\sin(mx)\sin(ny)$ can occur only when
$m+n$ is even, and $\cos(mx)\cos(ny)$ only when $m+n$ is odd.
The latter rule also applies to the Fourier modes $(m,0)$ and $(0,n)$.
\end{corollary}
\begin{proof}
Write $\mathcal I f=-f(x+\pi,\pi-y)$. The coordinate map reverses
orientation, preserves $L_\gamma$, and takes $Y$ to $-Y$. Hence
$\F_\delta(\mathcal I\psi,\gamma)=\mathcal I\F_\delta(\psi,\gamma)$.
The action fixes $h$ and $g$ and commutes with the frozen operator, so it
fixes $q^0$. It acts isometrically on $X_t$, so $\|\mathcal I v\|_{X_t}=\|v\|_{X_t}$. Theorem~\ref{jn:high} therefore gives
$\mathcal Iq=q$ throughout the locally selected family. Apply
Corollary~\ref{det:identification} to the fixed-$Y$ solutions.
Central evenness permits only sine--sine and cosine--cosine products.
On these products the involution $\mathcal I $ acts by $(-1)^{m+n}$ and
$(-1)^{m+n+1}$, respectively. Comparing Fourier coefficients in $\mathcal I\psi=\psi$ gives
the stated parity conditions on $m+n$.
\end{proof}

\subsection{The third-derivative energy and the separation of the two solutions}
\label{det:endpoint-section}

Write $\psi_{\delta,\zeta}$ for the solutions in \eqref{det:inputs}. On
$\Ran P$, write $\mathsf S=(1+\Delta)^{-1}$, and set
${D_{\rm det}}=-Y-\mathsf S\chi_{\rm g},~W_{\delta,\zeta}=\delta^{-3/4}(\psi_{\delta,\zeta}-\psi_0)-\zeta {D_{\rm det}}$.
\TrimText{By \eqref{det:inputs}, $\delta^{-3/4}(\psi_{\delta,\zeta}-\psi_0)$
converges to $\zeta {D_{\rm det}}$ in $H^s$ for every $s<3$.
At $s=3$, we use the energy and enstrophy identities to compute
the limiting value of $\|\nabla\Delta W_{\delta,\zeta}\|_2^2$.}
\begin{proposition}\label{det:endpoint}
For each fixed $Z>0$, uniformly for $|\zeta|\le Z$,
$W_{\delta,\zeta}\to0$ in $H^s$ for every $s<3$, and
\begin{align}
 \delta^{-3/2}\|\nabla\Delta(\psi_{\delta,\zeta}-\psi_0)\|_2^2
 &=\frac{\kappa}{8}
   +\zeta^2\bigl(\tfrac12+\Gamma+E_{\rm g}\bigr)+o_Z(1),
 \label{det:energy-total}\\
 \|\nabla\Delta W_{\delta,\zeta}\|_2^2
 &=\frac{\kappa}{8}+o_Z(1).
 \label{det:energy-defect}
\end{align}
For every fixed Fourier cutoff $M$, the same limit in
\eqref{det:energy-defect} holds with $(I-\Pi_M)W_{\delta,\zeta}$
in place of $W_{\delta,\zeta}$.
In particular, for each fixed $0<|\zeta|\le Z$, we have
$\lim_{\delta\downarrow0}\left\|\frac{\psi_{\delta,\zeta}-\psi_0}{\mu}-{D_{\rm det}}\right\|_{\dot H^3}^2=\frac{\kappa}{8\zeta^2}$.
\end{proposition}
\begin{proof}
Write $r=P\psi_{\delta,\zeta}=\mathsf S q$.
By \eqref{det:inputs}, $\delta^{-3/4}r+\zeta\mathsf S\chi_{\rm g}\to0$
in $H^2$ and $\|r\|_{H^3}=O_Z(\delta^{3/4})$.
The low part satisfies
$h-\psi_0=-\mu Y+O_Z(\delta^{3/2})$ in every fixed Sobolev
norm by $\psi_0+(X-Y)/2=-Y$. Thus $W_{\delta,\zeta}$ tends to
zero in $H^2$ and is bounded in $H^3$. Interpolation gives the
asserted limits below $H^3$.
Subtract the two squared norms in \eqref{eq:energy-enstrophy}.
Since $-L_\gamma Y=Y$, the contribution of the $Y$ mode
vanishes for every $b$. With $a$ the coefficient of $X$ in $h$,
$\sum_{\rm high}\lambda_{\gamma,k}^2(\lambda_{\gamma,k}-1)|\widehat r_k|^2=\frac{\gamma(1-\gamma)^2a^2}{2}$.
Since $\lambda_{0,k}=|k|^2$, it follows from
\eqref{sharp:parameter-Lipschitz} and Parseval's identity that
$\|\nabla\Delta r\|_2^2-\|\Delta r\|_2^2=\frac{\gamma(1-\gamma)^2a^2}{2}+O\bigl(|\gamma|\|r\|_{H^3}^2\bigr)$.
The error term is $O_Z(\delta^3)$ by the preceding $H^3$ bound
and \eqref{det:inputs}. Dividing by $\delta^{3/2}$ and using
$a=-1/2+o_Z(1)$ and
$\gamma=(\kappa+8\Gamma\zeta^2)\delta^{3/2}+o_Z(\delta^{3/2})$,
we obtain
$\delta^{-3/2}\|\nabla\Delta r\|_2^2=\frac{\kappa}{8}+\Gamma\zeta^2+\delta^{-3/2}\|\Delta r\|_2^2+o_Z(1)$.
%
The last squared norm $\delta^{-3/2}\|\Delta r\|_2^2$, with its prefactor, equals
$\zeta^2 E_{\rm g}+o_Z(1)$ by the strong $H^2$ limit.
The orthogonal low modes of $h-\psi_0$ contribute
$\zeta^2/2+o_Z(1)$ on this scale. This proves \eqref{det:energy-total} by $\psi_{\delta,\zeta}-\psi_0=(h-\psi_0)+r$.

On the high modes the identity
$\|\nabla\Delta\mathsf S\chi_{\rm g}\|_2^2-
 \|\Delta\mathsf S\chi_{\rm g}\|_2^2
 =\|B^{1/2}\chi_{\rm g}\|_2^2$
follows from the multiplier $B(k)=|k|^4/(|k|^2-1)$.
Thus $\|\nabla\Delta {D_{\rm det}}\|_2^2=1/2+\Gamma+E_{\rm g}$.
The uniform $H^2$ convergence and $H^3$ bound give
$\langle\nabla\Delta W_{\delta,\zeta},\nabla\Delta {D_{\rm det}}\rangle=o_Z(1)$
by approximating ${D_{\rm det}}$ in $H^3$ with trigonometric polynomials.
Expand the square on the left of \eqref{det:energy-total} using
$\delta^{-3/4}(\psi_{\delta,\zeta}-\psi_0)=W_{\delta,\zeta}+\zeta {D_{\rm det}}$.
This gives \eqref{det:energy-defect}. For fixed $M$, the strong $H^2$
convergence gives $\|\nabla\Delta\Pi_M W_{\delta,\zeta}\|_2=o_Z(1)$
on the finite-dimensional range of $\Pi_M$. 
Combining this with \eqref{det:energy-defect} and using the
orthogonality of the low and high Fourier modes, we obtain
$\|\nabla\Delta(I-\Pi_M)W_{\delta,\zeta}\|_2^2=\frac{\kappa}{8}+o_Z(1)$.
\end{proof}

\begin{corollary}\label{det:separation}
Fix $Z>0$ and a nonempty compact interval $I\subset(\kappa,\kappa+8\Gamma Z^2)$
and set $z(\tau)=\sqrt{(\tau-\kappa)/(8\Gamma)}$.
{For all sufficiently small $\delta>0$ and each $\tau\in I$,
let $\zeta_\pm$ be the unique parameters with
$0<\pm\zeta_\pm\le Z$ at which the solutions of
Theorem~\ref{jm:family} have $\gamma=\tau\delta^{3/2}$.
Set $\psi^\pm_{\delta,\tau}=\psi_{\delta,\zeta_\pm}$.
Then, uniformly for $\tau\in I$ and for each fixed $s<3$,}
\[
 \delta^{-3/4}(\psi^\pm_{\delta,\tau}-\psi_\delta)
       =\pm z(\tau){D_{\rm det}}+o_{H^s}(1).
\]
Here $\psi_\delta$ denotes the normalized solution of
Theorem~\ref{thm:main} at the same rescaled viscosity, pulled back to
the same square torus at its own selected aspect ratio. In particular,
$\delta^{-3/4}\|\psi^+_{\delta,\tau}-\psi^-_{\delta,\tau}\|_{H^2}=2z(\tau)\|{D_{\rm det}}\|_{H^2}+o_I(1)$.
\end{corollary}
\begin{proof}
The aspect law in \eqref{det:inputs} gives
$\zeta_\pm=\pm z(\tau)+o_I(1)$ by $\inf_{\tau\in I}z(\tau)>0$.
For the normalized solution, Corollary~\ref{det:identification} gives
$\zeta_\delta\to0$. Subtraction of the strong limits in
Proposition~\ref{det:endpoint} gives the assertion. Since $\tau>\kappa$ and $\Gamma>0$,
we have $z(\tau)>0$. The coefficient of $Y$ in ${D_{\rm det}}$ is $-1$, so $2z(\tau)\|{D_{\rm det}}\|_{H^2}>0$.
\end{proof}

{
\section{The fold and the classification of steady flows}\label{fold:section}
Fix $M>\kappa$, $t=\sqrt\delta$ and $0\le\gamma\le Mt^3$.
We first show that every nonlaminar solution lies in the uniqueness
region of Theorem~\ref{jm:family} after a horizontal translation.
Until central symmetry has been proved, $P$ acts on the full real
Sobolev space and removes the mean and all four first harmonics.

\subsection{Bounds on the first harmonics without a symmetry assumption}
Let $\psi$ be a real, mean-zero $H^3$ solution. For the estimates only,
translate both coordinates so that
\[
 \psi=h+r,\qquad h=aX+bY,\quad a,b\le0,\quad Pr=r=\mathsf Sq .
\]
The translated forcing in \eqref{eq:F} is
$Q=\rho Y+\eta\sin y$, $\rho^2+\eta^2=1$.
We keep track of the vertical shift, since it changes the equation.
Set $A=(a^2+b^2)^{1/2}$.

\begin{lemma}\label{fold:low}
If $\psi$ is nonlaminar, then
\begin{equation}\label{fold:first}
 \|r\|_{H^3}+\|q\|_{H^1}\le C\sqrt\gamma\,|a|,\qquad
 ct^{5/4}\le |a|\approx |b|\approx A\le C,\qquad
 |a-b|\le C\sqrt\gamma .
\end{equation}
\end{lemma}
\begin{proof}
Since $L_\gamma Q=-Q$, testing with $\psi$ and $L_\gamma\psi$
as in Lemma~\ref{lem:identities} gives
\begin{align}
 (1-\gamma)^2a^2+b^2+\rho b+2\|L_\gamma r\|_2^2&=0,
 \label{fold:energy}\\
 \sum_{|k|^2\ge2}\lambda_{\gamma,k}^2
   (\lambda_{\gamma,k}-1)|\widehat r_k|^2
 &=\tfrac12\gamma(1-\gamma)^2a^2 .
 \label{fold:enstrophy}
\end{align}
The $Y$ mode drops out of the second identity for every $b$.
Thus $A\le C$, the first estimate in \eqref{fold:first} holds, and
$|A^2+\rho b|\le C\gamma a^2$. If $a=0$, then $r=0$ and the equation
gives $\psi=-Q$, the translated laminar solution. Hence $a\ne0$.

Testing with $\psi^3$ cancels the Jacobian and gives
\[
 0=\langle L_\gamma\psi,L_\gamma(\psi^3)\rangle+\langle Q,\psi^3\rangle
  =\langle h+Q,h^3\rangle+O(\sqrt\gamma\,|a|A^2).
\]
Indeed $\|\psi^3-h^3\|_{H^2}\le CA^2\|r\|_{H^2}$ by the algebra
property of $H^2$, and $\|(L_\gamma^2-I)h\|_2\le C\gamma|a|$.
The sine component of $Q$ pairs to zero with $h^3$. Since
\[
 \tfrac83\langle h+Q,h^3\rangle
 =(A^2+a^2)(A^2+\rho b)-a^2(a^2-b^2),
\]
we obtain
\begin{equation}\label{fold:cubic}
 |a|\,|a^2-b^2|\le C\sqrt\gamma\, A^2 .
\end{equation}

To bound $|a|$ from below, put $v=q/a$. Then
$\|v\|_{H^1}\le Ct^{3/2}$ and $\psi=bY+a(X+\mathsf Sv)$.
Divide \eqref{eq:F} with forcing $Q$ by $a$. Modulo functions of
$y$ alone, the result is
\begin{align*}
 t^2(1-\gamma)^2X+b\sin y\,v_x
 &= -t^2L_\gamma^2\mathsf Sv-aJ(X+\mathsf Sv,v)
       +\gamma J(\psi,-X+(\mathsf Sv)_{xx})\\
 &=:\mathcal R_{\rm low},\qquad
 \|\mathcal R_{\rm low}\|_{H^{-1}}\le C(t^3+|a|t^{3/2}).
\end{align*}
Test against $X\chi(y/w)$, where $\chi\in C_c^\infty(-1,1)$ is
even, nonnegative and nonzero, and $0<w<1$.
This test kills the omitted terms and has $H^1$ norm at most
$Cw^{-1/2}$. Integrate the transport term by parts in $x$ and
subtract $v(x,0)$ by oddness of $\sin y\,\chi(y/w)$. The trace bound
$\|v(\cdot,y)-v(\cdot,0)\|_{L_x^2}\le C|y|^{1/2}\|v_y\|_2$ yields
\[
 t^2w\le C t^{3/2}w^{5/2}
       +C(t^3+|a|t^{3/2})w^{-1/2}.
\]
Taking $w=t^{1/2}$ gives $t^{5/2}\le C(t^{11/4}+|a|t^{5/4})$,
hence $|a|\ge ct^{5/4}$. By \eqref{fold:cubic},
$|a^2-b^2|\le Ct^{1/4}A^2$, so both $|a|$ and $|b|$ are comparable
to $A$. Divide \eqref{fold:cubic} by $|a|\,|a+b|$ to conclude.
\end{proof}

\subsection{Transport on centrally odd functions}
The next estimate recovers the two sine modes lost in projecting
the transport. We write $K=J(H,\cdot)$ as in \eqref{eq:ps}.

\begin{lemma}\label{fold:odd}
For every $z=Pz\in H^1(\T^2)$ with $z(-x,-y)=-z(x,y)$,
\begin{equation}\label{fold:odd-est}
 \|z\|_2\le C\|PKz\|_{H^{-1}}^{1/5}\|z\|_{H^1}^{4/5}.
\end{equation}
\end{lemma}
\begin{proof}
By homogeneity take $\|z\|_{H^1}=1$. Write
$Kz=c_1\sin x+c_2\sin y+e$, where $e=PKz$.
It suffices to prove $\|z\|_2\le Cd^{1/5}$ whenever
$\|e\|_{H^{-1}}\le d$ and $0<d\ll1$. This also covers $e=0$
by letting $d\downarrow0$.

\smallskip\noindent\emph{The first harmonics.}
Work on the double cover in the coordinates $(p,s)$ of \eqref{eq:ps}
and set $u=|H|$.
Let $\chi\in C_c^\infty(1,2)$ be nonnegative and nonzero.
Choose a smooth odd $g_0$ with $vg_0(v)\ge0$ and
$g_0(v)=\operatorname{sgn}v$ for $|v|\ge1/2$. For $0<\eps\ll1$ set
\[
 A_\eps=\operatorname{sgn}(\cos s)g_0(\sin p)\chi(u/\eps).
\]
Here $g_0'$ vanishes for $|v|\ge1/2$.
The test is smooth and invariant under $(p,s)\mapsto(p+\pi,s\pm\pi)$.
By \eqref{eq:geometry},
\[
 KA_\eps=\tfrac12\cos^2 p\,\sin s\,\operatorname{sgn}(\cos s)
             g_0'(\sin p)\chi(u/\eps).
\]
It is uniformly bounded, supported where $|\cos p|\ge\sqrt3/2$
and $|\cos s|\le C\eps$, and odd across each line $\cos s=0$.
Subtracting the trace of $z$ on that line and using the strip
Poincar\'e inequality therefore gives
$|\langle z,KA_\eps\rangle|\le C\eps^{3/2}$.
Also $\int_{u\le2\eps}|\nabla H|^2\dd A\le C\eps$.
Indeed, integrate $\cos^2 p+\cos^2 s$ over
$|\cos p\cos s|\le2\eps$, using an $s$-length bounded by
$C\min(1,\eps/|\cos p|)$ for the first summand and interchanging
$p,s$ for the second. Hence $\|A_\eps\|_{H^1}\le C\eps^{-1/2}$.

Now $\langle\cos p\sin s,A_\eps\rangle=0$ by reflection in $s$,
whereas $\langle\sin p\cos s,A_\eps\rangle\ge c\eps$.
For the latter bound restrict to $|s|\le\pi/6$ and
$p$ near $\pi/2$, where changing variables to $u$ gives the bound
on a subinterval on which $\chi(u/\eps)$ is bounded below.
Writing the low modes as
$(c_1+c_2)\sin p\cos s+(c_1-c_2)\cos p\sin s$ thus gives
\[
 \eps|c_1+c_2|\le C(\eps^{3/2}+d\eps^{-1/2}).
\]
Interchanging $p,s$ gives the same bound for $\eps|c_1-c_2|$.
Thus $|c_1|+|c_2|\le Cd^{1/4}$ on choosing $\eps=\sqrt d$.

\smallskip\noindent\emph{The cell interiors.}
In each open cell $D$ with center $(x_0,y_0)=(0,0)$ or $(\pi,\pi)$,
use local angles $x-x_0,y-y_0\in(-\pi,\pi)$ and set
\[
 w=z-2c_1(y-y_0)+2c_2(x-x_0).
\]
Then $Kw=e$ in $D$, $\|w\|_{H^1(D)}\le C$, and $w$ is odd under
inversion about the center. Let $\Phi_\tau$ be the flow of
$(-H_y,H_x)$. The orbit on each regular level $|H|=u$ in $D$ has period
\[
 \frac{T(u)}8
 =\int_0^{\pi/2}\frac{\dd\theta}{\sqrt{1-(1-u^2)\sin^2\theta}}
 =\int_0^\infty\frac{\dd v}{\sqrt{(1+v^2)(1+u^2v^2)}} .
\]
The first equality follows from $4\dot p^2=\cos^2p-u^2$ on a
quarter orbit, using $\sin p=\sqrt{1-u^2}\sin\theta$ up to reflection.
Splitting at $1$ and $1/u$ and differentiating the last integral give
\[
 T(u)/8\le 2+\log(1/u),\qquad
 |T'(u)|\le8u\int_0^\infty\frac{v\dd v}{(1+u^2v^2)^{3/2}}=8/u .
\]
Let $\mathcal R_D$ be the quarter turn about the cell center in the
direction of the flow. On the torus, $\mathcal R_D=\mathcal R$ for
the cell centered at $(0,0)$ and $\mathcal R_D=\mathcal R^{-1}$ for
the cell centered at $(\pi,\pi)$. It preserves $H$ and commutes with
$\Phi_\tau$. The four rotated arcs have equal travel time, so
$\Phi_{T(u)/4}=\mathcal R_D$ on this orbit. Since $w\circ\mathcal R_D^2=-w$,
\[
 f=-\tfrac12\int_0^{T(u)/4}(w+w\circ\mathcal R_D)\circ\Phi_\tau\dd\tau
 \quad\text{satisfies}\quad Kf=w.
\]
Indeed the two endpoint values of the integrand differ by $-2w$.

Write $D_\eps=D\cap\{u>\eps\}$. The derivative of the velocity field
has operator norm at most $1/2$, so $\|D\Phi_\tau\|\le e^{\tau/2}$
for $\tau\ge0$. Area preservation and invariance of $u$ yield
\[
 \|f\|_{L^2(D_\eps)}\le C\log(2/\eps),\qquad
 \|\nabla f\|_{L^2(D_\eps)}
 \le C\left(\int_0^{T(\eps)/4}e^{\tau/2}\dd\tau+\eps^{-1}\right)
 \le C\eps^{-1}.
\]
Here the endpoint term is bounded using $|T'(u)|\le8/\eps$ and the
$L^2$ norms of $w\circ\mathcal R_D$ and $w\circ\mathcal R_D^2$.
These estimates follow first for smooth odd $w$ and then by $H^1$
approximation preserving oddness. Take a smooth $0\le\xi\le1$ with
$\xi=0$ on $(-\infty,1]$ and $\xi=1$ on $[2,\infty)$.
Extending $\xi(u/\eps)f$ by zero outside $D$, we obtain
\[
 \int_{D_{2\eps}}|w|^2\dd A
 \le \int_D \xi(u/\eps)wKf\dd A
 =-\langle e,\xi(u/\eps)f\rangle
 \le Cd\eps^{-1}\log(2/\eps).
\]
Finally $|\{u\le2\eps\}|\le C\eps\log(2/\eps)$ by the same length
bound used above. By $H^1\hookrightarrow L^{12}$ and the bound on
$c_1,c_2$, summing over the two cells gives
\[
 \|z\|_2\le C\left[d^{1/4}
   +\big(d\eps^{-1}\log(2/\eps)\big)^{1/2}
   +\big(\eps\log(2/\eps)\big)^{5/12}\right].
\]
With $\eps=\sqrt d$ the right-hand side is $O(d^{1/5})$.
\end{proof}

\subsection{Recovery of symmetry and entry into the constructed family}

\begin{lemma}\label{fold:phase}
Every nonlaminar solution in the stated range is centrally even
after a horizontal translation alone. In this phase
\begin{equation}\label{fold:parameters}
 |\mu|\le C\sqrt\gamma,\qquad |\sigma-1-\mu|\le C\gamma .
\end{equation}
\end{lemma}
\begin{proof}
In the translated coordinates of Lemma~\ref{fold:low} write $q=q^++z$
as the sum of its centrally even and centrally odd parts. Central
inversion preserves the orientation, so the odd part of the high
equation is linear in $z$,
\begin{equation}\label{fold:odd-row}
 (T_h-t^2B_\gamma)z+\mathcal B(q^+,z)-\gamma D A_h(q^+)z=0 .
\end{equation}
The force $Q$ has no high modes. By elliptic smoothing and
\eqref{fold:first},
\[
 \|\mathcal B(q^+,z)\|_2\le C\|q^+\|_{H^1}\|z\|_{H^1},\qquad
 \|D A_h(q^+)z\|_2\le C(A+\|q^+\|_{H^1})\|z\|_{H^1}.
\]
Since $h=\sigma H+\mu\mathcal C$, $\sigma\approx A$ and
$|\mu|\le Ct^{3/2}$, \eqref{fold:odd-row} and Lemma~\ref{fold:odd} give
\[
 \|PKz\|_{H^{-1}}\le C\frac{t^{3/2}}A\|z\|_{H^1},
 \qquad
 \|z\|_2\le C\left(\frac{t^{3/2}}A\right)^{1/5}\|z\|_{H^1}.
\]
Pair \eqref{fold:odd-row} with $z$. Both $J(h,z)$ and
$J(\mathsf Sq^+,z)$ pair to zero. Using
$\|\nabla\mathsf Sz\|_\infty\le C\|z\|_{H^{1/8}}
 \le C\|z\|_2^{7/8}\|z\|_{H^1}^{1/8}$, we find
\begin{align*}
 ct^2\|z\|_{H^1}^2
 &\le |\langle J(\mathsf Sz,q^+),z\rangle|+Ct^3\|z\|_{H^1}^2\\
 &\le Ct^{3/2}A\|z\|_2^{15/8}\|z\|_{H^1}^{1/8}
        +Ct^3\|z\|_{H^1}^2\\
 &\le C(t^{33/16}A^{5/8}+t^3)\|z\|_{H^1}^2 .
\end{align*}
Thus $z=0$. The odd part of the full equation gives $\eta=0$,
and \eqref{fold:energy} with $b<0$ forces $\rho=1$. The vertical
translation was therefore zero modulo $2\pi$.

It follows that $-b=A^2+O(\gamma a^2)$. Since $|b|\approx A$,
we have $A\ge c>0$. Use $\sigma+\mu=-2b$ and
\[
 (\sigma-1-\mu)(\sigma+\mu)+2\mu^2=2(A^2+b)
\]
to obtain \eqref{fold:parameters}.
\end{proof}

\begin{proposition}\label{fold:entry}
There are constants $c_M,C_M>0$ such that every nonlaminar solution
in the phase of Lemma~\ref{fold:phase} satisfies
\[
 c_M\le\Sigma=\gamma/t^3\le M,\qquad
 |\zeta|+|s|\le C_M,\qquad \|q-q^0\|_{X_t}=o_M(1),
\]
where $\zeta=\mu/t^{3/2}$ and $s=(\sigma-1-\mu)/t^3$.
For all sufficiently small $t$ it is a member of
Theorem~\ref{jm:family}.
\end{proposition}
\begin{proof}
The bounds for $s,\zeta$ follow from \eqref{fold:parameters}.
We now work in $E^3$. By \eqref{jm:LC}, $\sigma=1+O_M(t^{3/2})$
and the pairing estimates in Lemma~\ref{jm:scalar},
\begin{equation}\label{fold:forced}
 d(q)=-8\langle g,q\rangle=t^2(1+O_M(t)).
\end{equation}
Indeed $V_{\mathcal C}=-1+O_M(t^{3/2})$, and the two nonlinear
pairings with their prefactors are $O(\gamma)$ and $O(\gamma^{3/2})$
by \eqref{fold:first}.

Write $x_U=\|q_U\|_2$ and recall $D=PK|_U$.
The $V$ component of \eqref{jn:equation} reads
\[
 \sigma Dq_U=t^2 B_\gamma q_V-\mu PJ(\mathcal C,q_U)
                   -\mathcal B(q_U,q_V)+\gamma(A_h(q))_V .
\]
Using the mixed estimate
$\|\mathcal B(q_U,q_V)\|_{H^{-1}}\le Cx_U\|q_V\|_{H^1}$
from Lemma~\ref{jn:weighted} gives
\begin{equation}\label{fold:Dbound}
 \|Dq_U\|_{H^{-1}}
 \le C(t^2\sqrt\gamma+\sqrt\gamma\,x_U+\gamma^{3/2}).
\end{equation}
Initially this is $O_M(t^3)$ by \eqref{fold:first}.
Since $(q_U)_{11}=-d(q)$, applying \eqref{jl:odd-test} with $e=t$
to $q_U$ gives
\[
 x_U^2\le C_M\big(t^2x_U+t^{9/2}\log(2/t)+t^5\big).
\]
Hence $x_U\le C_Mt^2$, $\|q\|_{X_t}\le C_M$, and
\eqref{fold:Dbound} improves to $\|Dq_U\|_{H^{-1}}\le C_Mt^2\sqrt\gamma$.
By \eqref{jl:blocks-1}, \eqref{jl:square-cap} and \eqref{fold:forced},
\[
 ct^5\le m_t(0)d(q)^2\le\mathcal D_{t,0}(q_U)
 \le C_M t^2\gamma.
\]
This proves the missing positive lower bound for $\Sigma$.

Choose $Z>C_M$ with $\Sigma_0(\pm Z)>M$ and a fixed parameter box
whose interior contains the above parameter range and the entire
limiting graph $(\zeta,\Sigma_0(\zeta),s_E(\zeta))$ for $|\zeta|\le Z$.
The exact equation has the form
\[
 q=Rf,\qquad f=\gamma(\sigma^2-\mu^2)g-N(q)+\gamma A_h(q),
 \qquad \|f\|_{Y_t}\le C_M
\]
by Lemma~\ref{jn:weighted} and the estimates for $A_h$ in
Lemma~\ref{jn:residual}. Along any sequence $t\downarrow0$ we may
pass to a subsequence on which
\[
 t^{-2}q_U\to c_0\ell,\qquad t^{-3/2}q_V\to V_0
 \quad\text{in }L^2,\qquad V_0\in\mathcal G_H .
\]
The second convergence is also weak in $H^1$. As in
Lemma~\ref{jn:residual}, the same-parity and mixed products satisfy
\begin{align*}
 t^{-3}(N(q))_U&\rightharpoonup PJ(\mathsf SV_0,V_0)
      &&\text{in }L^2,\\
 t^{-7/2}(N(q))_V&\longrightarrow \mathcal B(c_0\ell,V_0)
      &&\text{in }H^{-1}.
\end{align*}
Indeed $t^{-3/2}q_U\to0$ and $t^{-3/2}q_V\to V_0$ strongly in
$H^{1/2}$ by interpolation. The smoothed gradients therefore converge
in $L^\infty$, and the two mixed fluxes converge in $L^2$ by
\eqref{check-9.2}. The exchange $x\leftrightarrow y$ preserves
$\ell$ and every function in $\mathcal G_H$ and reverses a Jacobian.
Both limits satisfy \eqref{jn:moments}. Lemma~\ref{jn:weighted} gives
$\|RN(q)\|_{X_t}\to0$ along this subsequence, and hence uniformly
by the subsequence criterion. Consequently
\[
 \|q-q^0\|_{X_t}
 =\|R[-N(q)+\gamma A_h(q)+t^2(B_\gamma-B)q^0]\|_{X_t}
 \le\|RN(q)\|_{X_t}+O_M(t)+O_M(t^3)=o_M(1).
\]
By Theorem~\ref{jn:high}, $q=q^{\rm H}$. Now $\mathbf F_t=0$ and
Lemma~\ref{jm:scalar} imply
$\Sigma-\Sigma_0(\zeta)=o_M(1)$ and $s-s_E(\zeta)=o_M(1)$.
The conditions in \eqref{jm:near} hold, proving the claim.
\end{proof}

\subsection{Counting the solutions and verifying nondegeneracy}

\begin{proof}[Proof of Theorem~\ref{fold:main}]
Use Proposition~\ref{fold:entry} and its choice of $Z=Z_M$.
By \eqref{fold:cm},
\[
 G_\delta'(\zeta)=16\Gamma\zeta+o_M(1),\qquad
 G_\delta''(\zeta)=16\Gamma+o_M(1).
\]
Thus there is a unique minimum at $\zeta_*=\zeta_*(\delta)=o(1)$,
smooth for positive $\delta$. Since $G_\delta(\pm Z)>M$,
strict convexity and Proposition~\ref{fold:entry} prove
\eqref{fold:count}. Distinct parameters give distinct horizontal
translation classes by the strict monotonicity of $b$ proved in
Section~\ref{jm:modulation}. At the minimum,
\[
 \delta^{-1/2}\gamma_*'(\delta)
 =\tfrac32 G_\delta(\zeta_*)+
       (\delta\partial_\delta G_\delta)(\zeta_*) .
\]
Formula~\eqref{fold:cm} gives \eqref{fold:slope}.

\smallskip\noindent\emph{Separation up to the fold.}
For every $|\zeta|\le Z$ Taylor's integral formula gives
\begin{equation}\label{fold:taylor}
 \gamma_{\delta,\zeta}-\gamma_*
 =(\mu-\mu_*)^2
 \int_0^1(1-v)G_\delta''(\zeta_*+v(\zeta-\zeta_*))\dd v
 =(8\Gamma+o_M(1))(\mu-\mu_*)^2 .
\end{equation}
This gives the first limit in \eqref{fold:split} even for levels
arbitrarily close to the minimum. For the second, put
$U_\delta(\zeta)=\delta^{-3/4}(\psi_{\delta,\zeta}-H)$.
From \eqref{fold:derivatives}, \eqref{fold:cm} and
$\mathsf S:H^1\to H^3$ we have
$\|U_\delta\|_{C^2([-Z,Z];H^3)}\le C_M$.
By Proposition~\ref{det:endpoint} its uniform $H^s$ limit for
$s<3$ is $\zeta D_{\rm det}$. Compactness of $H^3\hookrightarrow H^s$
and equicontinuity of the first derivatives therefore give
$U_\delta'\to D_{\rm det}$ uniformly in $H^s$.
Writing $\zeta_-<\zeta_*<\zeta_+$ for the two roots, we find
\[
 \frac{\psi^+-\psi^-}{\mu_+-\mu_-}
 =\int_0^1 U_\delta'\big(\zeta_-+v(\zeta_+-\zeta_-)\big)\dd v
 =D_{\rm det}+o_{H^s}(1).
\]
Combining with \eqref{fold:taylor} proves \eqref{fold:split}.

\smallskip\noindent\emph{The linearization at the fold.}
We first work in $E^3\to E^{-1}$ at fixed $\delta$.
Near the solution the domain coordinates are $(q,\Sigma,s,\zeta)$.
The residual can be replaced by
$(P\F_\delta,t^{-2}L_{\mathcal C},t^{-3}E)$, since
\[
 \sigma L_H+\mu L_{\mathcal C}
     +4\langle P\F_\delta,\mathsf Sq\rangle=2t^2 E,\qquad \sigma\ne0 .
\]
This change of range coordinates is invertible at a zero.
At fixed $\zeta$ the derivative in $(q,\Sigma,s)$ is an isomorphism.
Indeed its high block is $\mathfrak J$ from Theorem~\ref{jn:high}
and the Schur complement is $D_{(\Sigma,s)}\mathbf F_t$,
invertible by Lemma~\ref{jm:scalar}. Hence
$D_{(\psi,\gamma)}\F_\delta$ is onto with kernel spanned by
$(\partial_\zeta\psi_{\delta,\zeta},t^3 G_\delta'(\zeta))$.
At the fold put $v_*=(\partial_\zeta\psi_{\delta,\zeta})|_{\zeta=\zeta_*}$.
Then $v_*\ne0$ since $\partial_\zeta\mu=t^{3/2}$.
For $\mathcal L_*=D_\psi\F_\delta$ at the fold we have
\[
 \ker\mathcal L_*=\operatorname{span}\{v_*\},\qquad
 E^{-1}=\Ran\mathcal L_*\oplus\operatorname{span}\{\partial_\gamma\F_\delta\}.
\]
The range is closed by the same isomorphism. Differentiating twice
along the curve gives, modulo $\Ran\mathcal L_*$,
\begin{equation}\label{fold:transverse}
 D_\psi^2\F_\delta[v_*,v_*]
 \equiv -t^3G_\delta''(\zeta_*)\,\partial_\gamma\F_\delta
 \not\equiv0 .
\end{equation}
These are the simple fold conditions.

For completeness we verify that no further degeneracy occurs
after fixing the horizontal phase. Denote the solution at the fold
by $\psi_*$. Every centrally odd variation is uniquely of the form
$c_x\partial_x\psi_*+c_y\partial_y\psi_*+\mathsf Sz$ with $Pz=z$
centrally odd, since $ab\ne0$. Differentiation in space gives
\[
 \mathcal L_*\partial_x\psi_*=0,\qquad
 \mathcal L_*\partial_y\psi_*=\delta\sin y .
\]
On the odd high space $P\mathcal L_*\mathsf S:H^1\to H^{-1}$
is invertible. Its kernel equation is exactly \eqref{fold:odd-row}
with $q^+=q$, so the proof of Lemma~\ref{fold:phase} gives injectivity.
It is a compact perturbation of $-t^2 B_\gamma$, since the remaining
terms map $H^1$ to $L^2$. Thus it is onto as well.
Fixing the $\sin x$ coefficient of $\psi$ at zero sets $c_x=0$.
With the $\sin x$ row omitted from the residual, the odd derivative
is now invertible by the two identities above. For any nearby even component and parameters, a zero odd component
solves the retained odd equations. It is locally unique by the implicit
function theorem. The omitted row thus vanishes as well. This proves the same fold conditions for the
phase-fixed problem. Before fixing the phase, horizontal translations
supply the additional kernel vector $\partial_x\psi_*$.

\smallskip\noindent\emph{Fixed physical viscosity.}
For fixed $\nu$ we have $\delta=\nu(1-\gamma)^{-1/2}$.
On $0\le\gamma\le M\nu^{3/2}$ one has $\gamma\le M\delta^{3/2}$.
By \eqref{fold:slope},
\[
 \frac{\dd}{\dd\gamma}
 \left[\gamma-\gamma_*\big(\nu(1-\gamma)^{-1/2}\big)\right]
 =1-\frac{\delta\,\gamma_*'(\delta)}{2(1-\gamma)}
 =1+O_M(\nu^{3/2}).
\]
The bracket is negative at zero and positive at $M\nu^{3/2}$.
Its unique zero $\widehat\gamma_*(\nu)$ is asymptotic to
$\kappa\nu^{3/2}$, and its sign proves the stated count.
To check transversality, differentiate the solution curve in $\delta$
at fixed $\zeta=\zeta_*(\delta_0)$ and evaluate at any fold point
$\delta=\delta_0$. Since $G_{\delta_0}'(\zeta_*)=0$, this gives
$\partial_\delta\F_\delta\equiv-\gamma_*'(\delta_0)
\partial_\gamma\F_\delta$ modulo $\Ran\mathcal L_*$.
The derivative in $\gamma$ at fixed $\nu$ is therefore the derivative
at fixed $\delta$ multiplied, modulo the range, by the positive factor
in the preceding display. The second derivative in $\psi$ is unchanged,
so \eqref{fold:transverse} still gives a nondegenerate fold.
\end{proof}
\par}
{
\section{Continuation through the merging saddle levels}\label{sec:bridge}
For fixed $\alpha<1$ close to one, Gao and Lin
\cite[Theorems~3.12, 3.13, 4.4 and Corollary~8.7]{GaoLin2026} obtain two
viscous solutions near $H$ with distinct nonsmooth Euler limits.
Write $(\Psi_\mu,\gamma_{\rm E}(\mu))$ for their selected Euler
curve on the fixed square, parametrized by
$m(f)=4\langle f,\mathcal C\rangle$, so that $m(\Psi_\mu)=\mu$.
Their rescaled viscosity is our $\delta$. The smallness condition on
this parameter in their fixed-aspect theorem depends on $\alpha$.
We continue the solutions through the intervening range by prescribing
$\mu$ and solving for the aspect ratio.

\begin{theorem}\label{thm:bridge}
There are constants $\mu_0,\gamma_0,\delta_0>0$ and a fixed open ball
$\mathcal O$ about $H$ in the centrally even, mean-zero $C^2$ space
with the following properties. For each $0<\delta<\delta_0$ there is
a smooth curve of solutions of \eqref{eq:F}
\[
 \mu\longmapsto(\psi^{\rm c}_\delta(\mu),\gamma^{\rm c}_\delta(\mu)),
 \qquad m(\psi^{\rm c}_\delta(\mu))=\mu,\qquad |\mu|\le\mu_0,
 \qquad \psi^{\rm c}_\delta(\mu)\in\mathcal O .
\]
For each fixed $Z>0$ and all sufficiently small $\delta>0$ depending
on $Z$, this curve agrees with the family of Theorem~\ref{jm:family}
under the parametrization $\mu=\delta^{3/4}\zeta$ for $|\zeta|\le Z$.
The continued curve contains every solution in $\mathcal O$ with
$0\le\gamma\le\gamma_0$.
Its only fold is the nondegenerate fold of Theorem~\ref{fold:main}.
Thus the number of solutions in $\mathcal O$ is zero below
$\gamma_*(\delta)$, one at the fold and two above it up to $\gamma_0$.
For each fixed $0<\gamma\le\gamma_0$, these two solutions coincide
with those of Gao and Lin for all sufficiently small $\delta>0$
depending on $\gamma$.

As $(\delta,\mu)\to(0,0)$, with no restriction on their relative sizes,
\begin{align}
 \gamma^{\rm c}_\delta(\mu)
 &=\kappa\delta^{3/2}+8\Gamma\mu^2+o(\delta^{3/2}+\mu^2),
 \label{cont:law}\\
 \partial_\mu\gamma^{\rm c}_\delta(\mu)
 &=16\Gamma\mu+o(\delta^{3/4}+|\mu|).
 \label{cont:slope}
\end{align}
On the fixed interval $I=[-\mu_0,\mu_0]$,
\begin{equation}\label{cont:c1}
 (\psi^{\rm c}_\delta,\gamma^{\rm c}_\delta)
 \longrightarrow(\Psi_\cdot,\gamma_{\rm E})
 \quad\text{in }C^1(I;H^3\times\R).
\end{equation}
There is a continuous family $\Phi_\mu\in H^2$, odd in each coordinate,
with $\Phi_0=\phi$, such that
\begin{equation}\label{cont:first}
 \sup_{\mu\in I}\left(
 \|\psi^{\rm c}_\delta(\mu)-\Psi_\mu-\delta\Phi_\mu\|_{H^2}
 +|\gamma^{\rm c}_\delta(\mu)-\gamma_{\rm E}(\mu)|\right)=o(\delta).
\end{equation}
\end{theorem}

The expansion \eqref{cont:first} compares flows at the same detuning.
If $\gamma\to0$ and $\delta^{3/2}/\gamma\to0$, the two solutions at
the same aspect ratio satisfy
\begin{equation}\label{cont:outer}
 \mu_\pm=\pm\sqrt{\frac{\gamma}{8\Gamma}}+o(\sqrt\gamma),
 \qquad
 \psi^\pm=H\pm\sqrt{\frac{\gamma}{8\Gamma}}D_{\rm det}
               +o_{H^3}(\sqrt\gamma).
\end{equation}
More generally, both limits in \eqref{fold:split} hold with $s=3$
along every path $(\delta,\gamma)\to(0,0)$ above the fold for these
two solutions. We prove these assertions at the end of this section.

At fixed detuning the aspect ratio is an unknown. This choice removes
the degeneracy of the selected Euler equation at $H$. To use the same
parametrization at positive viscosity we will prove convergence of the
derivative of a scalar solution map. The estimate that permits
differentiation is an $O(\delta)$ bound in $L^2$ for the part of the
scalar orthogonal to the streamline invariants in the Dirichlet norm.

\subsection{The two scalar maps}
Throughout this section set
\[
 A=\diag(1-\gamma,1),\quad D=L_\gamma=\Div(A\nabla),\quad
 K_f=J(f,\cdot),\qquad |\nabla_A f|^2=\nabla f\cdot A\nabla f .
\]
We take $|\gamma|$ small and $f$ centrally even and mean-zero in a
small closed $C^2$ ball about $H$. For $\delta>0$ define $\Omega_\delta$
and, at $\delta=0$, define $\mathcal U$ by
\begin{equation}\label{cont:maps}
 \begin{aligned}
 (K_f+\delta D)\Omega_\delta&=-\delta Y,\qquad
       \langle\Omega_\delta\rangle=0,\\
 \mathcal U&=\operatorname{proj}_{\ker K_f\cap E^1}Y
   \quad\text{in the inner product }\langle A\nabla u,\nabla v\rangle.
 \end{aligned}
\end{equation}
Both maps depend on $(f,\gamma)$. The projection uses the mean-zero
subspace, on which the Dirichlet seminorm is a norm. Coercivity of $-K_f-\delta D$
on $E^1$ gives a unique scalar solution. If $f$ is a $C^2$ distributional
solution of \eqref{eq:F}, put $V_f=(-f_y,f_x)$. For fixed $\delta>0$,
\[
 \delta D(Df)=-\Div(V_f Df)-\delta Y\in W^{-1,p}(\T^2)
 \qquad (2<p<\infty).
\]
Since $Df$ has zero mean, elliptic regularity gives $Df\in W^{1,p}$
and then $f\in W^{3,p}\subset H^3$. Thus $Df\in E^1$ and uniqueness
gives $\Omega_\delta=Df$, the negative of the physical curl in our
convention. This argument requires no uniform bound as $\delta\downarrow0$.
We write $\mathcal U=-F_f(f)$, suppressing the
dependence of $F_f$ on $\gamma$.

We recall the geometric facts used below from
\cite[Lemma~2.9, Lemma~3.1, Theorem~3.2 and Lemma~3.5]{GaoLin2026}.
For a regular level put $\dd\tau=\dd\ell/|\nabla f|$ and write
$\oint_s$ for integration over all components of $\{f=s\}$ with
this time measure. In the coarea formulas we use ordinary area.
If a level has two components, central inversion exchanges them.
Thus centrally even invariants are functions of $f$, and smooth
functions of $f$ are dense in the centrally even $H^1$ invariants.
Indeed the graph tests constant near the vertices in the density
lemma can be averaged under inversion. The two middle profiles then
coincide. This also applies when the saddle heights coincide.
With $s_1,s_2$ the two saddle values, set
\[
 \Lambda_f(s)=1+\sum_{i=1}^2\log_+\frac1{|s-s_i|},\quad
 \tau_f(s)=\oint_s1,\qquad
 B_f(s)=\oint_s|\nabla_A f|^2=\int_{\{f<s\}}Df .
\]
Here and below a sublevel integral is taken with respect to area.
Uniformly in the separation of the saddle values,
\begin{equation}\label{cont:geom}
 \tau_f(s)\le C\Lambda_f(s),\qquad
 b_f(s):=F_f'(s)=\frac{\int_{\{f<s\}}Y}{B_f(s)},\qquad
 \tfrac12<b_f(s)<\tfrac32 .
\end{equation}
On levels outside fixed small neighborhoods of the extremal values,
$B_f\ge c>0$. Near either extremal value, at level distance $t$,
$B_f\approx t$, $\tau_f\approx1$ and $|\nabla f|^2\le Ct$.
These estimates follow from the quadratic bounds at the centers and
the sublevel formula for $B_f$ in the interior. They also give a
positive lower bound on every component period, since the two middle
periods are equal. Coarea gives
$\|\Lambda_f(f)\|_p\le C_p$ for every finite $p$.

Put
\begin{equation}\label{cont:passive}
 a_f=b_f(f),\quad w=\Omega_\delta-\mathcal U,\quad
 h=-D\mathcal U-Y=a_fDf+b_f'(f)|\nabla_A f|^2-Y,\quad
 (K_f+\delta D)w=\delta h .
\end{equation}
The quotient in \eqref{cont:geom} is locally absolutely continuous
in the open level interval, including across the saddle values, and
\begin{equation}\label{cont:slopeformula}
 B_f(s)b_f'(s)=\oint_s(Y-b_f(s)Df).
\end{equation}
In particular $\oint_s h=0$, also on each component separately.
We have $|h|\le C\Lambda_f(f)$, since $|b_f'|\le C/t$ near a center.
The formula for $D\mathcal U$ holds weakly by continuity of $b_f$
across the saddles and removal of small disks at the centers, as in
\cite[Lemma~8.6]{GaoLin2026}. Denote by $Z_f$ the primitive
$K_f Z_f=h$ with zero time average on each orbit. It satisfies
$|Z_f|\le C\Lambda_f(f)^2$ and solves this identity in distributions
by integrating in time and then in the level value.

\subsection{A uniform estimate for the scalar error}
Fix $0<\beta<1$ and $R<\infty$. In the next three lemmas we assume
in addition that $\|f\|_{C^{2,\beta}}\le R$. Constants may depend on
$\beta,R$ and on the fixed ball. We will obtain this extra bound for
all the solutions used in the continuation before applying the lemmas.

\begin{lemma}\label{cont:modulus}
There is $c_0>0$ such that, for $\epsilon=\sqrt\delta$,
\begin{equation}\label{cont:gain}
 \|w\|_{H^1}+\epsilon\|w\|_{H^2}\le C\epsilon^{1+c_0}.
\end{equation}
Also $\|a_f\|_{W^{1,2+\eta}}\le C$ for some $\eta>0$.
If $f_n\to f$ in $C^2$ and $\gamma_n\to\gamma$ under these bounds,
then $a_{f_n}\to a_f$ in $H^1$.
\end{lemma}

\begin{proof}
Near a center $x_v$ the ratio in \eqref{cont:geom} differs from
$Y(x_v)/Df(x_v)$ by $O(t^{\beta/2})$, using the complementary
superlevel set at a maximum. On that level
$|Y-b_f(s)Df|\le Ct^{\beta/2}$, whence
\[
 |b_f'(s)|\le Ct^{-1+\beta/2},\qquad
 |\nabla a_f|\le Ct^{(\beta-1)/2}.
\]
In the remaining region $|\nabla a_f|\le C\Lambda_f(f)$.
This gives the claimed bound for $(2+\eta)(1-\beta)<2$.
On compact regular level intervals the coarea integrals in
\eqref{cont:geom} and \eqref{cont:slopeformula} converge by local
level charts. Thus the functions and their gradients converge almost
everywhere, and uniform integrability gives the $H^1$ convergence.

For $v=h,Z_f$ put
$\omega_2(v,\epsilon)=\sup_{|y|\le\epsilon}\|v(\cdot-y)-v\|_2$.
We first prove
\begin{equation}\label{cont:omega}
 \omega_2(h,\epsilon)+\omega_2(Z_f,\epsilon)\le C\epsilon^{c_0}.
\end{equation}
Remove the levels within distance $r$ of any of the four critical
values, with $0<r\ll1$. The removed set has area at most
$Cr\log(2/r)$. On the remaining levels $|\nabla f|\ge c\sqrt r$
by the uniform Morse bounds. For $|s-s'|\le c r$ the flow of
$\nabla f/|\nabla f|^2$ takes one such level onto the other, with
displacement at most $C|s-s'|/\sqrt r$. Its derivative differs from
the identity by at most $C|s-s'|/r$, since the differentiated vector
field is bounded by $C/r$ along the flow. The time measure changes by
a factor $1+O(|s-s'|/r)$ by the arclength formula and the gradient
bound. Consequently the coarea integrals of $1,Y,Df$ on these levels
have $C^\beta$ seminorm at most $Cr^{-N}$ for some fixed $N$.
For $|s-s'|>c r$ this follows directly from their supremum bounds.
The same polynomial bound holds for $b_f,b_f'$ and for $h$ on the
retained set, by \eqref{cont:geom}--\eqref{cont:slopeformula} and
$B_f\ge cr$ there.

Write $\varphi_t$ for the flow of $(-f_y,f_x)$ and $P_x$ for its
period at $x$. On each regular level the period is the total period
divided by the number of components. We have
\[
 Z_f(x)=-\frac1{P_x}\int_0^{P_x}(P_x-t)h(\varphi_t x)\dd t .
\]
For $0\le t\le C\log(2/r)$ the flow has Lipschitz constant at most
$e^{Ct}\le Cr^{-N}$ after increasing $N$. Comparing the integrals on
their common time interval and estimating the remaining interval by
the period difference proves the same polynomial $C^\beta$ bound
for $Z_f$. The orbits stay on the retained levels. Since both
functions have uniformly bounded $L^4$ norms, removing also the
translate of the exceptional set gives
\[
 \omega_2(v,\epsilon)
 \le C\big[(r\log(2/r))^{1/4}+r^{-N}\epsilon^\beta\big].
\]
Taking $r=\epsilon^{\beta/(2N+2)}$ proves \eqref{cont:omega} for
some $0<c_0<\beta$.

We give the energy argument to record its uniformity. Let $J_\epsilon$
denote convolution with a smooth even mollifier supported in the
$\epsilon$-disk. As in \cite[(8.5)--(8.8)]{GaoLin2026},
\[
 \|\nabla J_\epsilon Z_f\|_2\le C\epsilon^{-1+c_0},\qquad
 \|h-K_f J_\epsilon Z_f\|_{H^{-1}}\le C\epsilon^{1+c_0}.
\]
Indeed evenness gives
$\|h-J_\epsilon h\|_{H^{-1}}\le C\epsilon\omega_2(h,\epsilon)$.
The commutator is the divergence of the average of
$[V_f(x)-V_f(x-y)]Z_f(x-y)$, where $V_f=(-f_y,f_x)$. Subtract
$\nabla V_f(x)y Z_f(x)$, whose average vanishes. The two errors are
bounded in $L^2$ by $C\epsilon\omega_2(Z_f,\epsilon)$ and
$C\epsilon^{1+\beta}\|Z_f\|_2$. Coercivity applied to
$w-\delta J_\epsilon Z_f$ proves the $H^1$ bound. For each fixed
$\delta>0$, \eqref{cont:passive} gives
$Dw=h-\delta^{-1}K_fw\in L^2$, so elliptic regularity gives
$w\in H^2$. We may therefore test \eqref{cont:passive} with $Dw$.
Integrating the transport term by parts yields
\[
 \|Dw\|_2^2\le|\langle h,Dw\rangle|+C\delta^{-1}\|\nabla w\|_2^2 .
\]
Splitting $h$ into $h-J_\epsilon h$ and $J_\epsilon h$, and integrating
by parts in the second term, bounds the pairing by
$C\epsilon^{c_0}\|Dw\|_2+C\epsilon^{-1+c_0}\|w\|_{H^1}$.
This proves \eqref{cont:gain}.
\end{proof}

\begin{lemma}\label{cont:scalar}
Under the same assumptions,
\begin{equation}\label{cont:wl2}
 \|\Omega_\delta(f,\gamma)-\mathcal U(f,\gamma)\|_2\le C\delta .
\end{equation}
Suppose $\delta_n\downarrow0$, $\gamma_n\to\gamma$ and $f_n\to f$
in $C^2$, and the limit $f$ is even in each variable. Then
\begin{equation}\label{cont:wlimit}
 \delta_n^{-1}\big(\Omega_{\delta_n}(f_n,\gamma_n)
             -\mathcal U(f_n,\gamma_n)\big)\longrightarrow Z_f
             \quad\text{in }L^2 .
\end{equation}
The primitive on the right is odd in each variable. In particular
it is $Q_0$ at $(H,0)$.
\end{lemma}

\begin{proof}
Write $u=w/\delta$, so $K_f u=h-Dw$. For a centrally even scalar $v$
with zero time integral on each orbit, let $\mathcal P_f v$ be its
orbit primitive with zero average for the weight
$|\nabla_A f|^2\dd\tau$. Its absolute value on a level is bounded by
$O_v(s)=\oint_s |v|$. Since the middle components are exchanged, the
weighted mean of $u$ on each of them equals the mean on their union.
Thus, with
\[
 M(s)=B_f(s)^{-1}\oint_s u|\nabla_A f|^2,\qquad
 U_1=\mathcal P_f h,\qquad U_2=-\mathcal P_f(Dw),
\]
we have $u=M(f)+U_1+U_2$. Compatibility of $Dw$ follows from the
equation and compatibility of $h$. These orbit identities hold for
almost every regular value by restriction in regular charts.
Cauchy's inequality and coarea give
\begin{equation}\label{cont:fluct}
 \|\mathcal P_f v\|_2^2\le C\int O_v(s)^2\tau_f(s)\dd s
 \le C\|\Lambda_f(f)v\|_2^2 .
\end{equation}
We have $O_h\le C\Lambda_f^2$. Also
$\|Dw\|_4\le\|h\|_4+C\delta^{-1}\|w\|_{H^2}\le C\delta^{-1}$.
Choose $0<\theta<c_0/(2+c_0)$ and set
$1/p=(1-\theta)/2+\theta/4$. Since $\epsilon=\sqrt\delta$,
interpolation with \eqref{cont:gain} gives
\[
 \|Dw\|_p\le \|Dw\|_2^{1-\theta}\|Dw\|_4^\theta
 \le C\epsilon^{c_0(1-\theta)-2\theta}=o(1).
\]
As $p>2$, H\"older's inequality and the uniform bound on
$\|\Lambda_f(f)\|_{2p/(p-2)}$ yield $\|\Lambda_f(f)Dw\|_2=o(1)$.

It remains to determine $M$. The equation gives
$\langle Du,\Theta(f)\rangle=0$ for every Lipschitz $\Theta$.
Take $\Theta(t)=\min(t,s)$ to obtain
$\int_{\{f<s\}} A\nabla f\cdot\nabla u=0$. The divergence theorem
applied to $uA\nabla f$ now yields
\begin{equation}\label{cont:mflux}
 B_f(s)M(s)=\int_{\{f<s\}}uDf,\qquad
 B_f(s)M'(s)=\oint_s (U_1+U_2)Df .
\end{equation}
The first formula makes $M$ locally absolutely continuous across
both saddle values, since $B_f$ is positive in the interior and
both sublevel integrals are absolutely continuous. Differentiating
gives the second formula.

Fix an interior regular value $s_0$ common to the ball, for example
$-1/2$. For $i=1,2$ let $M_i$ vanish there and have derivative
$B_f^{-1}\oint_s U_iDf$. Then $M=M(s_0)+M_1+M_2$.
For the term associated with $v=h$ or $v=Dw$, respectively,
\[
 |M_i'(s)|\le C\tau_f(s)O_v(s)/B_f(s).
\]
Away from the centers the $L^1$ norm of this bound is controlled by
$C\|O_v\|_{L^2(\tau_f\dd s)}$ by Cauchy's inequality. Near a center
the additional variation is bounded by
$C\int_t^{t_0} O_v(s_{\rm ext}\pm r)\dd r/r$ with the sign pointing
into the interval. The inequality
\[
 \left\|\int_t^{t_0} k(r)\frac{\dd r}{r}\right\|_{L^2(0,t_0)}
 \le 2\|k\|_{L^2(0,t_0)}
\]
follows by integration by parts and density. Hence
$\|M_1(f)\|_2\le C$ and $\|M_2(f)\|_2=o(1)$ by
\eqref{cont:fluct}. The scalar $M(s_0)$ is controlled by the zero
mean of $u$. This proves \eqref{cont:wl2}.

For the convergence assertion restore subscripts $n$. On compact
regular level intervals of the limit, the flows, periods, coarea
integrals, and the functions $h_n$ in the moving charts converge
uniformly. This follows by the implicit function theorem on finitely
many regular charts and \eqref{cont:slopeformula}. Subtracting the
weighted mean from the time primitive shows that $U_{1,n}$ converges
there to $\mathcal P_f h$. The bound $|U_{1,n}|\le C\Lambda_{f_n}(f_n)^2$
and coarea give uniform integrability of the squares, so convergence
holds in $L^2$ on the torus. At the limit each coordinate reflection
preserves $f,h$ and the weight and reverses the flow. Uniqueness of
the normalized primitive makes it odd under each reflection. Its
time mean is then zero on each orbit, since it is centrally even and
the two middle time means coincide. Thus $\mathcal P_f h=Z_f$.

On compact regular intervals $M_{1,n}'$ consequently tends to zero,
since $\oint_s Z_f Df=0$ by reflection. Outside fixed center
neighborhoods $|M_{1,n}'|\le C\Lambda_{f_n}^3$ is uniformly integrable
in the level variable. Thus $M_{1,n}\to0$ uniformly there. The remaining
tails satisfy $|M_{1,n}|\le C(1+|\log t|)$ near the two centers
because $O_{h_n}$ is bounded there. Coarea now gives
$M_{1,n}(f_n)\to0$ in $L^2$. The second terms already tend to zero,
and the mean condition implies $M_n(s_0)\to0$. This proves
\eqref{cont:wlimit}. At the square $h=\mathcal C$ and
$J(H,Q_0)=\mathcal C$. The odd--odd symmetry fixes the primitive.
\end{proof}

\subsection{Differentiation of the frozen equation}
We denote a differential in $(f,\gamma)$ by $\mathrm d$ and keep $D$
for the spatial operator. For fixed $\delta>0$, the map
$(f,\gamma)\mapsto\Omega_\delta(f,\gamma)$ is real analytic into
$E^1$ for centrally even, mean-zero $f\in C^1(\T^2)$ and
$|\gamma|<1/4$. Indeed, the divergence form of the Jacobian gives
$\|J(v,z)\|_{H^{-1}}\le C\|\nabla v\|_\infty\|z\|_2$.
Thus $K_f+\delta D:E^1\to E^{-1}$ depends continuously and affinely
on $(f,\gamma)$ in the $C^1\times\R$ topology. Its negative is
coercive, so the claim follows by analytic inversion. In particular,
we can take derivatives in $E^3$ directions at every $C^{2,\beta}$
base point considered above. For the second map we use
\cite[Proposition~3.4 and Lemma~3.6]{GaoLin2026}. On the $C^2$ ball
its differential extends to $E^2\times\R$ with values in $W^{1,p}$
for every $1<p<\infty$. The extension is compact and continuous in
operator norm as the base point varies in $C^2\times\R$.
We use these extensions only for variations at $C^2$ base points.

\begin{lemma}\label{cont:derivative}
For the geometries of Lemma~\ref{cont:modulus} one has
\[
 \|\mathrm d\Omega_\delta(f,\gamma)[v,b]\|_{H^1}
 \le C(\|v\|_{C^1}+|b|),\qquad (v,b)\in E^3\times\R .
\]
For every sequence as in Lemma~\ref{cont:scalar} with separately
even limit $f$,
\begin{equation}\label{cont:op}
 \|\mathrm d\Omega_{\delta_n}(f_n,\gamma_n)
       -\mathrm d\mathcal U(f,\gamma)\|_{\mathcal L(E^3\times\R,E^1)}
 \longrightarrow0 .
\end{equation}
\end{lemma}

\begin{proof}
Set $p=\mathrm d\Omega_\delta[v,b]$ and $r=p+a_f v$.
The equalities $K_f a_f=0$ and $J(v,\mathcal U)=a_fK_f v$ give
\begin{equation}\label{cont:var}
 (K_f+\delta D)r=\delta R_f,\qquad
 R_f=D(a_f v)+b\partial_x^2\Omega_\delta-J(v,w/\delta),
 \qquad \langle r\rangle=\langle a_fv\rangle .
\end{equation}
The divergence form of the Jacobian gives
$\|J(v,w/\delta)\|_{H^{-1}}\le C\|\nabla v\|_\infty\|w/\delta\|_2$.
By Lemmas~\ref{cont:modulus} and \ref{cont:scalar} the right hand
side $R_f$ has $H^{-1}$ norm bounded by $C(\|v\|_{C^1}+|b|)$.
Testing by $r$ and using its mean proves the estimate.

Take any bounded sequence of directions with $v_n\rightharpoonup v$
in $E^3$, $b_n\to b$. Then $v_n\to v$ in $C^1$. By
\eqref{cont:gain}, \eqref{cont:wlimit} and the convergence of $a_{f_n}$,
the sources in \eqref{cont:var} converge strongly in $H^{-1}$ to
\[
 R_*=D(a_fv)+b\partial_x^2\mathcal U-J(v,Z_f).
\]
Every weak $H^1$ limit $r_*$ satisfies $K_f r_*=0$ with mean
$\langle a_f v\rangle$. Testing by $\Theta(f_n)$ for smooth $\Theta$
before passing to the limit gives
\begin{equation}\label{cont:weak}
 \langle D r_*,\Theta(f)\rangle=\langle R_*,\Theta(f)\rangle .
\end{equation}
These conditions determine $r_*$ by density of the invariant tests
and ellipticity.

To identify it, set $p_0=\mathrm d\mathcal U(f,\gamma)[v,b]$.
Differentiating $K_f\mathcal U=0$ gives $K_f(p_0+a_f v)=0$.
Differentiating $\langle D\mathcal U+Y,\Theta(f)\rangle=0$ gives
\[
 \langle Dp_0-b\partial_x^2\mathcal U,\Theta(f)\rangle
 =\langle h,\Theta'(f)v\rangle
 =-\langle J(v,Z_f),\Theta(f)\rangle .
\]
The last equality follows from $K_fZ_f=h$ by integration by parts.
These differentiations hold first in smooth directions and then by
the extended differential. Thus $r_*=p_0+a_fv$, including its mean since $\langle p_0\rangle=0$.
Finally $\langle D_n r_n,r_n\rangle=\langle R_{f_n},r_n\rangle$
converges to $\langle D r_*,r_*\rangle$ by \eqref{cont:weak}, using
$r_*$ as a test by density. Ellipticity and convergence of the means
give strong $H^1$ convergence. Hence $p_n\to p_0$ in $H^1$. Since
$\mathrm d\mathcal U(f,\gamma)$ is compact, a subsequence argument
on the unit ball proves \eqref{cont:op}.
\end{proof}

\subsection{The augmented equation and continuation}
Define
\begin{equation}\label{cont:aug}
 \mathcal A_\delta(f,\gamma)
   =(f-D^{-1}\Omega_\delta(f,\gamma),m(f)),\qquad
 \mathcal A_0(f,\gamma)
   =(f-D^{-1}\mathcal U(f,\gamma),m(f)).
\end{equation}
At positive $\delta$, solving $\mathcal A_\delta=(0,\mu)$ is
equivalent to \eqref{eq:F} with detuning $\mu$. At zero it is the
selection equation of Gao and Lin. In the notation of
\cite[Lemmas~3.8--3.10 and Theorems~3.12--3.13]{GaoLin2026},
$H_a=\mathcal C$, their high projection is $P$, and their logarithmic
primitive is $\ell=-Q_0$. Thus their functional on the square high
invariants is $v\mapsto-\langle J(\mathcal C,Q_0),v\rangle$.
The Riesz equation of Lemma~\ref{jl:graph} gives the same $\chi_{\rm g}$
and $\Gamma$. In particular
\begin{equation}\label{cont:tangent}
 \mathcal A_0(\Psi_\mu,\gamma_{\rm E}(\mu))=(0,\mu),\qquad
 (\Psi_0,\gamma_{\rm E}(0))=(H,0),\qquad
 (\partial_\mu\Psi_\mu,\gamma_{\rm E}'(\mu))|_{\mu=0}
  =(D_{\rm det},0).
\end{equation}
Since both coordinate reflections preserve the selected equation and
$m$, local uniqueness at fixed $\mu$ implies that $\Psi_\mu$ is even
in each variable.

Write $\mathcal X_s=E^s\times\R$ for $s=2,3$.
The extended differential $\mathcal B=\mathrm d\mathcal A_0(H,0)$
is an isomorphism on both $\mathcal X_s$. Indeed the first component
differs from the identity in $f$ by an operator mapping
$\mathcal X_s$ compactly into $W^{3,p}$ for any finite $p>2$, by the
Sobolev extension above and elliptic regularity. The last row is
finite dimensional. Thus the index is zero. Any kernel vector has
first component in $C^{2,\eta}$ for $0<\eta<1$, by taking
$p>2/(1-\eta)$. It vanishes by the augmented isomorphism in
\cite[Proposition~3.11]{GaoLin2026}. This argument gives the same
conclusion near $(H,0)$ by operator norm continuity. Here and below
Taylor formulas for $\mathcal A_0$ are taken along $C^2$ segments and
estimated with the extended differentials.

\begin{proof}[Proof of Theorem~\ref{thm:bridge}]
\emph{A priori bounds and the parameter interval.}
Start with a closed ball as in \eqref{cont:maps}. For all exact
solutions in this ball we first obtain a common $C^{2,\beta}$ bound
without assuming one. Indeed, the proof of
\cite[Lemma~8.6 and Corollary~8.7]{GaoLin2026} gives
$\|w\|_{H^1}+\sqrt\delta\|w\|_{H^2}\le C\sqrt\delta$ on this closed
ball, uniformly also at equal saddle values. The argument uses
$\|Z_f\|_2+\|h\|_2\le C$ in the mollifier proof above, with
$|V_f(x)-V_f(x-y)|\le C|y|$ in the commutator. Thus $Df=\mathcal U+w$
is bounded in $W^{1,p}$ for every finite $p>2$, by
\eqref{cont:geom} and $H^2\hookrightarrow W^{1,p}$. Elliptic
regularity gives a uniform bound $R$ in $C^{2,\beta}$, say with
$\beta=1/8$. It holds also on segments between solutions. For fixed
$\delta>0$, solutions bounded in $H^3$ are bounded in $H^4$ by
\eqref{eq:F}, since $J(f,Df)\in L^2$, and are smooth by bootstrapping.

By Lemma~\ref{cont:derivative} at the separately even limit $H$,
\eqref{cont:gain} and the smooth dependence of $D^{-1}$ on $\gamma$,
we can choose a smaller ball $\overline{\mathcal O}$, an upper bound
$\bar\gamma>0$ and $\delta_0>0$ so that
\begin{equation}\label{cont:close}
 \|\mathrm d\mathcal A_\delta(f,\gamma)-\mathcal B\|_{\mathcal L(\mathcal X_3)}
 \le (2\|\mathcal B^{-1}\|_{\mathcal L(\mathcal X_3)})^{-1}
\end{equation}
whenever $f\in\overline{\mathcal O}\cap E^3$, $\|f\|_{C^{2,\beta}}\le R$,
$|\gamma|\le\bar\gamma$ and $0<\delta<\delta_0$. If no such choice were possible,
a sequence converging to $(H,0,0)$ in $C^2\times\R^2$ would
contradict \eqref{cont:op}. No bound on $\|f\|_{H^3}$ is required.
The regularity proved after \eqref{cont:maps} ensures that the
solutions and the segments joining them lie in $E^3$. In particular,
at each solution the augmented differential is invertible. Integrating
\eqref{cont:close} on the segment between any two such solutions at the
same $\delta$ with $\mathcal A_\delta(f_i,\gamma_i)=(0,\mu_i)$ gives
\begin{equation}\label{cont:secant}
 \|f_1-f_2\|_{H^3}+|\gamma_1-\gamma_2|\le C|\mu_1-\mu_2|.
\end{equation}
We use the sum norm on $\mathcal X_3$. Closeness to the same operator
$\mathcal B$ along the entire segment is essential in this estimate.

For a solution in $\overline{\mathcal O}$ the first two cosine
coefficients are close to $-1/2$. In particular $a\ne0$.
For $|\gamma|\le\bar\gamma$ the high-mode weights in
\eqref{fold:enstrophy} are positive, so this identity forces
$\gamma\ge0$. At $\gamma=0$ it gives $Pf=0$, and \eqref{eq:F}
then gives $f=-Y$, outside the ball. Thus $\gamma>0$.
The tests in \eqref{fold:energy}--\eqref{fold:cubic} apply with
$\rho=1$ and no translation, independently of $\gamma/\delta^{3/2}$.
They yield
\[
 \|Pf\|_{H^3}\le C\sqrt\gamma,\qquad
 |a-b|\le C\sqrt\gamma,\qquad
 |\sigma-1-\mu|\le C\gamma,\qquad
 \|f-H\|_{H^3}\le C\sqrt\gamma .
\]
For the third inequality use
$(\sigma-1-\mu)(\sigma+\mu)+2\mu^2=2(a^2+b^2+b)$.
By the uniform $C^{2,\beta}$ bound, such solutions approach $H$
in $C^2$ as $\gamma\to0$. After reducing $\bar\gamma$ there are
no solutions on $\partial\mathcal O$ for $|\gamma|\le\bar\gamma$.

For bounded $\zeta$ the solutions of Theorem~\ref{jm:family} lie
inside this ball for small $\delta$. Indeed
$\|\psi_{\delta,\zeta}-H\|_{H^3}=O_Z(\delta^{3/4})$ and
$\|\psi_{\delta,\zeta}-H\|_{H^4}=O_Z(\delta^{-1})$ by \eqref{eq:F}.
Interpolation gives an $O_Z(\delta^{5/16})$ bound in $H^{3+1/4}$,
which embeds into $C^2$. Start at $\zeta=0$, with aspect defect
less than $\bar\gamma/2$. Choose $\mu_0$ so small that the right
side of \eqref{cont:secant} for comparison with this starting point
is less than $\bar\gamma/2$ when $|\mu|\le\mu_0$. No such solution
can reach $\gamma=\bar\gamma$. For fixed $\delta$ the set of attained
$\mu$ in $I$ is relatively open by the implicit function theorem on
$\mathcal X_3$. The local solutions are continuous also in $C^2$ by
the $H^4$ bound and interpolation. It is closed by the same compactness
and the exclusions on the boundary. Hence it equals $I$.
Equation~\eqref{cont:secant} proves uniqueness and identifies the
curve with that of Theorem~\ref{jm:family} on every bounded $\zeta$
interval for small $\delta$. Local implicit functions agree, so
the curve depends smoothly on $(\delta,\mu)$ at positive $\delta$.

\smallskip\noindent
\emph{Convergence on the fixed interval.}
Take $\delta_n\downarrow0$ and $\mu_n\to\mu$ in $I$. The corresponding
pairs have convergent subsequences in $C^2\times\R$. The identity
$Df=\mathcal U+w$ and \eqref{cont:gain} upgrade convergence to
$H^3\times\R$ and give the selected equation at the limit. The ball
and the aspect interval can from the outset be taken in the
$C^2$ uniqueness neighborhood of the selected curve. Equivalently,
every selected limit close to $H$ in $C^2$ is close in $C^{2,\beta}$
by $f=D^{-1}\mathcal U$ and
\cite[Proposition~3.4]{GaoLin2026}. Thus the limit is exactly
$(\Psi_\mu,\gamma_{\rm E}(\mu))$. It is separately even, so
\eqref{cont:op} applies at this limit too. Differentiating the
augmented equation gives
\[
 \partial_\mu(\psi^{\rm c}_\delta,\gamma^{\rm c}_\delta)
 =\big[\mathrm d\mathcal A_\delta
        (\psi^{\rm c}_\delta,\gamma^{\rm c}_\delta)\big]^{-1}(0,1).
\]
The inverses converge in operator norm along the sequence, by
\eqref{cont:close} and \eqref{cont:op}. This proves \eqref{cont:c1}
by compactness of $I$.

\smallskip\noindent
\emph{First correction at fixed detuning.}
Write $x_\delta=(\psi^{\rm c}_\delta,\gamma^{\rm c}_\delta)$ and
$x_{\rm E}=(\Psi_\mu,\gamma_{\rm E}(\mu))$, with the same $\mu$.
Use $D_\mu=L_{\gamma_{\rm E}(\mu)}$ and
$a_\mu=F_{\Psi_\mu}'(\Psi_\mu)$ at $x_{\rm E}$. Let $Z_\mu$ denote
the time primitive at $x_{\rm E}$, so
\begin{equation}\label{cont:profile}
 J(\Psi_\mu,Z_\mu)=-D_\mu^2\Psi_\mu-Y,\qquad
 (D_\mu+a_\mu)\Phi_\mu=Z_\mu,\qquad \Phi_\mu\in U\cap H^2 .
\end{equation}
The first equation is normalized by zero time average on every
regular orbit. By reflection $Z_\mu$ is odd in both variables.
The second operator is uniformly invertible on this parity space
since $-D_\mu\ge 2-\gamma_{\rm E}(\mu)$ there and $a_\mu<3/2$.
The time primitive is continuous in $L^2$ along the Euler curve by the
regular-level convergence and integrable bounds in
Lemma~\ref{cont:scalar}. Here $\Psi_\mu$ is uniformly bounded in
$C^{2,\beta}$ by the slope bound and elliptic regularity.
It follows that $\Phi_\mu$ is continuous in $H^2$.
At $\mu=0$ we recover \eqref{eq:Q0}--\eqref{eq:phi}.

By \eqref{cont:wlimit}, uniformly on $I$,
\[
 \mathcal A_0(x_\delta)-\mathcal A_0(x_{\rm E})
 =\big(L_{\gamma^{\rm c}_\delta}^{-1}w,0\big)
 =\delta(D_\mu^{-1} Z_\mu,0)+o_{\mathcal X_2}(\delta).
\]
The integrated differential on the left is
$\mathrm d\mathcal A_0(x_{\rm E})+o(1)$ in operator norm on
$\mathcal X_2$, by $C^2$ convergence, the extension of the
differential and compactness of the limiting curve. It has a uniformly
bounded inverse. For an odd--odd direction $v$,
$\mathrm d\mathcal U(x_{\rm E})[v,0]+a_\mu v$ is invariant by
differentiating the transport identity, and odd--odd by reflection
equivariance. Every centrally even invariant is a function of
$\Psi_\mu$, hence even in both coordinates. The sum therefore vanishes,
first for smooth $v$ and then for $v\in U\cap H^2$ by approximation.
As $m(\Phi_\mu)=0$, we obtain
\[
 \mathrm d\mathcal A_0(x_{\rm E})[\Phi_\mu,0]
   =(D_\mu^{-1} Z_\mu,0).
\]
Inverting the integrated equation proves \eqref{cont:first}.

\smallskip\noindent
\emph{The aspect defect and the number of solutions.}
For this calculation write $\gamma=\gamma^{\rm c}_\delta(\mu)$,
$\psi=\psi^{\rm c}_\delta(\mu)$ and $q(\mu)=(1+\Delta)P\psi$.
Set $d=\delta^{3/4}$ and $q_*=q(0)$. By \eqref{cont:c1} and
\eqref{cont:tangent}, in the unrestricted joint limit,
\begin{equation}\label{cont:dq}
 \partial_\mu q=-\chi_{\rm g}+o_{H^1}(1),\qquad
 q=q_*-\mu\chi_{\rm g}+o_{H^1}(|\mu|).
\end{equation}
At $\mu=0$, \eqref{det:inputs} gives $q_*/d\rightharpoonup0$ in
$H^1$, since the sequence is bounded there and converges to zero
in $L^2$. For high modes define
\[
 \mathfrak e_\gamma(q)=
 \sum_{|k|^2\ge2}\frac{\lambda_{\gamma,k}^2
       (\lambda_{\gamma,k}-1)}{(|k|^2-1)^2}|\widehat q_k|^2,
 \qquad c_{\rm low}(\gamma,\sigma,\mu)=\frac{(1-\gamma)^2(\sigma-\mu)^2}{8}.
\]
Then \eqref{fold:enstrophy} is
$\gamma c_{\rm low}(\gamma,\sigma,\mu)=\mathfrak e_\gamma(q)$.
We have $\mathfrak e_0(q)=\|B^{1/2}q\|_2^2$ and
$|\partial_\gamma\mathfrak e_\gamma(q)|\le C\|q\|_{H^1}^2$.
At $\mu=0$ the aspect law of Theorem~\ref{jm:family} gives
$\mathfrak e_0(q_*)=(\kappa/8+o(1))d^2$.
In fact $\langle B^{1/2}q_*,B^{1/2}\chi_{\rm g}\rangle=o(d)$ by
weak convergence. Thus the cross term between $q_*$ and
$-\mu\chi_{\rm g}$ is $o(d|\mu|)$. Consequently
\[
 \mathfrak e_\gamma(q)=\frac{\kappa}{8}d^2+\Gamma\mu^2+
 o(d^2+\mu^2).
\]
Since $c_{\rm low}\to1/8$, this proves \eqref{cont:law}.
Differentiate the exact identity, using the polarization
$\mathfrak e_\gamma(q,v)$ of $\mathfrak e_\gamma$. Then
\[
 (c_{\rm low}-\partial_\gamma\mathfrak e_\gamma(q))\,\partial_\mu\gamma
 =2\mathfrak e_\gamma(q,\partial_\mu q)
       -\gamma\,\frac{\dd}{\dd\mu}c_{\rm low}(\gamma,\sigma,\mu).
\]
The total derivative of $c_{\rm low}$ is bounded by \eqref{cont:c1}.
The first term on the right is $2\Gamma\mu+o(d+|\mu|)$ by
\eqref{cont:dq} and weak convergence. This proves \eqref{cont:slope}.

Reduce $\mu_0,\delta_0$ so that $\partial_\mu\gamma$ has the sign
of $\mu$ on $d\le|\mu|\le\mu_0$. On $|\mu|\le d$,
\eqref{fold:cm} gives $\partial_\mu^2\gamma=16\Gamma+o(1)$.
The unique critical point is therefore precisely the fold in
Theorem~\ref{fold:main}. Finally choose $0<\gamma_0<\bar\gamma$
so small that $C\sqrt{\gamma_0}<\mu_0$ in the a priori estimate
for $|a-b|$ and that both endpoint defects exceed $\gamma_0$,
using \eqref{cont:law}. All solutions in $\mathcal O$ up to $\gamma_0$
are now included by \eqref{cont:secant}. Monotonicity gives the
claimed count. For each fixed $0<\gamma\le\gamma_0$, the two
solutions tend to the corresponding selected states by
\eqref{cont:c1} and the strict monotonicity of $\gamma_{\rm E}$
on each side of zero. Indeed the two detunings eventually have opposite
signs since $\gamma^{\rm c}_\delta(0)\to0$, and neither limiting detuning
can be zero at this fixed $\gamma$. They coincide for small $\delta$ with the
solutions of \cite[Corollary~8.7]{GaoLin2026}, taking our ball inside
theirs. This completes the proof.
\end{proof}

\begin{proof}[Proof of \eqref{cont:outer} and the $H^3$ separation]
If $d^2/\gamma\to0$, \eqref{cont:law} gives the asserted detunings.
By \eqref{cont:c1} and \eqref{cont:tangent},
\[
 \psi^{\rm c}_\delta(\mu)=\psi^{\rm c}_\delta(0)
                       +\mu D_{\rm det}+o_{H^3}(|\mu|),\qquad
 \|\psi^{\rm c}_\delta(0)-H\|_{H^3}=O(d).
\]
This proves \eqref{cont:outer}. In the joint limit above the fold,
the first formula of \eqref{fold:split} follows from
\eqref{fold:taylor} if $\gamma/d^2$ stays bounded, and from
\eqref{cont:outer} and $\mu_*=o(d)$ if $\gamma/d^2\to\infty$.
Every sequence admits a subsequence of one of these two types. For the other formula use
\[
 \frac{\psi^+-\psi^-}{\mu_+-\mu_-}
 =\int_0^1\partial_\mu\psi^{\rm c}_\delta
     \big(\mu_-+t(\mu_+-\mu_-)\big)\dd t
 \longrightarrow D_{\rm det}\quad\text{in }H^3 .
\]
The common term $\psi^{\rm c}_\delta(0)$ cancels even arbitrarily
close to the fold. Thus the nonzero energy in
\eqref{det:energy-defect} is consistent with this endpoint limit.
\end{proof}
\par}

{
\section{The laminar bifurcation and coexistence of steady flows}\label{sec:laminarco}

We vary $\gamma$ at fixed $\delta$. The laminar bifurcation studied in
\cite{ChenPrice2006,Iudovich1965,MatsudaMiyatake2002} occurs on a larger
scale than the fold in Theorem~\ref{fold:main}. We work in $E^3$, so
the first horizontal harmonic has only a cosine component.
We locate the crossing by reducing the linearized equation to a
three-term recurrence. We then use the Leray--Schauder degree to
separate the solution near the laminar flow from the two cellular
solutions. The constants $\gamma_0$ and $\delta_0$ are those of
Theorem~\ref{thm:bridge}.

\filbreak
\begin{samepage}
\begin{theorem}\label{thm:laminarco}
After decreasing $\gamma_0,\delta_0$ if necessary, the laminar
solution has a unique bifurcation value in $0\le\gamma\le\gamma_0$
at each $0<\delta<\delta_0$ in the centrally even, mean-zero class.
The bifurcation is simple and occurs at
\begin{equation}\label{cont:neutral}
 \gamma_{\rm L}(\delta)=\delta+\frac{\pi^2}{6}\delta^2+O(\delta^{7/3}).
\end{equation}
For every $\gamma_{\rm L}(\delta)<\gamma\le\gamma_0$ there exists
a nonlaminar solution $\psi_{\rm L}\in E^3$ with
$\|\psi_{\rm L}+Y\|_{H^3}\le C\sqrt\gamma$.
Together with the two solutions in Theorem~\ref{thm:bridge},
this gives at least three nonlaminar solutions modulo horizontal
translations at the same viscosity and aspect ratio.
\end{theorem}
\end{samepage}

In particular, the upper bound of two nonlaminar solutions
modulo horizontal translations in Theorem~\ref{fold:main}
cannot be extended to any interval $0\leq\gamma\leq c$
with $c>0$ independent of $\delta$.

\subsection{Reduction at the laminar solution}
Fix $0<\delta<1$ and initially take $0\le\gamma\le 1/8$. On $E^3$ set
\[
 \mathcal G_{\delta,\gamma}(\psi)
 =\delta^{-1}L_\gamma^{-2}\F_\delta(\psi,\gamma)
 =\psi+L_\gamma^{-2}\bigl(Y+\delta^{-1}J(\psi,L_\gamma\psi)\bigr).
\]
Here $L_\gamma^{-2}$ acts on mean-zero functions. The nonlinear term
inside the parentheses maps bounded sets of $E^3$ to bounded sets of
$E^0$. Thus $\mathcal G_{\delta,\gamma}$ is the identity plus a compact
map, jointly continuous in $\gamma$ and $\psi$, with compactness uniform
in $\gamma$ for fixed $\delta$. At $\psi=-Y$ the original linearization is
\[
 \mathcal L_{\delta,\gamma}v
 =\delta L_\gamma^2v-\sin y\,\partial_x(1+L_\gamma)v .
\]
Write $\Pi_X v=2\langle v,X\rangle X$ and $Q_X=I-\Pi_X$.
The compression of $D_\psi\mathcal G_{\delta,\gamma}(-Y)$ to
$Q_XE^3$ is an isomorphism of positive degree. Indeed, multiply
the transport term in $\mathcal L_{\delta,\gamma}$ by any
$\vartheta\in[0,1]$ and denote the resulting operator by
$\mathcal L^{(\vartheta)}$. For $v\in Q_XE^3$ with
$Q_X\mathcal L^{(\vartheta)}v=0$, pairing with $(1+L_\gamma)v$
gives
\[
 0=\delta\sum_{k\ne0}\lambda_{\gamma,k}^2
              (1-\lambda_{\gamma,k})|\widehat v_k|^2 .
\]
The only remaining mode with zero weight is $Y$ and
$\mathcal L^{(\vartheta)}Y=\delta Y$, so $v=0$. The preconditioned
compressions are Fredholm of index zero and form a path of isomorphisms
starting at the identity.

Let $v$ be the unique function with $\Pi_Xv=X$ and
$Q_X\mathcal L_{\delta,\gamma}v=0$. Since horizontal frequencies
decouple, $v$ has only the horizontal frequencies $\pm1$. Central
symmetry and reality give real Fourier coefficients satisfying
$\widehat v_{-1,-n}=\widehat v_{1,n}$. Set
\[
 \lambda_n=1-\gamma+n^2,\quad
 \eta_n=2(1-\lambda_n)\widehat v_{1,n}\quad(n\in\Z),\qquad
 d_n=\frac{2\delta\lambda_n^2}{\lambda_n-1}\quad(n\ge1).
\]
In particular $\eta_0=\gamma$. The equations at $(1,n)$ for $n\ne0$
are $\eta_{n+1}-\eta_{n-1}=d_{|n|}\eta_n$. Hence
\begin{equation}\label{lam:recur}
 \eta_{-n}=\gamma z_n,\qquad \eta_n=(-1)^n\gamma z_n\quad(n\ge1),
 \qquad z_0=1,\quad z_{n-1}-z_{n+1}=d_n z_n\quad(n\ge1),
\end{equation}
where $(z_n)_{n\ge1}$ is the unique square-summable solution, as
verified below. Taking the $X$ coefficient now gives
\begin{equation}\label{lam:schur}
 \mathcal L_{\delta,\gamma}v=S_{\delta}(\gamma)X,\qquad
 S_{\delta}(\gamma)=\delta(1-\gamma)^2-\gamma z_1 .
\end{equation}
Thus the scalar Schur complement of $D_\psi\mathcal G_{\delta,\gamma}(-Y)$
is $S_{\delta}(\gamma)/(\delta(1-\gamma)^2)$.

\subsection{A uniform estimate for the recurrence}
On $\ell^2(\{1,2,\ldots\})$ let
\[
 (Az)_n=d_nz_n+z_{n+1}-z_{n-1},
 \qquad \mathcal D(A)=\{z:(n^2z_n)_{n\ge1}\in\ell^2\},
\]
where the missing term at $n=1$ is set to zero in the operator.
Then \eqref{lam:recur} reads $Az=e_1$, with $e_1$ the first unit
sequence. The diagonal is positive, $d_n\approx\delta n^2$, and
the off-diagonal part is bounded and skew-adjoint. The lower bound
$\operatorname{Re}\langle Az,z\rangle\ge c\delta\|z\|_2^2$
holds also for $A^*$. Closedness and the adjoint bound give
invertibility. Every square-summable solution belongs to
$\mathcal D(A)$ by the equation.

The finite truncations with $z_{N+1}=0$ are positive on $1\le n\le N$,
as follows by starting with a positive $z_N$, iterating backwards,
and rescaling to $z_0=1$. Extended by zero, they are bounded in $\ell^2$
for fixed $\delta$ by the same coercivity estimate. Any weak limit
solves the infinite system, so each $z_n$ is nonnegative. A zero would
force all subsequent terms of the same parity to vanish by
\eqref{lam:recur}, and then the whole tail would vanish, contradicting
$z_0=1$. Both parity subsequences decrease, so $z_nz_{n+1}\le z_1$.
Taking the scalar product with $z$ gives
\begin{equation}\label{lam:energy}
 \sum_{n\ge1}d_nz_n^2=z_1 .
\end{equation}
For the reflection $(Rz)_n=(-1)^{n-1}z_n$ we have $A^*=RAR$ and
$R e_1=e_1$. Hence the first component of the error of any
$y\in\mathcal D(A)$ satisfies
\begin{equation}\label{lam:residual}
 z_1-y_1=-\langle Rz,Ay-e_1\rangle.
\end{equation}
In particular an $\ell^1$ residual costs at most $\max(1,z_1)$
because the parity subsequences decrease.

We separate the two terms in
$d_n=2\delta(n^2+2-\gamma)+2\delta/(n^2-\gamma)$.
Set $\ell_0=\delta^{1/3}$, $b_0=2-\gamma$ and for $x\ge0$ put
\[
 F(x)=e^{-x^3/3},\quad
 G(x)=F(x)\left[\left(\tfrac13-b_0\right)x-\tfrac14x^4+
                  \tfrac1{42}x^7\right],\quad
 y_n=F(n\ell_0)+\ell_0^2G(n\ell_0).
\]
Use $y_0=1$ in the recurrence. The two differential identities
\[
 F'+x^2F=0,\qquad G'+x^2G=-\tfrac16F'''-b_0F
\]
cancel the terms of orders $\ell_0$ and $\ell_0^3$ in the centered
difference. More precisely, for $x=n\ell_0$ and $n\ge1$ let
\[
 \rho_n=y_{n+1}-y_{n-1}+2\ell_0(x^2+b_0\ell_0^2)y_n .
\]
Taylor's formula on $[x-\ell_0,x+\ell_0]$ yields
$|\rho_n|\le C\ell_0^5(1+x)^{-4}$, since $F,G$ and their derivatives
through order five decay faster than every power, uniformly in
$\gamma$. Thus
\[
 \|\rho\|_{\ell^1}\le C\ell_0^4,\qquad
 (Ay-e_1)_n=\rho_n+\frac{2\delta}{n^2-\gamma}y_n,\qquad
 y_1=1-b_0\delta+O(\delta^2).
\]
Equation~\eqref{lam:residual} first gives
$|z_1-y_1|\le C\delta\max(1,z_1)$ and hence $z_1=1+O(\delta)$.

To evaluate the remaining term, sum \eqref{lam:recur} separately
over the two parities. For $1\le n\le\ell_0^{-1}$ this gives
$|z_n-1|\le C\delta n^3$ since $d_j\le C\delta j^2$ and the sequence
is bounded. The explicit formula gives the same bound for $|y_n-1|$.
For larger $n$ both sequences remain bounded. Therefore
\[
 \left|\sum_{n\ge1}\frac{(-1)^{n-1}z_ny_n}{n^2-\gamma}
              -\frac{\pi^2}{12}\right|
 \le C\left(\gamma+\delta\sum_{n\le\ell_0^{-1}}n+
                     \sum_{n>\ell_0^{-1}}n^{-2}\right)
 \le C(\gamma+\ell_0),
\]
where $\sum_{n\ge1}(-1)^{n-1}/n^2=\pi^2/12$.
Returning to \eqref{lam:residual} gives
\begin{equation}\label{lam:z1}
 z_1=1-\left(2+\frac{\pi^2}{6}\right)\delta
             +O(\delta^{4/3}+\gamma\delta).
\end{equation}

For a differentiable diagonal variation of $A$ on its fixed domain,
the adjoint identity also gives
\begin{equation}\label{lam:variation}
 \dot z_1=-\sum_{n\ge1}(-1)^{n-1}\dot d_n z_n^2 .
\end{equation}
For the $\gamma$ derivative, $|\partial_\gamma d_n|\le C d_n$.
Thus \eqref{lam:energy} implies
$|\partial_\gamma z_1|\le C z_1$ and
$S_\delta'(\gamma)=-1+O(\delta+\gamma)$.
After reducing $\gamma_0$ and then $\delta_0$, $S_\delta$ has exactly
one zero $\gamma_{\rm L}$ in $[0,\gamma_0]$, since $S_\delta(0)>0$
and $S_\delta(2\delta)<0$. At this zero, \eqref{lam:schur} gives
$\gamma_{\rm L}=\delta+O(\delta^2)$. Substitution of
\eqref{lam:z1} into $\gamma_{\rm L}z_1=\delta(1-\gamma_{\rm L})^2$
cancels the contribution $2\delta^2$ and proves
\eqref{cont:neutral}.

\subsection{The crossing and the degree}
View $\mathcal L_{\delta,\gamma}$ as an operator $E^3\to E^{-1}$.
At $\gamma_{\mathrm L}$ the kernel is spanned by $v$ and the range
has codimension one, with $X$ outside the range by invertibility of
the complementary block. Differentiating \eqref{lam:schur} proves
$(\partial_\gamma\mathcal L_{\delta,\gamma})v\notin
\Ran\mathcal L_{\delta,\gamma}$ at the crossing. To check algebraic
simplicity as well, replace $\mathcal L_{\delta,\gamma}$ by
$\mathcal L_{\delta,\gamma}-\xi I$ near $\xi=0$. The complementary
block stays invertible, and the scalar equation becomes
\[
 \delta(1-\gamma)^2-\xi-\gamma z_1(\xi)=0,\qquad
 d_n(\xi)=\frac{2(\delta\lambda_n^2-\xi)}{\lambda_n-1}.
\]
By \eqref{lam:variation} and \eqref{lam:energy}, at the crossing
\[
 \gamma|\partial_\xi z_1(0)|
 \le \frac{\gamma z_1}{\delta\lambda_1^2}
 =\frac{(1-\gamma)^2}{(2-\gamma)^2}<1 .
\]
The scalar zero in $\xi$ is therefore simple. All kernel and generalized
kernel elements are smooth by elliptic regularity.

For the local bifurcation write $\psi=-Y+aX+w$, $w\in Q_XE^3$.
Solving $Q_X\mathcal G_{\delta,\gamma}(\psi)=0$ by the implicit
function theorem gives $w=w(a,\gamma)$ with $w(0,\gamma)=0$.
The remaining scalar equation has the form $a\,p(a,\gamma)=0$,
where $p$ is smooth and
$p(0,\gamma)=S_\delta(\gamma)/(\delta(1-\gamma)^2)$.
Since $\partial_\gamma p(0,\gamma_{\mathrm L})\ne0$, it gives a
nonlaminar branch for small $a\ne0$. Translation by $\pi$ in $x$
exchanges the two signs of $a$.

\begin{proof}[Proof of Theorem~\ref{thm:laminarco}]
For any solution in $E^3$, write $\psi=aX+bY+r$, $Pr=r$.
The tests giving \eqref{fold:energy}, \eqref{fold:enstrophy}
and \eqref{fold:cubic} apply with $\rho=1$ throughout
$0\le\gamma\le\gamma_0$. They require only uniform positivity of the
high-mode weights and use no relation between $\delta$ and $\gamma$.
In particular,
\begin{equation}\label{lam:sep}
 \begin{aligned}
  &\|\psi\|_{H^3}\le C,\qquad
  \|r\|_{H^3}\le C\sqrt\gamma\,|a|,\qquad
  |a^2+b^2+b|\le C\gamma a^2,\\
  &|a|\,|a^2-b^2|\le C\sqrt\gamma\,(a^2+b^2).
 \end{aligned}
\end{equation}
If $b=-3/4$, then $a^2=3/16+O(\gamma)$, contradicting the last
inequality for small $\gamma_0$. In the region $b<-3/4$ the energy
identity gives $-1\le b<-3/4$ and
$a^2\le(1-\gamma)^{-2}(-b-b^2)\le(1-\gamma)^{-2}3/16$.
Thus $b^2-a^2$ is bounded away from zero and \eqref{lam:sep} implies
\begin{equation}\label{lam:size}
 |a|\le C\sqrt\gamma,\qquad |1+b|+\|r\|_{H^3}\le C\gamma .
\end{equation}

Take $R_0$ larger than the uniform bound in \eqref{lam:sep} and set
\[
 \mathcal D=\{\psi\in E^3:\ \|\psi\|_{H^3}<R_0,\quad
                    2\langle\psi,Y\rangle<-3/4\}.
\]
There are no zeros on its boundary. At fixed $\delta$, the degree
$\deg_{\rm LS}(\mathcal G_{\delta,\gamma},\mathcal D,0)$ is therefore
independent of $\gamma$. At $\gamma=0$, \eqref{fold:enstrophy}
forces $r=0$ and \eqref{eq:F} gives $\psi=-Y$.
For $\gamma\ne\gamma_{\mathrm L}$ the local index at $-Y$ is
$\operatorname{sgn} S_\delta(\gamma)$. Indeed, eliminating the two
off-diagonal blocks of the derivative uses triangular shears with
finite-rank off-diagonal entries, each joined to the identity through
invertible shears. The resulting diagonal blocks are the positive-degree
compression and the scalar Schur complement in \eqref{lam:schur}
divided by $\delta(1-\gamma)^2$.

The total degree is thus $+1$, whereas the laminar index is $-1$ for
$\gamma_{\mathrm L}<\gamma\le\gamma_0$. Excision of a small ball about
$-Y$ leaves degree $2$, so there is a nonlaminar solution in $\mathcal D$.
It satisfies \eqref{lam:size}. By \eqref{fold:slope} and
\eqref{cont:neutral}, $\gamma_*<\gamma_{\mathrm L}$ for all small
$\delta$. Theorem~\ref{thm:bridge} gives two cellular solutions at the
same parameters. Their $Y$ coefficients are close to $-1/2$, hence
greater than $-3/4$ upon reducing the parameter interval. Horizontal
translations preserve this coefficient. Moreover the two cellular
representatives already have the same fixed horizontal phase, so they
are distinct modulo translation. This proves coexistence of at least
three nonlaminar translation classes.
\end{proof}

\begin{corollary}\label{lam:physical}
At fixed physical viscosity $\nu$ the laminar threshold is
\[
 \widehat\gamma_{\rm L}(\nu)
  =\nu+\left(\tfrac12+\frac{\pi^2}{6}\right)\nu^2+O(\nu^{7/3}).
\]
For every sufficiently small $\nu>0$ and every
$\widehat\gamma_{\rm L}(\nu)<\gamma\le\gamma_0$ there are at least
three nonlaminar solutions modulo horizontal translations.
\end{corollary}
\begin{proof}
Set $\delta=\nu(1-\gamma)^{-1/2}$. Since
$\partial_\delta d_n=d_n/\delta$, \eqref{lam:variation} gives
$|\partial_\delta z_1|\le z_1/\delta$. The additional term from
differentiating $S_{\delta(\gamma)}(\gamma)$ is bounded by
$C(\delta+\gamma)$, since $\delta'(\gamma)=\delta/(2(1-\gamma))$.
Thus this function is strictly decreasing for small $\nu,\gamma_0$,
and it changes sign between $0$ and $2\nu$. At its zero
$\delta=\nu+\nu\gamma/2+O(\nu\gamma^2)$. Applying \eqref{cont:neutral}
first gives $\gamma=\nu+O(\nu^2)$ and then the displayed expansion.
Above that zero $S_{\delta(\gamma)}(\gamma)<0$, so the assertion
follows from Theorem~\ref{thm:laminarco} at the corresponding pair.
\end{proof}
\par}

\appendix
{
\section{The remainder after the first-order stream-function correction}
\label{app:next-profile}
Let $(\psi_\delta,\gamma_\delta)$ be the normalized family in
Theorem~\ref{thm:main}, and let
\[
 R_\delta=\psi_\delta-\psi_0-\delta\phi,\qquad
 d_\delta=\|R_\delta\|_{H^2}.
\]
We use the normalized area measure $\dd A=(2\pi)^{-2}\dd x\dd y$.
Equations \eqref{eq:main-expansion}, \eqref{eq:main-parameter} and
\eqref{eq:main-first} give
\begin{equation}\label{app:inputs}
 d_\delta=o(\delta),\qquad
 |\gamma_\delta|=O(\delta^{3/2}),\qquad
 \|(1-P)(\psi_\delta-\psi_0)\|_{H^2}=O(\delta^{3/2}).
\end{equation}
\begin{theorem}\label{app:theorem}
Let $N=\lfloor\delta^{-1/4}\rfloor$, and let $\Pi_N$ retain the Fourier
modes $|k|\le N$. Then
\[
 \|(I-\Pi_N)R_\delta\|_{H^2}
     \approx \delta^{5/4}\sqrt{\log(1/\delta)}.
\]
{On the fixed-$Y$ curve the full remainder satisfies
$d_\delta\approx\delta^{5/4}\sqrt{\log(1/\delta)}$.}
Moreover $R_\delta/d_\delta\rightharpoonup0$ in $H^2$ and
$R_\delta/d_\delta\to0$ in $H^{2-\eta}$ for every $\eta>0$.
In particular there are no $t_\delta>0$ and fixed $\Phi\ne0$ in $H^2$ with
$R_\delta=t_\delta\Phi+o_{H^2}(t_\delta)$. More generally, for every positive scalar family $t_\delta$, every strong $H^2$ subsequential
limit of $R_\delta/t_\delta$ equals zero.
\end{theorem}

\subsection{The high-frequency remainder near a separatrix edge}
By \eqref{close:reconstruct} and \eqref{close:error}, the scalar approximation and its reconstruction satisfy
\[
 \psi_\delta^a=\psi_0+\delta\phi_\delta,\qquad
 (1+L_{\gamma^a_\delta})\phi_\delta=Pq_\delta,\qquad
 \|\psi_\delta-\psi_\delta^a\|_{H^3}=o(\delta).
\]
Equation \eqref{close:background-bounds} gives $\gamma_\delta^a=o(\delta)$
and $\|\phi_\delta\|_{H^3}=o(\delta^{-1/2})$. Moreover
$\|(1-P)q_\delta\|_{H^1}=o(1)$ follows from $q_\delta\to Q_0$ in $L^2$,
$PQ_0=Q_0$, and the finite rank of $1-P$. Consequently
\begin{equation}\label{app:res}
 \delta^{-1}(1+\Delta)R_\delta=q_\delta-Q_0+\widetilde e_\delta,
 \qquad \|\widetilde e_\delta\|_{H^1}=o(1).
\end{equation}
Indeed $\widetilde e_\delta=(1+\Delta)(\psi_\delta-\psi_\delta^a)/\delta
-(1-P)q_\delta+\gamma^a_\delta\partial_x^2\phi_\delta$.
Put $\eps=\sqrt{\delta}$ and $\rho=\delta^{3/16}$. In the edge chart
$a=p-\pi/2$, $b=\pi/2-s>0$, the glued scalar agrees with its outgoing
profile \eqref{glue:edge} wherever $|\sin a|\le\rho$ and $\sin b\ge2\rho$. There
$q_\delta-Q_0=\cos a\,D(\sin a\sin b/\eps,\cos b)$.
Here $D(H,T)=V(H,T)-\log|H|$, $V$ is a positive-time heat evolution near
$T=1$, and $G(H)=V(H,1)$ is smooth. The function $D_0(H)=D(H,1)$ is
nonconstant on $(0,\infty)$, since it diverges as $H\downarrow0$ and
tends to zero as $H\to\infty$. Choose $\theta\in C_c^\infty((0,\infty))$
with $\int\theta=0$ and $\int D_0\theta>0$, for example by subtracting two
equal-mass bumps where $D_0$ takes different values.

For a sufficiently small fixed $b_0>0$, define in this chart
$W_\delta=\mathbf1_{[3\rho,b_0]}(b)\,\theta(ab/\eps)$ and extend by zero.
On its support $|a|\le {\EstC}\eps/\rho=o(\rho)$ and $\sin b\ge2\rho$.
For $z=ab/\eps$ in the fixed support of $\theta$,
$\sin a\sin b/\eps=z\bigl(1+O(a^2+b^2)\bigr),~\cos b=1+O(b^2)$.
Smoothness of $D$ near this compact set at $T=1$ gives, uniformly in $b$,
\[
 \int \cos(\eps z/b)
 D\bigl(\sin(\eps z/b)\sin b/\eps,\cos b\bigr)\theta(z)\dd z
 =\int D_0\theta+O(b_0^2+(\eps/\rho)^2)\ge c>0,
\]
after choosing $b_0$ and then $\delta$. The measure in the chart is
$(2\pi^2)^{-1}\dd a\dd b$. Changing variables $a=\eps z/b$ yields
\begin{equation}\label{app:test}
 \ip{q_\delta-Q_0}{W_\delta}\gtrsim \eps\log(1/\rho),\qquad
 \|W_\delta\|_2^2\approx \eps\log(1/\rho).
\end{equation}
Let $\Theta$ be the compactly supported primitive of $\theta$. {In the sense of distributions,}
$W_\delta=\partial_a\bigl[\mathbf1_{[3\rho,b_0]}(b)(\eps/b)\Theta(ab/\eps)\bigr]$.
The squared $L^2$ norm of the expression in brackets is at most
${\EstC}\eps^3\int_{3\rho}^{b_0}b^{-3}\dd b\le {\EstC}\eps^3\rho^{-2}$. 
\TrimText{The part of the exact remainder above a growing cutoff admits a matching
upper bound.} Set ${F_\delta^{\rm edge}}=q_\delta-Q_0$ and
$L_\delta=\log(1/\rho)$. \TrimText{We claim that
$\|(I-\Pi_N)R_\delta\|_{H^2}\approx \delta^{5/4}\sqrt{\log(1/\delta)}$.}

\TrimText{Indeed }\eqref{sharp:scalar-l2-rate} gives
$\|{F_\delta^{\rm edge}}\|_2\le {\EstC}\sqrt{\eps L_\delta}$.
The primitive estimate above yields
$\|\Pi_NW_\delta\|_2\le {\EstC} N\eps^{3/2}/\rho$. {Indeed, $\partial_a=\partial_x+\partial_y$ in this chart, so its Fourier multiplier on $|k|\le N$ has modulus at most $\sqrt{2}N$. Also, $N\eps/\rho\le\delta^{1/16}$.} Consequently
$|\langle {F_\delta^{\rm edge}},\Pi_NW_\delta\rangle|\le {\EstC}\eps L_\delta\,\frac{N\eps}{\rho\sqrt{L_\delta} }=o(\eps L_\delta)$.
By \eqref{app:test}, $(I-\Pi_N){F_\delta^{\rm edge}}$ therefore has $L^2$ norm
at least $c\sqrt{\eps L_\delta}$. On the same modes
$\|(I-\Pi_N)\widetilde e_\delta\|_2\le o(1)/N=o(\sqrt\eps)$.
The lower and upper estimates now follow from \eqref{app:res} and
$|1-|k|^2|\approx1+|k|^2$ on $|k|>N$.
Since $d_\delta\ge\|(I-\Pi_N)R_\delta\|_{H^2}$, the same lower
bound holds for $d_\delta$. Combining this with the upper bound
proved after Corollary~\ref{det:identification} in
Section~\ref{det:identification-section}, we obtain
$d_\delta\approx\delta^{5/4}\sqrt{\log(1/\delta)}$.
\subsection{Constraints on a weak limit}
Pass to a sequence along which $R_\delta/d_\delta\rightharpoonup h$ in $H^2$.
By \eqref{app:inputs} and the lower bound for $d_\delta$, one has $Ph=h$. Set $q=(1+\Delta)h$.
We first show that $Kq=0$. Write $v=\psi_\delta-\psi_0$. Since
$\Delta\psi_0=-\psi_0$, the linear part of $J(\psi_0+v,\Delta(\psi_0+v))$
is $K(1+\Delta)v$. For any smooth fixed test function $w$, periodic
integration by parts gives
\[
 |\ip{J(v,\Delta v)}{w}|\le {\EstC}_w\|v\|_{H^2}^2,\qquad
 |\ip{J(\psi_\delta,\partial_x^2\psi_\delta)}{w}|
 \le {\EstC}_w\|\psi_\delta\|_{H^2}^2.
\]
Moving the four derivatives onto $w$ also bounds the difference
$\delta(L_{\gamma_\delta}^2\psi_\delta-\Delta^2\psi_0)$ by
${\EstC}_w\delta(\|v\|_{L^2}+|\gamma_\delta|)$ in the pairing.
Since $\Delta^2\psi_0+Y=F_0$ and $KQ_0=-F_0$, the terms of order
$\delta$ cancel. The remaining error $|\langle K(1+\Delta)R_\delta,w\rangle|$ is $O_w(\delta^2+|\gamma_\delta|)=o(d_\delta)$.
Dividing by $d_\delta$ and passing to the weak limit gives
$\langle q,Kw\rangle=0$ for every smooth $w$. Hence $Kq=0$
in distributions.

Each regular level $\psi_0=t$ with $0<|t|<1$ is a connected closed curve.
Near each regular point, choose local coordinates $(t,\vartheta)$,
where $t=\psi_0$ labels the streamline and $\vartheta$ measures
the position along it. Then $K=a(t,\vartheta)\partial_\vartheta$,
where $a$ is smooth and nonvanishing. Thus $Kq=0$ gives $\partial_\vartheta q=0$ in
distributions there. Overlapping charts and connectedness give
$q=f(\psi_0)$ almost everywhere. The exceptional levels have area zero.
In particular $q$ is invariant under exchange of $x,y$. The multiplier
$(1+\Delta)^{-1}P$ has the same symmetry, so $h$ is exchange symmetric.

A second identity uses the exact solution. For every smooth real $g$, set
${\mathscr I_g}(\psi,\gamma)=\ip{L_\gamma\psi}{L_\gamma g(\psi)}+\ip{Y}{g(\psi)}$.
The stream-function test used in Okamoto's selection condition
\cite{Okamoto1994}, applied here to \eqref{eq:F} with
$g(\psi_\delta)$, yields ${\mathscr I_g}(\psi_\delta,\gamma_\delta)=0$.
The transport part vanishes by $J(\psi_\delta,g(\psi_\delta))=0$. Also
${\mathscr I_g}(\psi_0,0)=\ip{F_0}{g(\psi_0)}=0$ by exchange symmetry.
The map is twice continuously differentiable locally on $H^2\times\R$,
by the two-dimensional embeddings $H^2\subset L^\infty$ and
$H^1\subset L^4$ and the chain rule. Its stream-function derivative at
$(\psi_0,0)$ is
\[
 D_\psi {\mathscr I_g}[v]=\ip{\Delta v}{\Delta g(\psi_0)}
                 +\ip{F_0}{g'(\psi_0)v}.
\]
Since $Q_0$ is odd in $x$, so is $\phi=\mathsf S Q_0$.
As $\psi_0$ and $F_0$ are even in $x$, we have
$\ip{\Delta\phi}{\Delta g(\psi_0)}=0$ and
$\ip{F_0}{g'(\psi_0)\phi}=0$ by symmetry.
Taylor expansion of ${\mathscr I_g}(\psi_\delta,\gamma_\delta)$
now leaves an error $O_g(\delta^2+|\gamma_\delta|)=o(d_\delta)$, so one has $\langle\Delta R_\delta,\Delta g(\psi_0)\rangle+\langle F_0,g'(\psi_0)R_\delta\rangle=O_g(\delta^2+|\gamma_\delta|)$. Dividing
by $d_\delta$ and using exchange symmetry of $h$ in the second term gives
\begin{equation}\label{app:orth}
 \ip{\Delta h}{\Delta g(\psi_0)}=0\qquad\text{for every smooth }g.
\end{equation}

\subsection{The one-dimensional energy identity}
For regular $t$ define the densities
\[
 m(t)=\frac1{4\pi^2}\int_{\psi_0=t}\frac{\dd\sigma}{|\nabla\psi_0|},
 \qquad A(t)=\frac1{4\pi^2}\int_{\psi_0=t}|\nabla\psi_0|\dd\sigma.
\]
For $\Sigma_t=\{\psi_0=t\}$, let $\bar h(t)={\int_{\Sigma_t}\frac{h(x,y)}{|\nabla\psi_0|}\,d\sigma}/{\int_{\Sigma_t}\frac{1}{|\nabla\psi_0|}\,d\sigma}$. Coarea and Jensen's inequality give
$f,\bar h\in L^2(m\dd t)$ and $\int_{-1}^1m\dd t=1$. Since
$\Delta\psi_0=-\psi_0$, integration by parts yields $A'=-t m$
distributionally, including across $t=0$. For example,
$\int A g'\dd t=\int\nabla\psi_0\cdot\nabla g(\psi_0)\dd A=\int t m g\dd t$
for compactly supported $g$. Near a saddle, $\psi_0=-\cos p\cos s$ is
a product of the smooth local coordinates $\cos p,\cos s$. In a small
square the level density is bounded by a constant times
{$\int_{|t|/r_0}^{r_0}\dd u/u$ for a fixed coordinate square of half-width $0<r_0<1$ and $0<|t|<r_0^2$, so $m(t)=O(1+|\log|t||)$.}
For $|t|$ sufficiently small, the level set $\{\psi_0=t\}$ contains
an arc of length at least $c>0$ on which $|\nabla\psi_0|\ge c$.
Hence $A(t)$ is bounded away from zero near $t=0$.
Since $A'(t)=-tm(t)$ is locally bounded and $A(t)>0$ at every
regular value, $A$ has a strictly positive, locally Lipschitz
representative on $(-1,1)$.
Near either extremum, the Morse lemma gives local coordinates
$(u,v)$ in which $1-|\psi_0|=u^2+v^2$. Thus both the length of
the level curve $\{\psi_0=t\}$ and $|\nabla\psi_0|$ along it are
comparable to $\sqrt{1-|t|}$. By the definitions of $m$ and $A$,
we obtain $m(t)\approx1$ and $A(t)\approx1-|t|$ as $t\to\pm1$.
Since $\Delta h=q-h$, \eqref{app:orth} first gives
$\ip{q}{\Delta g(\psi_0)}=\ip{h}{\Delta g(\psi_0)}
=\ip{q-h}{g(\psi_0)}$. Using
$\Delta g(\psi_0)=g''(\psi_0)|\nabla\psi_0|^2-\psi_0g'(\psi_0)$ gives
\begin{equation}\label{app:weak}
 \int_{-1}^1 f(t)(A(t)g'(t))'\dd t
 =\int_{-1}^1 m(t)(f(t)-\bar h(t))g(t)\dd t
 \qquad(g\in C^\infty([-1,1])).
\end{equation}
Write $B(t)=\int_{-1}^t {m(s)\bigl(f(s)-\bar h(s)\bigr)\,\dd s}$. This is absolutely continuous
up to the endpoints, and $B(-1)=B(1)=0$ by \eqref{app:weak} with $g=1$.
%
For any $\eta\in C_c^\infty((-1,1))$, take
$g(t)=\int_{-1}^t\eta(s)\,\dd s$ in \eqref{app:weak}.
Since $B'=m(f-\bar h)$ and $B(\pm1)=0$, integration by parts gives
$\int_{-1}^1 f(A\eta)'\,\dd t=\int_{-1}^1 B'g\,\dd t =-\int_{-1}^1 B\eta\,\dd t$.
Expanding $(A\eta)'$ yields $(Af)'=A'f+B$ in distributions.
Since $A'f=-tmf\in L^1(-1,1)$ and $B$ is bounded,
$Af$ is locally absolutely continuous.
As $A$ is strictly positive and locally Lipschitz on $(-1,1)$,
$f$ is also locally absolutely continuous and satisfies
$Af'=B$ almost everywhere on $(-1,1)$.
By Cauchy--Schwarz, $B(t)$
is $O(\sqrt{1-|t|})$ near each endpoint. Hence $f'=B/A$ is integrable
up to the ends, $f$ has finite endpoint limits and $\int A|f'|^2<\infty$.
We can therefore integrate $fB'$ by parts to get
\[
 -\int_{-1}^1 A|f'|^2\dd t=\int_{-1}^1 m f(f-\bar h)\dd t
 =\|q\|_2^2-\ip{h}{(1+\Delta)h}.
\]
Since $Ph=h$,
$\ip{h}{(1+\Delta)h}=\sum_{|k|^2\ge2}(1-|k|^2)|\widehat h_k|^2\le0$.
The equality forces $q=0$ and then $h=0$. 
Since every weakly convergent subsequence has limit zero,
$R_\delta/d_\delta\rightharpoonup0$ in $H^2$.
The compact embedding $H^2\hookrightarrow\hookrightarrow H^{2-\eta}$ then gives
$R_\delta/d_\delta\to0$ strongly in $H^{2-\eta}$ for every $\eta>0$.

In particular, the first-order expansion cannot be extended to
 $\psi_\delta=\psi_0+\delta\phi+t_\delta\Phi+o_{H^2}(t_\delta)$
for any $t_\delta>0$ and any fixed nonzero $\Phi\in H^2$.
Indeed, if $R_\delta/t_\delta\to\Phi$ strongly in $H^2$ along
a subsequence, then $d_\delta/t_\delta\to\|\Phi\|_{H^2}$.
On the other hand, along the same subsequence,
$\frac{R_\delta}{t_\delta}=\frac{d_\delta}{t_\delta}\frac{R_\delta}{d_\delta}\rightharpoonup0\quad\text{in }H^2$.
Hence $\Phi=0$. {This completes the proof of Theorem~\ref{app:theorem}.}
\subsection{The next correction to the full stream function}
\label{app:correction-section}
Write $\phi_\delta^a=\phi_\delta$ for the coefficient of the matched
background $z_\delta^a=(\psi_\delta^a,\gamma_\delta^a)$ in \eqref{close:reconstruct}, so that
$\gamma_\delta^a=8\delta\langle q_\delta,Y\rangle,~\phi_\delta^a=(1+L_{\gamma_\delta^a})^{-1}Pq_\delta,~\psi_\delta^a=\psi_0+\delta\phi_\delta^a$.
The inverse acts on $\Ran P$. Define $(v_\delta,b_\delta)\in\mathcal X$ by
\begin{equation}\label{app:correction-solve}
 D\F_\delta(z_\delta^a)(v_\delta,b_\delta)=-\F_\delta(z_\delta^a),
 \qquad \langle v_\delta,Y\rangle=0 .
\end{equation}
Propositions~\ref{close:background} and~\ref{inv:inverse} give a unique
solution for this prescribed background.

\begin{proposition}\label{app:correction-prop}
Let $\phi_\delta^a$ denote the matched coefficient $\phi_\delta$ from
\eqref{close:reconstruct}, and let $(v_\delta,b_\delta)$ solve the
normalized linear equation \eqref{app:correction-solve} at the reconstructed
approximation. Then the full stream function has the expansion
\[
 \psi_\delta=\psi_0+\delta\phi+{\mathscr C_\delta}+o_{H^2}\bigl(\|{\mathscr C_\delta}\|_{H^2}\bigr){,}
\]
{where}
\begin{equation}\label{app:full-correction}
 {\mathscr C_\delta}=\delta(\phi_\delta^a-\phi)+Pv_\delta
                  -\tfrac{\kappa}{2}\delta^{3/2}X .
\end{equation}
{The relative error satisfies $\|R_\delta-{\mathscr C_\delta}\|_{H^2}/\|R_\delta\|_{H^2}\to0$.}
Along the normalized family of Theorem~\ref{thm:main},
\begin{equation}\label{app:relative-correction}
 \frac{\|\psi_\delta-\psi_0-\delta\phi-{\mathscr C_\delta}\|_{H^2}}
      {\|{\mathscr C_\delta}\|_{H^2}}\longrightarrow0,\qquad
 \frac{\|{\mathscr C_\delta}\|_{H^2}}{d_\delta}\longrightarrow1 .
\end{equation}
\end{proposition}

\begin{proof}
Write $h=\psi_\delta-\psi_\delta^a$ and $\beta=\gamma_\delta-\gamma_\delta^a$.
Estimate \eqref{close:error} gives $\|h\|_{H^3}+|\beta|=o(\delta)$.
At one derivative less, \eqref{sharp:sobolev-inputs} and Theorem~\ref{app:theorem} give
\[
 \delta\|\phi_\delta^a-\phi\|_{H^2}
 \le {\EstC}\delta^{5/4}\sqrt{1+\log(1/\delta)}\le {\EstC}' d_\delta .
\]
Since $h=R_\delta-\delta(\phi_\delta^a-\phi)$, this bounds $\|h\|_{H^2}$
by ${\EstC} d_\delta$. Equations \eqref{eq:main-parameter} and
\eqref{close:reconstruct}, together with Proposition~\ref{sharp:scalar-dissipation},
give $|\gamma_\delta|+|\gamma_\delta^a|=O(\delta^{3/2})=o(d_\delta)$.
Consequently
\begin{equation}\label{app:two-norms}
 \|h\|_{H^3}+|\beta|=o(\delta),\qquad
 \|h\|_{H^2}+|\beta|\le {\EstC} d_\delta .
\end{equation}

Put $a=\psi_\delta^a$, $L=L_{\gamma_\delta^a}$ and $M=\partial_x^2$.
Using $L_{\gamma_\delta}=L-\beta M$ in \eqref{eq:F} gives the Taylor remainder
\begin{align*}
 &\F_\delta(z_\delta^a+(h,\beta))-\F_\delta(z_\delta^a)
                          -D\F_\delta(z_\delta^a)(h,\beta)\\
 &\quad=\delta\bigl[-2\beta LMh+\beta^2 M^2(a+h)\bigr]+J(h,Lh)-\beta\bigl[J(h,Ma)+J(a,Mh)+J(h,Mh)\bigr].
\end{align*}
The viscous terms have $H^{-1}$ norm at most
${\EstC}\delta(|\beta|\|h\|_{H^3}+\beta^2)$, since $a$ and $a+h$ are bounded
in $H^3$. By \eqref{close:jacobian-bound},
$\|J(h,Lh)\|_{H^{-1}}\le {\EstC}\|h\|_{H^3}\|h\|_{H^2}$.
The same inequality bounds the three terms in the last line, including
their factor $|\beta|$, by
${\EstC}|\beta|(\|h\|_{H^3}+\|h\|_{H^2}+\|h\|_{H^3}\|h\|_{H^2})$.
The entire remainder therefore has $H^{-1}$ norm at most
\[
 {\EstC}(\|h\|_{H^3}+|\beta|)(\|h\|_{H^2}+|\beta|)
       =o(\delta d_\delta).
\]
Since $\F_\delta(z_\delta^a+(h,\beta))=0$, equation
\eqref{app:correction-solve} and the inverse estimate \eqref{inv:estimate} yield
\[
 \|h-v_\delta\|_{H^3}+|\beta-b_\delta|=o(d_\delta).
\]
Projecting onto $\Ran P$ now gives
$P R_\delta=\delta(\phi_\delta^a-\phi)+Pv_\delta+o_{H^2}(d_\delta)$.
For the complementary modes, the normalization and \eqref{eq:main-first}
give $(1-P)R_\delta=-(\kappa/2)\delta^{3/2}X+o_{H^2}(\delta^{3/2})$.
Adding the two projections gives $\|R_\delta-{\mathscr C_\delta}\|_{H^2}=o(d_\delta)$.
The reverse triangle inequality yields $\|{\mathscr C_\delta}\|_{H^2}/d_\delta\to1$,
which proves \eqref{app:relative-correction}.
\end{proof}

\subsection{\texorpdfstring{{An upper bound for the error after the next correction}}{An upper bound for the error after the next correction}}
\label{app:absolute-section}
\begin{proposition}\label{app:absolute-prop}
{Let $(v_\delta,b_\delta)$ be the unique solution of the normalized linear equation \eqref{app:correction-solve} at the reconstructed approximation \eqref{close:reconstruct}.}
The projected correction satisfies $Pv_\delta/\delta\to0$ strongly in
$H^3(\T^2)$. More precisely,
\[
 \frac{\|Pv_\delta\|_{H^3}}{\delta}
 \le \frac{\|v_\delta\|_{H^3}}{\delta}
 \le {\EstC}\delta^{1/24}\bigl(1+\log(1/\delta)\bigr)
 \longrightarrow 0 .
\]
{Let ${\mathscr C_\delta}$ be given by \eqref{app:full-correction}. The error
$E_\delta=R_\delta-{\mathscr C_\delta}$ satisfies, for all sufficiently small
$\delta>0$,}
\begin{equation}\label{app:absolute-bound}
 \|E_\delta\|_{H^2}\le {{\EstC}\delta^{31/24}\Lambda_\delta^{3/2}},
 \qquad \Lambda_\delta=1+\log(1/\delta).
\end{equation}
\end{proposition}

\begin{proof}
\smallskip\noindent\emph{Regularization of the Jacobian.}
In the coordinates \eqref{eq:ps}, put $\ell_c(t)=\log|\cos t|$ and
$z=\cos p\cos s=-\psi_0$. Then $Kz=0$ and
$Q_0=\ell_c(p)-\ell_c(s)$. {As in Proposition~\ref{prop:profile-geometry},}
$\phi=U(p)-U(s)$, where $U$ is the even $\pi$-periodic solution of
$U+\tfrac12U''=\log|2\cos t|$. For $0<\eta\le1$ set
$B_\eta=\bigl(U(p)+U(s)-2U(\pi/2)\bigr)\frac{z}{z^2+\eta^2}$.
This function is periodic in $(x,y)$, centrally even and invariant under
$x\leftrightarrow y$. Its constant and first Fourier modes lie in
$\operatorname{span}\{1,X+Y\}$, so $KPB_\eta=KB_\eta$. We claim that
\begin{equation}\label{app:jacobian-regularization}
 \|B_\eta\|_{H^1}\le {\EstC}\eta^{-2},\qquad
 \|KB_\eta+J(\phi,Q_0)\|_{H^{-1}}\le {\EstC}\eta^{1/2}.
\end{equation}
The first estimate follows by differentiating $z/(z^2+\eta^2)$ and
using $U\in C^1$. For the second, introduce the periodic function
$G_\tau(t)=\ell_c(t)-\frac12\log \frac{\cos^2t+\tau^2}{1+\tau^2}\qquad(\tau>0)$.
The coordinate formula \eqref{eq:geometry}, $Kz=0$, and
$J(\phi,Q_0)=[U'(p)\ell_c'(s)-U'(s)\ell_c'(p)]/2$ give
\begin{equation*}
 2\bigl(KB_\eta+J(\phi,Q_0)\bigr)
 =\partial_s\!\left[U'(p)G_{\eta/|\cos p|}(s)\right]
  -\partial_p\!\left[U'(s)G_{\eta/|\cos s|}(p)\right].
\end{equation*}
The derivatives are distributional. In each bracket the parameter of
$G$ is constant in the variable of differentiation. Its value at a
zero denominator can be taken by the limit $G_\infty=\ell_c$.

We have $\|G_\tau\|_{L^2(0,2\pi)}\le {\EstC}\min(1,\sqrt{\tau})$.
Indeed $|G_\tau|\le|\ell_c|$. For $0<\tau\le1$, if $r$ is the distance
to the nearest zero of $\cos t$, then
$|G_\tau(t)|\le\tfrac12\log(1+{\EstC}\tau^2/r^2)$. Substituting $r=\tau u$
and using $\int_0^\infty\log^2(1+{\EstC}/u^2)\dd u<\infty$ gives the claimed
bound. Symmetry gives $U'=0$ at those zeros, and integrating the
equation for $U''$ yields $|U'(t)|\le {\EstC}r(1+|\log r|)$ near them. Hence
\[
 \int_0^{2\pi}|U'(p)|^2
       \|G_{\eta/|\cos p|}\|_{L^2(0,2\pi)}^2\dd p
 \le {\EstC}\eta\int_0^{2\pi}\frac{|U'(p)|^2}{|\cos p|}\dd p
 \le {\EstC}\eta .
\]
The same estimate with $p,s$ interchanged proves
\eqref{app:jacobian-regularization} by the $L^2$ bound for both
distributional primitives.

\smallskip\noindent\emph{Size of the linear correction.}
First, the residual identity \eqref{close:residual-exact} gives
\begin{equation}\label{app:quant-background}
 \left\|\delta^{-2}\F_\delta(z_\delta^a)
    -\bigl(\phi-Q_0+J(\phi,Q_0)\bigr)\right\|_{H^{-1}}
 \le {\EstC}\delta^{1/24}\Lambda_\delta .
\end{equation}
Indeed, \eqref{glue:residual} bounds $e_\delta/\delta$ by the right-hand
side. By \eqref{sharp:scalar-limits} and \eqref{close:reconstruct},
$m_\delta=O(\sqrt\delta)$, $\gamma_\delta^a=O(\delta^{3/2})$ and
$\|q_\delta\|_{H^1}=O(\delta^{-1/4})$. These bounds control the next
two terms in \eqref{close:residual-exact}. The $L^4$ approximation
\eqref{glue:l4} and the elliptic estimate \eqref{elliptic1} give
\[
 \|Q_\delta^a-Q_0\|_4+\|\phi_\delta^a-\phi\|_{W^{2,4}}
 \le {\EstC}\delta^{1/8}\Lambda_\delta^{1/4}.
\]
Applying \eqref{close:jacobian-bound} to the difference of the two
Jacobians proves \eqref{app:quant-background}.

Write $\mathscr A_\delta^a=D\F_\delta(z_\delta^a)$ and use the
pair $(h_N,\beta_N)$ from \eqref{close:outer-correction}, with
$N=\lfloor\delta^{-1/16}\rfloor$. The diagonal coefficients of
$f=Q_0-\phi$ in \eqref{close:fN} have size $O(1/n)$, so
\[
 \|f-f_N\|_{H^{-1}}^2\le {\EstC}\sum_{n>N}n^{-4}\le {\EstC} N^{-3}.
\]
In \eqref{close:actual-response} the remaining errors after division
by $\delta^2$ are bounded by
${\EstC}(\delta N^4+|\gamma_\delta^a|N^2+\delta)$.
Since $N^{-3/2}=O(\delta^{3/32})$ and
$\delta N^4=O(\delta^{3/4})$, it follows that
\[
 \|\delta^{-2}\mathscr A_\delta^a(h_N,\beta_N)-(Q_0-\phi)\|_{H^{-1}}
 \le {\EstC}\delta^{1/24}\Lambda_\delta .
\]

Now set $\eta=\delta^{1/12}$ and
$k_\delta=\delta^2(1+\Delta)^{-1}PB_\eta$. By
\eqref{app:jacobian-regularization}, $\|k_\delta\|_{H^3}
\le {\EstC}\delta^2\eta^{-2}={\EstC}\delta^{11/6}$. In
\eqref{close:operator-difference} we have
$\|\nabla(\psi_\delta^a-\psi_0)\|_\infty=O(\delta)$ and
$\|Q_\delta^a\|_2=O(1)$. Including the viscous term
$\delta\Delta^2 k_\delta$, we obtain
$\|\mathscr A_\delta^a(k_\delta,0)-\delta^2 KB_\eta\|_{H^{-1}}\le {\EstC}\delta\|k_\delta\|_{H^3}$.
In particular the normalized error is $O(\delta\eta^{-2})$, while
the error in replacing $KB_\eta$ by $-J(\phi,Q_0)$ is
$O(\sqrt\eta)=O(\delta^{1/24})$. Adding these estimates cancels both
terms in the leading residual of \eqref{app:quant-background} and yields
$\|\F_\delta(z_\delta^a)+\mathscr A_\delta^a(h_N+k_\delta,\beta_N)\|_{H^{-1}}\le {\EstC}\delta^{2+1/24}\Lambda_\delta$.
By \eqref{app:correction-solve} and the inverse bound \eqref{inv:estimate},
the $\mathcal X$ distance from $(v_\delta,b_\delta)$ to
$(h_N+k_\delta,\beta_N)$ is at most ${\EstC}\delta^{25/24}\Lambda_\delta$.
The latter pair has norm $O(\delta^{7/4}+\delta^{11/6})$ by
\eqref{close:outer-size}. Thus
\begin{equation}\label{app:quant-linear}
 \|(v_\delta,b_\delta)\|_{\mathcal X}\le
 {\EstC}\delta^{25/24}\Lambda_\delta .
\end{equation}
Since $P$ deletes Fourier modes, $\|Pv_\delta\|_{H^3}\le\|v_\delta\|_{H^3}$.
{Dividing \eqref{app:quant-linear} by $\delta$ and using
$\delta^{1/24}\Lambda_\delta\to0$ proves the first assertion of this proposition.}

\smallskip\noindent\emph{Quadratic error in the exact solution.}
Put $w=(\psi_\delta-\psi_\delta^a,\gamma_\delta-\gamma_\delta^a)$.
Taylor's bound \eqref{inv:taylor-bound}, the exact equation and
\eqref{inv:estimate} give
$\|w-(v_\delta,b_\delta)\|_{\mathcal X}\le {\EstC}\delta^{-1}\|w\|_{\mathcal X}^2$.
Since $\|w\|_{\mathcal X}=o(\delta)$ by \eqref{close:error}, absorption
gives $\|w\|_{\mathcal X}\le 2\|(v_\delta,b_\delta)\|_{\mathcal X}$
{for small $\delta$. Using \eqref{app:quant-linear} in this estimate
gives $\|w\|_{\mathcal X}\le {\EstC}\delta^{25/24}\Lambda_\delta$.
\TrimText{The quadratic estimate alone would give
$\|PE_\delta\|_{H^2}\le {\EstC}\delta^{13/12}\Lambda_\delta^2$.
We can improve it by keeping the two norms separate.}
Indeed, writing $w=(h,\beta)$ as in the proof of
Proposition~\ref{app:correction-prop}, \eqref{app:two-norms} and
Theorem~\ref{app:theorem} give
$\|h\|_{H^2}+|\beta|\le {\EstC}d_\delta\le {\EstC}\delta^{5/4}\Lambda_\delta^{1/2}$.
Using the Taylor estimate in that proof and \eqref{inv:estimate}, we obtain
\[
 \begin{aligned}
 \|PE_\delta\|_{H^2}
 &=\|P(h-v_\delta)\|_{H^2}\le {\EstC}\delta^{-1}(\|h\|_{H^3}+|\beta|)(\|h\|_{H^2}+|\beta|)\\
 &\le {\EstC}\delta^{-1}\delta^{25/24}\Lambda_\delta
                  \,\delta^{5/4}\Lambda_\delta^{1/2}
 ={\EstC}\delta^{31/24}\Lambda_\delta^{3/2}.
 \end{aligned}
\]
Finally, \eqref{eq:main-first} and \eqref{app:full-correction} give
$(1-P)E_\delta=o_{H^2}(\delta^{3/2})$. Adding the two projections
proves \eqref{app:absolute-bound}.}
\end{proof}
}

\section{The square transfer coefficient}
\label{jc:section}

We use the notation of Section~\ref{jl:section} with $\mu=0$ and $\delta=t^2$. Set
$T_H=PKP$, $\mathcal D_t=\mathcal D_{t,0}$ and
\[
 q_{t,0}=(T_H-t^2B)^{-1}g,\qquad
 \tau_t=-\langle g,q_{t,0}\rangle,\qquad d_t(0)=8\tau_t.
\]

\begin{proposition}\label{jc:capacity}
For $m_t(0)=\min_{w\in U\cap H^1,\,w_{11}=-1}\mathcal D_t(w)$, we have
\[
  \tau_t=\frac{1}{64m_t(0)},\qquad
  \lim_{t\downarrow0}\frac{m_t(0)}{t}
   =J_\infty=\frac4\pi\int_0^\infty\sech^2(p^2)\,dp
   =\frac{\kappa}{8}.
\]
In particular $td_t(0)\to(8J_\infty)^{-1}$ and
$\|q_{t,0}\|_{H^1}=O(t^{-3/2})$.
\end{proposition}

\begin{proof}
By \eqref{jl:blocks} with $\mu=0$, we have $\tau_t=1/(64m_t(0))$.
It remains to determine the limit of $td_t(0)$.

Let $A_t=T_H-t^2B$, $w=Pq_\delta$ and $m_\delta=\langle q_\delta,Y\rangle$,
where $q_\delta$ is the approximation in Proposition~\ref{glue:main}.
Since $(I-P)q_\delta=-2m_\delta(X-Y)$ by \eqref{close:first-q},
$K(X-Y)=4g$ and $PF_0=0$, projecting \eqref{sharp:inputs} gives
$A_tw=8m_\delta g+f_t,\qquad f_t=Pe_\delta-t^2(B+\Delta)w$.
The symbol of $B+\Delta$ is $\lambda/(\lambda-1)$ for $\lambda=|k|^2\ge2$.
Thus \eqref{sharp:inputs} gives $\|f_t\|_{H^{-1}}\le {\EstC}t^2$.

Set $z_t=(A_t^*)^{-1}g$. Since $\langle g,z_t\rangle=\langle g,q_{t,0}\rangle$
and $T_H$ is skew-symmetric, testing the two equations against $q_{t,0}$
and $z_t$, respectively, gives
$t^2\|B^{1/2}q_{t,0}\|_2^2=t^2\|B^{1/2}z_t\|_2^2=d_t(0)/8$.
Hence $\|z_t\|_{H^1}\le {\EstC}t^{-1}\sqrt{d_t(0)}$, and
$\langle g,w\rangle=\langle z_t,A_tw\rangle=-m_\delta d_t(0)+O(t\sqrt{d_t(0)})$.
By Proposition~\ref{glue:main} and \eqref{eq:QFourier},
$\langle g,w\rangle\to\langle g,Q_0\rangle=-1/8$.
Moreover, \eqref{sharp:scalar-limits} and \eqref{sharp:gamma-law}
give $m_\delta=(\kappa/8)t+o(t)$. Consequently,
$(\kappa+o(1))td_t(0)=1+o(1)+O(\sqrt t\,\sqrt{td_t(0)})$.
Young's inequality gives $td_t(0)=O(1)$, so $td_t(0)\to1/\kappa$.
Thus $m_t(0)/t=1/(8td_t(0))\to\kappa/8$, and the energy identity above
gives $\|q_{t,0}\|_{H^1}=O(t^{-3/2})$.
\end{proof}
\section*{Acknowledgements}
Z. Chen was supported by the National Natural Science Foundation of
China (No.~12501294) and by start-up funds for doctoral research at
Anhui Normal University (No.~762350).
M. Fei was supported in part by the National Natural Science Foundation
of China (Nos.~12271004 and~12471222) and the Natural Science Foundation
of Anhui Province (No.~2308085J10).
C. Gao and Z. Lin were supported in part by the National Natural Science
Foundation of China (Nos.~12494541 and~12494544, respectively).
L. Liu was supported by the National Natural Science Foundation of China
(No.~12571243) and the Natural Science Foundation of Anhui Province
(No.~2508085Y004).
AI tools assisted in mathematical drafting, proof review and editorial preparation.
	
\section*{Declaration}
\textbf{Conflict of interest.} The authors declare that they have no conflicts of interest.


\begin{thebibliography}{99}
\setlength{\itemsep}{3pt plus 1pt minus .25pt}
\interlinepenalty=10000
\bibitem{Batchelor1956}
G. K. Batchelor,
\href{https://doi.org/10.1017/S0022112056000123}{\emph{On steady laminar flow with closed streamlines at large Reynolds number}},
Journal of Fluid Mechanics \textbf{1} (1956), no.~2, 177--190.

{
\bibitem{CaiWatanabe2021}
S. Cai and Y. Watanabe,
\href{https://doi.org/10.1016/j.cam.2021.113603}{\emph{Computer-assisted proofs of the existence of a symmetry-breaking bifurcation point for the Kolmogorov problem}},
Journal of Computational and Applied Mathematics \textbf{395} (2021), article~113603.\par}

{
\bibitem{ChenPrice2006}
Z.-M. Chen and W. G. Price,
\href{https://doi.org/10.1016/j.jmaa.2005.11.060}{\emph{Construction of circle bifurcations of a two-dimensional spatially periodic flow}},
Journal of Mathematical Analysis and Applications \textbf{324} (2006), no.~1, 66--81.\par}

{
\bibitem{ChildressKim2001}
S. Childress and S.-C. Kim,
\href{https://doi.org/10.1137/S003613999834981X}{\emph{Vorticity selection with multiple eddies in two-dimensional steady flow at high Reynolds number}},
SIAM Journal on Applied Mathematics \textbf{61} (2001), no.~5, 1605--1617.\par}

{
\bibitem{ChildressSoward1989}
S. Childress and A. M. Soward,
\href{https://doi.org/10.1017/S0022112089001965}{\emph{Scalar transport and alpha-effect for a family of cat's-eye flows}},
Journal of Fluid Mechanics \textbf{205} (1989), 99--133.\par}

\bibitem{CotiZelatiElgindiWidmayer2023}
M. Coti Zelati, T. M. Elgindi, and K. Widmayer,
\href{https://doi.org/10.1007/s00205-023-01842-3}{\emph{Stationary structures near the Kolmogorov and Poiseuille flows in the 2d Euler equations}},
Archive for Rational Mechanics and Analysis \textbf{247} (2023), article~12.

\bibitem{DrivasIyerNguyen2024}
T. D. Drivas, S. Iyer, and T. T. Nguyen,
\href{https://doi.org/10.1007/s00205-024-01991-z}{\emph{The Feynman--Lagerstrom criterion for boundary layers}},
Archive for Rational Mechanics and Analysis \textbf{248} (2024), article~55.

{
\bibitem{FannjiangPapanicolaou1994}
A. Fannjiang and G. Papanicolaou,
\href{https://doi.org/10.1137/S0036139992236785}{\emph{Convection enhanced diffusion for periodic flows}},
SIAM Journal on Applied Mathematics \textbf{54} (1994), no.~2, 333--408.\par}

\bibitem{FeiGaoLinTao2023}
M. Fei, C. Gao, Z. Lin, and T. Tao,
\href{https://doi.org/10.1007/s00220-022-04520-9}{\emph{Prandtl--Batchelor flows on a disk}},
Communications in Mathematical Physics \textbf{397} (2023), 1103--1161.

\bibitem{FeiGaoLinTao2024}
M. Fei, C. Gao, Z. Lin, and T. Tao,
\href{https://doi.org/10.1016/j.aim.2024.109994}{\emph{Prandtl--Batchelor flows on an annulus}},
Advances in Mathematics \textbf{458} (2024), article~109994.

\bibitem{FreidlinWentzell1993}
M. I. Freidlin and A. D. Wentzell,
\href{https://doi.org/10.1214/aop/1176989018}{\emph{Diffusion processes on graphs and the averaging principle}},
The Annals of Probability \textbf{21} (1993), no.~4, 2215--2245.

{
\bibitem{GalletYoung2013}
B. Gallet and W. R. Young,
\href{https://doi.org/10.1017/jfm.2012.524}{\emph{A two-dimensional vortex condensate at high Reynolds number}},
Journal of Fluid Mechanics \textbf{715} (2013), 359--388.\par}

{
\bibitem{GaoLin2026}
C. Gao and Z. Lin,
\href{https://arxiv.org/abs/2612.33265v1}{\emph{Two steady Kolmogorov flows with nonsmooth Euler limits on a fixed torus}},
arXiv:2612.33265v1 (2026).\par}

\TrimText{{\bibitem{GlattHoltzSverakVicol2015}
N. Glatt-Holtz, V. {\v S}ver\'ak, and V. Vicol,
\href{https://doi.org/10.1007/s00205-015-0841-6}{\emph{On inviscid limits for the stochastic Navier--Stokes equations and related models}},
Archive for Rational Mechanics and Analysis \textbf{217} (2015), no.~2, 619--649.}}

\bibitem{GuiXieXu2026}
C. Gui, C. Xie, and H. Xu,
\href{https://arxiv.org/abs/2601.08647v2}{\emph{A selection principle for 2D steady Euler flows via the vanishing viscosity limit}},
arXiv:2601.08647v2 (2026).

\bibitem{HaynesVanneste2014}
P. H. Haynes and J. Vanneste,
\href{https://doi.org/10.1017/jfm.2014.65}{\emph{Dispersion in the large-deviation regime. Part 2. Cellular flow at large P\'eclet number}},
Journal of Fluid Mechanics \textbf{745} (2014), 351--377.

{
\bibitem{Iudovich1965}
V. I. Iudovich,
\href{https://doi.org/10.1016/0021-8928(65)90062-6}{\emph{Example of the generation of a secondary stationary or periodic flow when there is loss of stability of the laminar flow of a viscous incompressible fluid}},
Journal of Applied Mathematics and Mechanics \textbf{29} (1965), no.~3, 527--544.\par}

\bibitem{IyerKomorowskiNovikovRyzhik2014}
G. Iyer, T. Komorowski, A. Novikov, and L. Ryzhik,
\href{https://doi.org/10.1016/j.anihpc.2013.06.003}{\emph{From homogenization to averaging in cellular flows}},
Annales de l'Institut Henri Poincar\'e C, Analyse non lin\'eaire \textbf{31} (2014), no.~5, 957--983.

\bibitem{KimOkamoto2003}
S.-C. Kim and H. Okamoto,
\href{https://doi.org/10.1093/imamat/68.2.119}{\emph{Bifurcations and inviscid limit of rhombic Navier--Stokes flows in tori}},
IMA Journal of Applied Mathematics \textbf{68} (2003), no.~2, 119--134.

\bibitem{KimOkamoto2010}
S.-C. Kim and H. Okamoto,
\href{https://doi.org/10.1007/s13160-010-0010-0}{\emph{Vortices of large scale appearing in the 2D stationary Navier--Stokes equations at large Reynolds numbers}},
Japan Journal of Industrial and Applied Mathematics \textbf{27} (2010), 47--71.

\bibitem{KimOkamoto2015}
S.-C. Kim and H. Okamoto,
\href{https://doi.org/10.1088/0951-7715/28/9/3219}{\emph{Unimodal patterns appearing in the Kolmogorov flows at large Reynolds numbers}},
Nonlinearity \textbf{28} (2015), no.~9, 3219--3242.

\bibitem{KimOkamoto2020}
S.-C. Kim and H. Okamoto,
\href{https://doi.org/10.7566/JPSJ.89.114401}{\emph{Prandtl--Batchelor theory for Kolmogorov flows}},
Journal of the Physical Society of Japan \textbf{89} (2020), no.~11, article~114401.

\bibitem{KimOkamoto2023}
S.-C. Kim and H. Okamoto,
\href{https://doi.org/10.1016/j.aml.2022.108500}{\emph{Stationary flows with highly localized vorticity of the incompressible viscous fluid at large Reynolds numbers}},
Applied Mathematics Letters \textbf{137} (2023), article~108500.

\bibitem{MatsudaMiyatake2002}
M. Matsuda and S. Miyatake,
\href{https://doi.org/10.2748/tmj/1113247600}{\emph{Bifurcation analysis of Kolmogorov flows}},
Tohoku Mathematical Journal (2) \textbf{54} (2002), no.~3, 329--365.

{
\bibitem{MeshalkinSinai1961}
L. D. Meshalkin and Ya. G. Sinai,
\href{https://doi.org/10.1016/0021-8928(62)90149-1}{\emph{Investigation of the stability of a stationary solution of a system of equations for the plane movement of an incompressible viscous liquid}},
Journal of Applied Mathematics and Mechanics \textbf{25} (1961), no.~6, 1700--1705.\par}

\bibitem{Morrey1958}
C. B. Morrey, Jr.,
\href{https://doi.org/10.2307/2372830}{\emph{On the analyticity of the solutions of analytic non-linear elliptic systems of partial differential equations. I. Analyticity in the interior}},
American Journal of Mathematics \textbf{80} (1958), 198--218.

{
\bibitem{NovikovPapanicolaou2001}
A. Novikov and G. Papanicolaou,
\href{https://doi.org/10.1017/S0022112001005730}{\emph{Eddy viscosity of cellular flows}},
Journal of Fluid Mechanics \textbf{446} (2001), 173--198.\par}

\bibitem{NovikovPapanicolaouRyzhik2005}
A. Novikov, G. Papanicolaou, and L. Ryzhik,
\href{https://doi.org/10.1002/cpa.20058}{\emph{Boundary layers for cellular flows at high P\'eclet numbers}},
Communications on Pure and Applied Mathematics \textbf{58} (2005), no.~7, 867--922.

\bibitem{Okamoto1994}
H. Okamoto,
\href{https://doi.org/10.1016/0893-9659(94)90048-5}{\emph{A variational problem arising in the two-dimensional Navier--Stokes equations with vanishing viscosity}},
Applied Mathematics Letters \textbf{7} (1994), no.~1, 29--33.

\bibitem{Okamoto1996}
H. Okamoto,
\href{https://doi.org/10.1007/BF02218891}{\emph{Nearly singular two-dimensional Kolmogorov flows for large Reynolds numbers}},
Journal of Dynamics and Differential Equations \textbf{8} (1996), no.~2, 203--220.

\bibitem{Okamoto1998}
H. Okamoto,
\href{https://doi.org/10.4171/DMS/1-3/50}{\emph{A study of bifurcation of Kolmogorov flows with an emphasis on the singular limit}},
Proceedings of the International Congress of Mathematicians, Vol.~III (Berlin, 1998),
Documenta Mathematica, Extra Volume ICM 1998, 513--522.

\bibitem{OkamotoShoji1993}
H. Okamoto and M. Sh\=oji,
\href{https://doi.org/10.1007/BF03167572}{\emph{Bifurcation diagrams in Kolmogorov's problem of viscous incompressible fluid on 2-D flat tori}},
Japan Journal of Industrial and Applied Mathematics \textbf{10} (1993), no.~2, 191--218.

{
\bibitem{SongTao2027}
J. Song and T. Tao,
\href{https://doi.org/10.3934/dcds.2026170}{\emph{Vanishing viscosity limit of the forced steady Navier--Stokes equations with slip boundary condition in a finite channel}},
Discrete and Continuous Dynamical Systems \textbf{59} (2027), 331--371.\par}

\bibitem{Watanabe2016}
Y. Watanabe,
\href{https://doi.org/10.1016/j.cam.2016.01.055}{\emph{An efficient numerical verification method for the Kolmogorov problem of incompressible viscous fluid}},
Journal of Computational and Applied Mathematics \textbf{302} (2016), 157--170.

\end{thebibliography}
\end{document}